\documentclass[12pt,letterpaper,leqno]{amsart}
\usepackage{amsmath}
\usepackage{amssymb}
\usepackage{mathtools}
\usepackage{mathrsfs}
\usepackage{microtype}
\usepackage[margin=1in]{geometry}
\usepackage{needspace}
\usepackage{cite}
\usepackage{hyperref}

\hypersetup{
  bookmarksdepth=3,
  pdftitle={Conformal soliton resolution for the 3D energy-critical wave equation: elliptic and geometric equivalences},
  pdfauthor={Xuwen Chen, Justin Holmer, and Shunlin Shen},
  pdfsubject={Energy-critical wave equations, stationary Yamabe profiles, and Gromov--Hausdorff geometry},
  pdfkeywords={Energy-critical wave equation, soliton resolution conjecture, rigidity conjecture of compact solutions, Yamabe equation, conformal orbit isolation, Gromov--Hausdorff isolation}
}

\renewcommand{\baselinestretch}{1.10}
\allowdisplaybreaks[1]
\numberwithin{equation}{section}

\newcommand{\la}{\lambda}
\newcommand{\al}{\alpha}
\newcommand{\be}{\beta}
\newcommand{\ga}{\gamma}
\newcommand{\Ga}{\Gamma}
\newcommand{\V}{\Vert}
\newcommand{\ep}{\epsilon}
\newcommand{\ve}{\varepsilon}
\newcommand{\de}{\delta}
\newcommand{\vp}{\varphi}
\newcommand{\ka}{\kappa}

\newcommand{\Om}{\Omega}
\newcommand{\om}{\omega}

\newcommand{\n}[1]{\Vert #1\Vert }
\newcommand{\bn}[1]{\big \Vert #1 \big \Vert }

\newcommand{\lr}[1]{\left\{ #1\right\} }
\newcommand{\lrc}[1]{\left[ #1\right] }
\newcommand{\lrs}[1]{\left( #1\right) }
\newcommand{\lrv}[1]{\left| #1\right| }
\newcommand{\lra}[1]{\langle #1\rangle}

\newcommand{\bblra}[1]{\Big\langle #1\Big\rangle }
\newcommand{\abs}[1]{|#1| }

\newcommand{\wt}[1]{\widetilde{#1} }
\newcommand{\wq}{\infty}
\newcommand{\pa}{\partial}

\newcommand{\R}{\mathbb{R}}
\newcommand{\Sthree}{\mathbb{S}^{3}}
\newcommand{\G}{\mathcal{G}}
\newcommand{\cH}{\mathcal{H}}
\newcommand{\T}{\mathcal{T}}
\newcommand{\m}{\mathfrak{m}}
\newcommand{\Mod}{\mathcal{M}}
\newcommand{\Reach}{\mathcal{U}}

\DeclareMathOperator{\supp}{supp}

\newcommand{\dist}{\operatorname{dist}}
\DeclareMathOperator{\Conf}{Conf}
\DeclareMathOperator{\Stab}{Stab}

\newtheorem{theorem}{Theorem}[section]
\newtheorem{proposition}[theorem]{Proposition}
\newtheorem{lemma}[theorem]{Lemma}
\newtheorem{corollary}[theorem]{Corollary}
\theoremstyle{definition}
\newtheorem{conjecture}[theorem]{Conjecture}
\newtheorem*{example}{Examples}
\theoremstyle{remark}
\newtheorem{remark}[theorem]{Remark}

\newcommand{\proofstep}[1]{\par\smallskip\noindent\textit{#1.}\enspace}

\title[CONFORMAL SOLITON RESOLUTION: FORMULATION AND EQUIVALENCES]
{Conformal soliton resolution for the 3D\\
energy-critical wave equation:\\
elliptic and geometric equivalences}

\author{Xuwen Chen}
\email{xuwenmath@gmail.com}
\author{Justin Holmer}
\email{justin\_holmer@brown.edu}
\author{Shunlin Shen}
\email{slshen@ustc.edu.cn}

\AtBeginDocument{\begingroup\fontsize{7}{8}\selectfont\endgroup}

\begin{document}

\begin{abstract}
Soliton resolution predicts that a nonlinear wave eventually separates into free radiation and finitely many traveling waves whose shapes are fixed up to translation and rescaling. We study this problem for forward-global
solutions of the three-dimensional focusing energy-critical wave equation.
As shown by our earlier counterexamples, there exists a localized core whose shape continues to vary under conformal
transformations. We prove that when each core is allowed to vary within a fixed conformal orbit, soliton resolution is equivalent to an isolation problem for stationary solutions
of the Yamabe equation on the three-dimensional sphere. For each finite bound $B>0$
on the total mass at any one velocity, the reformulated conjecture
holds exactly when every nonzero stationary conformal orbit of mass at most $B$ is isolated in the strong $H^{1}(\mathbb S^{3})$ quotient topology on that mass range. This isolation condition is equivalent to Gromov--Hausdorff isolation of the corresponding compact metric spaces among those arising from nonzero stationary solutions of mass at most $B$.
During the course of the proof, we settle the three-dimensional Duyckaerts--Kenig--Merle rigidity conjecture for solutions with the
compactness property, without a nondegeneracy assumption. Combining this equivalence with the classification of positive stationary solutions, the nodal energy gap, and our counterexamples, we discover a finite threshold $B_0$, strictly
greater than twice the ground-state mass, such that the original
fixed-profile conjecture holds for $0<B<B_{0}$, without symmetry assumptions or any additional restriction on the number of cores, and fails for every $B>B_{0}$.
The mass bound is imposed separately at each velocity and does not require small total energy. In particular, it implies an equal-mass soliton resolution.
The celebrated radial soliton resolution theorem provides a direct
and important example of our machinery.
\end{abstract}
\maketitle
\vspace{-1.5\baselineskip}
\tableofcontents

\section{Introduction}
We consider the focusing energy-critical wave equation
\begin{equation}\label{equ:energy critical wave equation}
u_{tt}-\Delta u=u^{5},\qquad x\in\R^{3},
\end{equation}
and write
\begin{equation*}
\vec{u}(t)=(u(t),u_{t}(t)),\qquad \cH=\dot{H}^{1}(\R^{3})\times L^{2}(\R^{3}).
\end{equation*}
We work with strong solutions defined for all forward times whose energy remains uniformly bounded, namely
\begin{equation*}
\sup_{t\geq 0}\n{\vec{u}(t)}_{\cH}<\wq.
\end{equation*}
As usual, a strong solution belongs locally to $L_{t}^{5}L_{x}^{10}$ on its interval of existence.

The soliton resolution conjecture predicts that, as $t\to\wq$,
such a solution separates into a free wave $v$ and finitely many
traveling waves. Here, the free wave $v$ satisfies
$$\Box v=(\pa_{t}^{2}-\Delta)v=0.$$
To describe the traveling waves, we first consider the stationary equation
\begin{equation}\label{equ:stationary equation,Q}
-\Delta Q=Q^{5},\qquad Q\in\dot{H}^{1}(\R^{3}).
\end{equation}
We denote by $\Sigma$ the set of nonzero real solutions of \eqref{equ:stationary equation,Q}.
For $Q\in\Sigma$, we define its mass by
\begin{equation}\label{equ:mass,Q}
\m(Q)=\frac{1}{3}\int_{\R^{3}}\abs{\nabla Q}^{2}\,dx=\frac{1}{3}\int_{\R^{3}}\abs{Q}^{6}
\,dx.
\end{equation}
By the sharp Sobolev inequality \cite{Aubin,Talenti} and Rosen's computation of the three-dimensional constant \cite{Rosen}, we have
\begin{equation}\label{equ:ground state mass bound}
\m(Q)\geq \m(W)=\frac{\sqrt{3}\pi^{2}}{4},
\qquad W(x)=\lrs{1+\frac{\abs{x}^{2}}{3}}^{-\frac{1}{2}},
\end{equation}
where $W$ is the ground state.

The Lorentz invariance of \eqref{equ:energy critical wave equation}
allows us to associate a traveling wave with each stationary solution.
For $\be\in\R^{3}$ with $\abs{\be}<1$, we define the Lorentz factor $\ga_{\be}$ and the map $S_{\be}$ by
\begin{equation}\label{equ:Lorentz map}
\begin{gathered}
 \ga_{\be}=(1-\abs{\be}^{2})^{-\frac{1}{2}},\qquad
 S_{\be}x=x+\frac{\ga_{\be}-1}{\abs{\be}^{2}}(\be\cdot x)\be\quad(\be\ne0),\qquad S_{0}=I,\\
 S_\be^{-2}=I-\be\otimes\be,\qquad
 S_\be\be=\ga_\be\be,\qquad\det S_\be=\ga_\be .
\end{gathered}
\end{equation}
The Lorentz change of spacetime coordinates
\begin{equation*}
(t,x)\longmapsto\bigl(\ga_{\be}(t-\be\cdot x),\, S_{\be}x-\ga_{\be}t\be\bigr)
\end{equation*}
preserves the equation in \eqref{equ:energy critical wave equation}, as recalled in \cite[Section~6]{DKMcompact}. Applying this change of variables to the stationary solution $Q(x)$,
we obtain the traveling wave with velocity $\be$
 \begin{equation*}
 u(t,x)=Q\bigl(S_{\be}(x-t\be)\bigr).
 \end{equation*}
After scaling by $\la>0$ and translating the center to $a$ at time zero, the solution has the form $f(x-t\be)$, with initial data
 \begin{equation}\label{equ:traveling wave,initial data}
 \T_{\la,a,\be}Q=(f,-\be\cdot\nabla f),\qquad
  f(x)=\la^{-\frac{1}{2}}Q\lrs{\frac{S_{\be}(x-a)}{\la}}.
 \end{equation}

In a soliton decomposition, several traveling waves may have
the same velocity. It is therefore natural to group them by
velocity and consider their total mass at each velocity.
A finite list $(\be_{g},M_{g})_{g=1}^{d}$ with distinct velocities $\be_{g}$ satisfying $\abs{\be_{g}}<1$ and corresponding total masses $M_{g}>0$ is called \emph{compatible} with $u$ if every sequence $t_{n}\to\wq$
has a subsequence, still denoted by $t_{n}$, along which
\begin{equation}\label{equ:profile decomposition,masses}
\begin{gathered}
 \vec{u}(t_{n})-\vec{v}(t_{n})=\sum_{j=1}^{J}\T_{\la_{j,n},a_{j,n},\be^{j}}Q_{j}+o_{\cH}(1),\\
 \be^{j}\in\{\be_{1},\ldots,\be_{d}\},\qquad
 \sum_{j:\,\be^{j}=\be_{g}}\m(Q_{j})=M_{g}\quad(1\leq g\leq d).
\end{gathered}
\end{equation}
Here, $v$ denotes the canonical free wave of $u$ characterized by \eqref{equ:free radiation,exterior convergence}, and $Q_{j}\in\Sigma$.
The scales and centers are further required to satisfy
\begin{equation}\label{equ:separation of parameters,intro}
\frac{\la_{j,n}}{t_{n}}\longrightarrow0,\qquad
\frac{a_{j,n}}{t_{n}}\longrightarrow\be^{j},\qquad
D_{ij,n}:=\frac{\la_{i,n}}{\la_{j,n}}+\frac{\la_{j,n}}{\la_{i,n}}+
\frac{\abs{a_{i,n}-a_{j,n}}}{\la_{i,n}}\longrightarrow\wq\quad(i\ne j).
\end{equation}

For $0<B<\wq$, we impose an upper bound on the total mass
at each velocity and set
\begin{equation}\label{equ:bounded mass class}
\Reach_{B}=\{u:\exists\,(\be_{g},M_{g})_{g=1}^{d}
\text{ compatible with }u,\quad M_{g}\leq B,\quad 1\leq g\leq d\}.
\end{equation}
In this setting, we state the conjecture of Duyckaerts, Kenig, and Merle in the following bounded-mass form.

\begin{conjecture}[Fixed-profile soliton resolution, {\mbox{\cite[Conjecture~5.5]{DKM}}} on $\Reach_{B}$]\label{conj:fixed profile soliton resolution}
For each $u\in\Reach_{B}$, there exist a free wave $v$, an integer $J\geq 0$, and fixed pairs $(Q_{j},\be^{j})$,
with $Q_{j}\in\Sigma$ and $\abs{\be^{j}}<1$, such that for every sequence $t_{n}\to\wq$, we can choose $\la_{j,n}>0$ and $a_{j,n}\in\R^{3}$ satisfying
\begin{equation}\label{equ:soliton resolution,fixed profiles,intro}
\vec{u}(t_{n})=\vec{v}(t_{n})+\sum_{j=1}^{J}\T_{\la_{j,n},a_{j,n},\be^{j}}Q_{j}
+o_{\cH}(1).
\end{equation}
The scattering case corresponds to $J=0$. The parameters satisfy
\begin{equation}\label{equ:orthogonality of the parameters}
D_{ij,n}\longrightarrow\wq\qquad(i\ne j).
\end{equation}
\end{conjecture}

A central feature of Conjecture~\ref{conj:fixed profile soliton resolution} is that the profiles $Q_{j}$ are independent of the sequence $t_{n}\to\wq$.
In our three- and five-dimensional counterexamples \cite{CHS,CHS5}, a single nonradial profile visits distinct similarity classes in the same conformal orbit. This suggests fixing its conformal class.
In fact, under full conformal nondegeneracy, we established in \cite[Theorem~1.2]{CHS} and \cite[Theorem~1.4]{CHS5} that a one-soliton decomposition along one sequence extends to all large times with the same conformal class, velocity,
and free wave.

In \cite[Theorems~1.1--1.3]{CHStower}, we used one sign-changing Hopf state to construct another counterexample with an oscillating profile, a forward-global two-soliton tower with zero asymptotic free radiation,
and a concentric two-bubble type~II blow-up.
To allow both changes of shape and interactions between scales, we adapt our earlier conformal resolution conjecture to $\Reach_{B}$, keeping track of the total mass at each velocity.

\vspace{0pt minus 1.5pt}
We arrived at the precise formulation of this conformal soliton resolution,
now Conjecture~\ref{conj:conformal soliton resolution},
when we found a purely elliptic criterion after \cite{CHS,CHS5,CHStower}.
Conformal soliton resolution on $\Reach_B$ holds if and only if
the stationary conformal orbits of mass at most $B$ are isolated.
We use this equivalence to establish a sharp threshold in $B$ for
Conjecture~\ref{conj:fixed profile soliton resolution}.
In the radial case, the profiles reduce to signed rescalings of $W$.
We thus recover the theorem of Duyckaerts, Kenig, and Merle
\cite[Theorem~1]{DKMradial} for bounded forward-global solutions.
We also settle their rigidity conjecture for compact solutions
\cite[Conjecture~5.4]{DKM} in dimension three without assuming nondegeneracy.\footnote{Requiring all $Q\in\Sigma$ to be nondegenerate is a strong assumption.
In three dimensions, this alone gives conformal soliton resolution for every $B>0$.
See Corollary~\ref{cor:nondegeneracy} and its proof in Section~\ref{sec:Proofs of the three corollaries}.}

\vspace{0pt minus 1.5pt}
On the other hand, we show that Conjecture~\ref{conj:conformal soliton resolution}
is optimal with respect to the choice of symmetry group.
See Remark~\ref{rem:optimality}.
In fact, the very examples that rule out Conjecture~\ref{conj:fixed profile soliton resolution}
in three dimensions
(\cite[Theorem~1.1]{CHS} and \cite[Theorem~1.1]{CHStower})
also single out its replacement.
No admissible group yields resolution for more solutions.
Any strictly stronger formulation fails for both examples.

To describe the conformal changes of a stationary profile,
we identify $\Sthree$ with $\R^{3}\cup\{\infty\}$
by stereographic projection.
Under this identification, the full conformal group of $\Sthree$
is generated by translations, orthogonal transformations,
dilations, and inversion in the unit sphere. More precisely,
\begin{equation*}
\G=\Conf(\Sthree)=\bblra{x\mapsto x+a,\quad x\mapsto Ox,\quad
x\mapsto\la x,\quad x\mapsto\frac{x}{\abs{x}^{2}}},
\end{equation*}
where $a\in\R^{3}$, $O\in O(3)$, and $\la>0$.
The subgroup $O(4)\subset\G$ acts by restriction on $\Sthree\subset\R^{4}$.
For $g\in\G$, the critical action on $\dot{H}^{1}(\R^{3})$ is given by
\begin{equation}\label{equ:conformal action in Euclidean coordinates}
(\rho(g)Q)(x)
=\abs{\det Dg^{-1}(x)}^{\frac{1}{6}}\,Q(g^{-1}(x)).
\end{equation}
For every $Q\in\Sigma$, we have
\begin{equation*}
 \rho(g)Q\in\Sigma,\qquad \m(\rho(g)Q)=\m(Q).
\end{equation*}
In view of this invariance and the counterexamples discussed above,
we propose the following reformulation of
Conjecture~\ref{conj:fixed profile soliton resolution}.
%Inversion gives the Kelvin transform $Q(x)\mapsto\abs{x}^{-1}Q(x/\abs{x}^{2})$.
%The action preserves \eqref{equ:stationary equation,Q} and the mass $\m$.

\begin{conjecture}[Conformal soliton resolution, {\mbox{\cite[Section~1.2]{CHS}}} and {\mbox{\cite[Conjecture~1.3]{CHS5}}}]\label{conj:conformal soliton resolution}
Let $u\in\Reach_{B}$ and let the pairs $(\be_{g},M_{g})_{g=1}^{d}$ be compatible with $u$.
Then there exist $J\geq 0$, stationary states $Q_{1},\ldots,Q_{J}\in\Sigma$,
and velocities $\be^{1},\ldots,\be^{J}$ such that
\begin{equation*}
 \be^{j}\in\{\be_{1},\ldots,\be_{d}\},\qquad
 \sum_{j:\,\be^{j}=\be_{g}}\m(Q_{j})=M_{g}\quad(1\leq g\leq d).
\end{equation*}
For every sequence $t_{n}\to\wq$, we can choose $\la_{j,n}>0$, $a_{j,n}\in\R^{3}$, and $k_{j,n}\in O(4)$ such that
\begin{equation}\label{equ:soliton resolution,conformal orbits,intro}
\vec{u}(t_{n})=\vec{v}(t_{n})+\sum_{j=1}^{J}\T_{\la_{j,n},a_{j,n},\be^{j}}
\bigl(\rho(k_{j,n})Q_{j}\bigr)+o_{\cH}(1).
\end{equation}
Here $v$ is the canonical free wave of $u$. The parameters satisfy
\begin{equation*}
\frac{\la_{j,n}}{t_{n}}\longrightarrow0,\qquad \frac{a_{j,n}}{t_{n}}\longrightarrow\be^{j}, \qquad D_{ij,n}\longrightarrow\wq\quad(i\ne j).
\end{equation*}
\end{conjecture}

\begin{remark}[Optimality of Conjecture~\ref{conj:conformal soliton resolution}]\label{rem:optimality}
After constructing our counterexamples, we considered two possibilities.
Allowing more symmetries might yield resolution for more solutions.
Confining each profile to a smaller orbit might give a finer description.
The discussion in \cite[Section~3.1.3, p.~745]{DKMcompact}
already hints at this optimality.
Let $H$ be a group of $\dot H^1$-isometries of $\Sigma$ containing
translations and dilations.
We use the same $H$ for all profiles and all solutions.
We compare resolutions over all bounded forward-global solutions,
with no common mass bound.
In \eqref{equ:soliton resolution,conformal orbits,intro}, we fix the $H$-orbit of each profile.
We call the resulting formulation \emph{strictly stronger} if it excludes
some solution that admits conformal soliton resolution.
The bounded linear maps on $\dot H^1$ preserving $\Sigma$ are precisely
$\pm\rho(g)$, $g\in\G$ (Proposition~\ref{prop:stationary symmetry}).
Their restrictions exhaust the isometries of $\Sigma$
(Corollary~\ref{cor:stationary distance}).
Thus the largest group adds only a sign change to the conformal group.
This puts $W$ and $-W$ in one orbit.
To resolve even one of our two three-dimensional examples, we must have
$\rho(\G^+)\subseteq H$, where $\G^+$ is the orientation-preserving conformal group.
Once this inclusion holds, resolution modulo $H$ and conformal soliton resolution
hold for exactly the same solutions (Corollary~\ref{cor:choice of profile classes}).
\end{remark}

We denote the conformal orbit of $Q$ by
 $$[Q]=\{\rho(g)Q:g\in\G\}.$$
Since the center $a_{j,n}$ and scale $\la_{j,n}$ already account for translations and dilations, the factor $k_{j,n}\in O(4)$ in \eqref{equ:soliton resolution,conformal orbits,intro} represents the remaining conformal freedom.
Hence, \eqref{equ:soliton resolution,conformal orbits,intro} allows each profile to vary within a fixed orbit $[Q_{j}]$.
Accordingly, Conjecture~\ref{conj:conformal soliton resolution} requires a fixed conformal orbit for each profile.
A continuous family of stationary states in distinct conformal orbits could obstruct this choice.
We therefore ask whether the conformal orbits of stationary states are isolated.
For this purpose, we adopt the strong $\dot{H}^{1}$ quotient topology on
\begin{equation}\label{equ:stationary conformal orbits,def}
\Mod_{B}=\{Q\in\Sigma:\m(Q)\leq B\}/\G.
\end{equation}
\begin{conjecture}[Stationary orbit isolation]\label{conj:isolation of stationary conformal orbits}
Every orbit in $\Mod_{B}$ is isolated. Equivalently, for each $Q\in\Sigma$ with $\m(Q)\leq B$,
there exists $\ep>0$ such that for every $R\in\Sigma$,
\begin{equation*}
\m(R)\leq B,\qquad \n{R-Q}_{\dot{H}^{1}}<\ep
\qquad\Longrightarrow\qquad R\in[Q].
\end{equation*}
\end{conjecture}
%By Proposition~\ref{prop:analytic arc through a nonisolated orbit}, this is equivalent to requiring that every nonempty compact connected subset of $\Mod_{B}$ be a singleton.
%Equivalently, $[Q(s)]$ is constant along every real-analytic arc of stationary states of mass at most $B$.

The conformal invariance of the stationary equation
\eqref{equ:stationary equation,Q} suggests a geometric formulation
of Conjecture~\ref{conj:isolation of stationary conformal orbits}.
Indeed, under stereographic projection, the stationary equation
takes the form of the Yamabe equation on $\Sthree$ \cite{LP}.

Let $g_{0}$ be the unit round metric on $\Sthree$.
We write the Yamabe equation as
\begin{equation}\label{equ:Yamabe equation on the sphere}
-\Delta_{g_{0}}q+\frac{3}{4}q=q^{5}.
\end{equation}
For each $Q\in\Sigma$, let $q$ be its spherical representative.
Under this correspondence, we identify the conformal orbits
$[Q]$ and $[q]$.

Each such $q$ induces a conformal metric
\begin{equation*}
g_{q}:=\abs{q}^{4}g_{0}
\qquad\text{on}\qquad U_{q}:=\{q\ne0\}.
\end{equation*}
By \eqref{equ:Yamabe equation on the sphere} and the conformal
transformation law for scalar curvature in dimension three,
the scalar curvature and volume of this metric satisfy
\begin{equation}\label{equ:curvature and volume identities}
\begin{aligned}
 R(g_{q})&=8\abs{q}^{-5}\lrs{-\Delta_{g_{0}}+\frac{3}{4}}\abs{q}=8\quad\text{on }U_{q},\\
 \operatorname{Vol}_{g_{q}}(U_{q})&=\int_{U_{q}}\abs{q}^{6}\,dV_{0}
 =\int_{\Sthree}\abs{q}^{6}\,dV_{0}=3\m(q)=3\m(Q),
\end{aligned}
\end{equation}
where $R(g)$ denotes the scalar curvature of $g$.

For
\begin{equation*}
 0\ne w\in C^{\wq}(\Sthree;\R),
\end{equation*}
we define $U_{w}$ and $g_{w}$ in the same way and introduce the pseudodistance
\begin{equation}\label{equ:pseudodistance,dq}
d_{w}(x,y):=\inf_{\ga:x\to y}\int_{\ga}\abs{w}^{2}\,ds_{0},
\end{equation}
where $\ga:x\to y$ denotes a piecewise smooth path in $\Sthree$ from $x$ to $y$,
and $ds_{0}$ is the $g_{0}$-arclength element.
Let $X_{w}:=\Sthree/{\sim_{w}}$ be the metric quotient with quotient map $p_{w}:\Sthree\to X_{w}$, where
\begin{equation*}
 p_{w}(x)=p_{w}(y)\quad\Longleftrightarrow\quad x\sim_{w}y
 \quad\Longleftrightarrow\quad d_{w}(x,y)=0,\qquad
 d_{X_{w}}(p_{w}(x),p_{w}(y))=d_{w}(x,y).
\end{equation*}
It is easy to see that $X_{w}$ is a compact metric space.
To compare such spaces up to isometry, we consider the class
\begin{equation*}
 [X_{w}]:=\lr{Y:\ Y\text{ is a compact metric space and }Y\simeq X_{w}},
\end{equation*}
where $Y\simeq X_{w}$ means that $Y$ is isometric to $X_{w}$.
For compact metric spaces $X$ and $Y$, we write $d_{\mathrm{GH}}(X,Y)$
for their Gromov--Hausdorff distance \cite[Definition~7.3.10]{BBI},
which depends only on $[X]$ and $[Y]$.
This distance measures how close isometric copies of $X$ and $Y$ can be in a common metric space.

In view of the curvature and volume identities \eqref{equ:curvature and volume identities},
the mass bound $\m(Q)\leq B$ has a natural geometric
counterpart. For $0<B<\wq$, we therefore consider
\begin{equation}\label{equ:bounded volume class}
\mathcal{X}_{B}:=\lr{[X_{w}]\ \middle|\
\begin{array}{l}
 0\ne w\in C^{\wq}(\Sthree;\R),\\
 g_{w}=\abs{w}^{4}g_{0},\quad R(g_{w})=8\ \text{on }U_{w},\\
 \operatorname{Vol}_{g_{w}}(U_{w})\leq 3B
\end{array}} .
\end{equation}

The following conjecture is the geometric version of Conjecture~\ref{conj:isolation of stationary conformal orbits}.
\begin{conjecture}[Collapsed spherical metrics]\label{conj:Gromov-Hausdorff isolation}
Each $[X]\in\mathcal{X}_{B}$ is isolated in $(\mathcal{X}_{B},d_{\mathrm{GH}})$. More precisely, there exists $\ep=\ep([X])>0$ such that
\begin{equation*}
\lr{[Y]\in\mathcal{X}_{B}\ \middle|\ d_{\mathrm{GH}}(X,Y)<\ep}=\{[X]\}.
\end{equation*}
\end{conjecture}

Our main result establishes the equivalence of the dynamical, elliptic, and geometric conjectures formulated above.
\begin{theorem}[Main theorem]\label{thm:main theorem}
For every finite positive $B$, Conjectures~\ref{conj:conformal soliton resolution}, \ref{conj:isolation of stationary conformal orbits}, and~\ref{conj:Gromov-Hausdorff isolation} are equivalent.
\end{theorem}

An immediate corollary of our main theorem is that nondegeneracy of
\eqref{equ:stationary equation,Q} alone implies conformal soliton resolution.
Here, nondegeneracy can be stated in two languages.
In the language of \eqref{equ:stationary equation,Q}, it is the nondegeneracy
condition~(1.8) in Duyckaerts--Kenig--Merle \cite{DKMcompact}.
In the language of \eqref{equ:Yamabe equation on the sphere}, it is
Assumption~(A3) in Bahri--Chanillo \cite[p.~453]{BC}.

\begin{corollary}\label{cor:nondegeneracy}
Suppose that Assumption~(A3) in \cite[p.~453]{BC} holds, or equivalently,
that every nonzero finite-energy solution of \eqref{equ:stationary equation,Q}
satisfies the nondegeneracy condition~(1.8) in \cite{DKMcompact}.
Then Conjectures~\ref{conj:conformal soliton resolution}--\ref{conj:Gromov-Hausdorff isolation}
(in particular, conformal soliton resolution) hold for every finite mass bound $B>0$.
\end{corollary}

Having clarified the role of nondegeneracy in soliton resolution,
we can no longer rely on nondegeneracy in our proof.
This has motivated us to broaden our perspective and seek new tools.

In proving Theorem~\ref{thm:main theorem}, we establish that
every bounded forward-global solution belongs to $\Reach_{B}$
for some finite $B$. The proof also leads to a rigidity result
for solutions with the compactness property.

Recall from \cite[Definition~1.1]{DKMcompact} that a solution
on its maximal interval of existence $I\ni0$ has the
\emph{compactness property} if there exist functions
$\la:I\to(0,\wq)$ and $a:I\to\R^{3}$ such that
\begin{equation}\label{equ:compactness property}
\lr{\bigl(\la(t)^{\frac{1}{2}}u(t,a(t)+\la(t)\,\cdot),
\la(t)^{\frac{3}{2}}u_{t}(t,a(t)+\la(t)\,\cdot)\bigr):t\in I}
\end{equation}
has compact closure in $\cH$.

In a series of fundamental works
\cite{DKMprofiles,DKMcompact,DKMglobal},
Duyckaerts, Kenig, and Merle developed the theory of
solutions with the compactness property.
They established global existence for such solutions
\cite[Theorem~1]{DKMglobal} and conjectured that every nonzero
solution with this property is a traveling wave
\cite[Conjecture~5.4]{DKM}.
A major step towards this conjecture was taken in
\cite[Theorem~1.3]{DKMcompact}, where they established rigidity
provided that one of the asymptotic stationary states is nondegenerate.
We resolve this conjecture in dimension three without
any nondegeneracy assumption.
\begin{corollary}[Rigidity conjecture for compact solutions {\mbox{\cite[Conjecture~5.4]{DKM}}}]\label{cor:rigidity of compact solutions}
Let $u$ be a strong solution of \eqref{equ:energy critical wave equation} with the compactness property on its maximal interval of existence $I\ni0$.
Then $I=\R$, and either $u=0$ or there exist $Q\in\Sigma$ and $\be\in\R^{3}$, $\abs{\be}<1$, such that
\begin{equation*}
u(t,x)=Q\bigl(S_{\be}(x-t\be)\bigr)\qquad(t\in\R).
\end{equation*}
\end{corollary}

Our counterexamples in \cite{CHS,CHS5} naturally raise the question of the range
of validity of Conjecture~\ref{conj:fixed profile soliton resolution}.
By Theorem~\ref{thm:main theorem}, together with the classification of positive stationary solutions,
the nodal energy gap, and our three-dimensional counterexample,
we obtain the following threshold result.
\begin{corollary}[Threshold for fixed-profile resolution]\label{cor:threshold for fixed profile resolution}
There exists a finite $B_{0}>2\m(W)$ such that Conjectures~\ref{conj:fixed profile soliton resolution} through \ref{conj:Gromov-Hausdorff isolation} hold for every $0<B<B_{0}$,
while Conjecture~\ref{conj:fixed profile soliton resolution} fails for every $B>B_{0}$.
\end{corollary}

We now illustrate the role of the mass bound at each velocity.

\begin{example}
For $d\geq1$, we obtain from Corollary~\ref{cor:threshold for fixed profile resolution}
\begin{equation*}
\max_{1\leq k\leq d}M_{k}<B_{0}
\quad\Longrightarrow\quad \text{$u$ admits fixed-profile soliton resolution}.
\end{equation*}

\smallskip
\noindent (a) An important example is the celebrated radial decomposition of
Duyckaerts, Kenig, and Merle \cite[Theorem~1]{DKMradial}. For a bounded
nonscattering forward-global radial solution, the decomposition
contains a fixed finite number $J$ of signed rescalings of $W$.
All bubbles have velocity zero, so
\[
 d=1,\qquad \beta_1=0,\qquad M_1=J\m(W).
\]
Radial fixed-profile resolution holds without the
restriction $M_1<B_0$. A verification is given in Section~\ref{sec:Wave Dynamics}.

\smallskip
\noindent (b) Kadar \cite[Theorem~1.1(c) and Lemmas~3.8 and~3.11]{Kadar} constructed a nonradial solution with four signed ground states traveling at distinct velocities. By \eqref{equ:traveling wave,energy and momentum}, we have
\begin{equation*}
E(\pm\T_{\la_{k},a_{k},\be_{k}}W)=\ga_{\be_{k}}\m(W),\qquad
M_{k}=\m(W)<B_{0}\quad(1\leq k\leq4),\qquad \sum_{k=1}^{4}M_{k}=4\m(W).
\end{equation*}

\smallskip
\noindent (c) Let $m_{\mathrm H}$ denote the mass of the Hopf state.
The pair $(0,m_{\mathrm H})$ is compatible with the oscillating solution in \cite[Theorem~1.1]{CHStower}, which violates Conjecture~\ref{conj:fixed profile soliton resolution}.
The forward-global Kelvin tower in \cite[Theorem~1.2]{CHStower} has two fixed profiles in the same conformal orbit. For the tower, we therefore have
\begin{equation*}
d=1,\qquad \be_{1}=0,\qquad B_{0}\leq m_{\mathrm H}<2m_{\mathrm H}=M_{1}.
\end{equation*}
To our knowledge, this is the only forward-global multi-core example in dimension three with fixed-profile resolution for which the total mass at some velocity exceeds $B_{0}$.
\end{example}

It is natural to ask what remains of soliton resolution
without a mass bound or an isolation assumption.
For the harmonic map heat flow from $\R^{2}$ to $\mathbb{S}^{2}$
without symmetry assumptions, Jendrej, Lawrie, and Schlag
\cite[Theorem~1.8 and Remark~1.9]{JLS} first established
convergence in continuous time to the family of
multi-bubble configurations, allowing both the bubbles
and their number to vary.

In a similar spirit, we establish the following
unconditional form of soliton resolution, in which
the velocities and the total mass at each velocity
remain fixed, while the individual profiles and their
number are allowed to vary with time.
\begin{corollary}[Equal-mass soliton resolution]\label{cor:equal mass soliton resolution}
Let $u$ be a bounded forward-global solution with canonical free wave $v$,
and let the pairs $(\be_{g},M_{g})_{g=1}^{d}$ be compatible with $u$.
For all sufficiently large $t$, we can choose a finite list $\mathcal{P}(t)$ of $J(t)$ quadruples
\begin{equation*}
(Q_{j}(t),\la_{j}(t),a_{j}(t),\be^{j}(t))\in
\Sigma\times(0,\wq)\times\R^{3}\times\{\be_{1},\ldots,\be_{d}\},
\qquad 1\leq j\leq J(t),
\end{equation*}
such that
\begin{equation*}
\sum_{j:\,\be^{j}(t)=\be_{g}}\m(Q_{j}(t))=M_{g}\quad(1\leq g\leq d).
\end{equation*}
With $D_{ij}(t)$ defined as in \eqref{equ:separation of parameters,intro}, we have
\begin{equation}\label{equ:resolution error}
\begin{aligned}
 F_{t}(\mathcal{P}(t))
 &:=\left\V\vec{u}(t)-\vec{v}(t)-\sum_{j=1}^{J(t)}
 \T_{\la_{j}(t),a_{j}(t),\be^{j}(t)}Q_{j}(t)\right\V_{\cH}\\
 &\quad+\sum_{j=1}^{J(t)}\lrs{\frac{\la_{j}(t)}{t}+\lrv{\frac{a_{j}(t)}{t}-\be^{j}(t)}}
 +\sum_{i\ne j}\frac{1}{D_{ij}(t)}\longrightarrow0\quad(t\to\wq).
\end{aligned}
\end{equation}
In particular, we have
\begin{equation*}
0\leq J(t)\leq\frac{1}{\m(W)}\sum_{k=1}^{d}M_{k},\qquad J(t)=0\quad\text{if $u$ scatters}.
\end{equation*}
\end{corollary}

Further interesting and important corollaries are presented in
Section~\ref{section:Further Corollaries}.

\subsection{Previous work and related results}
The study of the energy-critical wave equation goes back to the foundational
works of Struwe \cite{StruweWave}, Grillakis \cite{Grillakis}, and Shatah--Struwe \cite{ShatahStruwe} on global regularity for the
defocusing problem. In the focusing setting, the concentration-compactness
and rigidity approach of Kenig and Merle \cite{KenigMerle} initiated the modern study of
threshold dynamics and soliton resolution.

Duyckaerts, Kenig, and Merle \cite[Theorem~1]{DKMradial} established full-time resolution in the three-dimensional radial problem.
Shen \cite[Theorem~1.2]{ShenMultibubble}\footnote{This core count result used Example~(a).
Hence, one cannot use it to prove Example~(a).} further excluded two or more bubbles in radial global solutions and radial Type~II blow-up, which highlights the role of nonradial dynamics in the towers of \cite{CHStower}.

Beyond the radial setting, a further fundamental difficulty is to pass from
resolution along a sequence of times to resolution for all large times.
In dimensions three through five, Duyckaerts, Jia, Kenig, and Merle \cite[\href{https://arxiv.org/abs/1601.01871v3}{Theorem~1.1, Case~II}]{DJKM} obtained strong resolution in the energy space along a sequence $t_{n}\to\wq$ for every bounded forward-global solution.
For compactly supported data whose sequential decomposition consists of ground states moving at distinct velocities, Collot, Duyckaerts, Kenig, and Merle \cite{CDKM} established a dichotomy between resolution and collision, and they proved resolution for all large times whenever the decomposition contains at most two such profiles.

Closely related to soliton resolution is the classification of
solutions with the compactness property.
For such solutions, Duyckaerts, Kenig, and Merle obtained
traveling profiles along sequences in both time directions,
with a common velocity determined by energy and momentum \cite[\href{https://arxiv.org/abs/1311.0665v3}{Proposition~1.8 and Remark~1.9}]{DKMprofiles}.
They restated this result and proved rigidity when one asymptotic stationary state is nondegenerate \cite[Proposition~1.2 and Theorem~1.3]{DKMcompact}.
In Corollary~\ref{cor:rigidity of compact solutions}, we establish the three-dimensional classification without a nondegeneracy assumption.

In view of Theorem~\ref{thm:main theorem}, the structure of the set of
stationary solutions is of particular relevance to soliton resolution.
By the classification of Caffarelli, Gidas, and Spruck \cite[Corollary~8.2(b)]{CGS}, the positive solutions form one conformal orbit,
as do the negative solutions.
The situation is considerably more complicated for
sign-changing solutions.
Ding \cite{Ding} established their existence.
Subsequently, Del Pino, Musso, Pacard, and Pistoia
\cite{DMPPi} constructed families with unbounded energy,
and Musso and Wei \cite[\href{https://purehost.bath.ac.uk/ws/files/173510250/MussoWeiCMPRevised.pdf}{Theorem~1.1}]{MW} studied conformal nondegeneracy for specified members of these families, including a subsequence in dimension three.
By Weth's gap theorem \cite{Weth}, there exists $\de>0$ such that every sign-changing stationary solution has mass at least $2\m(W)+\de$.

A further question concerns the local structure of the
solution set near a given stationary state.
In this connection, Bahri and Chanillo
\cite[p.~453, Assumption~(A3)]{BC} consider the case
where the kernel of the linearized operator equals the
tangent space to the conformal orbit.
Under this hypothesis, the orbit is isolated by the modulation estimates in \cite[Lemmas~3.12 and~3.14]{DKMcompact}. Even if a transverse Jacobi field exists, a nonlinear obstruction may prevent its continuation.
In Section~\ref{section:Stationary Orbits and Their Spherical Geometry},
we show that failure of isolation leads to a real-analytic
arc of stationary solutions of constant mass in pairwise
distinct conformal orbits.

Another issue in the study of sign-changing solutions
is the regularity of their nodal sets.
The Hopf state used in our tower constructions provides
an example with a singular nodal set.\footnote{We gave the Hopf construction in Section~3.1 of the first version of
\cite{CHS} (\href{https://arxiv.org/abs/2611.17291v1}{arXiv:2611.17291v1}), following the Hopf and harmonic-morphism reductions of Clapp--Pistoia \cite[\href{https://arxiv.org/abs/1501.03349v1}{Section~3.1}]{CP} and Fern\'andez--Palmas--Petean \cite{FPP}.
For related signed-equivariant variational constructions on the sphere, see Clapp--Pistoia--Weth \cite[Section~2]{CPW}.} Its zero set consists of two Clifford tori meeting transversely along two Hopf fibers,
where both $q$ and its gradient vanish \cite[Section~2.2]{CHStower}.
The Hopf state therefore violates Assumption~(A2) of Bahri and Chanillo \cite[p.~453]{BC}, which requires zero to be a regular value of every sign-changing Yamabe solution on $\Sthree$.
The vanishing order at these crossings also enters the leading tower interaction.

From a geometric point of view, the presence of nodal sets
leads naturally to degenerate conformal metrics.
Such metrics also arise in the work of Ammann and Humbert
\cite{AH} on the second Yamabe invariant.
In Conjecture~\ref{conj:Gromov-Hausdorff isolation},
we ask whether the associated metric spaces are isolated,
up to isometry, in the Gromov--Hausdorff topology.
By Theorem~\ref{thm:main theorem}, this geometric question
is equivalent to conformal soliton resolution for the
three-dimensional energy-critical wave equation.

\section{Proofs of the main theorem and Corollaries~\ref{cor:nondegeneracy}--\ref{cor:equal mass soliton resolution}}\label{section:Proof of the Main Theorem and the Threshold Corollary}

In this section, we prove Theorem~\ref{thm:main theorem}
and Corollaries~\ref{cor:nondegeneracy}--\ref{cor:equal mass soliton resolution}.
Our proof relies on several theorems and propositions,
which we state here and prove in
Sections~\ref{section:Stationary Orbits and Their Spherical Geometry}--\ref{section:Construction of a Solution Oscillating along a Stationary Arc}.

\subsection{Equivalence of Conjectures~\ref{conj:isolation of stationary conformal orbits} and~\ref{conj:Gromov-Hausdorff isolation}}\label{sec:Equivalence of the Two Isolation Conjectures}
To establish the equivalence of
Conjectures~\ref{conj:isolation of stationary conformal orbits}
and~\ref{conj:Gromov-Hausdorff isolation},
we first ask to what extent we can recover a stationary solution $q$
from the isometry class of $X_{q}$, the metric quotient of $\Sthree$
associated with the pseudodistance $d_{q}$ in \eqref{equ:pseudodistance,dq}.
Since
\begin{equation*}
X_{\pm\rho(g)q}\simeq X_{q},\qquad g\in\G,
\end{equation*}
it is natural to ask whether the converse holds.
We answer this question in the following theorem,
which we prove in Section~\ref{sec:The Collapsed Nodal Metric}.

\Needspace{5\baselineskip}
\begin{theorem}[Intrinsic rigidity]\label{thm:intrinsic rigidity}
Let $q$ be a nonzero solution of the Yamabe equation
\eqref{equ:Yamabe equation on the sphere} and $p_q:\Sthree\to X_q$ be the quotient map.

\textup{(1)}\enspace For distinct $x,y\in\Sthree$, we have $p_q(x)=p_q(y)$ if and only
if $x,y$ belong to the same connected component of $\{q=0\}$.

\textup{(2)}\enspace For every $x\in\{q\ne0\}$, there exists $\de>0$ such that
$B_{g_q}(x,\de)\Subset\{q\ne0\}$ and
\begin{equation*}
 d_{X_q}(p_q(y),p_q(z)) =d_{g_q}(y,z) \qquad(y,z\in B_{g_q}(x,\de)),
\end{equation*}
where $g_q=|q|^4g_0$. In particular, we have
\begin{equation}\label{equ:scalar curvature and volume,Xq}
 \cH^3(X_q)=3\m(q),
\end{equation}
where $\cH^3$ denotes the three-dimensional Hausdorff measure.

\textup{(3)}\enspace For any nonzero solution $r$ of
\eqref{equ:Yamabe equation on the sphere} and any isometric embedding
$F:X_q\hookrightarrow X_r$, we have
\begin{equation*}
 F(X_q)=X_r.
\end{equation*}
Moreover,
\begin{equation}\label{equ:isometry of the metric spaces}
 X_q\simeq X_r \quad\Longleftrightarrow\quad r=\pm\rho(g)q\quad\text{for some }g\in\G.
\end{equation}
\end{theorem}

In the next proposition, we establish the continuity of the inverse map on each bounded
mass range.
We postpone the proof to Section~\ref{sec:The Collapsed Nodal Metric}.
\begin{proposition}[Continuity of the inverse map]\label{prop:inverse Gromov-Hausdorff continuity}
For $[q_n],[q]\in\Mod_B$, we have
\begin{equation*}
 d_{\mathrm{GH}}(X_{q_n},X_q)\longrightarrow0 \quad\Longleftrightarrow\quad \inf_{\ve=\pm1,\,g\in\G} \n{\ve\rho(g)q_n-q}_{H^1(\Sthree)} \longrightarrow0.
\end{equation*}
Consequently, the map
\begin{equation*}
 \{[q],[-q]\}\longmapsto[X_q]
\end{equation*}
is a homeomorphism of $\Mod_B/\{\pm1\}$ onto its image.
\end{proposition}

We can now deduce the equivalence of the two isolation conjectures from
Theorem~\ref{thm:intrinsic rigidity} and Proposition~\ref{prop:inverse Gromov-Hausdorff continuity}.

\begin{proof}[\textbf{Proof of the equivalence of Conjectures~\ref{conj:isolation of stationary conformal orbits} and~\ref{conj:Gromov-Hausdorff isolation}}]
Let $w$ satisfy the defining conditions of $\mathcal{X}_{B}$ in \eqref{equ:bounded volume class}.
By the curvature condition on $U_w$, vanishing on $\{w=0\}^{\circ}$ and continuity, we have
\begin{equation*}
-\Delta_{g_{0}}w+\frac{3}{4}w=w^{5}\quad\text{on }\Sthree,\qquad
3\m(w)=\int_{U_{w}}\abs{w}^{6}\,dV_{0}\leq 3B.
\end{equation*}
With $\Mod_{B}$ as in \eqref{equ:stationary conformal orbits,def}, Theorem~\ref{thm:intrinsic rigidity} and Proposition~\ref{prop:inverse Gromov-Hausdorff continuity} therefore give the homeomorphism
\begin{equation}\label{equ:orbit metric homeomorphism}
\Mod_{B}/\{\pm1\}\longrightarrow\mathcal{X}_{B},\qquad
\{[q],[-q]\}\longmapsto[X_{q}].
\end{equation}
Using the isometry $[q]\mapsto[-q]$ with respect to the quotient metric
\eqref{equ:distance between conformal orbits}, we have
\begin{equation*}
\begin{aligned}
[X_{q}]\text{ is isolated in }\mathcal{X}_{B}
&\quad\Longleftrightarrow\quad \{[q],[-q]\}\text{ is open in }\Mod_{B}\\
&\quad\Longleftrightarrow\quad [q]\text{ is isolated in }\Mod_{B}.
\end{aligned}
\end{equation*}
Each point of a finite open set in a metric space is isolated.
\end{proof}

\subsection{From Conjecture~\ref{conj:isolation of stationary conformal orbits} to Conjecture~\ref{conj:conformal soliton resolution}}\label{sec:From Isolation to Conformal Soliton Resolution}
By \cite[\href{https://arxiv.org/abs/1601.02107v1}{Theorem~2}]{DKMscattering},
each bounded forward-global solution $u$ has a canonical free wave $v$.
This free wave is unique by \cite[\href{https://arxiv.org/abs/1601.01871v3}{Lemma~9.1}]{DJKM}
and is characterized by
\begin{equation}\label{equ:free radiation,exterior convergence}
 \lim_{t\to\wq}\n{\vec{u}(t)-\vec{v}(t)}_{\cH(\abs{x}>t-R)}=0
 \qquad\text{for each fixed }R\in\R,
\end{equation}
where, for any measurable set $D\subset\R^{3}$, we write
\begin{equation*}
 \n{(f,g)}_{\cH(D)}^{2}:=\int_{D}\lrs{\abs{\nabla f}^{2}+\abs{g}^{2}}\,dx.
\end{equation*}
In Section~\ref{section:Prescribed-Time Resolution and Uniqueness of the Velocities and Masses},
we prove the following theorem on the uniqueness of the velocities and the corresponding total masses.

\begin{theorem}[Prescribed-time subsequential resolution, refining {\mbox{\cite[\href{https://arxiv.org/abs/1601.01871v3}{Theorem~1.1, Case~II}]{DJKM}}}]\label{thm:soliton resolution along a prescribed sequence}
Let $u$ be a bounded forward-global solution of \eqref{equ:energy critical wave equation}
and let $v$ be its canonical free wave characterized by \eqref{equ:free radiation,exterior convergence}.
Then, up to relabeling, there exists a unique finite list
\begin{equation*}
 (\be_{g},M_{g})_{g=1}^{d},\qquad d\geq0,\qquad
 \abs{\be_{g}}<1,\qquad M_{g}>0,\qquad \be_{g}\ne\be_{h}\quad(g\ne h),
\end{equation*}
with the following property. Given any sequence $t_{n}\to\wq$, we can pass to a subsequence,
still denoted by $t_{n}$, and find an integer $J\geq0$ and profiles $Q_{1},\ldots,Q_{J}\in\Sigma$
such that
\begin{equation*}
\begin{gathered}
 \vec{u}(t_{n})-\vec{v}(t_{n})=\sum_{j=1}^{J}\T_{\la_{j,n},a_{j,n},\be^{j}}Q_{j}+o_{\cH}(1),\\[4pt]
 \be^{j}\in\{\be_{1},\ldots,\be_{d}\},\qquad
 \sum_{j:\,\be^{j}=\be_{g}}\m(Q_{j})=M_{g}\quad(1\leq g\leq d),
\end{gathered}
\end{equation*}
where the parameters satisfy \eqref{equ:separation of parameters,intro}.
In particular, by \eqref{equ:bounded mass class},
\begin{equation*}
 u\in\bigcup_{0<B<\wq}\Reach_{B}.
\end{equation*}
\end{theorem}

For $u\in\Reach_{B}$, it remains to fix the conformal orbits.
In Section~\ref{section:Uniqueness of Conformal Orbits}, we prove the following proposition.
\begin{proposition}[Fixed conformal orbits]\label{prop:selection of the conformal orbits}
Assume Conjecture~\ref{conj:isolation of stationary conformal orbits} and let $u\in\Reach_{B}$.
Let $Q_{1},\ldots,Q_{m}$ and $P_{1},\ldots,P_{J}$ be the profiles at the same velocity $\be_{g}$
in any two decompositions \eqref{equ:profile decomposition,masses} satisfying \eqref{equ:separation of parameters,intro}.
Then, after relabeling, we have
\begin{equation*}
J=m,\qquad [P_{j}]=[Q_{j}],\qquad 1\leq j\leq m.
\end{equation*}
\end{proposition}

We now combine Theorem~\ref{thm:soliton resolution along a prescribed sequence} and Proposition~\ref{prop:selection of the conformal orbits} to obtain \eqref{equ:soliton resolution,conformal orbits,intro} and \eqref{equ:separation of parameters,intro}.

\begin{proof}[\textbf{Proof of Conjecture~\ref{conj:isolation of stationary conformal orbits} $\Rightarrow$ Conjecture~\ref{conj:conformal soliton resolution}}]
We assume Conjecture~\ref{conj:isolation of stationary conformal orbits},
fix $u\in\Reach_{B}$ and choose a list $(Q_{j},\be^{j})_{j=1}^{J}$
in \eqref{equ:profile decomposition,masses}.
Given $t_{n}\to\wq$, by Theorem~\ref{thm:soliton resolution along a prescribed sequence}
and Proposition~\ref{prop:selection of the conformal orbits},
we pass to a subsequence along which
\eqref{equ:profile decomposition,masses} holds with the list
\begin{equation*}
 \bigl(\rho(g_{j})Q_{j},\be^{j}\bigr)_{j=1}^{J},
 \qquad g_{j}\in\G,
\end{equation*}
where $g_{j}$ are independent of $n$.

For each $g\in\G$, we choose $k\in O(4)$ such that
\begin{equation*}
 k^{-1}(\wq)=g^{-1}(\wq)\quad\Longrightarrow\quad(gk^{-1})(\wq)=\wq.
\end{equation*}
Absorbing the orthogonal part of the similarity $gk^{-1}$ into $k$, we obtain
\begin{equation}\label{equ:conformal factorization}
 (gk^{-1})(x)=b+sx,\qquad s>0.
\end{equation}
Substituting the factorization \eqref{equ:conformal factorization} into the conformal action
\eqref{equ:conformal action in Euclidean coordinates} and the traveling wave data
\eqref{equ:traveling wave,initial data}, we derive
\begin{equation}\label{equ:absorption of conformal parameters}
 \T_{\la,a,\be}\bigl(\rho(g)Q\bigr)
 =\T_{s\la,a+\la S_{\be}^{-1}b,\be}\bigl(\rho(k)Q\bigr).
\end{equation}
From the parameter identity \eqref{equ:absorption of conformal parameters}, we get
\begin{equation*}
\la'_{j}\asymp\la_{j},\qquad
\abs{a'_{j}-a_{j}}\lesssim\la_{j},\qquad
D'_{ij}\asymp D_{ij}.
\end{equation*}
Thus, \eqref{equ:separation of parameters,intro} still holds. Setting
\begin{equation*}
 \mathcal{A}_{\mathrm{orb}}=\lr{\bigl(\rho(k_{j})Q_{j},\la_{j},a_{j},\be^{j}\bigr)_{j=1}^{J}:
 k_{j}\in O(4),\quad\la_{j}>0,\quad a_{j}\in\R^{3}},
\end{equation*}
we obtain
\begin{equation*}
 \mathcal{P}_{n}\in\mathcal{A}_{\mathrm{orb}},\qquad
 0\leq\inf_{\mathcal{P}\in\mathcal{A}_{\mathrm{orb}}}F_{t_{n}}(\mathcal{P})
 \leq F_{t_{n}}(\mathcal{P}_{n})\longrightarrow0,
\end{equation*}
where $F_{t}$ is defined by \eqref{equ:resolution error} in Corollary~\ref{cor:equal mass soliton resolution}.
Since $t_n\to\wq$ was arbitrary, we may choose $\mathcal{P}(t)\in\mathcal{A}_{\mathrm{orb}}$ such that
\begin{equation}\label{equ:distance to fixed conformal orbits}
F_{t}(\mathcal{P}(t))\leq\inf_{\mathcal{P}\in\mathcal{A}_{\mathrm{orb}}}F_{t}(\mathcal{P})+\frac{1}{t}
\longrightarrow0\qquad(t\to\wq).
\end{equation}
By the definition of the error functional \eqref{equ:resolution error},
the convergence \eqref{equ:distance to fixed conformal orbits} implies
\eqref{equ:soliton resolution,conformal orbits,intro} and \eqref{equ:separation of parameters,intro}.
\end{proof}

\subsection{From Conjecture~\ref{conj:conformal soliton resolution} to Conjecture~\ref{conj:isolation of stationary conformal orbits}}\label{sec:From Conformal Soliton Resolution to Isolation}
We prove by contraposition that each of Conjectures~\ref{conj:fixed profile soliton resolution}
and~\ref{conj:conformal soliton resolution} implies Conjecture~\ref{conj:isolation of stationary conformal orbits}.
The proof of Corollary~\ref{cor:threshold for fixed profile resolution} uses the first implication.
Our argument starts with the following result, proved in Section~\ref{sec:The Stationary Quotient and Analytic Arcs}.
\begin{proposition}[Analytic arc through a nonisolated orbit]\label{prop:analytic arc through a nonisolated orbit}
If $[q]$ is nonisolated in $\Mod_{B}$, there exist $\ep>0$ and an arc $q(s)$ of solutions of \eqref{equ:Yamabe equation on the sphere}, locally real analytic in each $H^{k}$, with
\begin{equation*}
q(0)=q,\qquad \m(q(s))=\m(q),\qquad [q(s)]\ne[q(t)]\quad(0\leq s<t<\ep).
\end{equation*}
Moreover, for some $0<s_{1}<s_{2}<\ep$ and some integer $m\geq0$, we have
\begin{equation*}
q'(s)\notin T_{q(s)}(\G q(s)),\qquad
\dim\ker_{H^{1}(\Sthree)}\lrs{-\Delta_{g_{0}}+\frac{3}{4}-5q(s)^{4}}=m+1\quad(s_{1}\leq s\leq s_{2}).
\end{equation*}
\end{proposition}

We use the following proposition, whose proof we defer to Section~\ref{section:Construction of a Solution Oscillating along a Stationary Arc}, to construct a solution of \eqref{equ:energy critical wave equation} with a profile that follows this arc.
\begin{proposition}[Construction of a solution oscillating along a stationary arc]\label{prop:construction of a solution oscillating along a stationary arc}
Let $a\mapsto Q(a)\in\Sigma$ be a real-analytic arc in $\dot{H}^{1}(\R^{3})$. Assume that
\begin{equation*}
\pa_{a}Q(a)\notin T_{Q(a)}(\G Q(a)),\qquad
\dim\ker_{\dot{H}^{1}(\R^{3})}\lrs{-\Delta-5Q(a)^{4}}=m+1,
\end{equation*}
where $m\geq0$ is independent of $a$.
On a sufficiently short interval $I=[a_{-},a_{+}]$, $a_{-}<a_{+}$,
we may choose conformal representatives, still denoted by $Q(a)$, with
$Q\in C(I,\dot H^1)$ and
\begin{equation*}
 Q(a,x)=\frac{c_{\wq}}{\abs{x}}+O(\abs{x}^{-2})
 \qquad(\abs{x}\to\wq,\ a\in I),
\end{equation*}
where $c_{\wq}\ne0$ is independent of $a$.
For this choice, there exist a bounded forward-global wave $u$, a free wave $v$, and a parameter $a(t)\in I$ such that
\begin{equation}\label{equ:oscillation along an arc of stationary solutions}
\vec{u}(t)-\vec{v}(t)=(Q(a(t)),0)+o_{\cH}(1).
\end{equation}
Moreover, there exist sequences $t_{n}^{\pm}\to\wq$ such that $a(t_{n}^{\pm})=a_{\pm}$.
\end{proposition}

To compare \eqref{equ:oscillation along an arc of stationary solutions} with \eqref{equ:soliton resolution,fixed profiles,intro} and \eqref{equ:soliton resolution,conformal orbits,intro} at both endpoints, we use the following lemma.
\begin{lemma}[A nonzero strong limit, {\mbox{\cite[Proposition~2.3]{CHS}}} and {\mbox{\cite[Proposition~5.5]{CHStower}}}]\label{lemma:nonzero strong limit}
Let $w$ be free, $\vec{d}_{j}\in\cH\setminus\{0\}$, and let $S_{n},S_{j,n}$ be translations and energy scalings.
Suppose the $S_{j,n}$ satisfy \eqref{equ:orthogonality of the parameters} and, for $\abs{t_{n}}\to\wq$,
\begin{equation*}
S_{n}^{-1}\lrs{\vec{w}(t_{n})+\sum_{j=1}^{J} S_{j,n}\vec{d}_{j}}
\longrightarrow \vec{d}\ne0\quad\text{in }\cH .
\end{equation*}
Then we have
\begin{equation*}
w=0,\qquad J=1,\qquad \vec{d}=S\vec{d}_{1}\quad\text{for some translation and energy scaling }S.
\end{equation*}
\end{lemma}
\begin{proof}
After time reversal if necessary, we may work along a subsequence with $t_{n}\to\wq$.
For any sequence $A_{n}$ of translations and scalings,
we let $w_{n}$ be the free wave with initial data
$A_{n}^{-1}\vec{w}(t_{n})$. By scaling and the Strichartz estimate, we have
\begin{equation*}
\n{w_{n}}_{L_{t}^{5}L_{x}^{10}([0,\wq)\times\R^{3})}
=\n{w}_{L_{t}^{5}L_{x}^{10}([t_{n},\wq)\times\R^{3})}
\longrightarrow0.
\end{equation*}
Thus every weak limit of the data generates the zero wave, and
\begin{equation}\label{equ:weak limit of a free wave}
A_{n}^{-1}\vec{w}(t_{n})\rightharpoonup0
\quad\text{in }\cH.
\end{equation}

By \eqref{equ:weak limit of a free wave}, $\vec{d}\ne0$ implies $J\geq1$. From \eqref{equ:orthogonality of the parameters} and \eqref{equ:weak limit of a free wave}, we obtain
\begin{equation*}
 S_{1,n}^{-1}S_n \vec{d}\rightharpoonup \vec{d}_1\ne0\quad\text{in }\cH.
\end{equation*}
Approximating $\vec{d}$ and $\vec{d}_{1}$ by smooth compactly supported data in $\cH$, we conclude that $S_{1,n}^{-1}S_{n}$ is precompact. After extraction, we have
\begin{equation*}
 S_{n}^{-1}S_{1,n}\to S,\qquad \vec{d}=S\vec{d}_{1}.
\end{equation*}
Combining the parameter orthogonality \eqref{equ:orthogonality of the parameters}
with the weak convergence \eqref{equ:weak limit of a free wave}, we obtain
\begin{equation*}
 \n{\vec{d}_{1}}_{\cH}^{2}=\n{\vec{d}}_{\cH}^{2}
 =\n{\vec{w}(0)}_{\cH}^{2}+\sum_{j=1}^{J}\n{\vec{d}_{j}}_{\cH}^{2},
\end{equation*}
which implies $w=0$ and $J=1$.
\end{proof}

With Lemma~\ref{lemma:nonzero strong limit} in hand, we now prove the remaining implication in Theorem~\ref{thm:main theorem}.

\begin{proof}[\textbf{Proof of Conjecture~\ref{conj:conformal soliton resolution} $\Rightarrow$ Conjecture~\ref{conj:isolation of stationary conformal orbits}}]
Suppose that $\Mod_{B}$ contains a nonisolated orbit.
By Propositions~\ref{prop:analytic arc through a nonisolated orbit} and~\ref{prop:construction of a solution oscillating along a stationary arc}, we obtain
\eqref{equ:oscillation along an arc of stationary solutions} with
\begin{equation*}
 a(t)\in I=[a_{-},a_{+}],\qquad
 a(t_{n}^{\pm})=a_{\pm},\qquad t_{n}^{\pm}\to\wq.
\end{equation*}
Setting $Q^{\pm}=Q(a_{\pm})$, we have
\begin{equation}\label{equ:two distinct endpoint orbits}
\begin{gathered}
[Q^{-}]\ne[Q^{+}],\qquad \m(Q(a))=M\leq B\quad(a\in I),\\
\vec{u}(t_{n}^{\pm})-\vec{v}(t_{n}^{\pm})
\longrightarrow(Q^{\pm},0)\quad\text{in }\cH.
\end{gathered}
\end{equation}

By the compactness of $Q(I)$ in $\dot{H}^{1}$ and \eqref{equ:oscillation along an arc of stationary solutions}, we obtain \eqref{equ:free radiation,exterior convergence}.
Thus $v$ is canonical. From any sequence $t_{n}\to\wq$ we can extract a subsequence with
\begin{equation}\label{equ:single stationary limit}
 a(t_{n})\to a_{*}\in I,\qquad
 (\vec{u}-\vec{v})(t_{n})\longrightarrow(Q(a_{*}),0)\quad\text{in }\cH,\qquad
 \m(Q(a_{*}))=M.
\end{equation}
Hence, by \eqref{equ:single stationary limit} and \eqref{equ:bounded mass class}, $(0,M)$ is compatible and $u\in\Reach_{B}$.

Suppose that $u$ admits a decomposition as in
Conjecture~\ref{conj:fixed profile soliton resolution}
or Conjecture~\ref{conj:conformal soliton resolution},
with free wave $w$. In \eqref{equ:soliton resolution,fixed profiles,intro}, we put $k_{j,n}^{\pm}=k_{j}^{\pm}=1$. In \eqref{equ:soliton resolution,conformal orbits,intro}, we pass to subsequences with $k_{j,n}^{\pm}\to k_{j}^{\pm}$ in $O(4)$.
Then by the strong continuity of $\rho$ and \eqref{equ:two distinct endpoint orbits}, we obtain in both cases
\begin{equation*}
(\vec{w}-\vec{v})(t_{n}^{\pm})+
\sum_{j=1}^{J}\T_{\la_{j,n}^{\pm},a_{j,n}^{\pm},\be^{j}}
\bigl(\rho(k_{j}^{\pm})Q_{j}\bigr)
\longrightarrow(Q^{\pm},0)\quad\text{in }\cH.
\end{equation*}
Applying Lemma~\ref{lemma:nonzero strong limit} along both sequences in
\eqref{equ:two distinct endpoint orbits}, we get
\begin{gather*}
 w=v,\qquad J=1,\\
 (Q^{\pm},0)=\T_{\la_{\pm},b_{\pm},\be^{1}}\bigl(\rho(k_{1}^{\pm})Q_{1}\bigr),
 \qquad\la_{\pm}>0,\quad b_{\pm}\in\R^{3}.
\end{gather*}
By the second component of the traveling wave data \eqref{equ:traveling wave,initial data}, we have
\begin{equation*}
\be^{1}\cdot\nabla Q^{-}=0,\qquad Q^{-}(\cdot+s\be^{1})=Q^{-}\quad(s\in\R).
\end{equation*}
If $\be^{1}\ne0$, then $Q^{-}\in L^{6}(\R^{3})$ implies that for every $R>0$,
\begin{equation*}
\int_{B(0,R)}\abs{Q^{-}(x)}^{6}\,dx
=\int_{B(s\be^{1},R)}\abs{Q^{-}(x)}^{6}\,dx\longrightarrow0\qquad(s\to\wq).
\end{equation*}
Since $Q^{-}\ne0$, we conclude that $\be^{1}=0$. As translations and dilations belong to $\G$, we obtain
\begin{equation*}
[Q^{-}]=[Q_{1}]=[Q^{+}],
\end{equation*}
which contradicts \eqref{equ:two distinct endpoint orbits}.
\end{proof}

Combining the equivalence established in Section~\ref{sec:Equivalence of the Two Isolation Conjectures} with the two implications proved in Sections~\ref{sec:From Isolation to Conformal Soliton Resolution} and~\ref{sec:From Conformal Soliton Resolution to Isolation}, we complete the proof of Theorem~\ref{thm:main theorem}.

\subsection{Proofs of Corollaries~\ref{cor:nondegeneracy}--\ref{cor:equal mass soliton resolution}}\label{sec:Proofs of the three corollaries}
In this subsection, we prove Corollaries~\ref{cor:nondegeneracy}--\ref{cor:equal mass soliton resolution}.
\begin{proof}[\textbf{Proof of Corollary~\ref{cor:nondegeneracy}}]
Stereographic projection identifies the kernels of the linearized operators of
\eqref{equ:stationary equation,Q} and \eqref{equ:Yamabe equation on the sphere}.
It also identifies the tangent spaces to the conformal orbits.
Thus, Assumption~(A3) in \cite[p.~453]{BC} is equivalent to condition~(1.8)
in \cite{DKMcompact} for every nonzero finite-energy solution of
\eqref{equ:stationary equation,Q}.
Under this condition, conformal orbit isolation follows from the modulation
estimates in \cite[Lemmas~3.12 and~3.14]{DKMcompact}.
The conclusion follows from Theorem~\ref{thm:main theorem}.
\end{proof}

\begin{proof}[\textbf{Proof of Corollary~\ref{cor:rigidity of compact solutions}}]
We may assume $u\ne0$.
By \cite[Theorem~1]{DKMglobal}, \cite[Lemma~4.4]{DKMuniversality},
and the compactness property \eqref{equ:compactness property}, we have
\begin{equation*}
 I=\R,\qquad E(u)>0,\qquad
 \sup_{t\in\R}\n{\vec{u}(t)}_{\cH}<\wq.
\end{equation*}
Applying Theorem~\ref{thm:soliton resolution along a prescribed sequence}
successively to
\begin{equation*}
 u_\pm(t,x)=u(\pm t,x),
\end{equation*}
we obtain \eqref{equ:profile decomposition,masses}
along a common sequence $t_n\to\wq$.
By compactness, after passing to a subsequence, we can choose
translations and energy scalings $S_n^\pm$ such that
\begin{equation*}
 (S_n^\pm)^{-1}\vec{u}_\pm(t_n)
 \longrightarrow \vec{d}^{\,\pm}\quad\text{in }\cH,\qquad
 E(\vec{d}^{\,\pm})=E(u)>0.
\end{equation*}
By Lemma~\ref{lemma:nonzero strong limit}, each decomposition
contains exactly one profile and no radiation.
From \eqref{equ:separation of parameters,intro} and
\eqref{equ:energy and momentum,decomposition}, we obtain
\begin{equation*}
 \frac{\la_n^\pm}{t_n}\longrightarrow0,\qquad
 \frac{a_n^\pm}{t_n}\longrightarrow
 \frac{P(u_\pm)}{E(u_\pm)}=\pm\be,\qquad
 \be=\frac{P(u)}{E(u)}.
\end{equation*}
Thus, by \eqref{equ:profile decomposition,masses}, we have
\eqref{eq:direct tube} with $U_n=u$ and $H_n=t_n$.
By the local convergence \eqref{eq:comoving cylinders} in Lemma~\ref{lemma:kinetic ray},
we obtain
\begin{equation*}
 \iint_{\substack{\abs t<R\\\abs{x-\be t}<R}}
 \abs{(\pa_t+\be\cdot\nabla)u}^2\,dx\,dt=0
 \qquad(R>0),
\end{equation*}
which implies that
\begin{equation*}
 (\pa_t+\be\cdot\nabla)u=0,\qquad
 u(t,x)=u(0,x-t\be).
\end{equation*}
Setting $Q(y)=u(0,S_\be^{-1}y)$, we have
\begin{equation*}
 u(t,x)=Q(y),\qquad y=S_\be(x-t\be).
\end{equation*}
Using the Lorentz identity $S_\be^{-2}=I-\be\otimes\be$ in \eqref{equ:Lorentz map}
and the wave equation \eqref{equ:energy critical wave equation}, we derive
\begin{align*}
 -\Delta_y Q(y)
 &=\lrs{(\be\cdot\nabla_x)^2-\Delta_x}u(t,x) =(\pa_t^2-\Delta_x)u(t,x)=Q^5(y).
\end{align*}
Hence, $Q\in\Sigma$.
\end{proof}

\begin{proof}[\textbf{Proof of Corollary~\ref{cor:threshold for fixed profile resolution}}]
By Weth's gap theorem \cite{Weth} and the classification of Caffarelli, Gidas, and Spruck \cite[Corollary~8.2(b)]{CGS}, there exists $\de>0$ such that
\begin{equation*}
B<2\m(W)+\de\quad\Longrightarrow\quad \Mod_{B}\subset\{[W],[-W]\}.
\end{equation*}
Thus, isolation holds. In Section~\ref{sec:From Isolation to Conformal Soliton Resolution},
we choose the representatives
\begin{equation*}
 \pm 3^{\frac{1}{4}}W(\sqrt{3}\,x).
\end{equation*}
The group $O(4)$ fixes the corresponding constants $\pm\lrs{\frac{3}{4}}^{\frac{1}{4}}$
on $\Sthree$, so the conformal soliton decomposition \eqref{equ:soliton resolution,conformal orbits,intro}
reduces to the fixed-profile decomposition \eqref{equ:soliton resolution,fixed profiles,intro}.

Finally, the three-dimensional counterexample in \cite[Theorem~1.1]{CHS} is a bounded forward-global wave for which fixed-profile resolution fails.\footnote{The profile in that version is the balanced one-node member of the isoparametric family of Fern\'andez and Petean \cite{FP}.
Its full three-dimensional nondegeneracy is verified in \cite[Appendix~A]{CHS}, using the angular modes and Wronskian identities of Neves and Pistoia \cite{NP}.
Theorems~A and~B of \cite{NP} establish full nondegeneracy for sufficiently large $k$ in dimension $2k-1$, and nondegeneracy in the $O(k)\times O(k)$-invariant sector for every $k\geq 2$, respectively.}
By Theorem~\ref{thm:soliton resolution along a prescribed sequence}, this solution belongs to $\Reach_{B}$ for some $0<B<\wq$.
Thus, with
\begin{equation*}
B_{0}=\inf\{B>0:\text{Conjecture~\ref{conj:fixed profile soliton resolution} fails on }\Reach_{B}\},
\end{equation*}
we have
\begin{equation*}
2\m(W)+\de\leq B_{0}<\wq.
\end{equation*}
By the monotonicity of $\Reach_{B}$ in $B$, Conjecture~\ref{conj:fixed profile soliton resolution}
holds for $0<B<B_{0}$ and fails for $B>B_{0}$.
For $0<B<B_{0}$, we first deduce Conjecture~\ref{conj:isolation of stationary conformal orbits} from Conjecture~\ref{conj:fixed profile soliton resolution} by the argument in Section~\ref{sec:From Conformal Soliton Resolution to Isolation}.
We then apply Theorem~\ref{thm:main theorem} to obtain Conjectures~\ref{conj:conformal soliton resolution} and~\ref{conj:Gromov-Hausdorff isolation}.
\end{proof}

\begin{proof}[\textbf{Proof of Corollary~\ref{cor:equal mass soliton resolution}}]
Let $\mathcal{A}_{\mathrm{mass}}$ consist of all finite lists satisfying
\begin{equation*}
\begin{gathered}
 \mathcal{P}=(Q_{j},\la_{j},a_{j},\be^{j})_{j=1}^{J},\qquad Q_{j}\in\Sigma,\quad \la_{j}>0,\quad a_{j}\in\R^{3},\\
 \be^{j}\in\{\be_{1},\ldots,\be_{d}\},\qquad
 \sum_{j:\,\be^{j}=\be_{g}}\m(Q_{j})=M_{g}\qquad(1\leq g\leq d).
\end{gathered}
\end{equation*}
Given $t_{n}\to\wq$, by Theorem~\ref{thm:soliton resolution along a prescribed sequence} we extract a subsequence satisfying
\eqref{equ:profile decomposition,masses} and \eqref{equ:separation of parameters,intro}. For the resulting $\mathcal{P}_{n}\in\mathcal{A}_{\mathrm{mass}}$, we have
\begin{equation*}
0\leq\inf_{\mathcal{P}\in\mathcal{A}_{\mathrm{mass}}}F_{t_{n}}(\mathcal{P})
\leq F_{t_{n}}(\mathcal{P}_{n})\longrightarrow0.
\end{equation*}
As in \eqref{equ:distance to fixed conformal orbits}, we choose $\mathcal{P}(t)\in\mathcal{A}_{\mathrm{mass}}$ such that
\begin{equation}\label{equ:equal mass selection}
F_{t}(\mathcal{P}(t))\leq\inf_{\mathcal{P}\in\mathcal{A}_{\mathrm{mass}}}F_{t}(\mathcal{P})+\frac{1}{t}
\longrightarrow0\qquad(t\to\wq).
\end{equation}
By the ground-state bound \eqref{equ:ground state mass bound}, we obtain
\begin{equation*}
J(t)\m(W)\leq\sum_{j=1}^{J(t)}\m(Q_{j}(t))=\sum_{g=1}^{d}M_{g}.
\end{equation*}
If $u$ scatters, the empty list is compatible. By uniqueness in Theorem~\ref{thm:soliton resolution along a prescribed sequence}, $d=0$, so $J(t)=0$.
\end{proof}

\section{Stationary orbits and their spherical geometry}\label{section:Stationary Orbits and Their Spherical Geometry}
In this section, we study the analytic and geometric structure
of the stationary set.
In Section~\ref{sec:The Stationary Quotient and Analytic Arcs},
we prove Proposition~\ref{prop:analytic arc through a nonisolated orbit},
which provides the analytic arc of stationary solutions used in
Section~\ref{sec:From Conformal Soliton Resolution to Isolation}.
In Section~\ref{sec:The Collapsed Nodal Metric},
we prove Theorem~\ref{thm:intrinsic rigidity}
and Proposition~\ref{prop:inverse Gromov-Hausdorff continuity},
which we use in Section~\ref{sec:Equivalence of the Two Isolation Conjectures}
to establish the equivalence of
Conjectures~\ref{conj:isolation of stationary conformal orbits}
and~\ref{conj:Gromov-Hausdorff isolation}.
Finally, in Section~\ref{sec:Profile Decomposition for Stationary Solutions},
we establish the profile decomposition needed in
Sections~\ref{section:Prescribed-Time Resolution and Uniqueness of the Velocities and Masses}
and~\ref{section:Further Corollaries}.

We denote by $A:=-\Delta_{g_0}+\frac{3}{4}$ the conformal
Laplacian on $\Sthree$. For $f,h\in H^1(\Sthree)$, we set
\begin{equation*}
 \lra{f,h}_A:=\int_{\Sthree}
 \lrs{\nabla f\cdot\nabla h+\frac{3}{4}fh}\,dV_0,
 \qquad \n{f}_A^2:=\lra{f,f}_A.
\end{equation*}
We take adjoints and orthogonal complements in $H^1(\Sthree)$
with respect to $\lra{\cdot,\cdot}_A$.

\subsection{The stationary quotient and analytic arcs}\label{sec:The Stationary Quotient and Analytic Arcs}
In this subsection, our goal is to prove Proposition~\ref{prop:analytic arc through a nonisolated orbit}.
We first recall the standard correspondence between the stationary equations
\eqref{equ:stationary equation,Q} and \eqref{equ:Yamabe equation on the sphere}
under stereographic projection. For $q\in C^\wq(\Sthree)$, we set
\begin{equation*}
 \Om(x)=\frac{2}{1+\abs x^2},\qquad
 \pi^*g_0=\Om^2\,dx^2,\qquad Q=\Om^{\frac{1}{2}}q\circ\pi,
\end{equation*}
where $\pi:\R^3\to\Sthree\setminus\{p\}$ is the inverse stereographic projection.
By conformal covariance \cite[(2.7)]{LP} and a change of variables, we have
\begin{equation}\label{equ:stereographic covariance}
\begin{gathered}
 -\Delta Q=\Om^{\frac{5}{2}}(Aq)\circ\pi,\qquad
 \n{\nabla Q}_2=\n q_A,\qquad \n Q_6=\n q_6,\\[3pt]
 Aq=q^5\quad\Longleftrightarrow\quad -\Delta Q=Q^5.
\end{gathered}
\end{equation}

Under the correspondence \eqref{equ:stereographic covariance}, the conformal action
\eqref{equ:conformal action in Euclidean coordinates} takes the form
\begin{equation}\label{equ:conformal action on the sphere}
 \rho(g)q=J_{g^{-1}}^{\frac{1}{6}}\,q\circ g^{-1},
\end{equation}
where $J_g$ denotes the volume Jacobian of $g$.

By G\'erard's orthogonality relation \cite[Remark~1.2\textup{(b)}, (1.9)]{Gerard}
and the factorization \eqref{equ:conformal factorization}, we have
\begin{equation}\label{equ:conformal orthogonality}
 g_n\to\wq\quad\Longrightarrow\quad
 \begin{cases}
 \rho(g_n)f\rightharpoonup0\quad\text{in }\dot H^1,
 &f\in\dot H^1,\\[4pt]
 \n{(\rho(g_n)u)v}_3\longrightarrow0,
 &u,v\in L^6,
 \end{cases}
\end{equation}
where $g_n\to\wq$ means that $g_n$ leaves every compact subset of $\G$.

It follows readily from the weak convergence in \eqref{equ:conformal orthogonality}
that every conformal orbit is closed. We may therefore equip $H^1(\Sthree)/\G$ with the metric
\begin{equation}\label{equ:distance between conformal orbits}
 d_\G([f],[h]):=\inf_{g\in\G}\n{f-\rho(g)h}_A,
\end{equation}
which induces the quotient topology.

We next recall two standard results on analytic sets and critical values.
Let $X,Y$ be separable real Hilbert spaces and suppose that
\begin{equation*}
 F\in C^\om(X,Y),\qquad DF(q):X\longrightarrow Y
 \quad\text{is Fredholm for every }q\in F^{-1}(0).
\end{equation*}
By Campos and Tarallo \cite[Proposition~11]{CT}, for every $q\in F^{-1}(0)$
and $\ve>0$, there exists $\de>0$ such that if $f$ satisfies
\begin{equation*}
 F(f)=0,\qquad \n{f-q}_X<\de,
\end{equation*}
then there exists a real analytic path $s\mapsto q(s)$, $0\leq s\leq1$, such that
\begin{gather*}
 q(0)=q,\qquad q(1)=f,\qquad
 \sup_{0\leq s\leq1}\n{q(s)-q}_X<\ve,\\
 F(q(s))=0\qquad(0\leq s\leq1).
\end{gather*}
Suppose in addition that $X=Y$ and
\begin{equation*}
 F=\nabla E,\qquad E\in C^\om(X,\R).
\end{equation*}
By Fu\v{c}\'{\i}k and Ne\v{c}as \cite[Theorem~10]{FN}, the set of critical values
$E(F^{-1}(0))$ is countable and, for every $q\in F^{-1}(0)$,
\begin{equation*}
 E\big(F^{-1}(0)\cap B_X(q,\de)\big)=\{E(q)\}
 \qquad\text{for some }\de>0.
\end{equation*}

In our setting, we take $X=Y=H^1(\Sthree)$ with the inner product
$\lra{\cdot,\cdot}_A$ and set
\begin{equation*}
 E(f)=\frac{1}{2}\n f_A^2-\frac{1}{6}\n f_6^6,\qquad
 F(f)=\nabla_A E(f)=f-A^{-1}f^5,
\end{equation*}
both of which are real analytic. By the mass identity \eqref{equ:mass,Q}
and the norm identities in \eqref{equ:stereographic covariance}, we have
\begin{gather*}
 F^{-1}(0)=\{q\in H^1(\Sthree):Aq=q^5\},\\
 E(q)=\frac{1}{3}\n q_A^2=\frac{1}{3}\n q_6^6=\m(q)
 \qquad(q\in F^{-1}(0)).
\end{gather*}

By Br\'ezis--Kato \cite[pp.~143--145]{BK}
and analytic elliptic regularity \cite{Morrey}, every stationary solution $q$
is real analytic. Thus the linearized operator
\begin{equation*}
 DF(q)h=h-5A^{-1}(q^4h)
\end{equation*}
is a self-adjoint compact perturbation of the identity and hence Fredholm.
By elliptic regularity, we obtain
\begin{equation}\label{equ:linearized stationary operator}
\begin{gathered}
 K_q:=\ker DF(q)=\ker_{H^k(\Sthree)}(A-5q^4)\qquad(k\geq1),\\
 K_q\subset C^\wq(\Sthree),\qquad \dim K_q<\wq.
\end{gathered}
\end{equation}

In view of \eqref{equ:linearized stationary operator}, part \textup{(i)} of the following lemma
follows from the results of Campos and Tarallo \cite[Proposition~11]{CT} and those of
Fu\v{c}\'{\i}k and Ne\v{c}as \cite[Theorem~10]{FN}.
For part \textup{(ii)}, let $P_q$ be the $A$-orthogonal projection onto $K_q$.
By self-adjointness, the Fredholm alternative and elliptic regularity,
$DF(q)$ is invertible on $K_q^\perp\cap H^k$ for every $k\geq1$.
As in \cite[proof of Lemma~10]{CT}, we apply the analytic implicit function theorem
to obtain an analytic map $\phi_k:K_q\to K_q^\perp\cap H^k$ near $0$ such that
\begin{equation*}
 \phi_k(0)=0,\qquad (I-P_q)F(q+z+\phi_k(z))=0.
\end{equation*}
By uniqueness in $H^1$, we have $\phi_k=\phi_1$ near $0$.
Every stationary solution $f$ sufficiently close to $q$ in $H^1$ satisfies
\begin{equation*}
 f=q+z+\phi_1(z),\qquad z=P_q(f-q),
\end{equation*}
which gives \eqref{equ:stationary regularity}.

\begin{lemma}[Local structure of the stationary set]\label{lemma:local constancy of mass}
Let $q\in H^1(\Sthree)$ solve \eqref{equ:Yamabe equation on the sphere}.

\textbf{\textup{(i)}} For every $\ve>0$, there exists $\de>0$ such that if $f$ satisfies
\begin{equation*}
 Af=f^5,\qquad \n{f-q}_A<\de,
\end{equation*}
then there exists a path $s\mapsto q(s)$, $0\leq s\leq1$, real analytic
in $H^1(\Sthree)$, such that
\begin{gather*}
 q(0)=q,\qquad q(1)=f,\qquad
 \sup_{0\leq s\leq1}\n{q(s)-q}_A<\ve,\\[3pt]
 Aq(s)=q(s)^5,\qquad \m(q(s))=\m(q)\qquad(0\leq s\leq1).
\end{gather*}
In particular, the set of masses $\{\m(Q):Q\in\Sigma\}$ is countable.

\textbf{\textup{(ii)}} For any sequence $q_n$ and any family $q(s)$, $s\in I$,
of solutions of \eqref{equ:Yamabe equation on the sphere}, we have, for every $k\geq2$,
\begin{equation}\label{equ:stationary regularity}
\begin{aligned}
 q_n\to q\quad\text{in }H^1
 &\quad\Longrightarrow\quad q_n\to q\quad\text{in }H^k,\\[4pt]
 q(\cdot)\in C^\om(I,H^1)
 &\quad\Longrightarrow\quad q(\cdot)\in C^\om(I,H^k).
\end{aligned}
\end{equation}
\end{lemma}

We now return to the quotient metric \eqref{equ:distance between conformal orbits}.
We recall a standard property of real analytic submanifolds, cf.\
Bierstone and Milman \cite[proof of Proposition~7.4]{BM}
and Patyi and Simon \cite[Section~3]{PS}.

Let $M$ be a closed real analytic embedded submanifold of a separable
Hilbert space $X$. For every $q\in M$, there exists $\de>0$ such that
the nearest-point projection
\begin{equation*}
 \Pi:B_X(q,\de)\longrightarrow M
\end{equation*}
is real analytic. In particular,
\begin{equation*}
 \dist_X(f,M)^2=\n{f-\Pi(f)}_X^2
\end{equation*}
is real analytic on $B_X(q,\de)$.

In our setting, we take
\begin{equation*}
 X=H^1(\Sthree),\qquad M=\G q,
\end{equation*}
where $q\ne0$ solves \eqref{equ:Yamabe equation on the sphere}.
By the real analyticity of $q$ and the conformal action
\eqref{equ:conformal action on the sphere}, we have a real analytic immersion
\begin{equation*}
 \G/\Stab(q)\longrightarrow H^1(\Sthree),\qquad
 g\Stab(q)\longmapsto\rho(g)q.
\end{equation*}
Moreover, by the weak convergence in \eqref{equ:conformal orthogonality},
\begin{equation*}
 \rho(g_n)q\to q\quad\text{in }H^1
 \quad\Longrightarrow\quad g_{n_j}\to g\in\Stab(q).
\end{equation*}
Thus $\G q$ is a closed real analytic embedded submanifold of $H^1(\Sthree)$.
By the definition of $d_\G$ in \eqref{equ:distance between conformal orbits},
we obtain the following lemma.

\begin{lemma}[Distance to a conformal orbit]\label{lemma:local geometry of conformal orbits}
Let $q\ne0$ solve \eqref{equ:Yamabe equation on the sphere}.
Then there exists $\de>0$ such that
\begin{equation*}
 D(f):=d_\G([f],[q])^2
\end{equation*}
is real analytic on $B_A(q,\de)$.
\end{lemma}

We now combine Lemmas~\ref{lemma:local constancy of mass}
and~\ref{lemma:local geometry of conformal orbits}
to prove Proposition~\ref{prop:analytic arc through a nonisolated orbit}.

\begin{proof}[\textbf{Proof of Proposition~\ref{prop:analytic arc through a nonisolated orbit}}]
Let $\de>0$ be as in Lemma~\ref{lemma:local geometry of conformal orbits}.
Under the nonisolation assumption on $[q]$, we use the definition of $d_\G$ in
\eqref{equ:distance between conformal orbits} and Lemma~\ref{lemma:local constancy of mass}
to choose a path $s\mapsto q(s)$ of stationary solutions, real analytic in each $H^k$, such that
\begin{gather*}
 q(0)=q,\qquad [q(1)]\in\Mod_B\setminus\{[q]\},\\
 q([0,1])\subset B_A(q,\de),\qquad \m(q(s))=\m(q)\qquad(0\leq s\leq1).
\end{gather*}
By Lemma~\ref{lemma:local geometry of conformal orbits},
$s\mapsto D(q(s))$ is real analytic on $[0,1]$. Since
\begin{equation*}
 D\geq0,\qquad D(q(0))=0<D(q(1)),
\end{equation*}
we choose $\ve>0$ such that
\begin{gather*}
 D'(q(s))q'(s)>0\qquad(0<s<\ve),\\
 0\leq s<t<\ve\quad\Longrightarrow\quad D(q(s))<D(q(t))
 \quad\Longrightarrow\quad [q(s)]\ne[q(t)].
\end{gather*}
Differentiating the orbit-invariant function $D$ along the conformal orbit
and $F(q(s))=0$ with respect to $s$, we get, for $0<s<\ve$,
\begin{gather*}
 D'(q(s))\big|_{T_{q(s)}(\G q(s))}=0,\qquad DF(q(s))q'(s)=0.
\end{gather*}
Combining $D'(q(s))q'(s)>0$ with the kernel identity
\eqref{equ:linearized stationary operator}, we conclude that
\begin{equation*}
 q'(s)\in K_{q(s)}\setminus T_{q(s)}(\G q(s))\qquad(0<s<\ve).
\end{equation*}
By upper semicontinuity of $\dim K_{q(s)}$, we choose $0<s_1<s_2<\ve$ such that
\begin{equation*}
 \dim K_{q(s)}=\min_{0<t<\ve}\dim K_{q(t)}=m+1
 \qquad(s_1\leq s\leq s_2).\qedhere
\end{equation*}
\end{proof}

\subsection{The collapsed nodal metric}\label{sec:The Collapsed Nodal Metric}
In this subsection, we prove Theorem~\ref{thm:intrinsic rigidity} and
Proposition~\ref{prop:inverse Gromov-Hausdorff continuity}.
We first recall three standard results.

\begin{lemma}\label{lemma:nodal sets and metric quotients}
\textup{(i)}\enspace \textup{(See
\cite[Corollary~2.7 and the proof of Theorem~6.10]{BM}.)} For $q\in C^\omega(\Sthree)$,
we have
\begin{equation*}
 \#\{\text{connected components of }\{q=0\}\}<\wq.
\end{equation*}

For $x,y$ in the same connected component of $\{q=0\}$, there exists a piecewise smooth
curve $\ga:[0,1]\to\Sthree$ such that
\begin{equation*}
 \ga(0)=x,\qquad \ga(1)=y,\qquad q\circ\ga=0.
\end{equation*}

\textup{(ii)}\enspace \textup{(See \cite{MS} and \cite[Chapter~2]{IM}.)} Let
$q,r\in C^\wq(\Sthree)$, $O\subset\{q\ne0\}$ be a nonempty connected open set and
$\vp:O\to\{r\ne0\}$. Then
\begin{equation*}
\begin{gathered}
 d_{g_r}(\vp(x),\vp(y))=d_{g_q}(x,y) \qquad(x,y\in O)\\
 \Longrightarrow\quad \exists\,g\in\G:\quad \vp=g|_O,\qquad q=\pm\rho(g^{-1})r\quad\text{on }O.
\end{gathered}
\end{equation*}

\textup{(iii)}\enspace \textup{(See \cite[Theorem~7.3.25]{BBI}.)} For
$u,v\in C^\wq(\Sthree)\setminus\{0\}$, we have
\begin{equation*}
 \inf_{F:\Sthree\to X_v} \sup_{x,y\in\Sthree} \big|d_{X_v}(F(x),F(y))-d_u(x,y)\big| \leq 2d_{\mathrm{GH}}(X_u,X_v) \leq\n{d_u-d_v}_\wq.
\end{equation*}
\end{lemma}

\begin{proof}[\textbf{Proof of Theorem~\ref{thm:intrinsic rigidity}}]
By standard analytic elliptic regularity \cite{Morrey} for the Yamabe equation
\eqref{equ:Yamabe equation on the sphere}, we have $q\in C^\omega(\Sthree)$.

\textbf{For (1),} we fix distinct $x,y\in\Sthree$.

``$\Leftarrow$'' For $x,y$ in the same connected component of $\{q=0\}$, by
Lemma~\ref{lemma:nodal sets and metric quotients}\textup{(i)}, there exists a piecewise
smooth curve $\ga_0\subset\{q=0\}$ joining $x$ and $y$. By the length formula
\eqref{equ:pseudodistance,dq}, we have
\begin{equation*}
 d_q(x,y) =\inf_{\ga:x\to y}\int_\ga |q|^2\,ds_0 \leq\int_{\ga_0}|q|^2\,ds_0=0.
\end{equation*}

``$\Rightarrow$'' If $x,y$ do not belong to the same connected component of $\{q=0\}$,
by Lemma~\ref{lemma:nodal sets and metric quotients}\textup{(i)}, there exists
$f\in C^\wq(\Sthree)$ such that
\begin{equation*}
 \supp\nabla f\Subset\{q\ne0\}, \qquad f(x)=0,\qquad f(y)=1,
\end{equation*}
which implies $|\nabla f|\leq C_f|q|^2$. By the length formula
\eqref{equ:pseudodistance,dq}, we have
\begin{equation*}
\begin{aligned}
 1=|f(x)-f(y)| &\leq\inf_{\ga:x\to y}\int_\ga|\nabla f|\,ds_0\\
 &\leq C_f\inf_{\ga:x\to y}\int_\ga|q|^2\,ds_0 =C_fd_q(x,y).
\end{aligned}
\end{equation*}

\textbf{For (2),} we fix $x\in\{q\ne0\}$. There exists $\de>0$ such that
$B_{g_q}(x,3\de)\Subset\{q\ne0\}$. For $y,z\in B_{g_q}(x,\de)$, we have
\begin{equation*}
 d_{g_q}(y,z) \leq d_{g_q}(y,x)+d_{g_q}(x,z)<2\de.
\end{equation*}
For each path $\ga:y\to z$, we have
\begin{equation*}
 \int_\ga |q|^2\,ds_0\geq \begin{cases}
 d_{g_q}(y,z), &\ga\subset B_{g_q}(x,3\de),\\[4pt]
 \displaystyle \inf_{w\in\pa B_{g_q}(x,3\de)}d_{g_q}(y,w) \geq3\de-d_{g_q}(x,y)>2\de, &\ga\not\subset B_{g_q}(x,3\de).
\end{cases}
\end{equation*}
Taking the infimum over all paths from $y$ to $z$ and using the length formula
\eqref{equ:pseudodistance,dq}, we get
\begin{equation*}
\begin{aligned}
 d_{g_q}(y,z) &\leq\inf_{\ga:y\to z}\int_\ga |q|^2\,ds_0\\
 &=d_q(y,z) =d_{X_q}(p_q(y),p_q(z)) \leq d_{g_q}(y,z).
\end{aligned}
\end{equation*}
Combining (1) with Lemma~\ref{lemma:nodal sets and metric quotients}\textup{(i)}, we have
\begin{equation*}
 p_q|_{\{q\ne0\}}\text{ is injective}, \qquad \#p_q(\{q=0\})<\wq.
\end{equation*}
By the volume identity \eqref{equ:curvature and volume identities}, we conclude that
\begin{equation*}
\begin{aligned}
 \cH^3(X_q)&=\cH^3(p_q(\{q\ne0\})) =\int_{\{q\ne0\}}dV_{g_q}=3\m(q).
\end{aligned}
\end{equation*}

\textbf{For (3),} we first prove \eqref{equ:isometry of the metric spaces}.

``$\Leftarrow$'' By the conformal action \eqref{equ:conformal action on the sphere} and
the length formula \eqref{equ:pseudodistance,dq}, we have
\begin{equation*}
 r=\pm\rho(g)q \quad\Longrightarrow\quad g^*g_r=g_q \quad\Longrightarrow\quad d_r(gx,gy)=d_q(x,y) \quad\Longrightarrow\quad X_q\simeq X_r.
\end{equation*}

``$\Rightarrow$'' Let $F:X_q\hookrightarrow X_r$ be an isometric embedding. By (1) and
Lemma~\ref{lemma:nodal sets and metric quotients}\textup{(i)}, we have
\begin{equation*}
 \#p_r(\{r=0\})<\wq, \qquad \#F(p_q(\{q\ne0\}))=\wq.
\end{equation*}
Hence, by (2), there exists a nonempty connected open set $O\subset\{q\ne0\}$ such that
\begin{equation*}
\begin{aligned}
 d_{g_r}(\vp(x),\vp(y)) &=d_{X_r}(F(p_q(x)),F(p_q(y)))\\
 &=d_{X_q}(p_q(x),p_q(y)) =d_{g_q}(x,y) \qquad(x,y\in O),
\end{aligned}
\end{equation*}
where $\vp=(p_r|_{\{r\ne0\}})^{-1}\circ F\circ p_q:O\to\{r\ne0\}$.
By Lemma~\ref{lemma:nodal sets and metric quotients}\textup{(ii)}, there exists
$g\in\G$ such that
\begin{equation*}
 \vp=g|_O,\qquad q=\pm\rho(g^{-1})r\quad\text{on }O.
\end{equation*}
By analytic continuation, we obtain
\begin{equation*}
 r=\pm\rho(g)q\quad\text{on }\Sthree.
\end{equation*}
By the standard fact that every isometric embedding of a compact metric space into
itself is surjective (see, e.g., \cite[Theorem~1.6.14]{BBI}), together with the
isometry $X_q\simeq X_r$, we conclude that $F(X_q)=X_r$.
\end{proof}

\Needspace{6\baselineskip}
For Proposition~\ref{prop:inverse Gromov-Hausdorff continuity}, we first establish the
convergence of the pseudodistances in \eqref{equ:pseudodistance,dq}.

\begin{lemma}\label{lemma:continuity of the metric quotient}
Let $q$ be a nonzero solution of the Yamabe equation
\eqref{equ:Yamabe equation on the sphere}. For $p\in\Sthree$ and
$q_n\in C^\wq(\Sthree)\setminus\{0\}$, we have
\begin{equation*}
\begin{alignedat}{2}
 \textup{(i)}\quad& q_n\to q\ \text{in }C_{\mathrm{loc}}(\Sthree\setminus\{p\}) &\quad&\Longrightarrow\quad d_{q_n}(x,y)\to d_q(x,y)\quad(x,y\ne p),\\[3pt]
 \textup{(ii)}\quad& q_n\to q\ \text{in }C(\Sthree) &\quad&\Longrightarrow\quad \n{d_{q_n}-d_q}_\wq\to0.
\end{alignedat}
\end{equation*}
\end{lemma}

\begin{proof}
For \textup{(i)}, we fix $x,y\ne p$ and $0<\ep\ll_{x,y}1$. By the length formula
\eqref{equ:pseudodistance,dq} and the convergence $q_n\to q$ in
$C_{\mathrm{loc}}(\Sthree\setminus\{p\})$, we have
\begin{equation*}
\begin{aligned}
 \limsup_n d_{q_n}(x,y) &\leq\inf_{\substack{\ga:x\to y\\ p\notin\ga}} \lim_n\int_\ga|q_n|^2\,ds_0\\
 &=\inf_{\substack{\ga:x\to y\\ p\notin\ga}}\int_\ga|q|^2\,ds_0
 \leq d_q(x,y)+\pi\ep\n{q}_\wq^2,
\end{aligned}
\end{equation*}
where in the last inequality we used the fact that a detour along $\pa B_{g_0}(p,\ep)$
adds at most $\pi\ep$ to the $g_0$-length.

For the lower bound, the finiteness of $p_q(\{q=0\})$ established in the proof of
Theorem~\ref{thm:intrinsic rigidity}\textup{(2)} allows us to choose an open set $E\subset\R$
such that
\begin{equation*}
 \{d_q(x,z):z\in\{q=0\}\cup\{p\}\}\subset E, \qquad |E|<\ep.
\end{equation*}
Since
\begin{equation*}
 \{z:d_q(x,z)\notin E\} \Subset\{q\ne0\}\setminus\{p\},
\end{equation*}
we deduce from the convergence $q_n\to q$ in $C_{\mathrm{loc}}(\Sthree\setminus\{p\})$
that, for large $n$,
\begin{equation*}
 \mathbf1_{\{d_q(x,\cdot)\notin E\}}|q|^2 \leq(1+\ep)|q_n|^2.
\end{equation*}

For any path $\ga:x\to y$ parametrized by $g_0$-arclength, we deduce from
\eqref{equ:pseudodistance,dq} that $s\mapsto d_q(x,\ga(s))$ is Lipschitz with
\begin{equation*}
 \left|\frac{d}{ds}d_q(x,\ga(s))\right| \leq|q(\ga(s))|^2\quad\text{a.e.}
\end{equation*}
By the one-dimensional area formula, we obtain
\begin{equation*}
\begin{aligned}
 d_q(x,y)-\ep &\leq |[0,d_q(x,y)]\setminus E|\\
 &\leq\inf_{\ga:x\to y}\int_\ga \mathbf1_{\{d_q(x,\cdot)\notin E\}}|q|^2\,ds_0 \leq(1+\ep)d_{q_n}(x,y).
\end{aligned}
\end{equation*}
Combining the two bounds and letting $n\to\wq$ and then $\ep\downarrow0$, we obtain
\begin{equation*}
 d_q(x,y)\leq\liminf_n d_{q_n}(x,y) \leq\limsup_n d_{q_n}(x,y)\leq d_q(x,y).
\end{equation*}

For \textup{(ii)}, by the triangle inequality and the length formula
\eqref{equ:pseudodistance,dq}, we have
\begin{equation*}
 |d_{q_n}(x,y)-d_{q_n}(x',y')| \leq\n{q_n}_\wq^2 \big(d_{g_0}(x,x')+d_{g_0}(y,y')\big).
\end{equation*}
Combining the preceding Lipschitz estimate and the uniform bound $\sup_n\n{q_n}_\wq<\wq$
with the pointwise convergence in \textup{(i)}, we apply the Arzel\`a--Ascoli theorem to obtain
$\n{d_{q_n}-d_q}_\wq\to0$.
\end{proof}

We now apply Lemma~\ref{lemma:continuity of the metric quotient} to prove
Proposition~\ref{prop:inverse Gromov-Hausdorff continuity}.

\begin{proof}[\textbf{Proof of Proposition~\ref{prop:inverse Gromov-Hausdorff continuity}}]
``$\Leftarrow$'' There exist $\ve_n\in\{\pm1\}$ and $g_n\in\G$ such that
\begin{equation*}
 \ve_n\rho(g_n)q_n\to q \quad\text{in }H^1(\Sthree).
\end{equation*}
By the $H^2$ convergence in \eqref{equ:stationary regularity} and Sobolev embedding, we
have
\begin{equation*}
 \n{\ve_n\rho(g_n)q_n-q}_\wq\to0.
\end{equation*}
By Theorem~\ref{thm:intrinsic rigidity}\textup{(3)},
Lemma~\ref{lemma:nodal sets and metric quotients}\textup{(iii)} and
Lemma~\ref{lemma:continuity of the metric quotient}\textup{(ii)}, we obtain
\begin{equation*}
\begin{aligned}
 2d_{\mathrm{GH}}(X_{q_n},X_q) &=2d_{\mathrm{GH}}(X_{\ve_n\rho(g_n)q_n},X_q) \leq\n{d_{\ve_n\rho(g_n)q_n}-d_q}_\wq\to0.
\end{aligned}
\end{equation*}

``$\Rightarrow$'' Suppose that $[q_n],[q]\in\Mod_B$ and
$d_{\mathrm{GH}}(X_{q_n},X_q)\to0$.
\proofstep{Step 1. Normalization and compactness}
Starting with an arbitrary subsequence, we normalize by translation and dilation in the
stereographic coordinates \eqref{equ:stereographic covariance} so that
\begin{equation*}
 \sqrt2|q_n(\pi(0))| =\n{\Om^{\frac12}q_n\circ\pi}_{L^\wq(\R^3)} =1.
\end{equation*}
By the Yamabe equation \eqref{equ:Yamabe equation on the sphere}, the mass bound in
\eqref{equ:stationary conformal orbits,def} and the formula for $\Om$, we have
\begin{equation*}
 \n{q_n}_A^2=3\m(q_n)\leq3B, \qquad |q_n(\pi(x))| \leq\left(\frac{1+|x|^2}{2}\right)^{\frac12}.
\end{equation*}
By Rellich compactness and interior elliptic estimates, we pass to a subsequence such
that
\begin{equation}\label{equ:normalized convergence}
\begin{gathered}
 q_n\rightharpoonup r\quad\text{in }H^1(\Sthree), \qquad q_n\to r\quad\text{in } L^5(\Sthree)\cap C^\wq_{\mathrm{loc}}(\Sthree\setminus\{p\}),\\
 Ar=r^5\quad\text{on }\Sthree,\qquad |r(\pi(0))|=\frac1{\sqrt2}.
\end{gathered}
\end{equation}
\proofstep{Step 2. Identification of the limit}
By Lemma~\ref{lemma:nodal sets and metric quotients}\textup{(iii)}, there exist maps
$F_n:\Sthree\to X_q$ such that
\begin{equation}\label{equ:GH approximation,distortion}
 \sup_{x,y\in\Sthree} \big|d_{X_q}(F_n(x),F_n(y))-d_{q_n}(x,y)\big| \to0.
\end{equation}
By compactness of $X_q$ and a diagonal argument, we pass to a subsequence such that
\begin{equation*}
 F_n(x)\to F(x)\qquad(x\in D),
\end{equation*}
where $D$ is a countable dense subset of $\Sthree\setminus\{p\}$.
Combining the pseudodistance convergence from \eqref{equ:normalized convergence} and
Lemma~\ref{lemma:continuity of the metric quotient}\textup{(i)} with the distortion estimate
\eqref{equ:GH approximation,distortion}, we get
\begin{equation*}
\begin{aligned}
 d_{X_q}(F(x),F(y)) &=\lim_{n\to\wq} d_{q_n}(x,y) =d_r(x,y) =d_{X_r}(p_r(x),p_r(y)) \qquad(x,y\in D).
\end{aligned}
\end{equation*}
By the density of $p_r(D)$ in $X_r$, we extend $p_r(x)\mapsto F(x)$ to an isometric embedding
$X_r\hookrightarrow X_q$. By Theorem~\ref{thm:intrinsic rigidity}\textup{(3)}, we conclude that
\begin{equation}\label{equ:limit embedding}
 r=\pm\rho(g)q\quad\text{for some }g\in\G, \qquad \overline{F(D)}=X_q.
\end{equation}
\proofstep{Step 3. Uniform boundedness}
For $f\in C^\wq(\Sthree)$, we recall the Bochner formula
\begin{equation*}
 \frac12\Delta_{g_0}|\nabla f|^2 =|\nabla^2f|^2 +\langle\nabla f,\nabla\Delta_{g_0}f\rangle +2|\nabla f|^2,
\end{equation*}
where we used $\operatorname{Ric}_{g_0}=2g_0$. Using the Yamabe equation
\eqref{equ:Yamabe equation on the sphere} in the Bochner formula and applying the chain rule, we derive
\begin{equation*}
\begin{aligned}
 \frac12\Delta_{g_0}|\nabla q_n|^2 &=|\nabla^2q_n|^2 +\left(\frac{11}{4}-5q_n^4\right)|\nabla q_n|^2,\\
 \frac12\Delta_{g_0}q_n^6 &=15q_n^4|\nabla q_n|^2 +\frac94q_n^6-3q_n^{10}.
\end{aligned}
\end{equation*}
Let $x_n$ be a maximum point of $|\nabla q_n|^2+q_n^6$. Adding the two identities and
evaluating at $x_n$, we get
\begin{equation*}
\begin{aligned}
 0&\geq\frac12\Delta_{g_0} \big(|\nabla q_n|^2+q_n^6\big)(x_n)\\
 &\geq\left(\frac{11}{4}+10q_n(x_n)^4\right) |\nabla q_n(x_n)|^2-3q_n(x_n)^{10}.
\end{aligned}
\end{equation*}
Solving for $|\nabla q_n(x_n)|^2$, we arrive at
\begin{equation}\label{equ:uniform gradient estimate}
\begin{gathered}
 |\nabla q_n(x_n)|^2\leq\frac3{10}|q_n(x_n)|^6,\qquad \bn{|\nabla q_n|^2+q_n^6}_\wq\leq\frac{13}{10}|q_n(x_n)|^6.
\end{gathered}
\end{equation}
By compactness of $X_q$, we pass to a subsequence such that $F_n(x_n)\to z\in X_q$. By
the density in \eqref{equ:limit embedding} and the distance estimate
\eqref{equ:GH approximation,distortion}, there exists $y\in D$ such that
\begin{equation*}
 \lim_n d_{q_n}(x_n,y) =\lim_n d_{X_q}(F_n(x_n),F_n(y)) =d_{X_q}(z,F(y))<\frac18.
\end{equation*}
By the length formula \eqref{equ:pseudodistance,dq} and the gradient estimate
\eqref{equ:uniform gradient estimate}, for large $n$ we have
\begin{equation}\label{equ:cubic distance estimate}
\begin{aligned}
 |q_n(x_n)|^3 &\leq |q_n(y)|^3+ \inf_{\ga:x_n\to y} \int_\ga|\nabla(q_n^3)|\,ds_0\\
 &\leq |q_n(y)|^3+ 3\n{\nabla q_n}_\wq d_{q_n}(x_n,y)\\
 &\leq |q_n(y)|^3+ 4|q_n(x_n)|^3d_{q_n}(x_n,y) \leq |q_n(y)|^3+\frac12|q_n(x_n)|^3.
\end{aligned}
\end{equation}
Combining \eqref{equ:uniform gradient estimate}, \eqref{equ:cubic distance estimate}
and the local convergence \eqref{equ:normalized convergence}, we obtain
\begin{equation*}
 \n{q_n}_\wq^3 \leq2|q_n(x_n)|^3 \leq4|q_n(y)|^3 \longrightarrow4|r(y)|^3<\wq.
\end{equation*}
Testing $A(q_n-r)=q_n^5-r^5$ against $q_n-r$ and using the uniform $L^\wq$ bound and
\eqref{equ:normalized convergence}, we obtain
\begin{equation*}
 \n{q_n-r}_A^2=\int_{\Sthree}(q_n^5-r^5)(q_n-r)\,dV_0
 \lesssim\n{q_n-r}_2^2\to0.
\end{equation*}
By the quotient metric \eqref{equ:distance between conformal orbits}, the identity for
$r$ in \eqref{equ:limit embedding} and the equivalence of the $A$- and $H^1$-norms, we
have
\begin{equation*}
 \inf_{\ve=\pm1,\,g\in\G}\n{\ve\rho(g)q_n-q}_{H^1(\Sthree)}
 \lesssim\min_{\ve=\pm1}d_{\G}([q_n],[\ve q])
 \leq\n{q_n-r}_A\to0.\qedhere
\end{equation*}
\end{proof}

\subsection{Profile decomposition for stationary solutions}\label{sec:Profile Decomposition for Stationary Solutions}
We now prove Lemma~\ref{lemma:Struwe decomposition on the sphere}.
In part~\textup{(i)}, we establish the profile decomposition
needed in Section~\ref{section:Prescribed-Time Resolution and Uniqueness of the Velocities and Masses}.
In part~\textup{(ii)}, we apply this decomposition to stationary
solutions to obtain the mass splitting used in the proof of
Corollary~\ref{cor:compactness at nonresonant masses}.

\begin{lemma}[Elliptic defect and the Struwe decomposition]\label{lemma:Struwe decomposition on the sphere}
\textup{(i)} Let $(u_{n})$ be bounded in $\dot{H}^{1}(\R^{3})$.
Suppose that along every subsequence and for all $\la_{n}>0$, $a_{n}\in\R^{3}$,
\begin{equation*}
\la_{n}^{\frac{1}{2}}u_{n}(a_{n}+\la_{n}x)\rightharpoonup Q\quad\text{in }\dot{H}^{1}
\quad\Longrightarrow\quad -\Delta Q=Q^{5}.
\end{equation*}
We may pass to a subsequence such that
\begin{equation*}
 u_n(x)=\sum_{j=1}^J\la_{j,n}^{-\frac{1}{2}}
 Q_j\lrs{\frac{x-a_{j,n}}{\la_{j,n}}}+r_n(x),\qquad
 \n{r_n}_6=o(1),
\end{equation*}
where $J\geq0$, $Q_{j}\in\Sigma$ and the parameters satisfy \eqref{equ:orthogonality of the parameters}.
For any such decomposition, we have
\begin{equation}\label{equ:scalar defect}
\begin{gathered}
 \n{u_n}_6^6=\sum_{j=1}^J\n{Q_j}_6^6+o(1),\qquad \n{\nabla u_n}_2^2-\n{u_n}_6^6
 =\n{\nabla r_n}_2^2+o(1).
\end{gathered}
\end{equation}

\textup{(ii)} Suppose that
\begin{equation*}
 Aq_{n}=q_{n}^{5},\qquad q_{n}\ne0,\qquad \sup_{n}\m(q_{n})<\wq.
\end{equation*}
After extraction, there exist nonzero solutions $q^{(1)},\ldots,q^{(J)}$ of \eqref{equ:Yamabe equation on the sphere}, $J\geq1$, and $g_{j,n}\in\G$ such that
\begin{equation}\label{equ:Struwe decomposition,splitting of mass}
\begin{gathered}
 q_{n}=\sum_{j=1}^{J}\rho(g_{j,n})q^{(j)}+o_{H^{1}}(1),\qquad
 g_{i,n}^{-1}g_{j,n}\to\wq\quad(i\ne j),\\
 \m(q_{n})=\sum_{j=1}^{J}\m(q^{(j)})+o(1).
\end{gathered}
\end{equation}
\end{lemma}
\begin{proof}
\textup{(i)} We apply G\'erard's profile decomposition \cite[Theorem~1.1]{Gerard}
to an arbitrary subsequence.
Let $r_n^{(N)}$ denote the remainder after the first $N$ profiles.
We pass to a common subsequence such that for each $j$,
\begin{equation*}
 \sqrt{\la_{j,n}}\,u_n(a_{j,n}+\la_{j,n}\cdot)\rightharpoonup R_j
 \quad\text{in }\dot H^1.
\end{equation*}
By the parameter orthogonality \eqref{equ:orthogonality of the parameters},
the weak convergence in \eqref{equ:conformal orthogonality} and weak lower semicontinuity,
we obtain for $N\geq j$,
\begin{equation*}
 \n{R_j-Q_j}_6\leq\limsup_{n\to\wq}\n{r_n^{(N)}}_6\xrightarrow[N\to\wq]{}0.
\end{equation*}
Thus $R_j=Q_j$. By the hypothesis of \textup{(i)}, we have
$-\Delta Q_j=Q_j^5$, so each nonzero profile $Q_j$ belongs to $\Sigma$.
By the ground-state bound \eqref{equ:ground state mass bound}
and the decoupling of the squared $\dot H^1$ norm in the profile decomposition, we have
\begin{equation*}
 3J\m(W)\leq\sum_{j=1}^{J}\n{Q_{j}}_{6}^{6}
 =\sum_{j=1}^{J}\n{\nabla Q_{j}}_{2}^{2}
 \leq\limsup_{n\to\wq}\n{\nabla u_{n}}_{2}^{2}<\wq.
\end{equation*}
Thus, there are only finitely many nonzero profiles and $\n{r_n}_6=o(1)$.
Let $Q_{j,n}$ denote the $j$th summand in the decomposition of $u_n$.
After rescaling and translation, we use the parameter orthogonality
\eqref{equ:orthogonality of the parameters} and
the product estimate \eqref{equ:conformal orthogonality} to get
\begin{equation*}
 \n{Q_{i,n}Q_{j,n}}_3=o(1)\qquad(i\ne j).
\end{equation*}
Expanding the sixth power (cf.\ \cite[Theorem~1]{BrezisLieb}), we have
\begin{equation*}
 \n{u_n}_6^6=\sum_{j=1}^J\n{Q_j}_6^6+o(1).
\end{equation*}
Testing $-\Delta Q_{j,n}=Q_{j,n}^5$ against $u_n+r_n$ and summing over $j$, we derive
\begin{align*}
 \n{\nabla u_n}_2^2-\n{\nabla r_n}_2^2
 &=\sum_{j=1}^J\int_{\R^3}Q_{j,n}^5(u_n+r_n)\,dx =\sum_{j=1}^J\n{Q_j}_6^6+o(1).
\end{align*}
Subtracting the two identities, we arrive at the scalar defect identity \eqref{equ:scalar defect}.

\textup{(ii)} Let $u_{n}=\Om^{\frac{1}{2}}q_{n}\circ\pi$.
By conformal covariance and the norm identity in \eqref{equ:stereographic covariance}, we have
\begin{equation*}
 -\Delta u_{n}=u_{n}^{5},\qquad
 \n{\nabla u_{n}}_{2}^{2}=3\m(q_{n})\lesssim1.
\end{equation*}
By Rellich compactness, as in \eqref{equ:normalized convergence}, we have
\begin{equation*}
\begin{aligned}
 \la_{n}^{\frac{1}{2}}u_{n}(a_{n}+\la_{n}\,\cdot)
 \rightharpoonup Q\quad&\text{in }\dot{H}^{1}\\
 \Longrightarrow\quad
 \la_{n}^{\frac{1}{2}}u_{n}(a_{n}+\la_{n}\,\cdot)
 \to Q\quad&\text{in }L^{5}_{\mathrm{loc}}\\
 \Longrightarrow\quad -\Delta Q&=Q^{5}.
\end{aligned}
\end{equation*}
We apply \textup{(i)} to $(u_n)$. By the scalar defect identity \eqref{equ:scalar defect},
the stationary mass identity \eqref{equ:mass,Q} and the ground-state bound
\eqref{equ:ground state mass bound}, we get
\begin{equation*}
\begin{gathered}
 \n{\nabla r_n}_2^2=\n{\nabla u_n}_2^2-\n{u_n}_6^6+o(1)=o(1),\\
 3\m(W)\leq 3\m(q_{n})=\sum_{j=1}^{J}\n{\nabla Q_{j}}_{2}^{2}+o(1)
 \quad\Longrightarrow\quad J\geq1.
\end{gathered}
\end{equation*}
Writing $Q_{j}=\Om^{\frac{1}{2}}q^{(j)}\circ\pi$, we set
\begin{equation*}
 g_{j,n}(x)=a_{j,n}+\la_{j,n}x.
\end{equation*}
By the parameter orthogonality \eqref{equ:orthogonality of the parameters}
and the conformal action \eqref{equ:conformal action in Euclidean coordinates}, we have
\begin{equation*}
 Q_{j,n}=\rho(g_{j,n})Q_{j},\qquad
 g_{i,n}^{-1}g_{j,n}\to\wq\quad(i\ne j).
\end{equation*}
We obtain the decomposition and mass splitting in \eqref{equ:Struwe decomposition,splitting of mass}
by the isometry \eqref{equ:stereographic covariance}
and the conformal action \eqref{equ:conformal action on the sphere}
(cf.\ \cite[main theorem]{Struwe} and \cite[\href{https://arxiv.org/abs/2111.02470v2}{(1.3)--(1.4)}]{Premoselli}).
\end{proof}

\section{Soliton resolution along prescribed sequences of times}\label{section:Prescribed-Time Resolution and Uniqueness of the Velocities and Masses}
In this section, we prove Theorem~\ref{thm:soliton resolution along a prescribed sequence}.
Our proof relies on the integrated local energy and dissipation estimate in
Proposition~\ref{lem:integrated cone estimate}, which we establish in
Sections~\ref{sec:four common}--\ref{sec:four integrated}.
We use this estimate to prove uniqueness of the velocities and masses in
Section~\ref{sec:four uniqueness} and to estimate the comoving derivative in
Section~\ref{sec:four comoving}. Finally, we complete the proof of
Theorem~\ref{thm:soliton resolution along a prescribed sequence} in Section~\ref{sec:four full}.

\subsection{Estimates near the light cone}\label{sec:four common}
We first prove the $L^6$ estimate near and outside the light cone in
Lemma~\ref{lem:four cone smallness}. We use it to establish the weighted flux estimates in
Lemma~\ref{lem:four weighted flux}, which in turn control the cutoff errors in
Lemma~\ref{lem:four self similar}.
In polar coordinates $x=r\om$, we write
\begin{equation*}
 r=\abs x,\qquad D_\pm=\pa_t\pm\pa_r,\qquad \lra f_{S^2}=\int_{S^2}f\,d\om.
\end{equation*}

\begin{lemma}[Smallness near the light cone]\label{lem:four cone smallness}
Let $0<L<T$ and suppose that $U$ satisfies
\begin{equation}\label{a:ends}
 \Box U=U^5,\qquad \sup_{L\leq t\leq T}\n{\pa_{t,x}U(t)}_2\leq M<\wq.
\end{equation}
Then, for $0<h<\frac{1}{4}$, we have
\begin{equation}\label{eq:thin shell smallness}
 \sup_{L\leq t\leq T}\n{U(t)}_{6,r>(1-h)t}^3
 \lesssim_M\sqrt h+\n{\pa_{t,x}U(L)}_{2,r>(1-2h)L}^2.
\end{equation}
In particular,
\begin{equation}\label{eq:asymptotic cone smallness}
 \lim_{h\downarrow0}\limsup_{t\to\wq}\n{u(t)}_{6,r>(1-h)t}=0.
\end{equation}
\end{lemma}
\begin{proof}
For $(f,g)\in\cH$ and $R>0$, we recall the exterior Hardy and Sobolev inequalities
\begin{equation}\label{eq:exterior Hardy Sobolev}
 \left\V\frac{f}{r}\right\V_{2,r>R}\leq2\n{\pa_r f}_{2,r>R},\qquad
 \n f_{6,r>R}\lesssim\n{\nabla f}_{2,r>R}.
\end{equation}
We use the extension
\begin{equation}\label{eq:exterior extension definition}
 (\wt f,\wt g)(r,\om)=
 \begin{cases}
 (f(r,\om),g(r,\om)),&r\geq R,\\[3pt]
 \displaystyle\lrs{f\lrs{\frac{R^2}{r},\om},0},&0<r<R.
 \end{cases}
\end{equation}
By a change of variables and the exterior inequalities \eqref{eq:exterior Hardy Sobolev},
we have $(\wt f,\wt g)\in\cH$ and
\begin{equation}\label{eq:exterior data extension}
 \n{\nabla\wt f}_2^2
 =\int_{\abs x>R}\lrs{1+\frac{R^2}{\abs x^2}}\abs{\nabla f}^2\,dx
 \leq2\n{\nabla f}_{2,r>R}^2,\qquad \n{\wt g}_2=\n g_{2,r>R}.
\end{equation}
For $0\leq L<T$, applying the small data estimate
\cite[\href{https://arxiv.org/abs/1601.02107v1}{Theorem~3~(a)}]{DKMscattering}
to the extension \eqref{eq:exterior extension definition}--\eqref{eq:exterior data extension}
of $\vec U(L)$, we obtain by finite speed of propagation and Sobolev's inequality
\begin{equation}\label{eq:translated exterior}
 \sup_{L\leq t\leq T}\lrs{\n{\pa_{t,x}U(t)}_{2,r>t-L+R}
 +\n{U(t)}_{6,r>t-L+R}}\lesssim\n{\pa_{t,x}U(L)}_{2,r>R},
\end{equation}
provided that $\n{\pa_{t,x}U(L)}_{2,r>R}$ is sufficiently small.
Using $D_\pm(rU)=rD_\pm U\pm U$, the energy bound \eqref{a:ends}
and the exterior inequalities \eqref{eq:exterior Hardy Sobolev}, we obtain
\begin{equation}\label{eq:cone outer small}
 \int_R^\wq\bblra{\sum_\pm\abs{D_\pm(rU)}^2+
 \abs{\nabla_\om U}^2+U^2+r^2U^6}_{S^2}\,dr
 \lesssim_M\n{\pa_{t,x}U(t)}_{2,r>R}^2.
\end{equation}
By radial integration and Cauchy--Schwarz, using the energy bound \eqref{a:ends}, we get
\begin{equation}\label{eq:cone radial Sobolev}
 r^2\lra{U^2}_{S^2}^2\lesssim r^2\lra{U^4}_{S^2}
 \lesssim\int_{\abs x>r}\abs U^3\abs{\pa_r U}\,dx
 \lesssim_M\n U_{6,\abs x>r}^3\lesssim_M1.
\end{equation}
Applying $W^{1,1}(S^2)\hookrightarrow L^2(S^2)$ to $\abs U^3$ and using
Cauchy--Schwarz and \eqref{eq:cone radial Sobolev}, we derive, for a.e. $r>0$,
\begin{equation}\label{equ:angular Sobolev}
\begin{aligned}
 r^2\lra{U^6}_{S^2}
 &\lesssim r^2\lra{U^4}_{S^2}\lra{\abs{\nabla_\om U}^2+U^2}_{S^2}\\
 &\lesssim_M\n U_{6,\abs x>r}^3\lra{\abs{\nabla_\om U}^2+U^2}_{S^2}.
\end{aligned}
\end{equation}

\proofstep{Proof of \eqref{eq:thin shell smallness}}
We set
\begin{equation*}
 \ve_h=\n{\pa_{t,x}U(L)}_{2,r>(1-2h)L}.
\end{equation*}
By Sobolev's inequality and the energy bound \eqref{a:ends}, we may assume
$\sqrt h+\ve_h^2\ll_M1$.
For $L\leq\tau\leq\min\{2L,T\}$, by the exterior estimate \eqref{eq:translated exterior},
\begin{equation*}
 \n{U(\tau)}_{6,r>(1-h)\tau}^3
 \leq\n{U(\tau)}_{6,r>\tau-2hL}^3\lesssim\ve_h^3.
\end{equation*}

By an approximation argument in $C([L,T],\cH)$, we may assume that the initial
 data are smooth and compactly supported. Multiplying
$D_-D_+(rU)=\frac{1}{r}\Delta_{S^2}U+rU^5$ by $2D_\pm(rU)$ and integrating by parts on $S^2$, we obtain
\begin{equation}\label{equ:light cone shell,energy identities}
 D_\mp\lra{\abs{D_\pm(rU)}^2}_{S^2}+D_\pm\bblra{\abs{\nabla_\om U}^2-\frac{r^2U^6}{3}}_{S^2}
 =\mp\frac{2}{r}\bblra{\abs{\nabla_\om U}^2-\frac{2r^2U^6}{3}}_{S^2}.
\end{equation}
We set
\begin{equation}\label{eq:cone H plus}
 H_+(t,r)=\bblra{\abs{D_+(rU)}^2+\abs{\nabla_\om U}^2+U^2-\frac{r^2U^6}{3}}_{S^2}.
\end{equation}
We recall the cone energy-flux identity \cite[(3.6)]{DJKM} on $r<t-a$,
\begin{equation}\label{eq:cone energy flux}
\begin{aligned}
 &\pa_t\int_{r<t-a}\lrs{\abs{\pa_{t,x}U}^2-\frac{U^6}{3}}\,dx =\left.\bblra{r^2\abs{D_+U}^2+\abs{\nabla_\om U}^2-\frac{r^2U^6}{3}}_{S^2}\right|_{r=t-a}.
\end{aligned}
\end{equation}
For $2L<\tau\leq T$, we have
\begin{equation*}
 (1-\sqrt h)\tau\leq t\leq\tau,\quad 0\leq a\leq h\tau
 \quad\Longrightarrow\quad t\geq\frac{\tau}{2}>L,\quad t-a\geq\frac{\tau}{4}.
\end{equation*}
By the $+$ identity in \eqref{equ:light cone shell,energy identities} and the exterior estimate
\eqref{eq:cone outer small}, we have
\begin{equation}\label{eq:integrated shell flux}
\begin{aligned}
 \pa_t\int_{t-a}^\wq H_+(t,r)\,dr
 &\leq-2\lra{\abs{D_+(rU)}^2}_{S^2}\Big|_{r=t-a}\\
 &\quad+\frac{4}{3}\int_{t-a}^\wq r\lra{U^6}_{S^2}\,dr
 +2\int_{t-a}^\wq\lra{UD_+U}_{S^2}\,dr\lesssim_M\frac{1}{\tau}.
\end{aligned}
\end{equation}
Using the identity $r^2\abs{D_+U}^2=\abs{D_+(rU)}^2-D_+(rU^2)$, the cone energy-flux
identity \eqref{eq:cone energy flux}, the radial estimate \eqref{eq:cone radial Sobolev}
and the energy bound \eqref{a:ends}, we obtain
\begin{align*}
 &\int_{(1-\sqrt h)\tau}^\tau H_+(t,t-a)\,dt\\
 &=\left[\int_{r<t-a}\lrs{\abs{\pa_{t,x}U}^2-\frac{U^6}{3}}\,dx
 +(t-a)\lra{U(t,t-a)^2}_{S^2}\right]_{t=(1-\sqrt h)\tau}^{t=\tau}\\
 &\qquad+\int_{(1-\sqrt h)\tau}^\tau\lra{U(t,t-a)^2}_{S^2}\,dt\lesssim_M1.
\end{align*}
Integrating \eqref{eq:integrated shell flux} with $a=h\tau$ from $t$ to $\tau$,
then averaging over $(1-\sqrt h)\tau\leq t\leq\tau$, and using the exterior estimates
\eqref{eq:translated exterior}--\eqref{eq:cone outer small}, we derive
\begin{equation}\label{eq:cone H plus bound}
\begin{aligned}
 &\int_{(1-h)\tau}^\wq H_+(\tau,r)\,dr \leq\frac{1}{\sqrt h\tau}\int_{(1-\sqrt h)\tau}^\tau\int_t^\wq H_+(t,r)\,dr\,dt\\
 &\quad+\frac{1}{\sqrt h\tau}\int_0^{h\tau}\int_{(1-\sqrt h)\tau}^\tau H_+(t,t-a)\,dt\,da
 +C_M\sqrt h \lesssim_M\ve_h^2+\sqrt h.
\end{aligned}
\end{equation}
Integrating the angular Sobolev estimate \eqref{equ:angular Sobolev} in $r>(1-h)\tau$
and using \eqref{eq:cone H plus} and \eqref{eq:cone H plus bound}, we get
\begin{equation}\label{eq:cone smallness bootstrap}
\begin{aligned}
 \n{U(\tau)}_{6,r>(1-h)\tau}^3
 &\lesssim_M\int_{(1-h)\tau}^\wq\lra{\abs{\nabla_\om U(\tau)}^2+U(\tau)^2}_{S^2}\,dr\\
 &\lesssim_M\int_{(1-h)\tau}^\wq H_+(\tau,r)\,dr+\n{U(\tau)}_{6,r>(1-h)\tau}^6\\
 &\lesssim_M\sqrt h+\ve_h^2+\n{U(\tau)}_{6,r>(1-h)\tau}^6.
\end{aligned}
\end{equation}
By a standard bootstrap argument, starting at $\tau=L$, we arrive at
\begin{equation*}
 \sup_{L\leq\tau\leq T}\n{U(\tau)}_{6,r>(1-h)\tau}^3\lesssim_M\sqrt h+\ve_h^2.
\end{equation*}

\proofstep{Proof of \eqref{eq:asymptotic cone smallness}}
Applying the $L^6$ estimate \eqref{eq:thin shell smallness} with $2h$ to
$u(\cdot-ht)$ on $[ht,(1+h)t]$, and noting that $(1-2h)(1+h)\leq1-h$, we obtain
\begin{equation*}
 \n{u(t)}_{6,r>(1-h)t}^3
 \lesssim_M\sqrt h+\n{\vec u(0)}_{\cH(r>(1-4h)ht)}^2,
\end{equation*}
where $0<h<\frac{1}{8}$.
Letting $t\to\wq$ and then $h\downarrow0$, we complete the proof.
\end{proof}

We now turn to the weighted flux estimates in Lemma~\ref{lem:four weighted flux}.
For $t>0$, we set $s=\log t$. For $0<h<\frac{1}{4}$, we choose a radial cutoff
$\theta_h(y)=\theta_h(\abs y)\in C_c^\wq(B_{1-h})$ such that
\begin{equation}\label{eq:cone cutoff}
\begin{gathered}
 \mathbf1_{B_{1-2h}}\leq\theta_h\leq1,\qquad
 \n{\nabla\theta_h}_\wq\lesssim h^{-1},\\
 \operatorname{supp}\nabla\theta_{h_0}
 \subset K_0:=\lr{y:1-2h_0\leq\abs y\leq1-h_0}.
\end{gathered}
\end{equation}
For $\nu,\de>0$, we set
\begin{equation}\label{eq:cone flux densities}
\begin{aligned}
 F_\pm(t,r)&=(t\mp r)^2\lra{\abs{D_\mp(rU)}^2}_{S^2} +(t\pm r)^2\bblra{\abs{\nabla_\om U}^2+\nu U^2-\frac{r^2U^6}{3}}_{S^2},\\
 \rho_\de(t,r)&=(2t+r)^{-\frac{1}{4}}\big(\de(2t+r)+(t-r)_+\big)^{-\frac{7}{4}}.
\end{aligned}
\end{equation}
\begin{equation}\label{eq:weighted flux split}
\begin{gathered}
 \mathcal F_\de[U](s)=\int_0^\wq\Big(1-\theta_{h_0}\lrs{\frac{r}{t}}\Big)
 \rho_\de(t,r)(F_-+F_+)\,dr,\\
 \mathcal F_\de^{\rm in}[U](s)=\int_0^t\Big(1-\theta_{h_0}\lrs{\frac{r}{t}}\Big)
 \rho_\de(t,r)(F_-+F_+)\,dr.
\end{gathered}
\end{equation}
To estimate $U_r$, we set for $0<\de<h_0$
\begin{equation}\label{eq:radial flux weights}
\begin{gathered}
 e[U]=\frac{1}{2}(U_t^2+\abs{\nabla U}^2)-\frac{1}{6}U^6,\\
 \mathcal G_\de[U](s)=-\int_\de^{h_0}\int_{r>(1-\tau)t}e[U](t,x)\,dx\,\frac{d\tau}{\tau},
 \qquad
 \mathcal B_\de[U](s)=\int_{\de t<t-r<h_0t}\abs{U_r(t,x)}^2\,dx.
\end{gathered}
\end{equation}

For $K\Subset B_1$, we set
\begin{equation}\label{eq:cone coordinates}
 A_K[U](s)=\int_{tK}\lrs{\abs{\pa_{t,x}U}^2+\frac{U^2}{t^2}+U^6}\,dx,\qquad t=e^s.
\end{equation}
By Hardy's and Sobolev's inequalities \eqref{eq:exterior Hardy Sobolev} and the energy bound \eqref{a:ends},
we have $A_{K_0}[U](s)\lesssim_M1$.

\begin{lemma}[Weighted flux estimates]
\label{lem:four weighted flux}
Suppose that $U$ satisfies \eqref{a:ends} with $0<L<T$. Let
\begin{equation*}
 0<\nu\ll1,\qquad 0<h_0\ll_{M,\nu}1,\qquad
 \ve:=\n{\pa_{t,x}U(L)}_{2,r>(1-8h_0)L}\ll_{M,\nu}1.
\end{equation*}
Then, for $L\leq t=e^s\leq T$ and $0<2\de<h_0$, we have
\begin{gather}
 r^2\lra{U^6}_{S^2}\leq\nu^{\frac{3}{2}}\lra{\abs{\nabla_\om U}^2+U^2}_{S^2}
 \quad\text{for a.e. }r>(1-2h_0)t,
 \label{eq:small angular term}\\
 \pa_s \mathcal F_\de[U](s)+\frac{1}{100}\mathcal F_\de^{\rm in}[U](s)
 \lesssim_{h_0} A_{K_0}[U](s),
 \label{eq:one weight}\\
 \pa_s\mathcal G_\de[U](s)+\frac{1}{2}\mathcal B_\de[U](s)
 \lesssim_\nu \mathcal F_\de^{\rm in}[U](s),
 \label{eq:log-flux}\\
 0\leq \mathcal F_\de^{\rm in}[U](s)\leq \mathcal F_\de[U](s)
 \lesssim_{M,h_0}1+\de^{-\frac{7}{4}}\ve^2.
 \label{eq:W uniform}
\end{gather}
Estimates \eqref{eq:one weight} and \eqref{eq:log-flux} require only \eqref{a:ends} and the angular bound \eqref{eq:small angular term}.
In particular, the solution $u$ in Theorem~\ref{thm:soliton resolution along a prescribed sequence}
satisfies \eqref{eq:small angular term} for all sufficiently large $t$, and
\begin{equation}\label{eq:uniform and exterior flux}
 \sup_{0<2\de<h_0}\limsup_{s\to\wq}\mathcal F_\de[u](s)\lesssim_{M,h_0}1.
\end{equation}
\end{lemma}
\begin{proof}
\proofstep{Proof of \eqref{eq:small angular term}}
We apply the angular Sobolev estimate
\eqref{equ:angular Sobolev} and the $L^6$ estimate \eqref{eq:thin shell smallness}
with $h=4h_0$ to obtain, for a.e. $r>(1-2h_0)t$,
\begin{equation*}
 r^2\lra{U^6}_{S^2}
 \leq C_M(\sqrt{h_0}+\ve^2)\lra{\abs{\nabla_\om U}^2+U^2}_{S^2},
\end{equation*}
where we chose $h_0$ and $\ve$ so that $C_M(\sqrt{h_0}+\ve^2)\leq\nu^{\frac{3}{2}}$.

\proofstep{Proof of \eqref{eq:one weight}}
By the angular bound \eqref{eq:small angular term},
we have on $r>(1-2h_0)t$
\begin{equation*}
 r^2\lra{U^6}_{S^2}\leq\sqrt\nu\lra{\abs{\nabla_\om U}^2+\nu U^2}_{S^2},
 \qquad F_\pm\geq0.
\end{equation*}
Using the cutoff property \eqref{eq:cone cutoff}, namely $\theta_{h_0}=0$ outside $B_{1-h_0}$,
in the flux formulas \eqref{eq:cone flux densities}--\eqref{eq:weighted flux split}, we obtain
\begin{equation}\label{eq:four inner flux control}
 \int_{(1-h_0)t}^t \rho_\de
 \bblra{\sum_\pm(t\pm r)^2\abs{D_\pm(rU)}^2+t^2\big(\abs{\nabla_\om U}^2+U^2\big)}_{S^2}\,dr
 \lesssim_\nu \mathcal F_\de^{\rm in}[U](s).
\end{equation}
We multiply the identities \eqref{equ:light cone shell,energy identities}
by $(t\pm r)^2$, respectively, and add them.
Using $D_\mp(t\pm r)^2=0$ and $D_\pm(t\pm r)^2=4(t\pm r)$, we obtain
\begin{equation*}
 \sum_\pm D_\pm F_\pm
 =\bblra{\frac{8tr^2U^6}{3}+\frac{2\nu U}{r}\sum_\pm(t\pm r)^2D_\pm(rU)}_{S^2}.
\end{equation*}
By the angular bound \eqref{eq:small angular term}, Cauchy--Schwarz and $2t+r\leq5r$, we have
\begin{equation*}
 \sum_\pm D_\pm F_\pm\leq\frac{C\sqrt\nu}{2t+r}(F_-+F_+),\qquad
 D_\pm\log\rho_\de\leq-\frac{2\pm1}{4(2t+r)},
\end{equation*}
where we used
\begin{equation*}
 2\nu\abs{UD_\pm(rU)}\leq\sqrt\nu\big(\nu U^2+\abs{D_\pm(rU)}^2\big),
 \qquad D_\pm(t-r)_+\geq0\quad\text{a.e.}
\end{equation*}
By the product rule, we obtain
\begin{equation*}
 \sum_\pm D_\pm(\rho_\de F_\pm)
 \leq\lrs{C\sqrt\nu-\frac{1}{4}}\frac{\rho_\de(F_-+F_+)}{2t+r}
 \leq-\frac{\rho_\de(F_-+F_+)}{8(2t+r)},
\end{equation*}
where we chose $\nu$ so that $C\sqrt\nu\leq\frac{1}{8}$.
By the cutoff bounds \eqref{eq:cone cutoff} and the weight in \eqref{eq:cone flux densities}, we have
\begin{gather*}
 t^2\rho_\de(t,r)\asymp\lrs{\de+1-\frac{r}{t}}^{-\frac{7}{4}}
 \qquad(0<r<t),\\
 t\lrv{D_\pm\lrc{\theta_{h_0}\lrs{\frac{r}{t}}}}
 \lesssim h_0^{-1}\mathbf1_{tK_0}(x),\qquad
 t^2\rho_\de\lesssim h_0^{-\frac{7}{4}}\quad(x\in tK_0),\\
 \frac{t}{8(2t+r)}\geq\frac{1}{32}>\frac{1}{100}\qquad(r<2t).
\end{gather*}
Integrating against $t(1-\theta_{h_0}(\frac{r}{t}))$ and using the cutoff bounds \eqref{eq:cone cutoff}, we obtain
\begin{equation}\label{eq:total flux dissipation}
 \pa_s \mathcal F_\de[U](s)+\frac{1}{100}\int_0^{2t}
 \Big(1-\theta_{h_0}\lrs{\frac{r}{t}}\Big)\rho_\de(F_-+F_+)\,dr
 \lesssim_{h_0} A_{K_0}[U](s).
\end{equation}
We restrict the integral in \eqref{eq:total flux dissipation} to $r<t$ to obtain \eqref{eq:one weight}.

\proofstep{Proof of \eqref{eq:log-flux}}
We differentiate the flux in \eqref{eq:radial flux weights}.
Using local energy conservation and the change of variables $r=(1-\tau)t$, we derive
\begin{equation*}
 \pa_s\mathcal G_\de[U](s)
 =t\int_\de^{h_0}\int_{r=(1-\tau)t}\big((1-\tau)e[U]+U_tU_r\big)\,dS\,\frac{d\tau}{\tau}
 =\int_{\de t<t-r<h_0t}\frac{r e[U]+tU_tU_r}{t-r}\,dx.
\end{equation*}
Using
\begin{equation*}
 2U_tU_r=(U_t+U_r)^2-U_t^2-U_r^2,\qquad
 r(U_t+U_r)=D_+(rU)-U,
\end{equation*}
we get
\begin{align*}
 \pa_s\mathcal G_\de[U](s)+\frac{1}{2}\mathcal B_\de[U](s)
 &\leq\frac{1}{2}\int_{(1-h_0)t}^{(1-\de)t}
 \frac{t}{t-r}\lra{\abs{D_+(rU)-U}^2+\abs{\nabla_\om U}^2}_{S^2}\,dr\\
 &\lesssim_\nu \mathcal F_\de^{\rm in}[U](s),
\end{align*}
where we used the inner flux estimate \eqref{eq:four inner flux control} and
\begin{equation*}
 \frac{t}{t-r}\leq\lrs{\frac{t}{t-r}}^{\frac{7}{4}}\asymp t^2\rho_\de
 \qquad(\de t<t-r<h_0t).
\end{equation*}

\proofstep{Proof of \eqref{eq:W uniform}}
For $R\geq(1-2h_0)t$, we obtain from the exterior estimate
\eqref{eq:cone outer small} and the weight formula \eqref{eq:cone flux densities}
\begin{align*}
 (t\pm r)^2\rho_\de(t,r)&\leq\de^{-\frac{7}{4}}
 \frac{(t\pm r)^2}{(2t+r)^2}\leq\de^{-\frac{7}{4}},\\
 \int_R^\wq\rho_\de(F_-+F_+)\,dr
 &\lesssim_M\de^{-\frac{7}{4}}\n{\pa_{t,x}U(t)}_{2,r>R}^2.
\end{align*}
Taking $R=2t$ and using the flux estimate \eqref{eq:total flux dissipation}
and $A_{K_0}[U](s)\lesssim_M1$, we obtain
\begin{equation*}
 \lrs{\pa_s+\frac{1}{100}}\mathcal F_\de[U](s)
 \lesssim_{M,h_0}1+\de^{-\frac{7}{4}}\n{\pa_{t,x}U(t)}_{2,r>2t}^2.
\end{equation*}
We take $R=(1-2h_0)L$ in the flux integral at time $L$
and $R=(1-8h_0)L$ in the small data estimate \eqref{eq:translated exterior} to obtain
\begin{equation*}
 \de^{\frac{7}{4}}\mathcal F_\de[U](\log L)
 +\sup_{L\leq t\leq T}\n{\pa_{t,x}U(t)}_{2,r>2t}^2\lesssim_M\ve^2.
\end{equation*}
By Gronwall's inequality and the nonnegativity of $F_\pm$ on $r>(1-2h_0)t$, we obtain
\begin{equation*}
 0\leq \mathcal F_\de^{\rm in}[U](s)\leq \mathcal F_\de[U](s)\lesssim_{M,h_0}1+\de^{-\frac{7}{4}}\ve^2.
\end{equation*}

\proofstep{Proof of \eqref{eq:uniform and exterior flux}}
For $u$, the angular estimate \eqref{eq:small angular term} for sufficiently large $t$ follows from the smallness estimate
\eqref{eq:asymptotic cone smallness} and the angular Sobolev estimate \eqref{equ:angular Sobolev}, decreasing $h_0$ if necessary.
We use the exterior estimate \eqref{eq:translated exterior}
with $L=0$ and $R=t$ to obtain
\begin{equation*}
 \n{\pa_{t,x}u(t)}_{2,r>2t}\lesssim
 \n{\pa_{t,x}u(0)}_{2,r>t}\longrightarrow0\qquad(t\to\wq).
\end{equation*}
For each fixed $\de$, we apply Gronwall's inequality for large $s$ to obtain
\begin{equation*}
 \limsup_{s\to\wq}\mathcal F_\de[u](s)
 \lesssim_{M,h_0}1+\de^{-\frac{7}{4}}\limsup_{t\to\wq}\n{\pa_{t,x}u(t)}_{2,r>2t}^2=1.
\end{equation*}
Taking the supremum over $0<2\de<h_0$, we complete the proof.
\end{proof}

\subsection{Self-similar dissipation and local energy}\label{sec:four integrated}
In this subsection, our goal is to prove Lemma~\ref{lem:asymptotic dissipation and energy}.
The main estimate is the integrated local energy and dissipation estimate in
Proposition~\ref{lem:integrated cone estimate}.

Following Kenig and Merle \cite[Section~6]{KenigMerle}, we introduce the self-similar variables
\begin{equation*}
 w(s,y)=\sqrt t\,U(t,ty),\qquad t=e^s.
\end{equation*}
For $\phi\in C_c^\wq(B_1)$, extended by zero outside $B_1$, we set
\begin{equation}\label{eq:localized momentum densities}
 p[U]=-U_t\nabla U,\qquad
 J_\phi[U](t)=\int\phi\lrs{\frac{x}{t}}(e[U],p[U])(t,x)\,dx.
\end{equation}

\begin{lemma}[Self-similar dissipation and localized energy]\label{lem:asymptotic dissipation and energy}
Let $w$, $A_K[u]$ and $J_\phi[u]$ correspond to the solution $u$ in
Theorem~\ref{thm:soliton resolution along a prescribed sequence}.

\textup{(i)} We have
\begin{equation}\label{eq:asymptotic self similar}
 \int_0^\wq\n{\pa_s w(s)}_{2,B_1}^2\,ds<\wq.
\end{equation}
\textup{(ii)} Let $K\Subset B_1$ and $0\leq\psi\leq1$ in $C_c^\wq(B_1)$ with
$\psi=1$ near $\overline K$. Then
\begin{equation}\label{eq:four localized}
 \int_{\{s\geq0:\,\int\psi\lrs{\frac{x}{e^s}}e[u](e^s,x)\,dx<\frac{\m(W)}{2}\}} A_K[u](s)\,ds<\wq.
\end{equation}
\textup{(iii)} Given $t_n\to\wq$, we can pass to a subsequence and find
$d\geq0$, distinct $\be_g\in B_1$ and $M_g\geq\m(W)$ such that, for every $\phi\in C_c^\wq(B_1)$,
\begin{equation}\label{eq:four lists}
 J_\phi[u](t_n)\longrightarrow\sum_{g=1}^d\phi(\be_g)\ga_{\be_g}M_g(1,\be_g),
 \qquad d\m(W)\leq M^2.
\end{equation}
\end{lemma}

We postpone the proof of Lemma~\ref{lem:asymptotic dissipation and energy} to the end of this subsection.
We first estimate the error introduced by cutting off the self-similar energy near $\pa B_1$.
With $\ga_y$ and $S_y$ as in \eqref{equ:Lorentz map}, we have
\begin{equation}\label{equ:ball change of variables}
 w_s=t^{\frac{3}{2}}\lrs{U_t+y\cdot\nabla_xU+\frac{U}{2t}}(t,ty),\qquad
 \nabla_y w=t^{\frac{3}{2}}\nabla_xU(t,ty).
\end{equation}
For $y\in B_1$, we recall
\begin{equation}\label{eq:four Lorentz coefficients}
 \ga_y=(1-|y|^2)^{-\frac{1}{2}},\quad
 S_y=I+\frac{\ga_y^2}{1+\ga_y}y\otimes y,\quad S_y^{-2}=I-y\otimes y.
\end{equation}
By the chain rule and $S_y^{-2}=I-y\otimes y$, we rewrite $\Box U=U^5$ on $B_1$ as
\begin{equation}\label{eq:cone ball equation}
 w_{ss}-\frac{1}{\ga_y}\operatorname{div}(\ga_y S_y^{-2}\nabla w)
 +\frac{3}{4}w-w^5=2(y\cdot\nabla+1)w_s\quad\text{in }B_1.
\end{equation}
For $0<2\de<h_0$, we set
\begin{equation}\label{eq:energy cutoff definition}
 E_\de[U](s)=\frac{1}{2}\int_{B_1}\theta_\de\ga_y
 \lrs{w_s^2+\abs{S_y^{-1}\nabla w}^2+\frac{3}{4}w^2-\frac{w^6}{3}}\,dy.
\end{equation}

\begin{lemma}[Truncated self-similar energy]\label{lem:four self similar}
We choose $\nu,h_0$ as in Lemma~\ref{lem:four weighted flux} and take $0<2\de<h_0$.
Suppose that $U$ satisfies the angular bound \eqref{eq:small angular term} and
\begin{equation}\label{eq:local flux hypotheses}
 \Box U=U^5,\qquad \n{\vec U(t)}_{\cH}\leq M,\qquad
 \mathcal F_\de[U](s)\lesssim_{M,h_0}1.
\end{equation}
Then, for $\de<h\leq h_0$, we have
\begin{equation}\label{eq:cone annular bound}
 \int_{1-h<\abs y<1-\de}\ga_y\lrs{\abs{S_y^{-1}\nabla w}^2+\ga_y^2(w_s^2+w^2)+w^6}\,dy
 \lesssim_\nu h^{\frac{1}{4}}\mathcal F_\de^{\rm in}[U](s).
\end{equation}
Moreover,
\begin{gather}
 \int_{\abs y<1-\de}\ga_y\lrs{\abs{S_y^{-1}\nabla w}^2+\ga_y^2(w_s^2+w^2)+w^6}\,dy
 \lesssim_{M,h_0,\nu}1,\label{eq:uniform cutoff energy}\\
 \pa_s E_\de[U]+\n{w_s(s)}_{2,B_1}^2
 \lesssim_\nu\de^{\frac{1}{4}}\mathcal F_\de^{\rm in}[U].\label{a:diss}
\end{gather}
\end{lemma}
\begin{proof}
For $y=\frac{x}{t}$ and $(1-h_0)t<r<t$, we have by \eqref{equ:ball change of variables}
\begin{align*}
 \frac{2r}{t^{\frac{3}{2}}}w_s
 &=\sum_\pm\lrs{1\pm\frac{r}{t}}D_\pm(rU)-\frac{r}{t}U,\\
 \frac{r^2}{t^3}\abs{S_y^{-1}\nabla w}^2
 &=\ga_y^{-2}r^2 U_r^2+\abs{\nabla_\om U}^2,\\
 2rU_r&=D_+(rU)-D_-(rU)-2U,\qquad
 \ga_y^{-2}\leq2\lrs{1-\frac{r}{t}}.
\end{align*}
Changing variables by $x=ty$, we obtain from the angular bound \eqref{eq:small angular term}
and the inner flux estimate \eqref{eq:four inner flux control}
\begin{equation*}
 \int_{1-h_0<\abs y<1}t^2\rho_\de(t,t\abs y)
 \lrs{w_s^2+w^2+\ga_y^{-2}\big(\abs{S_y^{-1}\nabla w}^2+w^6\big)}\,dy
 \lesssim_\nu \mathcal F_\de^{\rm in}[U].
\end{equation*}
Using the weight formula \eqref{eq:cone flux densities}, we have
\begin{align*}
 \frac{\ga_y^3}{t^2\rho_\de(t,t\abs y)}
 &\lesssim(1-\abs y)^{\frac{1}{4}}\leq h^{\frac{1}{4}}
 &&(1-h<\abs y<1-\de),\\
 \frac{1}{t^2\rho_\de(t,t\abs y)}
 &\lesssim(\de+1-\abs y)^{\frac{7}{4}}\lesssim\de^{\frac{7}{4}}
 &&(1-2\de<\abs y<1).
\end{align*}
We use the first bound for \eqref{eq:cone annular bound} and the second for
\begin{equation*}
 \int_{B_1}(1-\theta_\de)w_s^2\,dy\lesssim_\nu\de^{\frac{7}{4}}\mathcal F_\de^{\rm in}[U].
\end{equation*}
For \eqref{eq:uniform cutoff energy}, we take $h=h_0$ in \eqref{eq:cone annular bound}
and use \eqref{eq:local flux hypotheses}. On $B_{1-h_0}$, we have $\ga_y\lesssim_{h_0}1$
and, by \eqref{equ:ball change of variables} and Sobolev's inequality,
\begin{equation*}
 \n{\nabla w}_2+\n w_6+\n{w_s}_{2,B_1}
 \lesssim \n{\vec U(t)}_{\cH}+\n{U(t)}_6\lesssim M.
\end{equation*}

By radiality of $\theta_\de$ and the definition of $\ga_y$, we have
\begin{gather*}
 \abs{S_y^{-1}\nabla\theta_\de}=\ga_y^{-1}\abs{\nabla\theta_\de}
 \lesssim\ga_y\quad\text{on }\supp\nabla\theta_\de,\qquad
 \operatorname{div}(\ga_y y)=2\ga_y+\ga_y^3.
\end{gather*}
We test the self-similar equation \eqref{eq:cone ball equation} against $\theta_\de\ga_y w_s$.
Integrating by parts, we derive
\begin{equation}\label{eq:cone ball identity}
 \pa_s E_\de[U]+\int_{B_1}\theta_\de\ga_y^3w_s^2\,dy
 =-\int_{B_1}\ga_y w_s\nabla\theta_\de\cdot(S_y^{-2}\nabla w+yw_s)\,dy.
\end{equation}
Applying Cauchy--Schwarz in \eqref{eq:cone ball identity} and using
\eqref{eq:cone annular bound} with $h=2\de$, we obtain
\begin{align*}
 \pa_s E_\de[U]+\n{w_s}_{2,B_1}^2
 &\lesssim\int_{1-2\de<\abs y<1-\de}\ga_y
 \big(\abs{S_y^{-1}\nabla w}^2+\ga_y^2 w_s^2\big)\,dy
 +\int_{B_1}(1-\theta_\de)w_s^2\,dy\\
 &\lesssim_\nu\de^{\frac{1}{4}}\mathcal F_\de^{\rm in}[U].\qedhere
\end{align*}
\end{proof}

We recall the local conservation laws for $\Box f=f^5$.
\begin{equation}\label{equ:local conservation laws}
\begin{gathered}
 \mathsf{T}[f]=\nabla f\otimes\nabla f+(f_t^2-e[f])I_3,\qquad
 (E(f),P(f))=\int(e[f],p[f])\,dx,\\
 \pa_t(e[f],p[f])+\operatorname{div}(p[f],\mathsf{T}[f])=0.
\end{gathered}
\end{equation}
We test the conservation laws \eqref{equ:local conservation laws} for $U$
against $\phi(\frac{x}{t})$ and integrate by parts to obtain
\begin{equation}\label{equ:localized conservation}
\begin{gathered}
 \pa_s J_\phi[U](e^s)
 =\int\Big(\lrs{p[U]-\frac{x}{t}e[U]}\cdot\nabla\phi\lrs{\frac{x}{t}},\lrs{\mathsf{T}[U]-p[U]\otimes\frac{x}{t}}\nabla\phi\lrs{\frac{x}{t}}\Big)\,dx,\\
 \abs{\pa_s J_\phi[U](e^s)}\lesssim_\phi A_{\supp\nabla\phi}[U](s)\lesssim_{M,\phi}1.
\end{gathered}
\end{equation}

For $Q\in\Sigma$, we test $\operatorname{div}\mathsf{T}[Q]=0$ against
$x_j\chi(\frac{x}{R})e_i$, where $\chi\in C_c^\wq(\R^3)$ equals one near zero.
The integrability of $\mathsf{T}[Q]$ allows us to let $R\to\wq$ and use the mass identity
\eqref{equ:mass,Q} to obtain
\begin{equation*}
 \int\nabla Q\otimes\nabla Q\,dx=\lrs{\int e[Q]\,dx}I_3=\m(Q)I_3.
\end{equation*}
For the traveling wave data $(f,g)=\T_{\la,a,\be}Q$ in \eqref{equ:traveling wave,initial data},
we change variables by $x\mapsto\frac{S_\be(x-a)}{\la}$, whose Jacobian is $\frac{\ga_\be}{\la^3}$, to obtain
\begin{equation*}
 \int\nabla f\otimes\nabla f\,dx=\ga_\be^{-1}\m(Q)S_\be^2,\qquad
 g=-\be\cdot\nabla f,\qquad \n f_6^6=\ga_\be^{-1}\n Q_6^6.
\end{equation*}
Using $S_\be\be=\ga_\be\be$ and $\operatorname{tr}S_\be^2=2+\ga_\be^2$, we have
\begin{equation}\label{equ:traveling wave,energy and momentum}
\begin{aligned}
 (E,P)(f,g)&=\ga_\be\m(Q)(1,\be),\\
 (\n{\nabla f}_2^2,\n g_2^2,\n f_6^6)
 &=\m(Q)(\ga_\be+2\ga_\be^{-1},\ga_\be-\ga_\be^{-1},3\ga_\be^{-1}).
\end{aligned}
\end{equation}

We now use the dissipation estimate in Lemma~\ref{lem:four self similar} to identify
the weak profiles and derive the limits of the localized energy and momentum.

\begin{lemma}[Profiles at a time of small dissipation]\label{lem:cone profiles}
Let $I_n$ be closed intervals of fixed positive length, and let $w_n$
correspond to $U_n$. Suppose that $U_n$ satisfies the hypotheses of
Lemma~\ref{lem:four self similar} on $I_n$ with
\begin{equation*}
 \de_n\to0,\qquad \int_{I_n}\n{\pa_s w_n(s)}_{2,B_1}^2\,ds\longrightarrow0.
\end{equation*}
Given $s_n\in I_n$, we may pass to a subsequence and choose
$s_{*,n}\in I_n$, $N\geq0$ and $Q_1,\ldots,Q_N\in\Sigma$ such that,
for every $0<a<1$,
\begin{equation}\label{eq:41slice}
\begin{gathered}
 \abs{s_{*,n}-s_n}+\n{\pa_s w_n(s_{*,n})}_{2,B_a}\longrightarrow0,\\
 \left\V w_n(s_{*,n})-\sum_{i=1}^N\la_{i,n}^{-\frac{1}{2}}
 Q_i\lrs{\frac{S_{b_i}(\cdot-c_{i,n})}{\la_{i,n}}}\right\V_{H^1(B_a)}
 \longrightarrow0,\\
 \la_{i,n}\to0,\qquad c_{i,n}\to b_i,\qquad \abs{b_i}<1-2h_0\quad(1\leq i\leq N),
\end{gathered}
\end{equation}
where $(\la_{i,n},c_{i,n})$ satisfy the orthogonality condition
\eqref{equ:orthogonality of the parameters}.
Moreover, for every $\phi\in C_c^\wq(B_1)$, we have
\begin{equation}\label{eq:conditional moments}
 J_\phi[U_n](e^{s_n})\longrightarrow\sum_i\phi(b_i)\ga_{b_i}\m(Q_i)(1,b_i),
 \qquad\sum_i\ga_{b_i}\m(Q_i)\leq M^2.
\end{equation}
\end{lemma}
\begin{proof}
\proofstep{Step 1. Choice of $s_{*,n}$}
With $\abs{I_n}$ fixed, we choose $r_n\downarrow0$ and $\xi_n$ such that
\begin{gather*}
 2\de_n<r_n\leq\frac{h_0}{2},\qquad \n{\pa_s w_n}_{L^2(I_n\times B_1)}=o(r_n^2),\\
 0\leq\xi_n\in C_c^\wq(I_n^\circ\cap(s_n-r_n,s_n+r_n)),\qquad
 \int_{I_n}\xi_n\,ds=1,\qquad
 \n{\xi_n}_2+r_n\n{\xi_n'}_2\lesssim r_n^{-\frac{1}{2}}.
\end{gather*}
We test the self-similar equation \eqref{eq:cone ball equation} against
$\xi_n\theta_{r_n}\ga_y w_n$. Integrating by parts in $s$ and $y$, we derive
\begin{align*}
 &\iint\xi_n\theta_{r_n}\ga_y
 \lrs{\abs{S_y^{-1}\nabla w_n}^2+\frac{3}{4}w_n^2-w_n^6}\,dy\,ds\\
 &\quad=\iint\pa_s w_n(\pa_s-2y\cdot\nabla-4)
 (\xi_n\theta_{r_n}\ga_y w_n)\,dy\,ds\\
 &\qquad-\iint\xi_n\ga_y w_n S_y^{-2}\nabla w_n\cdot\nabla\theta_{r_n}\,dy\,ds.
\end{align*}
By the cutoff bounds and the radiality of $\theta_{r_n}$, we have
\begin{equation*}
 \n{\theta_{r_n}\ga_y}_\wq+r_n\n{\nabla(\theta_{r_n}\ga_y)}_\wq
 \lesssim r_n^{-\frac{1}{2}},\qquad
 \abs{S_y^{-1}\nabla\theta_{r_n}}\lesssim\ga_y\mathbf1_{\{1-2r_n<\abs y<1-r_n\}}.
\end{equation*}
For the first integral, we use Cauchy--Schwarz and the energy bound
\eqref{eq:local flux hypotheses} in the variables \eqref{equ:ball change of variables}.
For the second, we use \eqref{eq:cone annular bound} with $h=2r_n$.
By the $L^2$ boundedness of the Hardy--Littlewood maximal operator $\mathcal M$ in $s$,
we obtain
\begin{align*}
 &\int_{I_n}\xi_n\Bigg[\int\theta_{r_n}\ga_y
 \lrs{\abs{S_y^{-1}\nabla w_n}^2+\frac{3}{4}w_n^2-w_n^6}\,dy
 +\frac{\mathcal M(\mathbf1_{I_n}\n{\pa_s w_n}_{2,B_1})}{r_n}\Bigg]ds\\
 &\quad\lesssim_{M,\nu}\lrs{r_n^{-\frac{3}{2}}\n{\xi_n}_2+r_n^{-\frac{1}{2}}\n{\xi_n'}_2}
 \n{\pa_s w_n}_{L^2(I_n\times B_1)}
 +r_n^{\frac{1}{4}}\sup_{I_n}\mathcal F_{\de_n}^{\rm in}[U_n]=o(1).
\end{align*}
We choose a Lebesgue point $s_{*,n}\in\supp\xi_n$ of $\n{\pa_s w_n}_{2,B_1}$
where the bracket does not exceed its $\xi_n$-average.
By the bound for the sextic term in \eqref{eq:uniform cutoff energy}, we obtain
\begin{equation}\label{eq:small slice}
\begin{gathered}
 \abs{s_{*,n}-s_n}\leq r_n,\qquad
 \n{\pa_s w_n(s_{*,n})}_{2,B_1}
 \leq\mathcal M(\mathbf1_{I_n}\n{\pa_s w_n}_{2,B_1})(s_{*,n})\lesssim r_n,\\
 \int\theta_{r_n}\ga_y
 \lrs{\abs{S_y^{-1}\nabla w_n}^2+\frac{3}{4}w_n^2-w_n^6}(s_{*,n})\,dy\leq o(1).
\end{gathered}
\end{equation}

\proofstep{Step 2. Stationarity of the weak profiles}
By G\'erard's profile decomposition \cite[Theorem~1.1]{Gerard}, for $f_n=w_n(s_{*,n})$,
up to a subsequence, we have
\begin{equation}\label{eq:four Gerard profile decomposition}
\begin{gathered}
 f_n=\sum_{i=1}^j F_{i,n}+r_n^j,\qquad
 F_{i,n}(y)=\la_{i,n}^{-\frac{1}{2}}F_i\lrs{\frac{y-c_{i,n}}{\la_{i,n}}},\\
 \n{\nabla f_n}_2^2=\sum_{i=1}^j\n{\nabla F_i}_2^2+\n{\nabla r_n^j}_2^2+o_n(1),
 \qquad\lim_{j\to\wq}\limsup_{n\to\wq}\n{r_n^j}_6=0,
\end{gathered}
\end{equation}
where the parameters satisfy \eqref{equ:orthogonality of the parameters}.
We consider
\begin{equation*}
 \sqrt{\la_n}\,f_n(c_n+\la_n\,\cdot)\rightharpoonup F
 \quad\text{in }\dot H^1,\qquad
 \begin{cases}
 \la_n\to0,\quad c_n\to b\in B_1,\\
 \text{or}\quad(\la_n,c_n)=(1,0).
 \end{cases}
\end{equation*}
Up to a subsequence, we choose
\begin{equation*}
 J\in\lr{\lbrack 0,\frac{|I_n|}{2}\rbrack,\lbrack-\frac{|I_n|}{2},0\rbrack},
 \qquad s_{*,n}+\la_nJ\subset I_n.
\end{equation*}
For $\tau\in J$, we set
\begin{equation*}
 y=c_n+\la_n z,\qquad W_n(\tau,z)=\sqrt{\la_n}\,w_n(s_{*,n}+\la_n\tau,y).
\end{equation*}
For each compact set $K$ with $c_n+\la_n K\subset B_1$ for large $n$,
we obtain from the maximal function bound \eqref{eq:small slice}
\begin{equation}\label{eq:averaged profile test}
\begin{aligned}
 \sup_{\tau\in J}\n{W_n(\tau)-W_n(0)}_{2,K}
 &\leq\int_J\n{\pa_\tau W_n(\tau)}_{2,K}\,d\tau\\
 &\leq\frac{1}{\la_n}\int_{s_{*,n}+\la_n J}\n{\pa_s w_n(s)}_{2,B_1}\,ds
 \lesssim r_n.
\end{aligned}
\end{equation}
By Rellich compactness at $\tau=0$, the oscillation bound \eqref{eq:averaged profile test}
and interpolation with the uniform $L^6$ bound, we have
\begin{equation*}
 \sup_{\tau\in J}\n{W_n(\tau)^5-F^5}_{1,K}
 \lesssim_M\sup_{\tau\in J}\n{W_n(\tau)-F}_{3,K}
 \lesssim_M\big(\n{W_n(0)-F}_{2,K}+r_n\big)^{\frac{1}{2}}=o(1).
\end{equation*}
In the variables $(\tau,z)$, we rewrite \eqref{eq:cone ball equation} as
\begin{equation}\label{eq:local rescaled}
 \pa_\tau^2W_n-\ga_y^{-1}\operatorname{div}_z(\ga_y S_y^{-2}\nabla_zW_n)
 +\frac{3}{4}\la_n^2 W_n
 =2(y\cdot\nabla_z+\la_n)\pa_\tau W_n+W_n^5.
\end{equation}
The local $L^2$ convergence $W_n\to F(z)$ implies $\pa_\tau W_n\to0$ in distributions.
Passing to the limit in \eqref{eq:local rescaled}, we obtain
\begin{equation*}
 \begin{cases}
 -\operatorname{div}(S_b^{-2}\nabla F)=F^5\quad\text{in }\R^3,
 &\la_n\to0,\quad c_n\to b\in B_1,\\[3pt]
 -\ga_y^{-1}\operatorname{div}(\ga_y S_y^{-2}\nabla F)+\frac{3}{4}F=F^5\quad\text{in }B_1,
 &(\la_n,c_n)=(1,0).
 \end{cases}
\end{equation*}
In the first case, by the Lorentz map \eqref{equ:Lorentz map}, we have
\begin{align*}
 -\Delta(F\circ S_b^{-1})
 &=-\operatorname{div}(S_b^{-2}\nabla F)\circ S_b^{-1}\\
 &=(F\circ S_b^{-1})^5.
\end{align*}
In the second case, by weak lower semicontinuity on $B_a$ and
\eqref{eq:uniform cutoff energy}, we let $a\uparrow1$ to obtain
\begin{equation*}
 F\in H^1(B_1),\qquad
 \int_{B_1}\ga_y\lrs{\abs{S_y^{-1}\nabla F}^2+\ga_y^2F^2+\abs F^6}\,dy<\wq.
\end{equation*}
The integrability of $\ga_y^3F^2$ on $B_1$ and the $L^2(S^2)$ convergence of $F(r\,\cdot)$
to the trace imply $F|_{\pa B_1}=0$. By Hardy's inequality,
\begin{equation*}
 F\in H_0^1(B_1),\qquad
 \int_{B_1}\frac{F^2}{(1-\abs y^2)^2}\,dy\lesssim\n{\nabla F}_{2,B_1}^2.
\end{equation*}
Thus, by Kenig and Merle
\cite[\href{https://arxiv.org/pdf/math/0610801\#page=55}{Proposition~6.12}]{KenigMerle}
and Rellich compactness, we obtain
\begin{equation*}
 F=0\quad\text{in }B_1,\qquad \n{f_n}_{2,B_1}=o(1).
\end{equation*}

\proofstep{Step 3. Profile decomposition and localized energy limits}
For each nonzero profile concentrating at $b_i\in B_1$ in \eqref{eq:four Gerard profile decomposition}, we write
\begin{equation*}
 F_i=Q_i\circ S_{b_i},\qquad Q_i\in\Sigma.
\end{equation*}
By the ground-state bound \eqref{equ:ground state mass bound}, the traveling wave
identities \eqref{equ:traveling wave,energy and momentum} and the gradient orthogonality \eqref{eq:four Gerard profile decomposition}, we have
\begin{equation*}
 N\m(W)\leq\sum_i\ga_{b_i}\m(Q_i)\leq\sum_i\n{\nabla F_i}_2^2
 \leq\limsup_n\n{\nabla f_n}_2^2\leq M^2.
\end{equation*}
Thus there are finitely many profiles. For $h_0$ sufficiently small, we have
\begin{equation*}
 \ga_{b_i}\m(W)\leq M^2<\frac{\m(W)}{\sqrt{1-(1-2h_0)^2}}
 \quad\Longrightarrow\quad\abs{b_i}<1-2h_0.
\end{equation*}
We fix $0<a<1$. For each remaining profile $G$ other than the weak limit,
orthogonality \eqref{equ:orthogonality of the parameters} to $(1,0)$ and the choice of the $F_i$ imply
\begin{equation*}
 \la_n\to\wq\quad\text{or}\quad\frac{\dist(c_n,B_a)}{\la_n}\to\wq,
 \qquad\text{hence}\qquad
 \int_{\frac{B_a-c_n}{\la_n}}\abs{G(z)}^6\,dz\to0.
\end{equation*}
In view of the vanishing weak limit in $B_1$, we obtain from the remainder estimate
\eqref{eq:four Gerard profile decomposition}
\begin{equation*}
 \left\V f_n-\sum_i F_{i,n}\right\V_{6,B_a}=o(1).
\end{equation*}
We take $0<h<h_0$. By parameter orthogonality \eqref{equ:orthogonality of the parameters}
on $B_{1-h}$ and the annular bound \eqref{eq:cone annular bound} outside $B_{1-h}$, we have
\begin{equation*}
 \limsup_n\lrv{\int\theta_{r_n}\ga_y\abs{f_n}^6\,dy-\sum_i\ga_{b_i}\n{F_i}_6^6}
 \lesssim h^{\frac{1}{4}}.
\end{equation*}
We let $h\downarrow0$ and use \eqref{equ:Lorentz map} and \eqref{equ:mass,Q} to obtain
\begin{equation*}
 \lim_n\int\theta_{r_n}\ga_y\abs{f_n}^6\,dy
 =\sum_i\n{Q_i}_6^6=\sum_i\n{\nabla Q_i}_2^2
 =\sum_i\ga_{b_i}\n{S_{b_i}^{-1}\nabla F_i}_2^2.
\end{equation*}
For $1-h_0<a<1$, we expand the square. By weak convergence at each profile scale
and parameter orthogonality \eqref{equ:orthogonality of the parameters}, we obtain
\begin{align*}
 &\int_{B_a}\ga_y\left|S_y^{-1}\nabla\left(f_n-\sum_i F_{i,n}\right)\right|^2dy\\
 &\quad=\int_{B_a}\ga_y\abs{S_y^{-1}\nabla f_n}^2\,dy
 -\sum_i\ga_{b_i}\n{S_{b_i}^{-1}\nabla F_i}_2^2+o(1)\\
 &\quad\leq\int\theta_{r_n}\ga_y
 \lrs{\abs{S_y^{-1}\nabla f_n}^2-\abs{f_n}^6}\,dy+o(1)\leq o(1),
\end{align*}
where we used $\theta_{r_n}=1$ on $B_a$ for large $n$ and \eqref{eq:small slice}.
Combining the bound $\ga_y S_y^{-2}\gtrsim_a I$ on $B_a$ with the local $L^6$ convergence
and the time derivative bound \eqref{eq:small slice}, we obtain the profile decomposition \eqref{eq:41slice}.

At $t=e^{s_{*,n}}$, by \eqref{equ:ball change of variables}, \eqref{eq:small slice}
and $\n{f_n}_{2,B_1}=o(1)$, we have
\begin{equation*}
 t^{\frac{3}{2}}(\pa_t U_n,\nabla_x U_n)(t,ty)
 =(-y\cdot\nabla f_n,\nabla f_n)+o_{L^2(B_1)}(1).
\end{equation*}
For $\phi\in C_c^\wq(B_1)$, we combine the decomposition \eqref{eq:41slice},
the parameter orthogonality \eqref{equ:orthogonality of the parameters} and
the traveling wave identities \eqref{equ:traveling wave,energy and momentum}.
Using the concentration of the profiles at their respective points $b_i$ in \eqref{eq:41slice}, we obtain
\begin{equation*}
 J_\phi[U_n](e^{s_{*,n}})=\sum_i\phi(b_i)\ga_{b_i}\m(Q_i)(1,b_i)+o(1).
\end{equation*}
Integrating the derivative bound \eqref{equ:localized conservation} and using \eqref{eq:41slice}, we get
\begin{equation*}
 \abs{J_\phi[U_n](e^{s_{*,n}})-J_\phi[U_n](e^{s_n})}
 \lesssim_{M,\phi}\abs{s_{*,n}-s_n}=o(1),
\end{equation*}
which proves the limit in \eqref{eq:conditional moments}.
\end{proof}

We use the following Liouville-type lemma in the proof of Lemma~\ref{lem:time averaged energy}.

\begin{lemma}[Harmonic functions with isolated singularities]\label{lem:isolated harmonic singularities}
Let $p_1,\ldots,p_N$ be distinct points in $\R^3$ and $m_1,\ldots,m_N$ positive integers.
Suppose that
\begin{equation}\label{eq:four harmonic hypotheses}
 \Delta V=0\quad\text{in }\R^3\setminus\{p_j\}_{j=1}^N,\qquad
 \abs{V(y)}\lesssim\dist(y,\{p_j\})^{-\frac{1}{2}}\prod_{j=1}^N\abs{y-p_j}^{-m_j}.
\end{equation}
Then $V\equiv0$.
\end{lemma}
\begin{proof}
Suppose $p_i$ is a nonremovable singularity. By the spherical harmonic expansion
and the growth bound \eqref{eq:four harmonic hypotheses}, we have
\begin{equation*}
 V(p_i+r\om)=r^{-k-1}Y_k(\om)+O(r^{-k}),\qquad
 0\ne Y_k,\quad \deg Y_k=k<m_i.
\end{equation*}
For $z\in\mathbb C$, we set
\begin{gather*}
 \zeta(z)=(1-z^2,\mathrm i(1+z^2),2z),\qquad
 P_z(y)=(\zeta(z)\cdot(y-p_i))^k\prod_{j\ne i}(\zeta(z)\cdot(y-p_j))^{m_j}.
\end{gather*}
Since $\zeta(z)\cdot\zeta(z)=0$ and $k<m_i$, we have
\begin{equation*}
 \Delta P_z=0,\qquad \deg P_z\leq\sum_j m_j-1,\qquad
 P_z(y)=O_z(\abs{y-p_j}^{m_j})\quad(y\to p_j,\ j\ne i).
\end{equation*}
We apply Green's identity on $B_R$ with the balls $\overline{B(p_j,r)}$ removed.
By the growth bound \eqref{eq:four harmonic hypotheses} and the interior gradient estimate, we obtain
\begin{equation*}
 \lrv{\int_{\pa B(p_i,r)}(V\pa_\nu P_z-P_z\pa_\nu V)\,dS}
 \lesssim_z R^{-\frac{1}{2}}+r^{\frac{1}{2}}.
\end{equation*}
Letting $R\to\wq$ and $r\downarrow0$, we obtain from the term at $p_i$
\begin{equation*}
 (2k+1)\prod_{j\ne i}(\zeta(z)\cdot(p_i-p_j))^{m_j}
 \int_{S^2}Y_k(\om)(\zeta(z)\cdot\om)^k\,d\om=0.
\end{equation*}
The prefactor is a nonzero polynomial, so the integral vanishes for all $z$.
We evaluate the homogeneous polynomials $(\zeta(z)\cdot y)^k$ at $y=\zeta(\tau)$.
By the Vandermonde determinant, any $2k+1$ distinct values of $z$ give linearly
independent polynomials, since
\begin{equation*}
 (\zeta(z)\cdot\zeta(\tau))^k=(-2)^k(z-\tau)^{2k}.
\end{equation*}
Their restrictions form a basis of the degree-$k$ spherical harmonics, contradicting $Y_k\ne0$.
Thus all singularities are removable and $V=0$ by Liouville's theorem and \eqref{eq:four harmonic hypotheses}.
\end{proof}

We now turn to the local energy estimate on intervals of fixed length.

We fix $K\Subset B_1$ and an interval $J$ on which
the hypotheses of Lemma~\ref{lem:four self similar} hold.
We choose $0\leq\psi\leq1$ in $C_c^\wq(B_1)$ with $\psi=1$ near $\overline K$,
allowing $K=\varnothing$ and $\psi=0$.
We set
\begin{equation}\label{eq:cone A}
 A[U](s)=A_{K_0}[U](s)+\mathbf1_{\{\int\psi\lrs{\frac{x}{e^s}}e[U](e^s,x)\,dx<\frac{\m(W)}{2}\}}A_K[U](s).
\end{equation}
We fix $0<R_0\leq1$. The constants in Lemma~\ref{lem:time averaged energy}
and Proposition~\ref{lem:integrated cone estimate} may depend on $R_0$ but are independent of $J$.

\begin{lemma}[Local energy on a fixed interval]\label{lem:time averaged energy}
For every $\ep>0$, there exist $C_\ep,\de_\ep>0$ such that, for $0<\de<\de_\ep$
and every closed interval $I\subset J$ of length $R_0$,
\begin{equation}\label{eq:41obs}
 \int_I A[U](s)\,ds\leq
 \ep\int_I\big(\mathcal B_\de[U]+\mathcal F_\de^{\rm in}[U]\big)\,ds
 +C_\ep\int_I\n{\pa_s w(s)}_{2,B_1}^2\,ds.
\end{equation}
\end{lemma}
\begin{proof}
If \eqref{eq:41obs} fails for some $\ep>0$, we choose $\de_n\downarrow0$, solutions $U_n$
and intervals $I_n\subset J_n$ of length $R_0$ for which \eqref{eq:41obs} fails with $C_\ep=n$.
We denote the corresponding self-similar function by $w_n$.
Averaging over $I_n$, we choose $s_n\in I_n$ such that
\begin{equation}\label{eq:failed local bound}
\begin{gathered}
 D_n^2:=\int_{I_n}\n{\pa_s w_n(s)}_{2,B_1}^2\,ds,\\
 \ep\big(\mathcal B_{\de_n}[U_n]+\mathcal F_{\de_n}^{\rm in}[U_n]\big)(s_n)
 +\frac{n}{R_0}D_n^2<A[U_n](s_n)\lesssim_M1.
\end{gathered}
\end{equation}
Since $D_n=o(1)$, we apply Lemma~\ref{lem:cone profiles} at $s_n$
and write $f_n=w_n(s_{*,n})$.
By \eqref{eq:41slice}--\eqref{eq:conditional moments}, $\psi=1$ on $\overline K$
and $\m(Q_i)\geq\m(W)$, we have
\begin{equation*}
 K_0\cap\{b_i\}_i=\varnothing,\qquad
 \int\psi\lrs{\frac{x}{e^{s_n}}}e[U_n](e^{s_n},x)\,dx<\frac{\m(W)}{2}
 \ \Longrightarrow\ \overline K\cap\{b_i\}_i=\varnothing\quad(n\gg1).
\end{equation*}

\proofstep{Step 1. A local estimate at the profile time}
For $x_n\in\R^3$ and $0<\rho_n\leq1$, we set
\begin{gather*}
 y=x_n+\rho_n z,\qquad t=e^{s_{*,n}+\rho_n\tau},\qquad s_{*,n}+\rho_n\tau\in I_n,\\
 v_n(\tau,z)=\sqrt{\rho_n}\,w_n(\log t,y),\qquad \vec v_n=(v_n,\pa_\tau v_n).
\end{gather*}
For fixed balls $B\Subset B'$ with $x_n+\rho_n B'\subset B_a$, $a<1$, we claim that
for some $c>0$,
\begin{equation}\label{eq:41local}
\begin{gathered}
 \n{\vec v_n(0)}_{(H^1\times L^2)(B')}=o(1)\\
 \Longrightarrow\quad
 \sup_{\abs\tau<c}\n{\vec v_n(\tau)}_{(H^1\times L^2)(B)}
 \lesssim_{B,B',a,R_0}\n{v_n(0)}_{2,B'}+\frac{D_n}{\sqrt{\rho_n}}.
\end{gathered}
\end{equation}
By the change of variables \eqref{equ:ball change of variables}, we have
\begin{equation*}
 (\rho_n t)^{\frac{3}{2}}(\pa_t U_n,\nabla_xU_n)(t,ty)
 =\lrs{\pa_\tau v_n-y\cdot\nabla_zv_n-\frac{\rho_n}{2}v_n,\nabla_z v_n}.
\end{equation*}
For $\abs{\tau-\tau'}\leq2c$ and $c$ small, we have
\begin{equation*}
 \abs{ty-t'y'}\leq\abs{t-t'}
 \quad\Longrightarrow\quad
 \abs{z-z'}\leq\frac{(1+\abs y)\abs{t-t'}}{\rho_n t'}\leq4\abs{\tau-\tau'}.
\end{equation*}
We choose $B_0,B''$ and $c>0$ such that
\begin{equation*}
 B\Subset B_0\Subset B''\Subset B',\qquad
 8c<\min\{2R_0,\dist(B,\pa B_0),\dist(B'',\pa B')\}.
\end{equation*}
We cut off the data at $\tau=0$ in $B'$.
By finite propagation, the small data estimate \cite[Theorem~3~(a)]{DKMscattering}
and Sobolev's inequality, we get
\begin{equation*}
 \sup_{\abs\tau<c}\n{\vec v_n(\tau)}_{(H^1\times L^2)(B'')}
 \lesssim\n{\vec v_n(0)}_{(H^1\times L^2)(B')}=o(1).
\end{equation*}

Passing to a subsequence, we take $I=[0,c]$ or $[-c,0]$ with $s_{*,n}+\rho_n I\subset I_n$.
By Cauchy--Schwarz and \eqref{eq:failed local bound}, we obtain
\begin{equation*}
 \sup_{\tau\in I}\n{v_n(\tau)-v_n(0)}_{2,B'}
 \leq\sqrt c\,\n{\pa_\tau v_n}_{L^2(I\times B')}
 \leq\sqrt{\frac{c}{\rho_n}}D_n.
\end{equation*}
We take $(c_n,\la_n,W_n)=(x_n,\rho_n,v_n)$ in the rescaled equation
\eqref{eq:local rescaled} and test it against $\ga_y\chi^2v_n$, where
\begin{equation*}
 \chi\in C_c^\wq(I^\circ\times B''),\qquad
 \chi=1\quad\text{on }I'\times B_0,\qquad I'\Subset I^\circ,\quad \abs{I'}>0.
\end{equation*}
Since $\abs y\leq a$, we have
\begin{equation*}
 S_y^{-2}\geq(1-a^2)I_3,\qquad
 \abs{\operatorname{div}_z(\ga_y y\chi^2v_n)}\lesssim_{a,\chi}
 \abs{\nabla_z(\chi v_n)}+\abs{v_n}.
\end{equation*}
We integrate by parts and apply Cauchy--Schwarz to derive
\begin{align*}
 \iint\abs{\nabla_z(\chi v_n)}^2
 &\lesssim\n{v_n(0)}_{2,B'}^2+\frac{D_n^2}{\rho_n}+\iint\chi^2 v_n^6,\\
 \iint\chi^2v_n^6&\lesssim\sup_{\tau\in I}\n{v_n(\tau)}_{6,B''}^4
 \iint\abs{\nabla_z(\chi v_n)}^2.
\end{align*}
Here we used H\"older's and Sobolev's inequalities in the second line.
We absorb the last term and choose $\tau_n\in I'$ by averaging so that
\begin{equation*}
 \n{\vec v_n(\tau_n)}_{(H^1\times L^2)(B_0)}
 \lesssim \n{v_n(0)}_{2,B'}+\frac{D_n}{\sqrt{\rho_n}}.
\end{equation*}
By the smallness on $B''$, we can cut off the data in $B_0$ at $\tau_n$ and
apply the small data estimate in both time directions to obtain \eqref{eq:41local}.

Suppose that for some $a_n>0$,
\begin{equation*}
 \n{v_n(0)}_{2,B'}=O(a_n),\qquad D_n=o(a_n\sqrt{\rho_n}),\qquad (x_n,\rho_n)\to(x,\rho).
\end{equation*}
By \eqref{eq:41local} and Rellich compactness at $\tau=0$, we obtain along a subsequence
\begin{align*}
 \sup_{\tau\in I}\left\V\frac{v_n(\tau)}{a_n}-V\right\V_{2,B}
 &\leq\left\V\frac{v_n(0)}{a_n}-V\right\V_{2,B}+\frac{\sqrt c D_n}{a_n\sqrt{\rho_n}}=o(1),\\
 \sup_{\tau\in I}\frac{\n{v_n(\tau)^5}_{\frac{6}{5},B}}{a_n}
 &\lesssim\sup_{\tau\in I}\n{v_n(\tau)}_{6,B}^4=o(1).
\end{align*}
We divide \eqref{eq:local rescaled} by $a_n$ and pass to the limit in distributions.
The independence of $V$ from $\tau$ reduces the limiting equation to
\begin{equation*}
 -\ga_y^{-1}\operatorname{div}_z(\ga_y S_y^{-2}\nabla_z V)
 +\frac{3}{4}\rho^2V=0\quad\text{in }B,\qquad y=x+\rho z.
\end{equation*}

\proofstep{Step 2. Normalization}
We choose $1-h_0<b<1$ with $\overline K\subset B_b$.
By conformal invariance and analytic elliptic regularity \cite{Morrey}, the Kelvin transform
of each $Q_i\ne0$ has finite vanishing order at zero. We choose a positive integer $m$ such that
\begin{equation*}
 k_i:=\operatorname{ord}_0\lrs{\frac{1}{\abs x}Q_i\lrs{\frac{x}{\abs x^2}}}<m
 \qquad(1\leq i\leq N).
\end{equation*}
We set
\begin{equation}\label{eq:local weights}
\begin{gathered}
 \ell_n(x)=\min\big(\{1-b\}\cup\{\abs{x-c_{i,n}}\}_i\big),\qquad
 \varpi_n(x)=\prod_i\abs{x-c_{i,n}}^m,\\
 \alpha_n=\sup_{\substack{x\in B_b\\\ell_n(x)>0}}
 \frac{\varpi_n(x)}{\ell_n(x)}\n{f_n}_{2,B(x,\frac{\ell_n(x)}{4})}.
\end{gathered}
\end{equation}
For $G\Subset B_b\setminus\{b_i\}_i$, both weights are bounded below on $\overline G$.
By a finite covering in \eqref{eq:local weights} and the decomposition \eqref{eq:41slice}, we have
\begin{equation*}
 \n{f_n}_{2,G}\lesssim_G\alpha_n,\qquad
 \n{f_n}_{H^1(G)}+\n{\pa_sw_n(s_{*,n})}_{2,G}=o(1).
\end{equation*}
Since $s_n-s_{*,n}=o(1)$, we apply \eqref{eq:41local} at scale one on a finite covering of $K_0$.
When $\int\psi\lrs{\frac{x}{e^{s_n}}}e[U_n](e^{s_n},x)\,dx<\frac{\m(W)}{2}$, the energy limit \eqref{eq:conditional moments}
allows us to cover $\overline K$ in the same way. By \eqref{equ:ball change of variables},
Sobolev's inequality and \eqref{eq:failed local bound}, we obtain
\begin{equation*}
 A[U_n](s_n)\lesssim\alpha_n^2+D_n^2\leq\alpha_n^2+\frac{R_0}{n}A[U_n](s_n).
\end{equation*}
We absorb the last term to get
\begin{equation}\label{eq:local normalization}
\begin{gathered}
 A[U_n](s_n)\lesssim\alpha_n^2,\qquad D_n=o(\alpha_n),\qquad \big(\mathcal B_{\de_n}[U_n]+\mathcal F_{\de_n}^{\rm in}[U_n]\big)(s_n)
 \lesssim_\ep\alpha_n^2.
\end{gathered}
\end{equation}

By \eqref{eq:local weights} and H\"older's inequality, we choose $x_n\in B_b$ such that
\begin{gather*}
 \ell_n^*=\ell_n(x_n)>0,\qquad a_n=\frac{\alpha_n}{\varpi_n(x_n)},\\
 0<\frac{a_n}{2}\leq\frac{1}{\ell_n^*}\n{f_n}_{2,B(x_n,\frac{\ell_n^*}{4})}
 \lesssim\n{f_n}_6\lesssim1,\qquad \varpi_n(x_n)\lesssim_b\ell_n^*.
\end{gather*}
We claim that
\begin{equation*}
 \la_{i,n}=o(\abs{x_n-c_{i,n}})\qquad(1\leq i\leq N).
\end{equation*}
Otherwise, along a subsequence we have, for some $i$,
\begin{equation*}
 \abs{x_n-c_{i,n}}\lesssim\la_{i,n},\qquad
 \lim_n\frac{c_{j,n}-c_{i,n}}{\la_{i,n}}\in\R^3\cup\{\wq\}\quad(1\leq j\leq N).
\end{equation*}
We fix $r\gg1$ larger than twice the norm of each finite limit. For all large $n$,
\begin{gather*}
 y_n:=c_{i,n}+\la_{i,n}re_1,\qquad
 \frac{r\la_{i,n}}{2}\leq\ell_n(y_n)\leq r\la_{i,n},\\
 \frac{\abs{y_n-c_{j,n}}}{\abs{x_n-c_{j,n}}}
 \gtrsim\begin{cases}r,&j=i,\\1,&j\ne i\end{cases}
 \qquad\Longrightarrow\qquad\varpi_n(y_n)\gtrsim r^m\varpi_n(x_n).
\end{gather*}
Using weak convergence at scale $\la_{i,n}$ and \eqref{eq:local weights} at $y_n$, we obtain
\begin{align*}
 \n{Q_i(S_{b_i}\cdot)}_{2,B(re_1,\frac{r}{8})}
 &\leq\liminf_n\frac{\n{f_n}_{2,B(y_n,\frac{r\la_{i,n}}{8})}}{\la_{i,n}} \leq\liminf_n\frac{r\alpha_n}{\varpi_n(y_n)}\lesssim r^{1-m}.
\end{align*}
On the other hand, the first nonzero Taylor term of the Kelvin transform gives
\begin{equation*}
 \n{Q_i(S_{b_i}\cdot)}_{2,B(re_1,\frac{r}{8})}
 =r^{\frac{3}{2}}\n{Q_i(rS_{b_i}\cdot)}_{2,B(e_1,\frac{1}{8})}
 \asymp_i r^{\frac{1}{2}-k_i}.
\end{equation*}
As $m\geq k_i+1$, we arrive at a contradiction by letting $r\to\wq$.

\proofstep{Step 3. The limiting equations}
Suppose first that $\ell_n^*\to0$. We pass to a subsequence such that $x_n\to b_i$
for some $i$ and
\begin{equation*}
 \lim_n\frac{c_{k,n}-x_n}{\ell_n^*}\in\R^3\cup\{\wq\}\qquad(1\leq k\leq N).
\end{equation*}
Denoting the distinct finite limits by $p_j$, we set
\begin{equation*}
 m_j=m\,\#\lr{k:\frac{c_{k,n}-x_n}{\ell_n^*}\to p_j},\qquad d(z)=\dist(z,\{p_j\}).
\end{equation*}
Locally uniformly away from the $p_j$, we have
\begin{equation*}
 \frac{\ell_n(x_n+\ell_n^* z)}{\ell_n^*}\to d(z),\qquad
 \frac{\varpi_n(x_n+\ell_n^* z)}{\varpi_n(x_n)}\to
 \prod_j\lrs{\frac{\abs{z-p_j}}{\abs{p_j}}}^{m_j}.
\end{equation*}
We take $\rho_n=\ell_n^*$ in Step~1. For $G\Subset\R^3\setminus\{p_j\}$, the separation
in Step~2 and the decomposition \eqref{eq:41slice} imply
\begin{gather*}
 \inf_{z\in G}\frac{\abs{x_n+\ell_n^* z-c_{k,n}}}{\la_{k,n}}
 \gtrsim_G\frac{\abs{x_n-c_{k,n}}}{\la_{k,n}}\to\wq\quad\text{for every }k,\\
 \n{\nabla_zv_n(0)}_{2,G}+\n{\pa_\tau v_n(0)}_{2,G}+\n{v_n(0)}_{6,G}=o(1).
\end{gather*}
For fixed $z\notin\{p_j\}$, by \eqref{eq:local weights} at $x_n+\ell_n^* z$, we have
\begin{equation*}
 \frac{\n{v_n(0)}_{2,B(z,\frac{d(z)}{8})}}{a_n}
 \leq\frac{\ell_n(x_n+\ell_n^* z)\varpi_n(x_n)}{\ell_n^*\varpi_n(x_n+\ell_n^* z)}
 \longrightarrow d(z)\prod_j\lrs{\frac{\abs{p_j}}{\abs{z-p_j}}}^{m_j}.
\end{equation*}
By \eqref{eq:local normalization} and the bound for $\varpi_n(x_n)$ in Step~2,
\begin{equation*}
 \frac{D_n}{a_n\sqrt{\ell_n^*}}=\frac{\varpi_n(x_n)}{\sqrt{\ell_n^*}}\frac{D_n}{\alpha_n}
 \lesssim_b\sqrt{\ell_n^*}\,\frac{D_n}{\alpha_n}=o(1).
\end{equation*}
We apply Step~1 on these balls and pass to a diagonal subsequence to obtain
\begin{gather*}
 \frac{v_n(0)}{a_n}\to V\quad\text{in }L^2_{\rm loc}(\R^3\setminus\{p_j\}),\\
 \n V_{2,B_{\frac{1}{4}}}\geq\frac{1}{2},\qquad
 \operatorname{div}(S_{b_i}^{-2}\nabla V)=0.
\end{gather*}
Here we used the choice of $x_n$ and $\min_j\abs{p_j}=1$.
By the interior elliptic estimate, we obtain
\begin{equation*}
 \abs{V(z)}\lesssim d(z)^{-\frac{3}{2}}\n V_{2,B(z,\frac{d(z)}{8})}
 \lesssim d(z)^{-\frac{1}{2}}\prod_j\abs{z-p_j}^{-m_j}.
\end{equation*}
Applying Lemma~\ref{lem:isolated harmonic singularities} to $V(S_{b_i}^{-1}\cdot)$,
we obtain $V=0$, a contradiction.

Now suppose $\ell_n^*\gtrsim1$. By the radial flux formula \eqref{eq:radial flux weights},
the annular estimate \eqref{eq:cone annular bound} with $h=h_0$ and
\eqref{eq:local normalization}, we have
\begin{gather*}
 \int_{1-h_0}^{1-\de_n}\lrs{\n{\pa_r w_n(s_n,r\,\cdot)}_{2,S^2}^2
 +\frac{\n{w_n(s_n,r\,\cdot)}_{2,S^2}^2}{1-r}}\,dr
 \lesssim_\ep\alpha_n^2,\\
 \n{w_n(s_n)-f_n}_{2,B_1}\leq\sqrt{R_0}D_n=o(\alpha_n).
\end{gather*}
Together with \eqref{eq:local weights}, these estimates give
$\n{f_n}_{2,G}\lesssim_G\alpha_n$ for $G\Subset B_1\setminus\{b_i\}_i$.
We apply Step~1 with center zero, scale one and $a_n=\alpha_n$ to obtain
\begin{gather*}
 \frac{f_n}{\alpha_n},\quad\frac{w_n(s_n)}{\alpha_n}\longrightarrow V
 \quad\text{in }L^2_{\rm loc}(B_1\setminus\{b_i\}_i),\\
 -\ga_y^{-1}\operatorname{div}(\ga_y S_y^{-2}\nabla V)+\frac{3}{4}V=0.
\end{gather*}
For a fixed compact $G\subset B_1\setminus\{b_i\}_i$ containing $B(x_n,\frac{\ell_n^*}{4})$
for all large $n$, we have
\begin{equation*}
 \n V_{2,G}\geq\liminf_n\frac{\ell_n^*}{2\varpi_n(x_n)}>0.
\end{equation*}
By weak lower semicontinuity on compact subannuli, we have
\begin{equation*}
 \int_{1-h_0}^1\lrs{\n{\pa_r V(r\,\cdot)}_{2,S^2}^2
 +\frac{\n{V(r\,\cdot)}_{2,S^2}^2}{1-r}}\,dr<\wq.
\end{equation*}
The weight $(1-r)^{-1}$ is not integrable at $r=1$, so the radial trace vanishes.
By Cauchy--Schwarz,
\begin{equation*}
 \n{V(r\,\cdot)}_{2,S^2}\leq\sqrt{1-r}\,
 \n{\pa_rV}_{L^2((r,1)\times S^2)}=o(\sqrt{1-r}).
\end{equation*}
We lift $V$ to the upper hemisphere using
\begin{equation*}
 y=\cos\vartheta\,\om,\qquad \wt V(y,\sin\vartheta)=V(y),\qquad
 g_0^{-1}=S_y^{-2},\qquad dV_{g_0}=\ga_y\,dy.
\end{equation*}
By the equation for $V$ and $1-\cos\vartheta\lesssim\vartheta^2$, we obtain
\begin{equation*}
 \lrs{-\Delta_{g_0}+\frac{3}{4}}\wt V=0,\qquad
 \n{\wt V(\cos\vartheta\,\cdot,\sin\vartheta)}_{2,S^2}=o(\vartheta)
 \quad(0<\vartheta\ll1).
\end{equation*}
We extend $\wt V$ by zero across the equator. For a test function $\phi$ supported near the equator
and $\chi\in C_c^\wq((-2,2))$ equal to one near zero, we obtain
\begin{align*}
 \lrv{\lra{\wt V,(-\Delta_{g_0}+\frac{3}{4})\phi}}
 &=\lrv{\lra{\wt V,(-\Delta_{g_0}+\frac{3}{4})\lrs{\chi\lrs{\frac{\vartheta}{\eta}}\phi}}}\\
 &\lesssim_\phi\frac{1}{\eta^2}\int_0^{2\eta}o(\vartheta)\,d\vartheta=o(1).
\end{align*}
Letting $\eta\downarrow0$, we conclude by analytic elliptic regularity \cite{Morrey}
that $\wt V$ vanishes near the equator, hence $V=0$ on $B_1\setminus\{b_i\}_i$,
a contradiction.
\end{proof}

We now combine the weighted flux estimates in Lemma~\ref{lem:four weighted flux},
the dissipation estimate in Lemma~\ref{lem:four self similar} and the local energy
estimate in Lemma~\ref{lem:time averaged energy}. For $\mu,C_0>0$, we set
\begin{equation}\label{eq:combined energy}
 \mathcal L_\de[U](s)=E_\de[U](s)+\mu\big(\mathcal G_\de[U](s)+C_0 \mathcal F_\de[U](s)\big).
\end{equation}
\begin{proposition}[Local energy and dissipation on finite intervals]\label{lem:integrated cone estimate}
There exist $C_0>0$, $0<\mu\leq\frac{1}{2}$ and $\de_0>0$ such that, for $0<\de<\de_0$
and $J=[s_0,s_1]$ with $\abs J\geq R_0$,
\begin{equation}\label{a:absorb}
 \mathcal L_\de[U](s_1)+\mu\int_J\lrs{A[U](s)+\n{\pa_s w(s)}_{2,B_1}^2}\,ds
 \leq\mathcal L_\de[U](s_0).
\end{equation}
\end{proposition}
\begin{proof}
We add $\mu$ times \eqref{eq:log-flux} and $\mu C_0$ times \eqref{eq:one weight} to
\eqref{a:diss}. We take $\frac{C_0}{100}\geq C_\nu+1$, where $C_\nu$ bounds the constants
in \eqref{eq:log-flux} and \eqref{a:diss}. Using $A_{K_0}[U]\leq A[U]$, we obtain, for
$C_\nu\de^{\frac{1}{4}}\leq\frac{\mu}{2}$,
\begin{equation}\label{eq:41diff}
 \pa_s\mathcal L_\de[U]+\n{\pa_s w(s)}_{2,B_1}^2+\frac{\mu}{2}\big(\mathcal B_\de[U]+\mathcal F_\de^{\rm in}[U]\big)
 \leq C_1\mu A[U].
\end{equation}
We cover $J$ by intervals of length $R_0$ with multiplicity at most two a.e.
We choose $\ep$, then $\mu$, and finally $\de_0$ so that
\begin{equation*}
 4(C_1+1)\ep\leq1,\qquad 4(C_1+1)\mu C_\ep\leq1,\qquad
 \de_0\leq\de_\ep,\quad C_\nu\de_0^{\frac{1}{4}}\leq\frac{\mu}{2}.
\end{equation*}
We sum the local energy estimate \eqref{eq:41obs} over the covering to get
\begin{equation*}
 (C_1+1)\mu\int_J A[U]\,ds
 \leq\frac{\mu}{2}\int_J\big(\mathcal B_\de[U]+\mathcal F_\de^{\rm in}[U]\big)\,ds
 +\frac{1}{2}\int_J\n{\pa_s w(s)}_{2,B_1}^2\,ds.
\end{equation*}
We integrate \eqref{eq:41diff} over $J$ and add the estimate obtained by summing
\eqref{eq:41obs}. Since $0<\mu\leq\frac{1}{2}$, we arrive at \eqref{a:absorb}.
\end{proof}

\begin{proof}[Proof of Lemma~\ref{lem:asymptotic dissipation and energy}]
For $K,\psi$ as in part~\textup{(ii)}, we take $R_0=1$ in
Proposition~\ref{lem:integrated cone estimate}.
We fix $0<\de<\de_0$. By the angular bound \eqref{eq:small angular term} for large $t$
and the flux bound \eqref{eq:uniform and exterior flux}, the hypotheses of
Lemma~\ref{lem:four self similar} hold for all sufficiently large $s$.
Using the truncated energy estimate \eqref{eq:uniform cutoff energy}
and Sobolev's inequality in the radial flux formula \eqref{eq:radial flux weights}, we have
\begin{equation*}
 \limsup_{s\to\wq}\abs{\mathcal L_\de[u](s)}
 \lesssim_{M,h_0,\nu,K,\psi}1+\log\frac{h_0}{\de}<\wq.
\end{equation*}
We apply \eqref{a:absorb} on $[s_0,s_1]$ with $s_0$ sufficiently large and $s_1\geq s_0+1$
and let $s_1\to\wq$.
By \eqref{eq:cone coordinates} and \eqref{equ:ball change of variables},
the integrand is bounded on $[0,s_0]$, so we obtain
\begin{equation*}
 \int_0^\wq\big(A[u](s)+\n{\pa_s w(s)}_{2,B_1}^2\big)\,ds<\wq.
\end{equation*}
By the definition of $A$ in \eqref{eq:cone A}, this proves
\eqref{eq:asymptotic self similar} and \eqref{eq:four localized}.

For part~\textup{(iii)}, let $t_n=e^{s_n}\to\wq$.
By the flux bound \eqref{eq:uniform and exterior flux}, we pass to a subsequence, still
denoted by $s_n$, such that, for all sufficiently large $n$,
\begin{equation*}
 \sup_{s\in[s_n,s_n+1]}\mathcal F_{\frac{1}{n}}[u](s)\lesssim_{M,h_0}1.
\end{equation*}
By the dissipation estimate \eqref{eq:asymptotic self similar}, we have
\begin{equation*}
 \int_{s_n}^{s_n+1}\n{\pa_s w(s)}_{2,B_1}^2\,ds=o(1).
\end{equation*}
By the angular bound \eqref{eq:small angular term} for large $t$, we apply
Lemma~\ref{lem:cone profiles} on $[s_n,s_n+1]$ with $\de_n=\frac{1}{n}$
and group the profiles by velocity.
By \eqref{eq:conditional moments}, we have
\begin{gather*}
 \{\be_1,\ldots,\be_d\}=\{b_i\}_i,\qquad
 M_g:=\sum_{i:b_i=\be_g}\m(Q_i)\geq\m(W),\\
 d\m(W)\leq\sum_{g=1}^d\ga_{\be_g}M_g=\sum_i\ga_{b_i}\m(Q_i)\leq M^2.
\end{gather*}
This proves \eqref{eq:four lists}.
\end{proof}

\subsection{Uniqueness of the velocities and localization near the rays}\label{sec:four uniqueness}
In Proposition~\ref{prop:uniqueness and integrated dissipation}, we prove uniqueness
of the velocities $\be_g$ and of the total mass $M_g$ at each velocity.
In Proposition~\ref{cor:uniform localization near the rays}, we localize $u-v$
near the rays $x=t\be_g$.

\begin{proposition}[Uniqueness of the velocities and the total mass at each velocity]\label{prop:uniqueness and integrated dissipation}
There is a unique list $(\be_g,M_g)_{g=1}^d$, up to permutation,
with $d\geq0$, distinct $\be_g\in B_1$ and $M_g\geq\m(W)$, such that
\begin{equation}\label{eq:limit of localized energy and momentum}
 \lim_{t\to\wq}J_\psi[u](t)=\sum_{g=1}^d\psi(\be_g)\ga_{\be_g}M_g(1,\be_g),\qquad \psi\in C_c^\wq(B_1).
\end{equation}
If $t_n\to\wq$ and
\begin{equation}\label{eq:ray initial soliton decomposition}
 \vec u(t_n)-\vec v(t_n)=\sum_{j=1}^J\T_{\la_{j,n},a_{j,n},\be^j}Q_j+o_{\cH}(1),
 \quad Q_j\in\Sigma,\quad\be^j\in B_1,
\end{equation}
with parameters satisfying \eqref{equ:separation of parameters,intro}, then
\begin{equation}\label{equ:uniqueness of the total mass at each velocity}
 \{\be^j\}_{j=1}^J=\{\be_g\}_{g=1}^d,\qquad
 \sum_{j:\be^j=\be_g}\m(Q_j)=M_g\quad(1\leq g\leq d).
\end{equation}
We also have
\begin{equation}\label{equ:energy and momentum,decomposition}
\begin{gathered}
 (E(u),P(u))=(E_{\mathrm{lin}}(v),P(v))+\sum_{g=1}^d\ga_{\be_g}M_g(1,\be_g),\qquad E_{\mathrm{lin}}(v)=\frac{1}{2}\n{\vec v(0)}_{\cH}^2.
\end{gathered}
\end{equation}
\end{proposition}

\begin{proof}
By Lemma~\ref{lem:asymptotic dissipation and energy}\textup{(iii)}, every sequence
$t_n\to\wq$ has a subsequence satisfying \eqref{eq:four lists}.
The bound $d\m(W)\leq M^2$ in \eqref{eq:four lists} guarantees the existence of a
maximal $d$, and we choose a corresponding sequence $t_n=e^{s_n}$.
If $d=0$, all subsequential limits vanish and \eqref{eq:limit of localized energy and momentum} follows.
For $d\geq1$, we choose $\chi_g\in C_c^\wq(B_1)$ such that
\begin{equation}\label{eq:ray cutoffs}
\begin{gathered}
 0\leq\chi_g\leq1,\qquad \chi_g=1\quad\text{near }\be_g,\qquad \supp\chi_g\cap\supp\chi_h=\varnothing\qquad(g\ne h).
\end{gathered}
\end{equation}
We choose $\psi$ and set
\begin{gather*}
 K=\bigcup_g\supp\nabla\chi_g,\qquad
 0\leq\psi\leq1,\quad\psi\in C_c^\wq(B_1\setminus\{\be_g\}_g),\quad\psi=1\text{ near }K,\\
 D(s)=\max_g\lrv{J_{\chi_g}[u](e^s)-\ga_{\be_g}M_g(1,\be_g)},\qquad D(s_n)\to0.
\end{gather*}
Let $\sigma_n\to\wq$ with $D(\sigma_n)\to0$.
Along any subsequence for which \eqref{eq:four lists} holds at $t=e^{\sigma_n}$
with pairs $(\be_i',M_i')_{i=1}^{d'}$, we take $\phi=\chi_g$ to obtain
\begin{equation*}
 \sum_{i=1}^{d'}\chi_g(\be_i')\ga_{\be_i'}M_i'(1,\be_i')
 =\ga_{\be_g}M_g(1,\be_g)\ne0\qquad(1\leq g\leq d).
\end{equation*}
By the disjoint supports in \eqref{eq:ray cutoffs} and the maximality of $d$,
\begin{equation*}
 d\leq\sum_g\#\{i:\chi_g(\be_i')>0\}\leq d'\leq d.
\end{equation*}
After relabeling, we have
\begin{equation*}
 \chi_g(\be_g')\ga_{\be_g'}M_g'(1,\be_g')=\ga_{\be_g}M_g(1,\be_g)
 \quad\Longrightarrow\quad \be_g'=\be_g,\quad M_g'=M_g.
\end{equation*}
Every subsequence has a further subsequence satisfying the localized energy and momentum
limit \eqref{eq:four lists} with the same pairs $(\be_g,M_g)$.
By the subsequence criterion for convergence, we obtain
\begin{equation*}
 \int\psi\lrs{\frac{x}{e^{\sigma_n}}}e[u](e^{\sigma_n},x)\,dx
 \longrightarrow\sum_g\psi(\be_g)\ga_{\be_g}M_g=0.
\end{equation*}
Thus, for some $\ep>0$ and all sufficiently large $s$,
\begin{equation}\label{eq:ray localized smallness}
 D(s)<\ep\quad\Longrightarrow\quad
 \int\psi\lrs{\frac{x}{e^s}}e[u](e^s,x)\,dx<\frac{\m(W)}{2}.
\end{equation}
By the localized conservation law \eqref{equ:localized conservation}, $D$ is locally Lipschitz.
Using \eqref{eq:ray localized smallness} and \eqref{equ:localized conservation}, for a.e.
$s$ sufficiently large, we get
\begin{equation*}
 \abs{\pa_s\min\{D(s),\ep\}}
 =\mathbf1_{\{D(s)<\ep\}}\abs{D'(s)}
 \lesssim\mathbf1_{\{\int\psi(x/e^s)e[u](e^s,x)\,dx<\frac{\m(W)}{2}\}}A_K[u](s).
\end{equation*}
Integrating and using the localized energy estimate \eqref{eq:four localized}, we obtain
\begin{equation*}
 \sup_{s\geq s_n}\min\{D(s),\ep\}
 \leq D(s_n)+C\int_{s_n}^\wq
 \mathbf1_{\{\int\psi(x/e^\tau)e[u](e^\tau,x)\,dx<\frac{\m(W)}{2}\}}
 A_K[u](\tau)\,d\tau=o(1).
\end{equation*}
Hence $D(s)\to0$, so every subsequential limit in \eqref{eq:four lists} has the
same pairs $(\be_g,M_g)_{g=1}^d$ up to permutation.
This proves \eqref{eq:limit of localized energy and momentum}.

By the free wave estimates \cite[Lemma~2.1]{DJKM}
and \cite[proof of Lemma~4.4]{DKM}, we have
\begin{equation}\label{eq:free decay}
 \lim_{R\to\wq}\sup_{t\geq R}
 \n{\vec v(t)}_{\cH(\abs x<t-R)}=0,\qquad
 \lim_{t\to\wq}\n{v(t)}_6=0.
\end{equation}
For the decomposition \eqref{eq:ray initial soliton decomposition}, we take $0<c<1$ with
$\{\be^j\}_{j=1}^J\subset B_c$. By the free wave decay \eqref{eq:free decay}
and the parameter limits in \eqref{equ:separation of parameters,intro}, we have
\begin{gather*}
 \n{v(t_n)}_6+\n{\vec v(t_n)}_{\cH(r<ct_n)}=o(1),\qquad
 \sum_{j=1}^J\n{\T_{\la_{j,n},a_{j,n},\be^j}Q_j}_{\cH(r>ct_n)}=o(1),\\
 \psi\lrs{\frac{a_{j,n}+\la_{j,n}y}{t_n}}\longrightarrow\psi(\be^j)
 \qquad(y\in\R^3,\ \psi\in C_c^\wq(B_1)\cup\{1\}).
\end{gather*}
By dominated convergence, parameter orthogonality \eqref{equ:orthogonality of the parameters}
and the traveling wave identities \eqref{equ:traveling wave,energy and momentum}, we derive
\begin{equation}\label{eq:ray localized soliton moments}
\begin{aligned}
 &\int_{\R^3}\psi\lrs{\frac{x}{t_n}}
 \big[(e[u],p[u])(t_n,x)-(e[v],p[v])(t_n,x)\big]\,dx\\
 &\qquad\longrightarrow\sum_{j=1}^J\psi(\be^j)\ga_{\be^j}\m(Q_j)(1,\be^j).
\end{aligned}
\end{equation}
For $\psi\in C_c^\wq(B_1)$, we take the energy component in \eqref{eq:ray localized soliton moments}.
Combining the free wave decay \eqref{eq:free decay} with the localized energy and momentum limit
\eqref{eq:limit of localized energy and momentum}, we obtain
\begin{equation*}
 \sum_{j=1}^J\ga_{\be^j}\m(Q_j)\de_{\be^j}
 =\sum_{g=1}^d\ga_{\be_g}M_g\de_{\be_g}.
\end{equation*}
By the positivity of all masses, we conclude that the velocity and mass identities
\eqref{equ:uniqueness of the total mass at each velocity} hold.

By the soliton resolution along a sequence in
\cite[\href{https://arxiv.org/abs/1601.01871v3}{Theorem~1.1, Case~II, and Remark~1.2}]{DJKM},
there exists a sequence $t_n\to\wq$ satisfying \eqref{eq:ray initial soliton decomposition}
with the canonical free wave $v$ in \eqref{equ:free radiation,exterior convergence}.
We take $\psi\equiv1$ in \eqref{eq:ray localized soliton moments}.
By the mass identity \eqref{equ:uniqueness of the total mass at each velocity}
and the free wave decay \eqref{eq:free decay}, we obtain
\begin{align*}
 (E(u),P(u))
 &=\lim_{n\to\wq}\int_{\R^3}(e[v],p[v])(t_n,x)\,dx
 +\sum_{j=1}^J\ga_{\be^j}\m(Q_j)(1,\be^j)\\
 &=(E_{\mathrm{lin}}(v),P(v))+\sum_{g=1}^d\ga_{\be_g}M_g(1,\be_g).\qedhere
\end{align*}
\end{proof}

We next localize $u-v$ near the rays $x=t\be_g$.

\begin{proposition}[Localization near the rays]\label{cor:uniform localization near the rays}
For $K\Subset B_1\setminus\{\be_g\}_g$, we have
\begin{equation}\label{eq:interior away}
 \n{\vec u(t)}_{\cH(tK)}+\n{u(t)}_{6,tK}\longrightarrow0\qquad(t\to\wq).
\end{equation}
Moreover, for the cutoffs $\chi_g$ in \eqref{eq:ray cutoffs}, as $t\to\wq$, we have
\begin{gather}
 \vec u(t)-\vec v(t)=\sum_{g=1}^d\chi_g\lrs{\frac{\cdot}{t}}\vec u(t)+o_{\cH}(1),
 \label{eq:cutoff decomposition on rays}\\
 (E,P)\lrs{\chi_g\lrs{\frac{\cdot}{t}}\vec u(t)}
 \longrightarrow\ga_{\be_g}M_g(1,\be_g)\qquad(1\leq g\leq d),
 \label{eq:energy momentum on each ray}
\end{gather}
where
\begin{equation*}
 \chi_g\lrs{\frac{\cdot}{t}}\vec u(t)
 =\lrs{\chi_g\lrs{\frac{\cdot}{t}}u(t),\ \chi_g\lrs{\frac{\cdot}{t}}u_t(t)}.
\end{equation*}
The empty sum is understood as zero.
\end{proposition}
\begin{proof}
By the localized energy estimate \eqref{eq:four localized} and the limit
\eqref{eq:limit of localized energy and momentum} for test functions supported
away from $\{\be_g\}_g$, we have
\begin{equation}\label{eq:ray integrable away}
 \int_0^\wq A_G[u](s)\,ds<\wq
 \qquad\lrs{G\Subset B_1\setminus\{\be_g\}_g}.
\end{equation}
We take $0\leq\chi\leq1$ smooth and $\eta>0$ such that
\begin{equation*}
 \supp\chi\Subset B_1\setminus\{\be_g\}_g,\qquad 2(e^\eta-1)<\dist(K,\{\chi\ne1\}).
\end{equation*}
For sufficiently large $t$, we choose $\tau\in[e^{-\eta}t,t]$ such that, by
the integrability \eqref{eq:ray integrable away},
\begin{equation*}
 A_{\supp\chi}[u](\log\tau)
 \leq\frac{1}{\eta}\int_{\log t-\eta}^{\log t}A_{\supp\chi}[u](s)\,ds=o(1).
\end{equation*}
For $x\in tK+\overline B_{t-\tau}$, we have
\begin{equation*}
 \dist\lrs{\frac{x}{\tau},K}\leq\frac{2(t-\tau)}{\tau}\leq2(e^\eta-1)
 \quad\Longrightarrow\quad\chi\lrs{\frac{x}{\tau}}=1.
\end{equation*}
Thus, by finite speed of propagation and the small data estimate
\cite[\href{https://arxiv.org/abs/1601.02107v1}{Theorem~3~(a)}]{DKMscattering}, we get
\begin{equation*}
 \n{\vec u(t)}_{\cH(tK)}^2+\n{u(t)}_{6,tK}^2
 \lesssim\n{\chi\lrs{\frac{\cdot}{\tau}}\vec u(\tau)}_{\cH}^2
 \lesssim_\chi A_{\supp\chi}[u](\log\tau)=o(1).
\end{equation*}

By the cutoff properties \eqref{eq:ray cutoffs} and the interior decay \eqref{eq:interior away}, we have
\begin{gather*}
 \frac{1}{t}\n{u(t)\nabla\chi_g\lrs{\frac{\cdot}{t}}}_2=o(1),\\
 \int\chi_g\lrs{\frac{x}{t}}\lrs{1-\chi_g\lrs{\frac{x}{t}}}
 \abs{\pa_{t,x}u}^2\,dx
 +\int\lrs{\chi_g^2-\chi_g^6}\lrs{\frac{x}{t}}\abs u^6\,dx=o(1).
\end{gather*}
By the localized energy and momentum limit \eqref{eq:limit of localized energy and momentum}, we obtain
\begin{equation*}
 (E,P)\lrs{\chi_g\lrs{\frac{\cdot}{t}}\vec u(t)}
 =J_{\chi_g^2}[u](t)+o(1)
 =\ga_{\be_g}M_g(1,\be_g)+o(1).
\end{equation*}
By the interior decay \eqref{eq:interior away} and the light cone estimate
\eqref{eq:asymptotic cone smallness}, we get
\begin{equation*}
 0\leq\limsup_{t\to\wq}\int_{\R^3}\lrs{1-\sum_g\chi_g^6\lrs{\frac{x}{t}}}\abs u^6\,dx
 \leq\lim_{h\downarrow0}\limsup_{t\to\wq}\int_{r>(1-h)t}\abs u^6\,dx=0.
\end{equation*}
Using the disjoint supports in \eqref{eq:ray cutoffs} and the energy identities
\eqref{equ:energy and momentum,decomposition} and \eqref{eq:energy momentum on each ray}, we obtain
\begin{align*}
 \frac{1}{2}\left\V\vec u(t)-\sum_g\chi_g\lrs{\frac{\cdot}{t}}\vec u(t)\right\V_{\cH}^2
 &=E(u)-\sum_g E\lrs{\chi_g\lrs{\frac{\cdot}{t}}\vec u(t)}+o(1)\\
 &=E_{\mathrm{lin}}(v)+o(1).
\end{align*}
For fixed $R>0$ and all sufficiently large $t$, we have $\chi_g(\frac{x}{t})=0$ on $r>t-R$.
Subtracting the exterior contribution and using the exterior convergence
\eqref{equ:free radiation,exterior convergence}, we get
\begin{align*}
 \left\V\vec u(t)-\sum_g\chi_g\lrs{\frac{\cdot}{t}}\vec u(t)\right\V_{\cH(r<t-R)}^2
 &=2E_{\mathrm{lin}}(v)-\n{\vec v(t)}_{\cH(r>t-R)}^2+o_R(1)\\
 &=\n{\vec v(t)}_{\cH(r<t-R)}^2+o_R(1).
\end{align*}
Taking the upper limit as $t\to\wq$ and then letting $R\to\wq$, we obtain
\eqref{eq:cutoff decomposition on rays} by the free wave decay \eqref{eq:free decay}
and the exterior convergence \eqref{equ:free radiation,exterior convergence}.
\end{proof}

\subsection{Vanishing of the comoving derivative}\label{sec:four comoving}
In this subsection, we establish the vanishing of the comoving derivative,
which we use to identify the weak profiles in Lemma~\ref{lem:weak on ray}.

\begin{lemma}[Vanishing of the comoving derivative]
\label{lemma:kinetic ray}
Let $\be\in B_1$ and $H_n\to\wq$. Suppose that
\begin{gather}
 \pa_t^2U_n-\Delta U_n=U_n^5\quad\text{on }[-H_n,H_n]\times\R^3,\label{eq:direct tube equation}\\
 \sup_n\sup_{\abs t\leq H_n}\n{\vec{U}_n(t)}_{\cH}\leq M<\wq,\label{eq:direct tube energy}\\
 \max_{t=\pm H_n}\n{\vec{U}_n(t)}_{\cH(|x-\be t|>\eta H_n)}
 \longrightarrow0\qquad(\eta>0).\label{eq:direct tube}
\end{gather}
Then
\begin{equation}\label{eq:comoving cylinders}
 (\pa_t+\be\cdot\nabla)U_n\longrightarrow0\qquad\text{in }L^2_{\rm loc}(\R^{1+3}).
\end{equation}
\end{lemma}

We postpone the proof of Lemma~\ref{lemma:kinetic ray} to the end of this subsection and first estimate the comoving derivative on cylinders centered on $x=\be t$.
For $0<R\leq H_n$, we set
\begin{equation}\label{eq:four cylinder weights}
\begin{gathered}
 y=x-\be t,\qquad Y_n(t,y)=U_n(t,y+\be t),\qquad
 \alpha_R(y)=\min\lr{1,\frac{\abs y}{R}},\\
 a_n(t,R)^2=\int\alpha_R(x-\be t)^2
 \big(\abs{\pa_{t,x}U_n}^2+U_n^6\big)(t,x)\,dx,\\
 a_n^*(R)=\sup_{|t|\leq R}a_n(t,R),\qquad
 K_n(R)^2=\frac{1}{R}\iint_{|t|,|y|<R}|\pa_t Y_n|^2\,dy\,dt.
\end{gathered}
\end{equation}
Using the identity
\begin{equation*}
 \alpha_R(y)^2=\int_0^R\mathbf1_{\{\abs y>a\}}\frac{2a}{R^2}\,da,
\end{equation*}
we integrate the exterior Hardy and Sobolev inequalities \eqref{eq:exterior Hardy Sobolev}
against $\frac{2a}{R^2}\,da$. By the energy bound \eqref{eq:direct tube energy}, we obtain
\begin{equation}\label{eq:kin weighted}
\begin{gathered}
 \int\alpha_R^2\lrs{Y_n^6+\frac{Y_n^2}{\abs y^2}}\,dy
 \lesssim_M\n{\alpha_R\nabla_yY_n(t)}_2^2,\\
 a_n(t,R)\asymp_M\n{\alpha_R(x-\be t)\pa_{t,x}U_n(t,x)}_{L_x^2},\qquad \n{\Lambda_yY_n(t)}_{2,|y|<R}\lesssim_M R a_n(t,R),
\end{gathered}
\end{equation}
where $\Lambda_y=y\cdot\nabla_y+\frac{1}{2}$.

\begin{lemma}[Estimates on a cylinder]\label{lem:cylinder bounds}
Under \eqref{eq:direct tube equation} and \eqref{eq:direct tube energy}, we have
\begin{equation}\label{eq:cylinder}
 a_n^*(R)\lesssim_{M,\be}a_n(\tau_0,R)+K_n(R)
 \qquad(0<R\leq H_n,\ |\tau_0|\leq R).
\end{equation}
If, in addition, the endpoint concentration \eqref{eq:direct tube} holds, then
\begin{equation}\label{eq:cylinder fixed}
 \limsup_{n\to\wq}K_n(R)\lesssim_{M,\be}\limsup_{n\to\wq}a_n(0,R)
 \qquad(R>0),
\end{equation}
\begin{equation}\label{eq:cylinder endpoint}
 K_n(H_n)\longrightarrow0.
\end{equation}
\end{lemma}
\begin{proof}
\proofstep{Proof of \eqref{eq:cylinder}}
By \eqref{eq:direct tube equation} and the change of variables \eqref{eq:four cylinder weights},
we have
\begin{equation*}
 \pa_t^2Y_n-2\be\cdot\nabla_y\pa_t Y_n
 -\operatorname{div}_y(S_\be^{-2}\nabla_yY_n)=Y_n^5.
\end{equation*}
Multiplying by $\pa_t Y_n$, we derive the local energy identity
\begin{equation}\label{eq:comoving local energy}
 \pa_t\lrs{\frac{|\pa_tY_n|^2+|S_\be^{-1}\nabla_yY_n|^2}{2}-\frac{Y_n^6}{6}}
 =\operatorname{div}_y\big[\pa_tY_n(S_\be^{-2}\nabla_yY_n+\be\pa_tY_n)\big].
\end{equation}
We integrate \eqref{eq:comoving local energy} over $\abs y>a$ from $\tau_0$ to $t$.
By the exterior Sobolev inequality \eqref{eq:exterior Hardy Sobolev}, for a.e. $0<a<R$, we get
\begin{equation}\label{eq:comoving exterior preliminary}
\begin{aligned}
 \n{\pa_{t,y}Y_n(t)}_{2,\abs y>a}^2
 &\lesssim_\be \n{\pa_{t,y}Y_n(\tau_0)}_{2,\abs y>a}^2
 +\n{\nabla_yY_n(t)}_{2,\abs y>a}^6\\
 &\quad+\int_{-R}^R\int_{\abs y=a}|\pa_tY_n|\,|\pa_{t,y}Y_n|\,dS\,dt.
\end{aligned}
\end{equation}
When the sum of the first and third terms on the right-hand side of
\eqref{eq:comoving exterior preliminary} is sufficiently small, we use a continuity argument
starting at $\tau_0$. Otherwise, we use the energy bound \eqref{eq:direct tube energy}.
In both cases, we obtain
\begin{equation}\label{eq:comoving exterior energy}
\begin{aligned}
 &\sup_{|t|\leq R}\n{\pa_{t,y}Y_n(t)}_{2,\abs y>a}^2\\
 &\qquad\lesssim_{M,\be}\n{\pa_{t,y}Y_n(\tau_0)}_{2,\abs y>a}^2
 +\int_{-R}^R\int_{\abs y=a}|\pa_tY_n|\,|\pa_{t,y}Y_n|\,dS\,dt.
\end{aligned}
\end{equation}
Integrating the exterior energy estimate \eqref{eq:comoving exterior energy}
against $\frac{2a}{R^2}\,da$ and applying Cauchy--Schwarz and the weighted norm
equivalence \eqref{eq:kin weighted}, we derive
\begin{align*}
 a_n^*(R)^2&\lesssim_{M,\be}a_n(\tau_0,R)^2+
 \frac{1}{R^2}\iint_{|t|,|y|<R}|y|\,|\pa_tY_n|\,|\pa_{t,y}Y_n|\,dy\,dt\\
 &\lesssim_{M,\be}a_n(\tau_0,R)^2+a_n^*(R)K_n(R).
\end{align*}
This proves \eqref{eq:cylinder}.

\proofstep{Proof of \eqref{eq:cylinder fixed}}
By the endpoint concentration \eqref{eq:direct tube} and the weighted norm equivalence
\eqref{eq:kin weighted}, we have
\begin{align*}
 \limsup_{n\to\wq}\max_{t=\pm H_n}a_n(t,H_n)
 &\lesssim_M\eta M+\limsup_{n\to\wq}\max_{t=\pm H_n}
 \n{\vec U_n(t)}_{\cH(|x-\be t|>\eta H_n)}=\eta M.
\end{align*}
Letting $\eta\downarrow0$, we get
\begin{equation}\label{eq:cylinder endpoint smallness}
 \max_{t=\pm H_n}a_n(t,H_n)\longrightarrow0.
\end{equation}
For $0<R\leq H_n$, we set
\begin{equation*}
 U_n^{(R)}(t,x)=\sqrt R\,U_n(Rt,Rx),\qquad
 Y_n^{(R)}(t,y)=\sqrt R\,Y_n(Rt,Ry).
\end{equation*}
We fix $R>0$ and choose $\nu,h_0$ as in Lemma~\ref{lem:four weighted flux}
and $L$ sufficiently large in terms of $M,\be$, with
\begin{equation*}
 16h_0<1-\abs\be,\qquad (1-\abs\be)L\geq2.
\end{equation*}
For $L\leq t\leq T_{n,R}$, we set
\begin{equation}\label{eq:translated cone}
\begin{gathered}
 T_{n,R}=L+\frac{H_n}{R},\qquad \tau=t-L,\qquad y=x-t\be,\\
 U_{n,0}^{(R)}(t,x)=Y_n^{(R)}(\tau,y),\\
 w_{n,0}^{(R)}(s,z)=\sqrt t\,U_{n,0}^{(R)}(t,tz),\qquad
 t=e^s.
\end{gathered}
\end{equation}
By the self-similar change of variables \eqref{equ:ball change of variables}, we have
\begin{equation*}
 t^{-\frac{3}{2}}\pa_s w_{n,0}^{(R)}\lrs{s,\be+\frac{y}{t}}
 =\pa_\tau Y_n^{(R)}(\tau,y)+\frac{1}{t}\Lambda_yY_n^{(R)}(\tau,y).
\end{equation*}
Since
\begin{equation*}
 0<\tau<1,\quad |y|<1\quad\Longrightarrow\quad
 L<t<L+1,\quad\lrv{\be+\frac{y}{t}}<1,
\end{equation*}
we get, by the change of variables $z=\be+\frac{y}{t}$ and the weighted estimate
\eqref{eq:kin weighted},
\begin{equation}\label{eq:shifted dissipation}
 \int_0^1\int_{|y|<1}|\pa_\tau Y_n^{(R)}|^2\,dy\,d\tau
 \leq CL\int_{\log L}^{\log T_{n,R}}\n{\pa_s w_{n,0}^{(R)}(s)}_{2,B_1}^2\,ds
 +\frac{C_M}{L^2}a_n^*(R)^2.
\end{equation}
We apply Proposition~\ref{lem:integrated cone estimate} on $[\log L,\log T_{n,R}]$ with $K=\varnothing$, $\psi=0$ and
\begin{equation*}
 R_0=\log\lrs{1+\frac{1}{L}}\leq\log\frac{T_{n,R}}{L}.
\end{equation*}
We choose $0<\de<\de_0$ with $2\de<h_0$ sufficiently small.
By the energy bound \eqref{eq:direct tube energy},
\begin{equation*}
 a_n(0,R)>\de^{\frac{7}{8}}\quad\Longrightarrow\quad
 K_n(R)\lesssim_{M,\de}a_n(0,R).
\end{equation*}
Thus, we may assume that $a_n(0,R)\leq\de^{\frac{7}{8}}$.
By \eqref{eq:four cylinder weights} and \eqref{eq:translated cone},
\begin{equation*}
 U_{n,0}^{(R)}(t,x)=U_n^{(R)}(t-L,x-L\be),
\end{equation*}
which solves \eqref{equ:energy critical wave equation} and satisfies the energy bound
\eqref{eq:direct tube energy} on $[L,T_{n,R}]$. Moreover,
\begin{equation*}
 |x|>(1-8h_0)t\quad\Longrightarrow\quad
 |y|>\frac{1-|\be|}{2}t\geq1.
\end{equation*}
Thus, by scaling and the definition of $a_n$ in \eqref{eq:four cylinder weights},
\begin{equation*}
 \n{\pa_{t,x}U_{n,0}^{(R)}(L)}_{2,|x|>(1-8h_0)L}
 \leq a_n(0,R)\leq\de^{\frac{7}{8}}.
\end{equation*}
By the angular estimate \eqref{eq:small angular term} and the weighted flux bound
\eqref{eq:W uniform} in Lemma~\ref{lem:four weighted flux}, we have
\begin{equation*}
 \sup_{\log L\leq s\leq\log T_{n,R}}\mathcal F_\de[U_{n,0}^{(R)}](s)
 \lesssim_{M,h_0}1+\de^{-\frac{7}{4}}a_n(0,R)^2
 \lesssim_{M,h_0}1.
\end{equation*}
Thus, $U_{n,0}^{(R)}$ satisfies \eqref{eq:local flux hypotheses}.
By the truncated self-similar energy \eqref{eq:energy cutoff definition}
and the change of variables \eqref{equ:ball change of variables}, we have
\begin{equation}\label{eq:two cone cancellation}
\begin{aligned}
 E_\de[U_{n,0}^{(R)}](s)=\frac{1}{2}\int\theta_\de(z)\ga_z
 \Bigg[&\lrv{\pa_\tau Y_n^{(R)}+\frac{1}{t}\Lambda_yY_n^{(R)}}^2\\
 &+|S_z^{-1}\nabla_yY_n^{(R)}|^2+\frac{3(Y_n^{(R)})^2}{4t^2}
 -\frac{(Y_n^{(R)})^6}{3}\Bigg]\,dy,
\end{aligned}
\end{equation}
where $z=\be+\frac{y}{t}$, and we extend the integrand by zero for $|z|\geq1$.
By the energy and momentum densities \eqref{eq:radial flux weights} and
\eqref{eq:localized momentum densities} and the identity $S_\be^{-2}=I-\be\otimes\be$
in \eqref{eq:four Lorentz coefficients}, we have
\begin{align*}
 &\frac{\ga_\be}{2}\int\lrs{|\pa_\tau Y_n^{(R)}|^2+|S_\be^{-1}\nabla_yY_n^{(R)}|^2
 -\frac{(Y_n^{(R)})^6}{3}}\,dy\\
 &\qquad=\ga_\be\int\big(e[U_n^{(R)}]-\be\cdot p[U_n^{(R)}]\big)(\tau,x)\,dx\\
 &\qquad=\ga_\be\big(E(U_n)-\be\cdot P(U_n)\big),
\end{align*}
where we used the conservation and scaling invariance of energy and momentum
for \eqref{eq:direct tube equation}.
For $B=\theta_\de\ga$ or $\theta_\de\ga S^{-2}$, extended smoothly by zero outside $B_1$,
Taylor's formula yields
\begin{gather*}
 \lrv{B\lrs{\be+\frac{y}{t}}-B(\be)}\lesssim_\de\min\lr{1,\frac{|y|}{t}},\\
 \lrv{B\lrs{\be+\frac{y}{L}}+B\lrs{\be-\frac{y}{L}}-2B(\be)}
 \lesssim_\de\alpha_1(y)^2.
\end{gather*}
By the invariance of \eqref{eq:direct tube equation} under $(t,x)\mapsto(-t,-x)$,
estimates \eqref{eq:shifted dissipation}--\eqref{eq:two cone cancellation}
also hold for the reflected solution
\begin{equation*}
 \widehat U_{n,0}^{(R)}(t,x)=Y_n^{(R)}(L-t,t\be-x),\qquad L\leq t\leq T_{n,R}.
\end{equation*}
We denote its self-similar transform by $\widehat w_{n,0}^{(R)}$ as in \eqref{eq:translated cone}.
Changing $y$ to $-y$ in \eqref{eq:two cone cancellation} for the reflected solution at $t=L$,
we obtain, upon adding the two truncated energies, the cancellation of the first-order terms.
Using
\begin{equation*}
 |\Lambda_yY_n^{(R)}|\leq |y|\,|\nabla_yY_n^{(R)}|+\frac{1}{2}|Y_n^{(R)}|,
 \qquad |y|\leq2t\quad\text{on }\supp\theta_\de(z),
\end{equation*}
the cutoff property \eqref{eq:cone cutoff}, the weighted estimate \eqref{eq:kin weighted}
and Cauchy--Schwarz, we obtain the endpoint energy estimates
\begin{equation}\label{eq:translated endpoint energy}
\begin{aligned}
 &\lrv{E_\de[U_{n,0}^{(R)}](\log L)+E_\de[\widehat U_{n,0}^{(R)}](\log L)
 -2\ga_\be(E(U_n)-\be\cdot P(U_n))}\\
 &\quad\lesssim_{\de,\be}\int\alpha_1^2\lrs{|\pa_{\tau,y}Y_n^{(R)}|^2
 +\frac{(Y_n^{(R)})^2}{|y|^2}+(Y_n^{(R)})^6}(0,y)\,dy\\
 &\quad\lesssim_{M,\de,\be}a_n(0,R)^2,\\
 &\lrv{E_\de[U_{n,0}^{(R)}](\log T_{n,R})-\ga_\be(E(U_n)-\be\cdot P(U_n))}\\
 &\quad\lesssim_{\de,\be}\int\alpha_{\frac{H_n}{R}}\lrs{|\pa_{\tau,y}Y_n^{(R)}|^2
 +\frac{(Y_n^{(R)})^2}{|y|^2}+(Y_n^{(R)})^6}\lrs{\frac{H_n}{R},y}\,dy\\
 &\quad\lesssim_{M,\de,\be}a_n(H_n,H_n)=o(1).
\end{aligned}
\end{equation}
In the last equality, we used the endpoint smallness \eqref{eq:cylinder endpoint smallness}.
By the flux formulas \eqref{eq:weighted flux split}--\eqref{eq:radial flux weights},
the exterior Hardy inequality \eqref{eq:exterior Hardy Sobolev}
and the change of variables \eqref{eq:translated cone}, we have
\begin{equation}\label{eq:translated endpoint flux}
\begin{aligned}
 &|\mathcal F_\de[U_{n,0}^{(R)}](s)|+|\mathcal G_\de[U_{n,0}^{(R)}](s)|\\
 &\quad\lesssim_{M,\de,\be}\int_{|y|>\frac{1-|\be|}{2}t}
 (|\pa_{\tau,y}Y_n^{(R)}|^2+(Y_n^{(R)})^6)(\tau,y)\,dy\\
 &\quad\lesssim_{M,\de,\be}
 \begin{cases}
 a_n(0,R)^2,&t=L,\\
 a_n(H_n,H_n)^2,&t=T_{n,R}.
 \end{cases}
\end{aligned}
\end{equation}
We apply the finite-interval dissipation estimate \eqref{a:absorb} to both solutions
and expand the combined energies by \eqref{eq:combined energy}. Adding the two inequalities
and using reflection symmetry and the endpoint estimates \eqref{eq:cylinder endpoint smallness},
\eqref{eq:translated endpoint energy}--\eqref{eq:translated endpoint flux}, we obtain
\begin{equation*}
 \int_{\log L}^{\log T_{n,R}}\lrs{\n{\pa_s w_{n,0}^{(R)}(s)}_{2,B_1}^2
 +\n{\pa_s\widehat w_{n,0}^{(R)}(s)}_{2,B_1}^2}\,ds
 \lesssim_{M,\be,L,\de,\mu}a_n(0,R)^2+o(1).
\end{equation*}
Adding the two estimates \eqref{eq:shifted dissipation} and changing variables back to $(R\tau,Ry)$, we get
\begin{equation*}
 K_n(R)^2
 \leq C_{M,\be,L,\de,\mu}a_n(0,R)^2+\frac{C_M}{L^2}a_n^*(R)^2+o(1).
\end{equation*}
By the cylinder estimate \eqref{eq:cylinder},
\begin{equation*}
 a_n^*(R)^2\lesssim_{M,\be}a_n(0,R)^2+K_n(R)^2.
\end{equation*}
For sufficiently large $L=L(M,\be)$, we absorb the term involving $K_n(R)^2$ and obtain
\begin{equation*}
 K_n(R)^2\lesssim_{M,\be}a_n(0,R)^2+o(1).
\end{equation*}
This proves \eqref{eq:cylinder fixed}.

\proofstep{Proof of \eqref{eq:cylinder endpoint}}
We apply the same argument to $U_n^{(H_n)}$ and take
\begin{equation*}
 U_{n,-1}^{(H_n)}(t,x)=Y_n^{(H_n)}(t-L-1,x-t\be),\qquad L\leq t\leq L+2,
\end{equation*}
with $w_{n,-1}^{(H_n)}$ defined as in \eqref{eq:translated cone}.
By the endpoint smallness \eqref{eq:cylinder endpoint smallness},
\begin{equation*}
 a_n(\pm H_n,H_n)=o(1).
\end{equation*}
As in the proof of \eqref{eq:cylinder fixed}, by the angular estimate \eqref{eq:small angular term}
and the weighted flux bound \eqref{eq:W uniform}, $U_{n,-1}^{(H_n)}$ satisfies
\eqref{eq:local flux hypotheses}.
By the endpoint energy and flux estimates
\eqref{eq:translated endpoint energy}--\eqref{eq:translated endpoint flux},
applied at $\tau=\pm1$, we have
\begin{gather*}
 E_\de[U_{n,-1}^{(H_n)}](s)=\ga_\be(E(U_n)-\be\cdot P(U_n))+o(1),\\
 |\mathcal F_\de[U_{n,-1}^{(H_n)}](s)|+|\mathcal G_\de[U_{n,-1}^{(H_n)}](s)|=o(1),
 \qquad s\in\{\log L,\log(L+2)\}.
\end{gather*}
Applying the finite-interval dissipation estimate \eqref{a:absorb}
and the combined energy \eqref{eq:combined energy}, we get
\begin{equation*}
 \int_{\log L}^{\log(L+2)}\n{\pa_s w_{n,-1}^{(H_n)}(s)}_{2,B_1}^2\,ds=o(1).
\end{equation*}
By the dissipation estimate \eqref{eq:shifted dissipation}, with the integration interval
in $\tau$ replaced by $[-1,1]$, and by scaling, we have
\begin{equation*}
 K_n(H_n)^2\leq\frac{C_M}{L^2}a_n^*(H_n)^2+o(1).
\end{equation*}
By the cylinder estimate \eqref{eq:cylinder} and the endpoint smallness
\eqref{eq:cylinder endpoint smallness},
\begin{align*}
 a_n^*(H_n)^2&\lesssim_{M,\be}a_n(-H_n,H_n)^2+K_n(H_n)^2 \lesssim_{M,\be}K_n(H_n)^2+o(1).
\end{align*}
Absorbing the term involving $K_n(H_n)^2$ by the choice of $L$,
we obtain \eqref{eq:cylinder endpoint}.
\end{proof}

We use Duhamel's formula at $t=\pm H_n$ to estimate the exterior energy.

\begin{lemma}[Exterior decay]\label{lem:kin exterior decay}
Suppose that \eqref{eq:direct tube equation}--\eqref{eq:direct tube} hold and
\begin{equation*}
 \limsup_n a_n(0,1)\leq\ve,\qquad 0<\ve\ll_{M,\be}1.
\end{equation*}
Then
\begin{equation}\label{eq:kin decay}
 \limsup_{n\to\wq}\big(a_n^*(R)+K_n(R)\big)\lesssim_{M,\be}R^{-\frac{1}{2}}
 \qquad(R\geq1).
\end{equation}
\end{lemma}
\begin{proof}
For $R\geq1$, combining the bound $\alpha_R\leq\alpha_1$ with the cylinder estimates
\eqref{eq:cylinder}--\eqref{eq:cylinder fixed}, we get
\begin{equation*}
 m(R):=\limsup_n a_n(0,R)\leq\ve,\qquad
 \limsup_n\big(a_n^*(R)+K_n(R)\big)\lesssim_{M,\be}m(R).
\end{equation*}
Since
\begin{gather*}
 \abs x>\frac{R}{2}\quad\Longrightarrow\quad
 \abs{x\mp\frac{R}{2}\be}>\frac{1-\abs\be}{2}R,\\
 \frac{R}{2}+\abs{t\mp\frac{R}{2}}
 =\max\{\abs t,R-\abs t\}\leq\max\{R,\abs t\}
 \qquad(0\leq\pm t\leq H_n),
\end{gather*}
by \eqref{eq:four cylinder weights}, we have
\begin{equation*}
 \max_{t=\pm\frac{R}{2}}\n{\vec U_n(t)}_{\cH(r>\frac{R}{2})}
 \lesssim_\be a_n^*(R).
\end{equation*}
By the exterior extension \eqref{eq:exterior extension definition}--\eqref{eq:exterior data extension}
and the small data estimate
\cite[\href{https://arxiv.org/abs/1601.02107v1}{Theorem~3~(a)}]{DKMscattering} and finite speed of propagation, we derive
\begin{equation}\label{eq:exterior strichartz}
 \limsup_n\n{\mathbf1_{r>\max(R,\abs t)}U_n}_{L^5_tL^{10}_x([-H_n,H_n])}\lesssim_{M,\be}m(R).
\end{equation}

Let $S(t)$ be the free wave group. We choose a smooth radial cutoff $\chi$ and set
\begin{gather*}
 \mathbf1_{\{r>2\}}\leq\chi\leq\mathbf1_{\{r>1\}},\qquad
 \vec F_n=\chi\vec U_n(0),\\
 G_n=\mathbf1_{\{r>|t|\}}\Box(\chi U_n)
 =\mathbf1_{\{r>|t|\}}(\chi U_n^5-2\nabla\chi\cdot\nabla U_n-U_n\Delta\chi),\\
 \vec Z_n^\pm=-\int_0^{\pm H_n}S(-t)(0,G_n(t))\,dt.
\end{gather*}
Since
\begin{equation*}
 \supp\nabla\chi\cup\supp\Delta\chi\subset\{1\leq r\leq2\},
\end{equation*}
the terms involving derivatives of $\chi$ in $G_n$ are supported in $|t|\leq2$.
By the energy bound \eqref{eq:direct tube energy}, Hardy's inequality \eqref{eq:exterior Hardy Sobolev}
and the exterior Strichartz estimate \eqref{eq:exterior strichartz} with $R=1$, we get
\begin{equation*}
 \n{\vec F_n}_{\cH}+\sum_\pm\n{\vec Z_n^\pm}_{\cH}
 \lesssim_M1+\n{G_n}_{L_t^1L_x^2([-H_n,H_n])}\lesssim_M1.
\end{equation*}
For real data $\vec f=(f,g)\in\cH$, we set
\begin{equation*}
 V_{\vec f}(s,x)=\frac{g(\frac{x}{s})-i\operatorname{sgn}(s)(|\nabla|f)(\frac{x}{s})}{s|s|},
 \qquad b_R(s)=\frac{1}{1-iRs}\qquad(s\ne0).
\end{equation*}
We take norms and inner products of $V_{\vec f}$ over $s\in\R$ and $1<|x|<2$.
Changing variables to $y=\frac{x}{s}$, we obtain
\begin{equation*}
 \n{b_R V_{\vec f}}_2^2
 =2\int_{\R^3}\big(g^2+(|\nabla|f)^2\big)(y)
 \int_{\frac{1}{|y|}}^{\frac{2}{|y|}}\frac{ds}{s(1+R^2s^2)}\,dy
 \asymp\n{\alpha_R(|\nabla|f,g)}_2^2.
\end{equation*}
For the Riesz transform $\mathcal R_j=\pa_j|\nabla|^{-1}$,
by Plancherel's identity and Hardy's inequality \eqref{eq:exterior Hardy Sobolev}
in the Fourier variables, we have
\begin{equation*}
 \n{|x|\mathcal R_jh}_2\lesssim\n{\nabla_\xi\widehat h}_2+
 \left\V\frac{\widehat h}{|\xi|}\right\V_2\lesssim\n{|x|h}_2.
\end{equation*}
Using the weighted and unweighted $L^2$ bounds for $\mathcal R_j$, we get
\begin{align*}
 \n{\alpha_R\mathcal R_jh}_2
 &\leq\n{\alpha_R\mathcal R_j(\mathbf1_{\{|x|<R\}}h)}_2
 +\n{\alpha_R\mathcal R_j(\mathbf1_{\{|x|\geq R\}}h)}_2\\
 &\lesssim\frac{1}{R}\n{|x|h}_{2,|x|<R}+\n{h}_{2,|x|\geq R}
 \lesssim\n{\alpha_Rh}_2.
\end{align*}
Using
\begin{equation*}
 \pa_jf=\mathcal R_j|\nabla|f,\qquad
 |\nabla|f=-\sum_{j=1}^3\mathcal R_j\pa_jf,
\end{equation*}
we obtain the weighted norm equivalence
\begin{equation}\label{eq:pair norm}
 \n{b_RV_{\vec f}}_2\asymp\n{\alpha_R(\nabla f,g)}_2,\qquad
 \n{V_{\vec f}}_2^2=2\log2\,\n{\vec f}_{\cH}^2.
\end{equation}

We use the Fourier kernel $e^{-ix\cdot\xi}$ and write $p$ for the inverse Fourier
variable of $s$. By the free wave formula, we have
\begin{equation*}
 \mathcal F_x V_{S(-t)\vec f}(s,\xi)
 =s e^{its|\xi|}\big(\widehat g(s\xi)-is|\xi|\widehat f(s\xi)\big).
\end{equation*}
For smooth data supported in $\overline B_{|t|}$, the inverse Fourier transform in $s$
involves derivatives of the Dirac mass at
\begin{equation*}
 p=y\cdot\xi-t|\xi|,\qquad pt\leq|t||\xi|(|y|-|t|)\leq0
 \qquad(|y|\leq|t|).
\end{equation*}
By an approximation argument and the $L^2$ identity \eqref{eq:pair norm},
we obtain the Fourier support property
\begin{equation}\label{eq:four Fourier support}
 \supp\vec f\subset\overline B_{|t|}
 \quad\Longrightarrow\quad \supp\mathcal F_s^{-1}V_{S(-t)\vec f}
 \subset\{(p,x):pt\leq0\},
\end{equation}
where it suffices to consider $1<|x|<2$.

By Duhamel's formula and finite propagation, for $H_n>2$ we have
\begin{equation*}
 S(\pm H_n)(\vec F_n-\vec Z_n^\pm)=\vec U_n(\pm H_n)
 \qquad(r>H_n).
\end{equation*}
Thus, by the endpoint concentration \eqref{eq:direct tube},
\begin{equation*}
 \n{S(\pm H_n)(\vec F_n-\vec Z_n^\pm)}_{\cH(r>H_n)}
 \leq\n{\vec U_n(\pm H_n)}_{\cH(|x\mp\be H_n|>(1-|\be|)H_n)}=o(1).
\end{equation*}
Subtracting the exterior extension \eqref{eq:exterior extension definition}--\eqref{eq:exterior data extension},
by the Fourier support property \eqref{eq:four Fourier support} and the $L^2$ identity
\eqref{eq:pair norm}, we obtain
\begin{equation*}
 \n{\mathbf1_{\{\pm p>0\}}\mathcal F_s^{-1}(V_{\vec F_n}-V_{\vec Z_n^\pm})}_2=o(1).
\end{equation*}
For $R>0$, we have
\begin{equation*}
 b_R(s)=\int_0^\wq e^{-u}e^{iRsu}\,du,\qquad
 \mathcal F_s^{-1}(b_R V)(p,x)=\int_0^\wq e^{-u}(\mathcal F_s^{-1}V)(p+Ru,x)\,du.
\end{equation*}
Thus multiplication by $b_R$ preserves Fourier support in $p\leq0$.
By Plancherel's identity, we obtain
\begin{equation*}
 \lra{b_R(V_{\vec F_n}-V_{\vec Z_n^+}),V_{\vec F_n}-V_{\vec Z_n^-}}=o(1).
\end{equation*}
Taking real parts and using $\operatorname{Re}b_R=|b_R|^2$, we have
\begin{align*}
 \n{b_R V_{\vec F_n}}_2^2
 &\leq\n{b_R V_{\vec Z_n^+}}_2\n{V_{\vec F_n}-V_{\vec Z_n^-}}_2
 +\n{V_{\vec F_n}}_2\n{b_R V_{\vec Z_n^-}}_2+o(1)\\
 &\lesssim_{M,\be}\sum_\pm\n{b_R V_{\vec Z_n^\pm}}_2+o(1).
\end{align*}
Since $\alpha_R\leq\frac{2}{R}$ on $\supp(1-\chi)$, by Hardy's inequality
\eqref{eq:exterior Hardy Sobolev} and the norm equivalences \eqref{eq:kin weighted} and \eqref{eq:pair norm}, we have
\begin{equation}\label{eq:pair bound}
 m(R)^2\lesssim_{M,\be}R^{-2}+\limsup_n\sum_\pm\n{b_R V_{\vec Z_n^\pm}}_2.
\end{equation}

We now estimate the source terms in \eqref{eq:pair bound}.
Since $G_n(t)=0$ on $r\leq|t|$, by finite propagation for $|t|\leq a$
and conservation of the linear energy for $|t|>a$, we have
\begin{equation*}
 \n{S(-t)(0,G_n(t))}_{\cH(r>2a)}\leq\n{G_n(t)}_{2,r>a}\qquad(a>0).
\end{equation*}
We integrate the squares against $\frac{2a}{R^2}\,da$ on $(0,R)$.
By $\alpha_R\leq2\alpha_{2R}$, \eqref{eq:pair norm} and Minkowski's inequality, we obtain
\begin{align*}
 \n{b_R V_{\vec Z_n^\pm}}_2
 &\lesssim\n{\alpha_R G_n}_{L_t^1L_x^2}
 =\frac{1}{R}\left\V\int_0^R\mathbf1_{\{r>a\}}G_n\,da\right\V_{L_t^1L_x^2}\\
 &\leq\frac{1}{R}\int_0^R\n{\mathbf1_{\{r>a\}}G_n}_{L_t^1L_x^2}\,da.
\end{align*}
For $a\geq2$, the exterior Strichartz estimate \eqref{eq:exterior strichartz} implies
\begin{equation*}
 \limsup_n\n{\mathbf1_{\{r>a\}}G_n}_{L_t^1L_x^2}
 =\limsup_n\n{\mathbf1_{\{r>\max(a,|t|)\}}U_n}_{L_t^5L_x^{10}}^5\lesssim_{M,\be}m(a)^5.
\end{equation*}
Applying the reverse Fatou lemma with $\n{G_n}_{L_t^1L_x^2}\lesssim_{M,\be}1$
and using the estimate \eqref{eq:pair bound} for $m(R)$, we arrive at
\begin{equation}\label{eq:four m inequality}
 Rm(R)^2\lesssim_{M,\be}1+\int_1^R m(a)^5\,da\qquad(R\geq1).
\end{equation}
Since $m(a)\leq\ve$ for $a\geq1$, we have
\begin{align*}
 \int_1^R m(a)^5\,da
 &\leq\int_0^\wq\min\lr{\ve^2,\frac{1}{a}\sup_{1\leq r\leq R}r\,m(r)^2}^{\frac{5}{2}}\,da
 =\frac{5}{3}\ve^3\sup_{1\leq r\leq R}r\,m(r)^2,\\
 \sup_{1\leq a\leq R}a\,m(a)^2
 &\lesssim_{M,\be}1+\ve^3\sup_{1\leq a\leq R}a\,m(a)^2.
\end{align*}
Taking $\ve$ sufficiently small in terms of $M,\be$, we absorb the last term and obtain
\begin{equation*}
 m(R)\lesssim_{M,\be}R^{-\frac{1}{2}}.
\end{equation*}
Together with the cylinder estimates \eqref{eq:cylinder}--\eqref{eq:cylinder fixed},
this proves \eqref{eq:kin decay}.
\end{proof}

Before proving Lemma~\ref{lemma:kinetic ray}, we record a consequence of
finite speed of propagation and the small data theory.
Let $U_n$ solve \eqref{equ:energy critical wave equation} on $[-\ell_n,\ell_n]\times\R^3$,
where $\ell_n>0$. There exists a solution $\wt U_n$ on the same interval such that
\begin{equation}\label{eq:four annular gluing}
\begin{gathered}
\n{\vec U_n(0)}_{\cH(2\ell_n<\abs x<12\ell_n)}
 +\n{U_n(0)}_{L^6(2\ell_n<\abs x<12\ell_n)}=o(1)\\
 \Longrightarrow\quad
 \begin{cases}
 \wt U_n(t,x)=U_n(t,x)&(\abs t\leq\ell_n,\ \abs x<6\ell_n),\\
 \sup_{\abs t\leq\ell_n}
 \n{\overrightarrow{\wt{U}}_n(t)}_{\cH(\abs x>6\ell_n)}=o(1).
 \end{cases}
\end{gathered}
\end{equation}
Indeed, we choose a smooth radial cutoff $\chi_n$ satisfying
\begin{gather*}
 \mathbf1_{\{4\ell_n<|x|<8\ell_n\}}\leq\chi_n\leq\mathbf1_{\{2\ell_n<|x|<12\ell_n\}},
 \qquad\n{\nabla\chi_n}_\wq\lesssim\ell_n^{-1}.
\end{gather*}
By H\"older's inequality and the smallness assumption in \eqref{eq:four annular gluing},
we have
\begin{align*}
 \n{\chi_n\vec U_n(0)}_{\cH}
 &\lesssim\n{\vec U_n(0)}_{\cH(2\ell_n<|x|<12\ell_n)}
 +\n{U_n(0)}_{6,2\ell_n<|x|<12\ell_n}=o(1).
\end{align*}
By the small data estimate
\cite[\href{https://arxiv.org/abs/1601.02107v1}{Theorem~3~(a)}]{DKMscattering},
the solution with initial data $\chi_n\vec U_n(0)$ has $\cH$-norm $o(1)$ uniformly in time.
By finite propagation, it agrees with $U_n$ on $5\ell_n<\abs x<7\ell_n$
for $\abs t\leq\ell_n$. Gluing the two solutions at $\abs x=6\ell_n$, we obtain \eqref{eq:four annular gluing}.

\begin{proof}[Proof of Lemma~\ref{lemma:kinetic ray}]
If the local convergence \eqref{eq:comoving cylinders} fails, we pass to a subsequence
and apply a fixed scaling so that
\begin{equation*}
 \liminf_n K_n(1)>0.
\end{equation*}
By the endpoint dissipation estimate \eqref{eq:cylinder endpoint},
\begin{equation*}
 K_n(H_n)\longrightarrow0.
\end{equation*}
We set
\begin{equation*}
 m_*=\sup\left\{\limsup_{k\to\wq}a_{n_k}(0,R_k)^2:
 n_k\to\wq,\quad 1\leq R_k\leq H_{n_k},\quad K_{n_k}(R_k)\to0\right\},
\end{equation*}
By the energy bound \eqref{eq:direct tube energy}, the weighted norm equivalence
\eqref{eq:kin weighted} and the endpoint dissipation estimate \eqref{eq:cylinder endpoint},
we have
\begin{equation*}
 0\leq m_*\lesssim_M1.
\end{equation*}
By a diagonal argument, we pass to a subsequence and choose $32\ell_n\in[1,H_n]$ with
\begin{equation*}
 K_n(32\ell_n)\to0,\qquad a_n(0,32\ell_n)^2\to m_*.
\end{equation*}
By the monotonicity of $RK_n(R)^2$ in \eqref{eq:four cylinder weights},
\begin{gather*}
 0<\liminf_n K_n(1)^2,\qquad K_n(1)^2\leq32\ell_n K_n(32\ell_n)^2,\\
 \ell_n\to\wq,\qquad K_n(\ell_n)^2\leq32K_n(32\ell_n)^2=o(1).
\end{gather*}
By the monotonicity of $a_n(0,R)$ and the definition of $m_*$,
\begin{equation*}
 m_*\leq\liminf_n a_n(0,\ell_n)^2\leq\limsup_n a_n(0,\ell_n)^2\leq m_*.
\end{equation*}
For $|x|<16\ell_n$ we have $\alpha_{32\ell_n}\leq\frac{1}{2}\alpha_{\ell_n}$. Thus
\begin{equation}\label{eq:four annular choice}
\begin{aligned}
 &\int_{|x|<16\ell_n}\alpha_{\ell_n}^2
 \big(|\pa_{t,x}U_n|^2+U_n^6\big)(0,x)\,dx \leq \frac{4}{3}\big(a_n(0,\ell_n)^2-a_n(0,32\ell_n)^2\big)=o(1).
\end{aligned}
\end{equation}

We fix $\ve>0$ as in Lemma~\ref{lem:kin exterior decay} with $M$ replaced by $M+1$
to allow for the gluing. For large $n$, by continuity we have
\begin{gather*}
 r_n:=\min\{R\in[1,\ell_n]:a_n(0,R)^2\leq m_*+\ve^2\},\\
 r_n>1\quad\Longrightarrow\quad a_n(0,r_n)^2=m_*+\ve^2>m_*.
\end{gather*}
Thus $K_n(r_n)\to0$ along a subsequence with $r_n>1$ would contradict the definition
of $m_*$. Using also the lower bound on $K_n(1)$, we obtain
\begin{equation*}
 \liminf_n K_n(r_n)>0,\qquad
 \frac{r_n}{\ell_n}\leq\frac{K_n(\ell_n)^2}{K_n(r_n)^2}=o(1).
\end{equation*}
Since $\alpha_{\ell_n}=1$ for $\abs x\geq\ell_n$, the bound \eqref{eq:four annular choice}
allows us to apply \eqref{eq:four annular gluing} at scale $\ell_n$.
We denote the quantity $a_n$ in \eqref{eq:four cylinder weights} corresponding to $\wt U_n$
by $\widetilde a_n$.
By the energy bound \eqref{eq:direct tube energy} and the exterior smallness
in \eqref{eq:four annular gluing},
\begin{equation*}
 \sup_{|t|\leq\ell_n}\n{\overrightarrow{\wt U}_n(t)}_{\cH}\leq M+o(1).
\end{equation*}
Since $\abs{x-\be t},\abs t<R\leq\ell_n$ implies $\abs x<2\ell_n$,
by \eqref{eq:four annular gluing} we have
\begin{equation*}
 \frac{1}{R}\iint_{\substack{|t|<R\\|x-\be t|<R}}
 |(\pa_t+\be\cdot\nabla)\widetilde U_n|^2\,dx\,dt=K_n(R)^2
 \qquad(0<R\leq\ell_n).
\end{equation*}
By \eqref{eq:four annular choice} inside $B_{6\ell_n}$ and
\eqref{eq:four annular gluing} and the exterior Sobolev inequality
\eqref{eq:exterior Hardy Sobolev} outside, we obtain
\begin{align*}
 \widetilde a_n(0,\ell_n)^2&=o(1),\\
 \widetilde a_n(0,r_n)^2
 &=\int_{|x|<6\ell_n}(\alpha_{r_n}^2-\alpha_{\ell_n}^2)
 \big(|\pa_{t,x}U_n|^2+U_n^6\big)(0,x)\,dx+o(1)\\
 &\leq a_n(0,r_n)^2-a_n(0,\ell_n)^2+o(1)\leq\ve^2+o(1).
\end{align*}
For $0<\eta<1$, by \eqref{eq:four cylinder weights} and the cylinder estimate \eqref{eq:cylinder},
\begin{equation*}
 \max_{t=\pm\ell_n}\n{\overrightarrow{\wt U}_n(t)}_{\cH(|x-\be t|>\eta\ell_n)}
 \lesssim_{M,\be,\eta}\widetilde a_n(0,\ell_n)+K_n(\ell_n)=o(1).
\end{equation*}
Rescaling by
\begin{equation*}
 U_n(t,x)\mapsto\sqrt{r_n}\,\widetilde U_n(r_n t,r_n x),\qquad
 H_n\mapsto\frac{\ell_n}{r_n},
\end{equation*}
we obtain \eqref{eq:direct tube equation}--\eqref{eq:direct tube}, with $M$ replaced by $M+1$, and
\begin{equation}\label{eq:normalized cylinder}
 H_n\to\wq,\qquad\liminf_n K_n(1)>0,\qquad\limsup_n a_n(0,1)\leq\ve.
\end{equation}

We now apply the exterior decay estimate \eqref{eq:kin decay} to the normalized sequence
in \eqref{eq:normalized cylinder}.
With $\ga_\be$ and $S_\be$ as in \eqref{eq:four Lorentz coefficients}, we use the Lorentz coordinates
\begin{equation}\label{eq:kin lorentz map}
\begin{gathered}
 s=\ga_\be^{-1}t-\be\cdot z,\qquad z=S_\be y,\qquad V_n(s,z)=Y_n(t,y),\\
 \pa_s V_n=\ga_\be\pa_tY_n,\qquad
 \Lambda_z V_n=\Lambda_yY_n+(\be\cdot z)\pa_s V_n,\qquad ds\,dz=dt\,dy.
\end{gathered}
\end{equation}
By the Lorentz invariance of \eqref{eq:direct tube equation},
\begin{equation*}
 \pa_s^2V_n-\Delta_zV_n=V_n^5.
\end{equation*}
For $R\geq1$, we have
\begin{equation*}
 \{|s|,|z|<2R\}\subset\{|t|,|y|<5\ga_\be R\}.
\end{equation*}
By the weighted estimate \eqref{eq:kin weighted}, the exterior decay estimate
\eqref{eq:kin decay} and the Lorentz change of variables \eqref{eq:kin lorentz map}, we obtain
\begin{equation}\label{eq:kin lorentz}
\begin{aligned}
 &\limsup_n\iint_{|s|,|z|<2R}
 \lrs{|\pa_s V_n|^2+\frac{|\Lambda_z V_n|^2}{R^2}}\,dz\,ds\\
 &\qquad\lesssim_\be R\limsup_n\big(K_n(5\ga_\be R)^2+a_n^*(5\ga_\be R)^2\big)\lesssim1.
\end{aligned}
\end{equation}
For integers $b\geq4$ and $T\geq1$, we take $R=bT$.
We choose smooth cutoffs $\eta_T$ and $\chi_R$, with $\chi_R$ radial and nonincreasing, satisfying
\begin{gather*}
 \mathbf1_{[-T,T]}\leq\eta_T\leq\mathbf1_{[-2T,2T]},\qquad
 \mathbf1_{B_R}\leq\chi_R\leq\mathbf1_{B_{2R}},\\
 |\eta_T'|\lesssim T^{-1},\qquad|\nabla^j\chi_R|\lesssim R^{-j}
 \qquad(1\leq j\leq3).
\end{gather*}
We set $q_R=-z\cdot\nabla\chi_R\geq0$.
Testing the equation for $V_n$ against
\begin{equation*}
 \eta_T\lrs{\chi_R\Lambda_z V_n+\frac{1}{2}q_R V_n},
\end{equation*}
by an approximation argument and integration by parts, we derive the virial identity
\begin{equation}\label{eq:corrected virial}
\begin{aligned}
 &\iint\eta_T\chi_R |\pa_s V_n|^2+\iint\eta_T q_R\frac{|\nabla_\om V_n|^2}{|z|^2}\\
 &\quad=\iint\eta_T' \pa_s V_n\lrs{\chi_R\Lambda_z V_n+\frac{1}{2} q_R V_n}
 +\iint\eta_T q_R\lrs{|\pa_s V_n|^2+\frac{2}{3} V_n^6}\\
 &\qquad+\frac{1}{4}\iint\eta_T\Delta_z(\chi_R+q_R)V_n^2.
\end{aligned}
\end{equation}
Applying the Lorentz change of variables \eqref{eq:kin lorentz map} with $R=bT$, we obtain
\begin{equation*}
 |s|<2T,\quad R<|z|<2R\quad\Longrightarrow\quad
 |y|\geq\frac{|z|}{\ga_\be}>\frac{R}{\ga_\be},\quad |t|<5\ga_\be R.
\end{equation*}
By the exterior Sobolev inequality \eqref{eq:exterior Hardy Sobolev}, the weighted norm equivalence \eqref{eq:kin weighted}, the exterior decay estimate \eqref{eq:kin decay} and H\"older's inequality, we have
\begin{equation}\label{eq:virial annular}
\begin{aligned}
 \limsup_n\iint_{\substack{|s|<2T\\R<|z|<2R}}|V_n|^6\,dz\,ds
 &\lesssim_\be R\limsup_n a_n^*(5\ga_\be R)^6\lesssim_\be R^{-2},\\
 \limsup_n\frac{1}{R^2}\iint_{\substack{|s|<2T\\R<|z|<2R}}V_n^2\,dz\,ds
 &\lesssim_\be R^{-2}(TR^3)^{\frac{2}{3}}(R^{-2})^{\frac{1}{3}}=b^{-\frac{2}{3}}.
\end{aligned}
\end{equation}
By the bound \eqref{eq:kin lorentz} and a diagonal argument, we pass to a subsequence
such that
\begin{equation*}
 I(T):=\lim_{n\to\wq}\iint_{|s|,|z|<T}|\pa_s V_n|^2\,dz\,ds
\end{equation*}
exists for every integer $T\geq1$. In particular,
\begin{equation*}
 \lim_{n\to\wq}\iint_{T<\max(|s|,|z|)<2bT}|\pa_s V_n|^2\,dz\,ds=I(2bT)-I(T).
\end{equation*}
By the choice of $\eta_T$ and $\chi_R$,
\begin{gather*}
 \supp\eta_T'\subset\{T\leq |s|\leq2T\},\\
 \supp q_R\cup\supp\Delta_z(\chi_R+q_R)\subset\{R\leq|z|\leq2R\},
 \qquad|\Delta_z(\chi_R+q_R)|\lesssim R^{-2}.
\end{gather*}
Dropping the nonnegative angular term in the virial identity \eqref{eq:corrected virial}
and applying Cauchy--Schwarz, the Lorentz-coordinate bound \eqref{eq:kin lorentz}
and the annular estimates \eqref{eq:virial annular}, we derive
\begin{equation}\label{eq:virial contradiction}
 I(T)\lesssim_{M,\be} b\sqrt{I(2bT)-I(T)}+I(2bT)-I(T)+(bT)^{-2}+b^{-\frac{2}{3}}.
\end{equation}
By the monotonicity of $I$ and the uniform bound \eqref{eq:kin lorentz}, we have, for each fixed $b$,
\begin{equation*}
 \lim_{T\to\wq}\big(I(2bT)-I(T)\big)=0.
\end{equation*}
Letting $T\to\wq$ and then $b\to\wq$ in \eqref{eq:virial contradiction}, we conclude that $I\equiv0$.
On the other hand, by the Lorentz change of variables \eqref{eq:kin lorentz map} and the lower bound in \eqref{eq:normalized cylinder}, for $T\geq2\ga_\be$, we have
\begin{equation*}
 I(T)\geq\ga_\be^2\liminf_n\iint_{|t|,|y|<1}|\pa_tY_n|^2\,dy\,dt=\ga_\be^2\liminf_n K_n(1)^2>0,
\end{equation*}
a contradiction. This completes the proof of Lemma~\ref{lemma:kinetic ray}.
\end{proof}

\subsection{Proof of Theorem~\ref{thm:soliton resolution along a prescribed sequence}}\label{sec:four full}
By Proposition~\ref{cor:uniform localization near the rays}, it suffices to establish
soliton resolution near each ray. We identify the weak profiles in
Lemma~\ref{lem:weak on ray}, determine their total mass in Lemma~\ref{lem:six on ray}
and prove that the remainder tends to zero in $\cH$ in Lemma~\ref{lem:spatial on ray}.

For $1\leq g\leq d$, we set
\begin{gather*}
 \be=\be_g,\qquad f(t,z)=\chi_g\lrs{\be+\frac{S_\be^{-1}z}{t}}u(t,\be t+S_\be^{-1}z),
\end{gather*}
where $\chi_g$ is given by \eqref{eq:ray cutoffs}.

\begin{lemma}[Identification of weak profiles]\label{lem:weak on ray}
Let $t_n\to\wq$, $\la_n>0$ and $z_n\in\R^3$. Suppose that
\begin{equation*}
 \sqrt{\la_n}\,f(t_n,z_n+\la_n\cdot)\rightharpoonup Q\ne0
 \quad\text{in }\dot H^1.
\end{equation*}
Then
\begin{equation}\label{eq:profile P}
 \la_n+\abs{z_n}=o(t_n),\qquad -\Delta Q=Q^5\quad\text{in }\R^3.
\end{equation}
\end{lemma}
\begin{proof}
By the cutoff properties \eqref{eq:ray cutoffs} and the interior decay
\eqref{eq:interior away}, we have
\begin{equation}\label{eq:ray cutoff bounds}
 \n{\nabla f(t)}_2\lesssim1,\qquad
 \n{f(t)}_{6,\abs z>\eta t}=o(1)\quad(\eta>0).
\end{equation}
For $R>0$ with $\n Q_{2,B_R}>0$, by weak lower semicontinuity, H\"older's inequality
and the estimates \eqref{eq:ray cutoff bounds}, we have for any $\eta>0$,
\begin{align*}
 0<\n Q_{2,B_R}
 &\leq\liminf_n\n{\sqrt{\la_n}f(t_n,z_n+\la_n\cdot)}_{2,B_R}\\
 &\lesssim\liminf_n
 \left|B_R\cap B\lrs{-\frac{z_n}{\la_n},\frac{\eta t_n}{\la_n}}\right|^{\frac{1}{3}}.
\end{align*}
Thus, for all sufficiently large $n$,
\begin{equation*}
 \la_n\lesssim_Q\eta t_n,\qquad \abs{z_n}\leq\eta t_n+R\la_n.
\end{equation*}
Letting $\eta\downarrow0$, we obtain $\la_n+\abs{z_n}=o(t_n)$.

We choose $\de>0$ such that
\begin{equation*}
 \overline B(\be,16\de)\subset B_1\setminus\{\be_h:h\ne g\},
\end{equation*}
and set
\begin{equation*}
 a_n=\be t_n+S_\be^{-1}z_n,\qquad
 H_n=\frac{\de t_n}{\la_n}\to\wq.
\end{equation*}
For $0<\eta<1$ and all sufficiently large $n$, we have
\begin{gather*}
 \abs{\tau}\leq H_n,\qquad \abs y<12H_n,\qquad\abs{y-\be\tau}>\eta H_n\\
 \Longrightarrow\quad
 \frac{\eta\de}{2}<\lrv{\frac{a_n+\la_n y}{t_n+\la_n\tau}-\be}<16\de.
\end{gather*}
Taking $\tau=0$, by the interior decay \eqref{eq:interior away}, we obtain
\begin{align*}
 &\n{\vec u(t_n)}_{\cH(2\de t_n<\abs{x-a_n}<12\de t_n)} +\n{u(t_n)}_{6,2\de t_n<\abs{x-a_n}<12\de t_n}=o(1).
\end{align*}
By scale invariance and the annular gluing construction
\eqref{eq:four annular gluing}, we obtain a solution $U_n$ such that
\begin{gather*}
 \Box U_n=U_n^5\quad\text{on }[-H_n,H_n]\times\R^3,\qquad \sup_n\sup_{\abs{\tau}\leq H_n}\n{\vec U_n(\tau)}_\cH<\wq,\\
 U_n(\tau,y)=\sqrt{\la_n}\,u(t_n+\la_n\tau,a_n+\la_n y)
 \quad(\abs{\tau}\leq H_n,\ \abs y<6H_n),\\
 \sup_{\abs{\tau}\leq H_n}\n{\vec U_n(\tau)}_{\cH(\abs y>6H_n)}=o(1).
\end{gather*}
By the interior decay \eqref{eq:interior away} at $t=t_n\pm\la_n H_n$,
we obtain for $0<\eta<1$,
\begin{align*}
 &\max_{\tau=\pm H_n}\n{\vec U_n(\tau)}_{\cH(\abs{y-\be\tau}>\eta H_n)}\\
 &\quad\leq\max_{\tau=\pm H_n}
 \n{\vec U_n(\tau)}_{\cH(\abs y<6H_n,\ \abs{y-\be\tau}>\eta H_n)}\\
 &\qquad+\sup_{\abs{\tau}\leq H_n}\n{\vec U_n(\tau)}_{\cH(\abs y>6H_n)}=o(1).
\end{align*}
For $T,R>0$, we integrate along the lines $y+\be\tau$.
By the cutoff properties \eqref{eq:ray cutoffs} and Cauchy--Schwarz, we get
\begin{align*}
 &\sup_{\abs{\tau}\leq T}\n{U_n(\tau,\cdot+\be\tau)-Q(S_\be\cdot)}_{2,B_R}\\
 &\quad\leq\n{\sqrt{\la_n}f(t_n,z_n+\la_n S_\be\cdot)-Q(S_\be\cdot)}_{2,B_R}\\
 &\qquad+\sqrt T\n{(\pa_\tau+\be\cdot\nabla_y)U_n}_{L^2([-T,T]\times B_{R+T})}\\
 &\quad=o(1),
\end{align*}
where the two terms tend to zero by Rellich compactness and the comoving derivative
estimate \eqref{eq:comoving cylinders} in Lemma~\ref{lemma:kinetic ray}, respectively.
By interpolation with the uniform $L^6$ bound, we get
\begin{equation*}
 U_n(\tau,y)\longrightarrow Q(S_\be(y-\be\tau))
 \quad\text{in }L^5_{\mathrm{loc}}(\R^{1+3}).
\end{equation*}
Passing to the limit in $\Box U_n=U_n^5$ in distributions and using
the Lorentz map \eqref{equ:Lorentz map}, we derive
\begin{gather*}
 \Box[Q(S_\be(y-\be\tau))]=Q(S_\be(y-\be\tau))^5,\\
 -\operatorname{div}\lrs{S_\be(I-\be\otimes\be)S_\be\nabla Q}=-\Delta Q=Q^5.\qedhere
\end{gather*}
\end{proof}

We next determine the total mass of the profiles.

\begin{lemma}[The $L^6$ mass on a ray]\label{lem:six on ray}
We have
\begin{equation}\label{eq:total mass on a ray}
 \lim_{t\to\wq}\frac{1}{3}\n{f(t)}_6^6
 =\lim_{t\to\wq}\frac{\ga_\be}{3}
 \left\V\chi_g\lrs{\frac{\cdot}{t}}u(t)\right\V_6^6=M_g.
\end{equation}
\end{lemma}
\begin{proof}
Given $t_n\to\wq$, by the gradient bound \eqref{eq:ray cutoff bounds}
and the identification of weak profiles \eqref{eq:profile P},
we apply Lemma~\ref{lemma:Struwe decomposition on the sphere}\textup{(i)}.
Passing to a subsequence and using the $L^6$ splitting \eqref{equ:scalar defect}
and the mass identity \eqref{equ:mass,Q}, we obtain
\begin{equation}\label{eq:spatial weak dec}
\begin{gathered}
 f(t_n)=\sum_{j=1}^{J_g}\la_{j,n}^{-\frac{1}{2}}
 Q_j\lrs{\frac{\cdot-z_{j,n}}{\la_{j,n}}}+r_n,\qquad \n{r_n}_6=o(1),\\
 \la_{j,n}+\abs{z_{j,n}}=o(t_n),\qquad Q_j\in\Sigma,\qquad \frac{1}{3}\n{f(t_n)}_6^6=\sum_{j=1}^{J_g}\m(Q_j)+o(1),
\end{gathered}
\end{equation}
where the parameters satisfy \eqref{equ:orthogonality of the parameters}.

By continuity of $t\mapsto\n{f(t)}_6^6$, the intermediate value theorem
and the mass splitting \eqref{eq:spatial weak dec}, we have
\begin{equation}\label{eq:ray mass limits}
\begin{aligned}
 &\frac{1}{3}\lrc{\liminf_{t\to\wq}\n{f(t)}_6^6,\limsup_{t\to\wq}\n{f(t)}_6^6}\\
 &\qquad\subset\bigcup_{J\geq0}\lr{\sum_{j=1}^J\m(Q_j):Q_j\in\Sigma}.
\end{aligned}
\end{equation}
By the countability of the stationary masses in
Lemma~\ref{lemma:local constancy of mass}\textup{(i)} and the inclusion
\eqref{eq:ray mass limits}, we obtain
\begin{equation*}
 \liminf_{t\to\wq}\n{f(t)}_6^6=\limsup_{t\to\wq}\n{f(t)}_6^6.
\end{equation*}
We now take the sequence $t_n\to\wq$ satisfying \eqref{eq:ray initial soliton decomposition}
obtained in the proof of Proposition~\ref{prop:uniqueness and integrated dissipation}.
By the parameter limits \eqref{equ:separation of parameters,intro},
the parameter orthogonality \eqref{equ:orthogonality of the parameters},
the cutoff properties \eqref{eq:ray cutoffs} and free wave decay \eqref{eq:free decay}, we have
\begin{align*}
 \frac{1}{3}\lim_{t\to\wq}\n{f(t)}_6^6
 &=\frac{\ga_\be}{3}\lim_{n\to\wq}
 \left\V\chi_g\lrs{\frac{\cdot}{t_n}}u(t_n)\right\V_6^6\\
 &=\frac{\ga_\be}{3}\sum_{j:\be^j=\be}\n{Q_j(S_\be\cdot)}_6^6 =\sum_{j:\be^j=\be}\m(Q_j)=M_g,
\end{align*}
where we used the traveling wave identities \eqref{equ:traveling wave,energy and momentum}
and the mass identity \eqref{equ:uniqueness of the total mass at each velocity}.
\end{proof}

We now use the mass identity \eqref{eq:total mass on a ray} to control the remainder in $\cH$.

\begin{lemma}[Soliton resolution near a single ray]\label{lem:spatial on ray}
Every sequence $t_n\to\wq$ has a subsequence along which
\begin{equation}\label{eq:one ray resolution}
\begin{gathered}
 \chi_g\lrs{\frac{\cdot}{t_n}}\vec u(t_n)
 =\sum_{j=1}^{J_g}\T_{\la_{j,n},a_{j,n},\be}Q_j+o_\cH(1),\\
 \la_{j,n}+\abs{a_{j,n}-\be t_n}=o(t_n),\qquad Q_j\in\Sigma,\qquad \sum_{j=1}^{J_g}\m(Q_j)=M_g,
\end{gathered}
\end{equation}
where the parameters satisfy \eqref{equ:orthogonality of the parameters}.
\end{lemma}
\begin{proof}
We pass to a subsequence satisfying the spatial decomposition \eqref{eq:spatial weak dec}.
By the mass splitting \eqref{eq:spatial weak dec} and the mass identity
\eqref{eq:total mass on a ray}, we have
\begin{equation*}
 \sum_{j=1}^{J_g}\m(Q_j)=M_g.
\end{equation*}
Using the scalar defect identity \eqref{equ:scalar defect}, completing the square
and changing variables to $z=S_\be(x-\be t_n)$, we obtain
\begin{equation}\label{eq:two remainders}
\begin{aligned}
 &\n{\nabla r_n}_2^2+\ga_\be
 \left\V\chi_g\lrs{\frac{\cdot}{t_n}}u_t(t_n)
 +\be\cdot\nabla\lrc{\chi_g\lrs{\frac{\cdot}{t_n}}u(t_n)}\right\V_2^2\\
 &\qquad=2\ga_\be(E-\be\cdot P)
 \lrs{\chi_g\lrs{\frac{\cdot}{t_n}}\vec u(t_n)}
 -\frac{2}{3}\n{f(t_n)}_6^6+o(1)\\
 &\qquad=2M_g-\frac{2}{3}\n{f(t_n)}_6^6+o(1)=o(1),
\end{aligned}
\end{equation}
where we used the energy and momentum limit \eqref{eq:energy momentum on each ray},
$\ga_\be^2(1-\abs\be^2)=1$ in \eqref{equ:Lorentz map}
and the mass identity \eqref{eq:total mass on a ray}.

We set
\begin{gather*}
 a_{j,n}=\be t_n+S_\be^{-1}z_{j,n},\qquad \la_{j,n}+\abs{a_{j,n}-\be t_n}\leq\la_{j,n}+\abs{z_{j,n}}=o(t_n).
\end{gather*}
By the spatial decomposition \eqref{eq:spatial weak dec}, the remainder estimate
\eqref{eq:two remainders} and the traveling wave data \eqref{equ:traveling wave,initial data},
we obtain
\begin{align*}
 \chi_g\lrs{\frac{\cdot}{t_n}}\vec u(t_n)
 &=\lrs{\chi_g\lrs{\frac{\cdot}{t_n}}u(t_n),
 -\be\cdot\nabla\lrc{\chi_g\lrs{\frac{\cdot}{t_n}}u(t_n)}}+o_\cH(1)\\
 &=\sum_{j=1}^{J_g}\T_{\la_{j,n},a_{j,n},\be}Q_j+o_\cH(1).
\end{align*}
Since
\begin{equation*}
 \abs{a_{i,n}-a_{j,n}}=\abs{S_\be^{-1}(z_{i,n}-z_{j,n})}
 \asymp_\be\abs{z_{i,n}-z_{j,n}},
\end{equation*}
the parameters satisfy \eqref{equ:orthogonality of the parameters}.
\end{proof}

\begin{proof}[Proof of Theorem~\ref{thm:soliton resolution along a prescribed sequence}]
We take $(\be_g,M_g)_{g=1}^d$ from Proposition~\ref{prop:uniqueness and integrated dissipation}.
Given $t_n\to\wq$, we pass to a common subsequence in Lemma~\ref{lem:spatial on ray}
for all $1\leq g\leq d$. Substituting the decompositions \eqref{eq:one ray resolution}
into the cutoff decomposition \eqref{eq:cutoff decomposition on rays}, we obtain
\begin{align*}
 \vec u(t_n)-\vec v(t_n)
 &=\sum_{g=1}^d\chi_g\lrs{\frac{\cdot}{t_n}}\vec u(t_n)+o_\cH(1)\\
 &=\sum_{g=1}^d\sum_{j=1}^{J_g}\T_{\la_{g,j,n},a_{g,j,n},\be_g}Q_{g,j}
 +o_\cH(1).
\end{align*}
By the parameter limits in \eqref{eq:one ray resolution}, we have for $g\ne h$,
\begin{equation*}
 \frac{\abs{a_{g,j,n}-a_{h,k,n}}}{\la_{g,j,n}}
 =\frac{t_n}{\la_{g,j,n}}\lrs{\abs{\be_g-\be_h}+o(1)}\longrightarrow\wq.
\end{equation*}
Together with the parameter orthogonality \eqref{equ:orthogonality of the parameters}
on each ray, we obtain
\eqref{equ:profile decomposition,masses}--\eqref{equ:separation of parameters,intro}.

When $d=0$, the cutoff decomposition \eqref{eq:cutoff decomposition on rays}
gives \eqref{equ:profile decomposition,masses} with $J=0$.
Uniqueness up to permutation follows from the mass identity
\eqref{equ:uniqueness of the total mass at each velocity}.

By \eqref{equ:bounded mass class}, we have
\begin{equation*}
 u\in\Reach_B,\qquad B=1+\sum_{g=1}^d M_g.\qedhere
\end{equation*}
\end{proof}

\section{Uniqueness of conformal orbits}\label{section:Uniqueness of Conformal Orbits}
Under Conjecture~\ref{conj:isolation of stationary conformal orbits},
we now use Theorem~\ref{thm:soliton resolution along a prescribed sequence}
to prove Proposition~\ref{prop:selection of the conformal orbits},
which shows that the list of conformal orbits at each velocity
is also unique up to permutation.

\begin{proof}[\textbf{Proof of Proposition~\ref{prop:selection of the conformal orbits}}]
For the canonical free wave $v$ of $u$, we set
\begin{equation*}
 f_g(t)=\Big(\chi_g\lrs{\frac{\cdot}{t}}(u-v)(t)\Big)\circ S_{\be_g}^{-1},
\end{equation*}
where $1\leq g\leq d$ and $\chi_g$ is given by \eqref{eq:ray cutoffs}.

For any decomposition \eqref{equ:profile decomposition,masses}, by the parameter limits
\eqref{equ:separation of parameters,intro} and the cutoff properties
\eqref{eq:ray cutoffs}, we have
\begin{gather*}
 \chi_g\lrs{\frac{a_{j,n}+\la_{j,n}\cdot}{t_n}}
 \longrightarrow\mathbf1_{\{\be^j=\be_g\}}\quad\text{in }C^\wq_{\mathrm{loc}},\\
 \left\V\nabla\Big[\chi_g\lrs{\frac{a_{j,n}+\la_{j,n}\cdot}{t_n}}\Big]\right\V_3
 =\n{\nabla\chi_g}_3.
\end{gather*}
By H\"older's and Sobolev's inequalities and an approximation argument, we derive
\begin{equation}\label{eq:cutoff estimate at a fixed velocity}
 \left\V\lrc{\chi_g\lrs{\frac{a_{j,n}+\la_{j,n}\cdot}{t_n}}
 -\mathbf1_{\{\be^j=\be_g\}}}Q_j(S_{\be^j}\cdot)\right\V_{\dot H^1}
 =o(1).
\end{equation}
By the traveling wave data \eqref{equ:traveling wave,initial data}
and the cutoff estimate \eqref{eq:cutoff estimate at a fixed velocity},
we get from \eqref{equ:profile decomposition,masses}
\begin{equation*}
 f_g(t_n)=\sum_{j:\,\be^j=\be_g}\la_{j,n}^{-\frac12}
 Q_j\lrs{\frac{\cdot-S_{\be_g}a_{j,n}}{\la_{j,n}}}
 +o_{\dot H^1}(1).
\end{equation*}
By the conformal action \eqref{equ:conformal action in Euclidean coordinates}
and the parameter separation \eqref{equ:separation of parameters,intro},
we obtain after relabeling
\begin{equation}\label{equ:profile decomposition at a fixed velocity}
\begin{aligned}
 f_g(t_n)&=\sum_{j=1}^J\rho(h_{j,n})P_j+o_{\dot H^1}(1),\\
 P_j&\in\Sigma,\qquad\sum_{j=1}^J\m(P_j)=M_g\leq B,\\
 h_{j,n}(x)&=S_{\be_g}a_{j,n}+\la_{j,n}x,\qquad
 h_{j,n}^{-1}h_{k,n}\to\wq\quad(j\ne k).
\end{aligned}
\end{equation}
Among all decompositions \eqref{equ:profile decomposition at a fixed velocity},
we choose one with the fewest profiles and denote them by $Q_1,\ldots,Q_m$.
We set
\begin{equation}\label{equ:distance to sums of conformal transforms}
\begin{gathered}
 d_g(t)=\inf_{g_1,\ldots,g_m\in\G}
 \left\V f_g(t)-\sum_{i=1}^m\rho(g_i)Q_i\right\V_{\dot H^1},\\
 m\leq J,\qquad\liminf_{t\to\wq}d_g(t)=0.
\end{gathered}
\end{equation}
By Conjecture~\ref{conj:isolation of stationary conformal orbits},
the stereographic correspondence \eqref{equ:stereographic covariance}
and the quotient metric \eqref{equ:distance between conformal orbits},
there exists $\de>0$ such that
\begin{equation}\label{equ:isolation of the conformal orbits}
\begin{gathered}
 0<\de<\n{W}_{\dot H^1},\qquad \lr{[P]\in\Mod_B:d_\G([P],[Q_i])\leq\de}=\{[Q_i]\}
 \quad(1\leq i\leq m).
\end{gathered}
\end{equation}

For any decomposition \eqref{equ:profile decomposition at a fixed velocity}
with $\liminf_n d_g(t_n)<\de$, by the definition
\eqref{equ:distance to sums of conformal transforms}, we pass to a subsequence
and choose $g_{i,n}\in\G$ such that
\begin{gather*}
 \left\V f_g(t_n)-\sum_{i=1}^m\rho(g_{i,n})Q_i\right\V_{\dot H^1}<\de,\\
 \lim_{n\to\wq}h_{j,n}^{-1}g_{i,n}\in\G\cup\{\wq\}
 \quad(1\leq j\leq J,\ 1\leq i\leq m).
\end{gather*}
By the decomposition \eqref{equ:profile decomposition at a fixed velocity},
the conformal orthogonality \eqref{equ:conformal orthogonality}
and weak lower semicontinuity of the norm, we have
\begin{align*}
 &h_{j,n}^{-1}g_{i,n}\to\wq\quad(1\leq i\leq m)\\
 &\quad\Longrightarrow\quad
 \rho(h_{j,n}^{-1})\lrs{f_g(t_n)-\sum_{i=1}^m\rho(g_{i,n})Q_i}
 \rightharpoonup P_j\quad\text{in }\dot H^1\\
 &\quad\Longrightarrow\quad\n{P_j}_{\dot H^1}\leq\de<\n{W}_{\dot H^1},
\end{align*}
contrary to the mass identity \eqref{equ:mass,Q}
and the ground-state bound \eqref{equ:ground state mass bound}.

Thus, for each $j$, at least one sequence $h_{j,n}^{-1}g_{i,n}$ converges in $\G$.
By the parameter separation \eqref{equ:profile decomposition at a fixed velocity},
for each $i$, at most one sequence $h_{j,n}^{-1}g_{i,n}$ converges in $\G$.
By the minimality of $m$ in \eqref{equ:distance to sums of conformal transforms}, we obtain
\begin{equation*}
 m\leq J\leq m.
\end{equation*}
After relabeling, we have
\begin{gather*}
 J=m,\qquad h_{j,n}^{-1}g_{j,n}\to g_j\in\G,\qquad h_{j,n}^{-1}g_{i,n}\to\wq\quad(i\ne j).
\end{gather*}
By the conformal orthogonality \eqref{equ:conformal orthogonality}, we obtain
\begin{equation*}
 \rho(h_{j,n}^{-1})\lrs{f_g(t_n)-\sum_{i=1}^m\rho(g_{i,n})Q_i}
 \rightharpoonup P_j-\rho(g_j)Q_j\quad\text{in }\dot H^1.
\end{equation*}
By weak lower semicontinuity of the norm and the quotient metric
\eqref{equ:distance between conformal orbits}, we have
\begin{equation*}
 d_\G([P_j],[Q_j])\leq\n{P_j-\rho(g_j)Q_j}_{\dot H^1}\leq\de.
\end{equation*}
The profiles $P_j$ are independent of $n$. Combining the isolation condition
\eqref{equ:isolation of the conformal orbits} with the decomposition
\eqref{equ:profile decomposition at a fixed velocity}, we obtain on the original sequence
\begin{equation}\label{equ:matching of the conformal orbits}
\begin{aligned}
 \liminf_{n\to\wq}d_g(t_n)<\de
 &\quad\Longrightarrow\quad J=m,\qquad [P_j]=[Q_j]\quad(1\leq j\leq m)\\
 &\quad\Longrightarrow\quad d_g(t_n)\to0.
\end{aligned}
\end{equation}

By H\"older's and Sobolev's inequalities and an approximation argument,
we have $f_g\in C((0,\wq),\dot H^1)$.
By the definition \eqref{equ:distance to sums of conformal transforms}, we obtain
\begin{equation*}
 \abs{d_g(t)-d_g(s)}\leq\n{f_g(t)-f_g(s)}_{\dot H^1}.
\end{equation*}
By the intermediate value theorem and
\eqref{equ:distance to sums of conformal transforms}, we have
\begin{equation*}
 \limsup_{t\to\wq}d_g(t)>0
 \quad\Longrightarrow\quad
 \exists\,t_n\to\wq,\qquad 0<\lim_{n\to\wq}d_g(t_n)<\de.
\end{equation*}
Applying Theorem~\ref{thm:soliton resolution along a prescribed sequence}
and the matching criterion \eqref{equ:matching of the conformal orbits}
along a subsequence, we obtain
\begin{equation*}
 \lim_{n\to\wq}d_g(t_n)=0,
\end{equation*}
a contradiction. Thus,
\begin{equation*}
 \lim_{t\to\wq}d_g(t)=0.
\end{equation*}
Applying the matching criterion \eqref{equ:matching of the conformal orbits}
to every decomposition \eqref{equ:profile decomposition at a fixed velocity},
we complete the proof.
\end{proof}

\section{Construction of a solution oscillating along a stationary arc}\label{section:Construction of a Solution Oscillating along a Stationary Arc}

In this section, we aim to prove
Proposition~\ref{prop:construction of a solution oscillating along a stationary arc}.
Based on the linear estimates in Section~\ref{sec:Correction at a Fixed Frequency}
and the incident waves in Section~\ref{sec:Choice of the Incident Waves},
we construct an approximate solution in Section~\ref{sec:Construction of the Approximate Solution}
and then correct it to an exact solution in Section~\ref{sec:Correction to an Exact Wave}.\footnote{We refer to Pillai \cite[Theorem~1.1 and Remark~3]{Pillai} for oscillatory scales of the radial ground state, to \cite{Topping} for harmonic map heat flow and to \cite[Theorem~1.7]{EM} for wave maps.}

Fix an interior point $a_c$ of the arc in
Proposition~\ref{prop:construction of a solution oscillating along a stationary arc}
and denote its spherical representatives by $q(a)$.
By the analytic regularity \eqref{equ:stationary regularity}, we have
\begin{equation*}
 a\mapsto q(a)\in H^k(\Sthree)
 \quad\text{real analytic for every }k\geq1.
\end{equation*}
We choose $p\in\Sthree$ with $q(a_c,p)\ne0$ and let $\pi$ be
the inverse stereographic projection with pole $p$.
We normalize the representatives in \eqref{equ:stereographic covariance}
by setting, for $a$ near $a_c$,
\begin{gather*}
 \sigma(a)=\frac{q(a,p)}{q(a_c,p)}>0,\qquad
 \Om(x)=\frac{2}{1+\abs x^2},\\
 Q(a,x)=\sigma(a)\Om(\sigma(a)^2x)^{\frac{1}{2}}
 q(a,\pi(\sigma(a)^2x)).
\end{gather*}
By the norm identity in \eqref{equ:stereographic covariance}, the continuity of
$q(a)$ and $\sigma(a)$ and the strong continuity of dilations in $\dot H^1$,
we have $Q\in C(I,\dot H^1)$.
By the stereographic expansion \cite[(3.3)]{CHS} and the analytic regularity
\eqref{equ:stationary regularity}, we have
\begin{equation*}
 Q(a,x)=\frac{c_\wq}{r}+O(r^{-2}),\qquad
 \pa_a^jQ(a,x)=O_j(r^{-2})\quad(j\geq1),
\end{equation*}
where $r=\abs x$ and $c_\wq=\sqrt{2}\,q(a_c,p)$.

For $0<\ep\ll1$ and $t\gg1$, we set
\begin{equation}\label{equ:arc parameters}
 a(t)=a_c+\ep\sin(\log\log t),\quad Q(t,x)=Q(a(t),x),\quad
 \de(t)=\frac{1}{\sqrt{\log t}}.
\end{equation}
By the chain rule and \eqref{equ:arc parameters}, we have
\begin{equation}\label{equ:decay estimates,Q}
\begin{gathered}
 t^j\abs{\pa_t^ja(t)}\lesssim_j\ep\de(t)^2,\qquad
 \abs Q\lesssim\frac{1}{\lra r},\\
 \abs{\pa_t^jQ}\lesssim_j\frac{\de(t)^2}{t^j\lra r^2}
 \qquad(j\geq1),\\
 \n{Q_{tt}}_2+\frac{1}{t}\n{Q_t}_2\lesssim\frac{\de(t)^2}{t^2}.
\end{gathered}
\end{equation}

\subsection{Correction at a fixed frequency}\label{sec:Correction at a Fixed Frequency}
In this subsection, we establish the linear estimates in
Lemma~\ref{lemma:correction at a fixed frequency} for the construction in
Sections~\ref{sec:Choice of the Incident Waves}--\ref{sec:Correction to an Exact Wave}.

We set
\begin{equation*}
 V=5Q^4,\qquad K_Q=\ker_{\dot H^1}(-\Delta-V).
\end{equation*}
By conformal covariance \eqref{equ:stereographic covariance} and
the kernel characterization \eqref{equ:linearized stationary operator}, we have
\begin{gather*}
 K_{q(a)}=\ker_{H^1(\Sthree)}\lrs{-\Delta_{g_0}+\frac34-5q(a)^4},\\
 \zeta\in K_Q\quad\Longleftrightarrow\quad
 \zeta(x)=\sigma(a)\Om(\sigma(a)^2x)^{\frac{1}{2}}\vp(\pi(\sigma(a)^2x))
 \quad\text{for some }\vp\in K_{q(a)}.
\end{gather*}
By Proposition~\ref{prop:construction of a solution oscillating along a stationary arc}, we have
\begin{equation*}
 \dim K_{q(a)}=\dim K_Q=m+1.
\end{equation*}
By \cite[Proposition~3.1(b) and Lemma~3.8]{DKMcompact} and the normalization of $Q$, we have
\begin{gather*}
 Z_0=-\frac{2}{c_\wq}\lrs{x\cdot\nabla Q+\frac{Q}{2}}\in K_Q,\qquad
 Z_0=\frac{1}{r}+O(r^{-2}),\\
 0\ne\pa_{x_1}Q\in K_Q\cap L^2,\qquad m\geq1.
\end{gather*}
By the smooth spectral projection onto $K_{q(a)}$ and the expansion at $p$,
we choose $Z_1,\ldots,Z_m$ depending smoothly on $a$ such that
\begin{equation}\label{equ:Jacobi asymptotics}
\begin{gathered}
 K_Q=\operatorname{span}\{Z_0\}\oplus(K_Q\cap L^2),\qquad
 K_Q\cap L^2=\operatorname{span}\{Z_1,\ldots,Z_m\},\\
 \pa_a^\ell\lrs{Z_j-\frac{\delta_{0j}}{r}}=O_\ell(r^{-2})
 \qquad(0\leq j\leq m,\ \ell\geq0).
\end{gathered}
\end{equation}
We write $\vec Z=(Z_0,\ldots,Z_m)$ and $\vec Z^{\,*}f=(\int Z_jf)_{j=0}^m$.
By $-\Delta Z_j=VZ_j$, we have
\begin{equation}\label{equ:Jacobi projections}
\begin{gathered}
 \vec Z^{\,*}V\vec Z=\big(\lra{Z_i,Z_j}_{\dot H^1}\big)_{ij}>0,\\
 \Pi=V\vec Z(\vec Z^{\,*}V\vec Z)^{-1}\vec Z^{\,*},\qquad
 \vec Z^{\,*}\Pi=\vec Z^{\,*},\qquad \Pi V\vec Z=V\vec Z.
\end{gathered}
\end{equation}

We set
\begin{gather*}
 G_\nu f(x)=\int_{\R^3}\frac{e^{i\nu|x-y|}}{4\pi|x-y|}f(y)\,dy,\qquad
 \Pi_\nu=\mathbf{1}_{\{\nu=0\}}\Pi,\\
 \mathcal A F(t,x)=\int_{\R^3}\frac{F(t+|x-y|,y)}{4\pi|x-y|}\,dy,\qquad
 \Box\mathcal A F=F.
\end{gather*}

\begin{lemma}[Correction at a fixed frequency]\label{lemma:correction at a fixed frequency}
Fix $\nu_*\gg1$ and take $\nu=0$ or $\abs{\nu}\geq\nu_*$.

\textup{(i)} For $\abs{a-a_c}\leq\ep$, the operator $I-VG_\nu+\Pi_\nu$ is invertible
on $L^2(\lra{x}^4dx)$, and for $\lra{x}^2f\in L^2$ we have
\begin{equation}\label{equ:spatial equation,S}
\begin{gathered}
 \n{\lra{x}^2\pa_a^\ell(I-VG_\nu+\Pi_\nu)^{-1}f}_2
 \lesssim_\ell\n{\lra{x}^2f}_2\qquad(\ell\geq0),\\
 S_\nu(f)=(I-VG_\nu+\Pi_\nu)^{-1}f,\qquad
 S_\nu(f)-VG_\nu S_\nu(f)=f-\Pi_\nu f.
\end{gathered}
\end{equation}

\textup{(ii)} Let $a=a(t)$ be given by \eqref{equ:arc parameters}.
For $T\gg1$ and $n\geq0$, suppose that
\begin{gather*}
 e>\frac12,\qquad \ka\geq0,\qquad
 \lra{x}^2f\in W_{\mathrm{loc}}^{n+1,\wq}([T,\wq),L^2),\\
 t^j\n{\lra{x}^2\pa_t^j f(t)}_2\lesssim_j t^{-e}\de(t)^\ka
 \qquad(0\leq j\leq n+1).
\end{gather*}
Then, for $0\leq j\leq n$, we have
\begin{gather}
\begin{aligned}
 &\lra{x}\abs{\pa_t^j(e^{-i\nu t}\mathcal A(e^{i\nu t}S_\nu(f)))}\\
 &\quad+(t+\lra{x})\abs{\pa_t^j(e^{-i\nu t}\mathcal A(e^{i\nu t}S_\nu(f))-G_\nu S_\nu(f))}
 \lesssim_j t^{-e-j}\de(t)^\ka,
\end{aligned}\label{equ:pointwise estimates,Cnu}\\
 \lrv{\pa_t^j\big(e^{-i\nu t}(\Box-V)\mathcal A(e^{i\nu t}S_\nu(f))-f+\Pi_\nu f\big)}
 \lesssim_j\frac{\de(t)^\ka}{t^{e+j+1}\lra{x}^4},
 \label{equ:correction at frequency nu}\\
\begin{gathered}
 \mathcal A(e^{i\nu t}S_\nu(f))\in C([T,\wq),\dot H^1),\qquad
 \pa_t\mathcal A(e^{i\nu t}S_\nu(f))\in C([T,\wq),L^2),\\
 \n{\pa_{t,x}\mathcal A(e^{i\nu t}S_\nu(f))(t)}_2
 \lesssim_e t^{\frac12-e}\de(t)^\ka.
\end{gathered}\label{equ:energy bound,Cnu}
\end{gather}
\end{lemma}

\begin{proof}
By the weighted free estimates \cite[Lemma~4.2 and (4.32)]{CHS}
and complex conjugation for $\nu<0$, we have
\begin{equation}\label{equ:weighted cosine decay}
 \n{\lra{x}^{-2}\cos(t\abs{\nabla})\lra{x}^{-2}}_{2\to2}
 \lesssim\lra{t}^{-2},
\end{equation}
\begin{equation}\label{equ:weighted resolvent estimate}
 \n{\lra{x}^{-2}G_\nu\lra{x}^{-2}}_{2\to2}
 \lesssim\frac{1}{\abs{\nu}}
 \qquad(\abs{\nu}\geq\nu_*).
\end{equation}
For $F\in C_c^\wq$, we apply Duhamel's formula, unitarity,
the weighted cosine estimate \eqref{equ:weighted cosine decay} and Young's inequality to obtain
\begin{equation}\label{equ:energy estimate,advanced solution}
\begin{aligned}
 \n{\pa_{t,x}\mathcal A F(t)}_2^2
 &=\int_t^\wq\!\!\int_t^\wq
 \lra{F(s),\cos((s-\tau)\abs\nabla)F(\tau)}_{L^2}\,ds\,d\tau\\
 &\lesssim\min\lr{\lrs{\int_t^\wq\n{F(s)}_2\,ds}^{2},
 \int_t^\wq\n{\lra{x}^2F(s)}_2^2\,ds}.
\end{aligned}
\end{equation}
By an approximation argument, the energy estimate \eqref{equ:energy estimate,advanced solution}
holds whenever either term on the right-hand side is finite.

Splitting at $2d=\lra{x}$ and using $2\abs{y}\geq d$ for $d>2\lra{x}$, where $d=|x-y|$, we obtain
\begin{align*}
 \int_{\R^3}\frac{dy}{d^2\lra y^4}
 &\lesssim\frac{1}{\lra{x}^4}\int_{2d<\lra{x}}\frac{dy}{d^2}
 +\frac{\int_{\R^3}\lra y^{-4}\,dy}{\lra{x}^2}\lesssim\frac{1}{\lra{x}^2},\\
 \int_{d\geq s}\frac{dy}{d^2\lra y^4}
 &\lesssim\int_{d\geq s}d^{-6}\,dy\lesssim s^{-3}\qquad(s>2\lra{x}).
\end{align*}
Thus, by Cauchy--Schwarz, we have for $s\geq0$ and $\nu\in\R$
\begin{equation}\label{equ:resolvent kernel tail}
 \left\V\frac{\mathbf{1}_{\{d\geq s\}}}{d\lra y^2}\right\V_{L_y^2}
 \lesssim\frac{\lra{x}^{\frac12}}{(\lra{x}+s)^{\frac32}},\qquad
 \abs{G_\nu f(x)}\lesssim\frac{\n{\lra{x}^2f}_2}{\lra{x}}.
\end{equation}

By the expansion of $Q$ at infinity, we have $\abs{\pa_a^\ell V}\lesssim_\ell\lra{x}^{-4}$
for $\ell\geq0$. Using the kernel estimate \eqref{equ:resolvent kernel tail} at $s=0$, we get
\begin{equation*}
 \n{\lra{x}^2\pa_a^\ell(VG_\nu)\lra{x}^{-2}}_{\mathrm{HS}}^2
 \lesssim_\ell\iint\frac{dx\,dy}{\lra{x}^4\lra{y}^4|x-y|^2}
 \lesssim1.
\end{equation*}
For $\abs{\nu}\geq\nu_*$, by the decay of $V$ and the weighted resolvent
estimate \eqref{equ:weighted resolvent estimate}, we have
\begin{equation*}
 \n{\lra{x}^2 VG_\nu f}_2\lesssim\frac{1}{\abs{\nu}}\n{\lra{x}^2f}_2.
\end{equation*}
We conclude that $I-VG_\nu$ is invertible for sufficiently large $\nu_*$.

For $\nu=0$, we use $G_0V\vec Z=\vec Z$, $G_0f\in\dot H^1$ for
$\lra{x}^2f\in L^2$ and the projection identities \eqref{equ:Jacobi projections} to obtain
\begin{gather*}
 \ker_{L^2(\lra{x}^4dx)}(I-VG_0)=VK_Q=\operatorname{ran}\Pi,\\
 \vec Z^{\,*}VG_0=\vec Z^{\,*},\qquad
 \Pi(I-VG_0+\Pi)=\Pi.
\end{gather*}
Hence, we have
\begin{equation*}
 \ker_{L^2(\lra{x}^4dx)}(I-VG_0+\Pi)
 =\operatorname{ran}\Pi\cap\ker\Pi=\{0\}.
\end{equation*}
Using the compactness of $VG_0$ and the finite rank of $\Pi$, we apply the Fredholm alternative
to conclude that $I-VG_0+\Pi$ is invertible for $\abs{a-a_c}\leq\ep$.
By compactness of the parameter interval and smoothness in $a$, we have
\begin{equation*}
 \sup_{\abs{a-a_c}\leq\ep}
 \n{\lra{x}^2(I-VG_0+\Pi)^{-1}f}_2
 \lesssim\n{\lra{x}^2f}_2.
\end{equation*}
Since
\begin{align*}
 \pa_a(I-VG_\nu+\Pi_\nu)^{-1}
 &=(I-VG_\nu+\Pi_\nu)^{-1}
 \pa_a(VG_\nu-\Pi_\nu)(I-VG_\nu+\Pi_\nu)^{-1},\\
 \Pi_\nu S_\nu(f)&=\Pi_\nu f,
\end{align*}
we obtain \eqref{equ:spatial equation,S} from the Hilbert--Schmidt bound above and
the smoothness of the projection \eqref{equ:Jacobi projections}.

For a.e. $t\geq T$, applying the chain rule to the inverse in
\eqref{equ:spatial equation,S} and using the parameter estimates
\eqref{equ:decay estimates,Q}, we derive
\begin{equation}\label{equ:time derivatives of S}
 t^j\n{\lra{x}^2\pa_t^j S_\nu(f)(t)}_2
 \lesssim_j\sum_{i=0}^j t^i\n{\lra{x}^2\pa_t^if(t)}_2
 \lesssim_j t^{-e}\de(t)^\ka
 \qquad(0\leq j\leq n+1).
\end{equation}

For \eqref{equ:pointwise estimates,Cnu}, by the fundamental theorem of calculus and Fubini's theorem, we have
\begin{align*}
 &\pa_t^j\big(e^{-i\nu t}\mathcal A(e^{i\nu t}S_\nu(f))-G_\nu S_\nu(f)\big)\\
 &\quad=\int_0^\wq\!\int_{d\geq s}\frac{e^{i\nu d}}{4\pi d}
 \pa_t^{j+1}S_\nu(f)(t+s,y)\,dy\,ds.
\end{align*}
Since $e>\frac12$ and $\de$ is decreasing, we have
\begin{equation*}
 (t+s)^{-e-j-1}\de(t+s)^\ka
 \leq t^{-e-j}\de(t)^\ka\frac{\sqrt t}{(t+s)^{\frac32}}.
\end{equation*}
By Cauchy--Schwarz, the kernel estimate \eqref{equ:resolvent kernel tail}
and the time derivative bound \eqref{equ:time derivatives of S}, we obtain
\begin{align*}
 &\lrv{\pa_t^j\big(e^{-i\nu t}\mathcal A(e^{i\nu t}S_\nu(f))-G_\nu S_\nu(f)\big)}\\
 &\quad\lesssim_j t^{-e-j}\de(t)^\ka
 \int_0^\wq\frac{\lra{x}^{\frac12}}{(\lra{x}+s)^{\frac32}}
 \frac{\sqrt t}{(t+s)^{\frac32}}\,ds
 \lesssim_j\frac{t^{-e-j}\de(t)^\ka}{t+\lra{x}}.
\end{align*}
We obtain \eqref{equ:pointwise estimates,Cnu} by combining this with the pointwise bound
in \eqref{equ:resolvent kernel tail},
\begin{equation*}
 \abs{G_\nu\pa_t^j S_\nu(f)(x)}\lesssim
 \frac{\n{\lra{x}^2\pa_t^j S_\nu(f)}_2}{\lra{x}}
 \lesssim_j\frac{t^{-e-j}\de(t)^\ka}{\lra{x}}.
\end{equation*}

For \eqref{equ:correction at frequency nu}, by $\Box\mathcal A=I$
and the spatial equation \eqref{equ:spatial equation,S}, we have
\begin{align*}
 &e^{-i\nu t}(\Box-V)\mathcal A(e^{i\nu t}S_\nu(f))-f+\Pi_\nu f =-V\big(e^{-i\nu t}\mathcal A(e^{i\nu t}S_\nu(f))-G_\nu S_\nu(f)\big).
\end{align*}
By the product rule and the pointwise estimates \eqref{equ:decay estimates,Q} and
\eqref{equ:pointwise estimates,Cnu}, we obtain \eqref{equ:correction at frequency nu}.

For \eqref{equ:energy bound,Cnu}, by the energy estimate
\eqref{equ:energy estimate,advanced solution} and the inverse bound
\eqref{equ:spatial equation,S}, we obtain
\begin{align*}
 \n{\pa_{t,x}\mathcal A(e^{i\nu t}S_\nu(f))(t)}_2
 &\lesssim\lrs{\int_t^\wq\n{\lra{x}^2S_\nu(f)(s)}_2^2\,ds}^{\frac12}\\
 &\lesssim_e t^{\frac12-e}\de(t)^\ka.\qedhere
\end{align*}
\end{proof}

\subsection{Choice of the incident waves}\label{sec:Choice of the Incident Waves}
We construct the incident waves needed to cancel the Jacobi components of the error,
following \cite[Theorem~6.1 and Lemma~6.2]{CHS} and \cite[Section~5]{CHS5}.

For $\abs{a-a_c}\leq\ep$, $k\geq\nu_*$ and $\alpha_k\in C^\wq(S^2,\mathbb C)$,
we set
\begin{equation}\label{equ:definition of psik}
\begin{gathered}
 \psi_k^{\mathrm{in}}(x)=\int_{S^2}e^{ikx\cdot\om}\alpha_k(\om)\,d\om,\\
 \psi_k(a,x)=\psi_k^{\mathrm{in}}(x)+G_k S_k(V\psi_k^{\mathrm{in}})(x).
\end{gathered}
\end{equation}
By the spatial equation \eqref{equ:spatial equation,S}, we have
\begin{equation}\label{equ:incident field identity}
 V\psi_k=S_k(V\psi_k^{\mathrm{in}}),\qquad
 \psi_k=\psi_k^{\mathrm{in}}+G_k(V\psi_k).
\end{equation}
By \eqref{equ:spatial equation,S}, the weighted resolvent estimate
\eqref{equ:weighted resolvent estimate} and the kernel estimate
\eqref{equ:resolvent kernel tail}, we obtain for $\ell\geq0$,
\begin{equation}\label{equ:incident parameter bounds}
\begin{aligned}
 &\n{\lra{x}^2\pa_a^\ell(V\psi_k)}_2
 +\n{\pa_a^\ell\psi_k}_\wq +k\n{\lra{x}^{-2}\pa_a^\ell(\psi_k-\psi_k^{\mathrm{in}})}_2
 \lesssim_\ell\n{\alpha_k}_1.
\end{aligned}
\end{equation}
For distinct $k_j\geq\nu_*$, we define
\begin{equation}\label{equ:zero mode matrix}
 M(a)=\left[\vec Z^{\,*}(V),\ \left(5\vec Z^{\,*}(Q^3\abs{\psi_{k_j}}^2)\right)_{j=1}^{J}\right].
\end{equation}

\begin{lemma}[Choice of the incident waves]\label{lemma:choice of the incident waves}
For $0<\ep\ll1$, there exist
\begin{equation*}
 J\geq1,\quad k_*\geq\nu_*,\quad k_j=jk_*,\quad
 \alpha_{k_j}\in C^\wq(S^2,\mathbb C)\quad(1\leq j\leq J)
\end{equation*}
and a smooth map $\mathcal R:[a_c-\ep,a_c+\ep]\times\R^{m+1}\longrightarrow\R^{J+1}$
such that
\begin{equation}\label{equ:right inverse and positive null vector,M}
\begin{gathered}
 M(a)\mathcal R(a,y)=y,\qquad \abs{(\mathcal R(a,y))_0}\lesssim\lra y,\qquad
 (\mathcal R(a,y))_j\asymp\lra y\quad(1\leq j\leq J).
\end{gathered}
\end{equation}
\end{lemma}
\begin{proof}
At $a=a_c$, fix $0\ne\zeta\in K_Q\cap L^2$.
By the normalization of $Q$ and the Jacobi asymptotics
\eqref{equ:Jacobi asymptotics}, the Kelvin transforms satisfy
\begin{equation}\label{equ:Kelvin Jacobi transform}
\begin{gathered}
 (\wt Q,\wt\zeta)(y)=\frac{1}{\abs y}(Q,\zeta)\lrs{\frac{y}{\abs y^2}},\qquad
 (\wt Q,\wt\zeta)(0)=(c_\wq,0),\\
 -\Delta\wt\zeta=5\wt Q^4\wt\zeta,\qquad c_\wq\ne0.
\end{gathered}
\end{equation}
By analyticity and \eqref{equ:Kelvin Jacobi transform}, the first nonzero homogeneous term $P_\ell$ of $\wt\zeta$ satisfies
\begin{equation}\label{equ:Kelvin Jacobi leading term}
\begin{gathered}
 \wt\zeta(y)=P_\ell(y)+O(\abs y^{\ell+1}),\qquad\ell\geq1,\qquad \Delta P_\ell=0,\qquad\int_{S^2}P_\ell(\om)\,d\om=0.
\end{gathered}
\end{equation}
After a rotation, we have
\begin{equation}\label{equ:negative homogeneous direction}
 c_\wq^3P_\ell(e_1)=\min_{\om\in S^2}c_\wq^3P_\ell(\om)<0.
\end{equation}
For $s>0$, we have
\begin{equation*}
 y=\frac{x}{\abs x^2},\qquad
 2sx_1=1\quad\Longleftrightarrow\quad\abs{y-se_1}=s,\qquad
 dS_x=\abs y^{-4}dS_y.
\end{equation*}
Using the mean value property of $P_\ell$ and \eqref{equ:Kelvin Jacobi transform}--\eqref{equ:negative homogeneous direction},
we derive for $0<s\ll1$
\begin{equation}\label{equ:negative plane pairing}
\begin{aligned}
 \int_{2sx_1=1}Q^3\zeta\,dS_x
 &=\int_{\abs{y-se_1}=s}\wt Q^3\wt\zeta\,dS_y =4\pi s^{\ell+2}\big(c_\wq^3P_\ell(e_1)+O(s)\big)<0.
\end{aligned}
\end{equation}
Writing $x=(x',x_3)$, $x'=(x_1,x_2)$, we obtain by \eqref{equ:negative plane pairing},
Fubini's theorem, the decay estimates \eqref{equ:decay estimates,Q} and
\eqref{equ:Jacobi asymptotics}, and Plancherel's theorem, that there exists
$\widehat f\in C_c^\wq(\R^2,\mathbb C)$ such that
\begin{equation}\label{equ:negative line pairing}
\begin{gathered}
 \int_{\R^3} Q^3\zeta\abs{f(x')}^2\,dx<0,\\
 f(x')=\frac{1}{(2\pi)^2}\int_{\R^2}e^{ix'\cdot\xi}\widehat f(\xi)\,d\xi.
\end{gathered}
\end{equation}
For $k>\sup_{\xi\in\supp\widehat f}\abs\xi$, we take in \eqref{equ:definition of psik}
\begin{equation*}
 \alpha_k(\om)=\frac{k^2\om_3}{(2\pi)^2}\widehat f(k\om')\mathbf1_{\{\om_3>0\}},
 \qquad \om=(\om',\om_3).
\end{equation*}
With $\xi=k\om'$, we have
\begin{equation}\label{equ:incident dephased limit}
\begin{aligned}
 e^{-ikx_3}\psi_k^{\mathrm{in}}(x)
 &=\frac{1}{(2\pi)^2}\int_{\abs\xi<k}
 e^{ix'\cdot\xi+ix_3(\sqrt{k^2-\abs\xi^2}-k)}\widehat f(\xi)\,d\xi\\
 &\longrightarrow f(x').
\end{aligned}
\end{equation}
By dominated convergence and the parameter bounds \eqref{equ:incident parameter bounds},
we obtain
\begin{align*}
 &\n{\lra{x}^{-2}(e^{-ikx_3}\psi_k-f(x'))}_2\\
 &\quad\leq\n{\lra{x}^{-2}(e^{-ikx_3}\psi_k^{\mathrm{in}}-f(x'))}_2
 +\n{\lra{x}^{-2}(\psi_k-\psi_k^{\mathrm{in}})}_2\longrightarrow0,
\end{align*}
where $\n{\alpha_k}_1\lesssim\n{\widehat f}_1$. Combining the weighted $L^2$ convergence
with the decay bound $\abs{Q^3\zeta}\lesssim_\zeta\lra{x}^{-4}$ and the negative line pairing
\eqref{equ:negative line pairing}, we obtain
\begin{equation}\label{equ:negative pairing,Hk}
 \lim_{k\to\wq}\int_{\R^3}Q^3\zeta\abs{\psi_k}^2\,dx
 =\int_{\R^3}Q^3\zeta\abs{f(x')}^2\,dx<0.
\end{equation}

For $\vec z\in\R^{m+1}$ with $z_0=0$ and $\abs{\vec z}=1$, we set
$\zeta=\sum_{j=1}^m z_jZ_j$.
By compactness of this sphere and \eqref{equ:negative pairing,Hk},
we choose finitely many rotations and functions $f$.
For each choice, the convergence in \eqref{equ:negative pairing,Hk} is uniform on this
sphere by linearity in $\zeta$. Taking $k_j=jk_*$ with $k_*\geq\nu_*$ sufficiently large and using the matrix definition
\eqref{equ:zero mode matrix}, we arrive at
\begin{equation}\label{equ:negative finite pairings}
 \max_{\substack{z_0=0\\\abs{\vec z}=1}}
 \min_{1\leq j\leq J}(M(a_c)^\top\vec z)_j<0.
\end{equation}
By $-\Delta Z_j=VZ_j$ and the Jacobi asymptotics \eqref{equ:Jacobi asymptotics},
we have
\begin{equation*}
 \vec Z^{\,*}(V)=(4\pi,0,\ldots,0)^\top.
\end{equation*}
By the negativity condition \eqref{equ:negative finite pairings} and the separating hyperplane theorem, we conclude that
\begin{equation}\label{equ:positive null vector,M}
 \operatorname{rank}M(a_c)=m+1,\qquad
 \exists\,p_*\in\ker M(a_c)\cap\big(\R\times[1,\wq)^J\big).
\end{equation}
By the parameter bounds \eqref{equ:incident parameter bounds}, $M$ is smooth.
Thus, for $\abs{a-a_c}\leq\ep$ with $\ep$ sufficiently small, by \eqref{equ:positive null vector,M},
\begin{equation*}
 \det(M(a)M(a)^\top)>0.
\end{equation*}
We set
\begin{equation*}
 \mathcal R(a,y)=C\lra y p_*+M(a)^\top\big(M(a)M(a)^\top\big)^{-1}
 \big(y-C\lra y M(a)p_*\big).
\end{equation*}
Since $M(a)\mathcal R(a,y)=y$ and $M(a_c)p_*=0$,
we take $\ep$ sufficiently small and $C$ sufficiently large to obtain
\eqref{equ:right inverse and positive null vector,M}.
\end{proof}

\subsection{Construction of an approximate solution}\label{sec:Construction of the Approximate Solution}
We now combine Lemmas~\ref{lemma:correction at a fixed frequency}
and~\ref{lemma:choice of the incident waves}
to construct the approximate solution in Lemma~\ref{lemma:construction of an approximate solution}.
We write $\la(t)=\frac{\de(t)}{t}$. For $a=a(t)$ and $\mu=(\mu_1,\ldots,\mu_J)^\top$, we set
\begin{equation}\label{equ:incident wave expression}
 H=H(\mu)=\sum_{j=1}^J\mu_j(t)\operatorname{Re}\big(e^{ik_jt}\psi_{k_j}(a(t),x)\big).
\end{equation}
\begin{lemma}[Construction of an approximate solution]\label{lemma:construction of an approximate solution}
For $0<\ep\ll1$ and $T_0\gg1$, there exist $\Phi,v$ and $\mu\in C^\wq([T_0,\wq),\R^J)$ such that
\begin{gather}
\begin{gathered}
 \Box v=0,\qquad \vec v\in C(\R,\cH),\qquad \vec\Phi\in C([T_0,\wq),\cH),\\
 t^4\n{\Box\Phi(t)-\Phi(t)^5}_2\lesssim\de(T_0),\\
 \n{\vec\Phi(t)-\vec v(t)-(Q(t),0)}_{\cH}\lesssim\frac{\de(t)}{\sqrt t}
 \qquad(t\geq T_0),
\end{gathered}\label{equ:approximate solution,Phi}\\
\begin{gathered}
 \lra r\abs{\Phi(t,x)}\lesssim1,\qquad
 \abs{\mu(t)}+t\abs{\mu'(t)}\lesssim\la(t),\\
 \sup_{4r\leq t}\abs{\Phi-Q-H(\mu)}\lesssim\frac{\la(t)}{t}.
\end{gathered}\label{equ:pointwise estimate,Phi}
\end{gather}
\end{lemma}
\begin{proof}
By the stationary equation \eqref{equ:stationary equation,Q} and $\Box\mathcal A=I$, we have
\begin{equation*}
 \Box(Q-\mathcal A Q_{tt})=Q^5.
\end{equation*}
By Newton's formula and the normalization of $Q$, we have
\begin{gather*}
 Q=G_0(Q^5),\qquad \int_{\R^3}Q^5\,dy=4\pi c_\wq,\\
 \int_{\R^3}\pa_t^j(Q^5)\,dy=0\qquad(j\geq1).
\end{gather*}
Using Newton's spherical average
\begin{equation*}
 \frac{s}{4\pi}\int_{S^2}\frac{d\om}{\abs{x+s\om-y}}
 =\frac{s}{\max(s,\abs{x-y})},
\end{equation*}
we obtain for $l\geq0$
\begin{equation*}
 4\pi\pa_t^l\mathcal A Q_{tt}
 =\int_{\R^3}\int_0^\wq
 \lrs{\frac{s}{\max(s,\abs{x-y})}-\frac{s}{\max(s,r)}}
 \pa_t^{l+2}(Q^5)(t+s,y)\,ds\,dy.
\end{equation*}
Since
\begin{equation*}
 \frac{s}{\max(s,d)}=\int_0^1\mathbf1_{\{s>\theta d\}}\,d\theta\qquad(d\geq0,\ s>0),
\end{equation*}
we have
\begin{align*}
 &\int_0^\wq\lrv{\frac{s}{\max(s,\abs{x-y})}-\frac{s}{\max(s,r)}}\frac{ds}{(t+s)^2}\\
 &=\int_0^1\frac{\theta\lrv{\abs{x-y}-r}}{(t+\theta\abs{x-y})(t+\theta r)}\,d\theta
 \leq\frac{\abs y}{t(t+r)}.
\end{align*}
By the decay estimates \eqref{equ:decay estimates,Q}, we obtain
\begin{equation}\label{equ:pointwise estimate,P-Q}
 \abs{\pa_t^l\mathcal A Q_{tt}}
 \lesssim_l\frac{\de(t)^2}{t^{l+1}(t+r)}
 \int_{\R^3}\frac{\abs y}{\lra y^6}\,dy
 \lesssim_l\frac{\de(t)^2}{t^{l+1}(t+r)}\qquad(l\geq0).
\end{equation}

We choose a smooth cutoff $\chi$ such that
\begin{equation*}
 \mathbf1_{\{4r\leq t\}}\leq\chi\lrs{\frac rt}\leq\mathbf1_{\{2r<t\}},
 \qquad k_0=0,\qquad\alpha_0=\frac1{4\pi}.
\end{equation*}
For amplitudes $\mu_j$ on $[T,\wq)$, $0\leq j\leq J$, and $t\geq2T$, we set
\begin{equation}\label{equ:definition Psi E}
\begin{gathered}
 \mathcal J(t,x)=\chi\lrs{\frac rt}\sum_{j=0}^J\operatorname{Re}
 \int_{S^2}e^{ik_j(t+x\cdot\om)}\mu_j(t+x\cdot\om)\alpha_{k_j}(\om)\,d\om,\\
 E(t,x)=(Q+\Psi)^5(t,x)-\Box(Q+\Psi-\mathcal J)(t,x),
\end{gathered}
\end{equation}
where $\mathcal J(t,x)=0$ for $2r\geq t$.
For $n=0,1,2$, we consider the bounds
\begin{equation}\label{equ:induction hypothesis,error terms}
\begin{gathered}
 (E,\Psi,H)(t,x)=\sum_{\nu\in k_*\mathbb Z}e^{i\nu t}(E_\nu,\Psi_\nu,H_\nu)(t,x),\qquad E_{-\nu}=\overline{E_\nu},\\
 \lra r^4\left(\abs{\pa_t^lE_0}
  +\de(t)\max_\nu\abs{\pa_t^lE_\nu}\right)
 \lesssim_l t^{-n-l}\la(t)^2\qquad(l\geq0),
\end{gathered}
\end{equation}
where the sums are finite and the coefficients are determined by the following construction.
We start with $(\mu_0,\mu,\Psi)=(0,0,-\mathcal A Q_{tt})$.
By the decay estimates \eqref{equ:decay estimates,Q} and
\eqref{equ:pointwise estimate,P-Q}, we have \eqref{equ:induction hypothesis,error terms}
with $n=0$ and
\begin{equation}\label{equ:bounds on the iterates}
\begin{gathered}
 \abs{\pa_t^l\mu_0}\lesssim_l t^{-l}\la^2,\qquad \abs{\pa_t^l\mu}+\lra r\abs{\pa_t^l\Psi_\nu}
 +t\abs{\pa_t^l(\Psi-H)_\nu}
 \lesssim_l t^{-l}\la\qquad(l\geq0).
\end{gathered}
\end{equation}

For $n=0,1$, suppose that \eqref{equ:induction hypothesis,error terms}--\eqref{equ:bounds on the iterates}
hold for $t\geq T$.
By the incident field \eqref{equ:incident wave expression} and the matrix \eqref{equ:zero mode matrix}, we have
\begin{equation}\label{equ:zero mode identity,H}
\begin{gathered}
 (H^2)_0=\sum_\nu H_\nu H_{-\nu}
 =\frac12\sum_{j=1}^J\mu_j^2\abs{\psi_{k_j}}^2,\\
 \vec Z^{\,*}\big(\mu_0V+10Q^3(H^2)_0\big)
 =M(a)(\mu_0,\mu_1^2,\ldots,\mu_J^2)^\top.
\end{gathered}
\end{equation}
With $\Delta g=g^+-g$, we use the right inverse \eqref{equ:right inverse and positive null vector,M} to set
\begin{equation}\label{equ:cancellation of the zero frequency term}
\begin{gathered}
 (\Delta\mu_0,\Delta(\mu_1^2),\ldots,\Delta(\mu_J^2))^\top
 =t^{-n}\la^2\mathcal R\lrs{a,-\frac{t^n\vec Z^{\,*}E_0}{\la^2}},\\
 \vec Z^{\,*}E_0+M(a)(\Delta\mu_0,\Delta(\mu_1^2),\ldots,\Delta(\mu_J^2))^\top=0.
\end{gathered}
\end{equation}
By the error estimate \eqref{equ:induction hypothesis,error terms} and
the bounds for $\mathcal R$ in \eqref{equ:right inverse and positive null vector,M}, we have
\begin{equation}\label{equ:amplitude increment estimates}
\begin{gathered}
 \abs{\pa_t^l(\vec Z^{\,*}E_0)}+\abs{\pa_t^l\Delta\mu_0}
 +\abs{\pa_t^l\Delta(\mu_j^2)}
 \lesssim_l t^{-n-l}\la^2,\\
 \Delta(\mu_j^2)\asymp t^{-n}\la^2,\qquad
 \mu_j^+=\sqrt{\mu_j^2+\Delta(\mu_j^2)}\asymp\la,\\
 \Delta\mu_j=\frac{\Delta(\mu_j^2)}{\mu_j^++\mu_j}
 \quad\Longrightarrow\quad
 \abs{\pa_t^l\Delta\mu_j}\lesssim_l t^{-n-l}\la
 \qquad(1\leq j\leq J,\ l\geq0),
\end{gathered}
\end{equation}
where $\mu_j=0$ for $n=0$ and $\mu_j\asymp\la$ for $n=1$.
For $t\geq2T$, we set
\begin{equation}\label{equ:intermediate correction}
\begin{gathered}
 \wt\Psi(t,x)=\Psi(t,x)+\Delta\mathcal J(t,x)+\mathcal A(V\Delta H)(t,x),\\
 \wt E(t,x)=(Q+\wt\Psi)^5(t,x)-\Box(Q+\wt\Psi-\mathcal J^+)(t,x).
\end{gathered}
\end{equation}
For $g\in W^{1,1}([-r,r])$ and $k\geq0$, integrating by parts in the polar angle
with axis $x/r$, we derive
\begin{equation}\label{equ:oscillatory integral estimate,spherical cap}
 \lrv{\int_{S^2}e^{ikx\cdot\om}g(x\cdot\om)\alpha(\om)\,d\om}
 \lesssim\frac{\n\alpha_{C^1}}{1+kr}
 \lrs{\n g_\wq+\n{g'}_1}.
\end{equation}
Taking $g=1$ in the oscillatory integral estimate \eqref{equ:oscillatory integral estimate,spherical cap}
and using the kernel estimate \eqref{equ:resolvent kernel tail} and
the parameter bounds \eqref{equ:incident parameter bounds}, we get
\begin{equation}\label{equ:spatial decay of incident waves}
 \n{\lra{x}\pa_a^l\psi_{k_j}}_\wq\lesssim_l1\qquad(l\geq0,\ 1\leq j\leq J).
\end{equation}
By the incident field identity \eqref{equ:incident field identity} and
the definition \eqref{equ:intermediate correction}, we have
\begin{align*}
 &2(\wt\Psi-\Psi-\Delta H)_{k_j}\\
 &\quad=\int_{S^2}e^{ik_jx\cdot\om}
 \left(\chi\lrs{\frac rt}\Delta\mu_j(t+x\cdot\om)-\Delta\mu_j(t)\right)
 \alpha_{k_j}(\om)\,d\om\\
 &\qquad+e^{-ik_jt}\mathcal A(e^{ik_jt}\Delta\mu_j V\psi_{k_j})
 -G_{k_j}(\Delta\mu_j V\psi_{k_j})
 \qquad(1\leq j\leq J).
\end{align*}
Moreover,
\begin{equation*}
 (\wt\Psi-\Psi-\Delta H)_0
 =\chi\lrs{\frac rt}\int_{S^2}\frac{\Delta\mu_0(t+x\cdot\om)}{4\pi}\,d\om.
\end{equation*}
Using the amplitude increment estimate \eqref{equ:amplitude increment estimates}, the spherical integral estimate
\eqref{equ:oscillatory integral estimate,spherical cap}, the decay estimate
\eqref{equ:spatial decay of incident waves} and the proof of the fixed-frequency pointwise estimate \eqref{equ:pointwise estimates,Cnu} applied to $\Delta\mu_j V\psi_{k_j}$, we obtain
\begin{equation}\label{equ:linear error,Hk}
\begin{gathered}
 \lra r\abs{\pa_t^l(\Delta H)_\nu}\lesssim_l t^{-n-l}\la,\\
 \abs{\pa_t^l(\wt\Psi-\Psi-\Delta H)_\nu}
 \lesssim_l t^{-n-l}
 \begin{cases}
 \la^2\mathbf1_{\{2r<t\}},&\nu=0,\\
 \displaystyle\frac{\la}{t+r},&\nu\neq0,
 \end{cases}\\
 \abs{\pa_t^l\big((\wt\Psi-\Psi-\Delta H)_0-\Delta\mu_0\big)}
 \lesssim_l t^{-n-l}\la^2\min\lr{1,\frac rt}.
\end{gathered}
\end{equation}
In the application of \eqref{equ:oscillatory integral estimate,spherical cap},
the mean value theorem and \eqref{equ:amplitude increment estimates} give
\begin{align*}
 &\n{\pa_t^l\left(\chi\lrs{\frac rt}\Delta\mu_j(t+\cdot)-\Delta\mu_j(t)\right)}_{L^\wq([-r,r])}
 +\n{\pa_t^l\left(\chi\lrs{\frac rt}\Delta\mu_j'(t+\cdot)\right)}_{L^1([-r,r])}\\
 &\qquad\lesssim_l t^{-n-l}\la\min\lr{1,\frac rt}\qquad(1\leq j\leq J).
\end{align*}
By \eqref{equ:definition Psi E}, \eqref{equ:intermediate correction} and $\Box\mathcal A=I$, we have
\begin{equation*}
 \wt E-E=(Q+\wt\Psi)^5-(Q+\Psi)^5-V\Delta H.
\end{equation*}
Using the product rule, the bounds on the iterates \eqref{equ:bounds on the iterates},
the increment estimates \eqref{equ:linear error,Hk} and $t\la\leq1$, we derive
\begin{equation}\label{equ:intermediate residual expansion}
 \left|\pa_t^l\left(
 \wt E-E-V(\wt\Psi-\Psi-\Delta H)-10Q^3\Delta(H^2)
 \right)_\nu\right|
 \lesssim_l\frac{t^{-n-l-1}\la^2}{\lra r^4}.
\end{equation}
Here the quadratic remainder is estimated using
\begin{align*}
 (\wt\Psi^2-\Psi^2)-\Delta(H^2)
 &=(\wt\Psi-\Psi-\Delta H)(\wt\Psi+H^+) +(\Psi-H)(\wt\Psi-\Psi+\Delta H).
\end{align*}
In particular, $\wt E$ satisfies \eqref{equ:induction hypothesis,error terms}.
By the zero-mode identity \eqref{equ:zero mode identity,H},
the cancellation \eqref{equ:cancellation of the zero frequency term}
and the residual expansion \eqref{equ:intermediate residual expansion}, we have
\begin{equation*}
 \lrv{\pa_t^l\left(\vec Z^{\,*}\wt E_0-
 \vec Z^{\,*}\big(V((\wt\Psi-\Psi-\Delta H)_0-\Delta\mu_0)\big)\right)}
 \lesssim_l t^{-n-l-1}\la^2.
\end{equation*}
By the increment estimate \eqref{equ:linear error,Hk} and the Jacobi projection \eqref{equ:Jacobi projections}, we obtain
\begin{equation}\label{equ:cancellation of the Jacobi components}
 \abs{\pa_t^l(\vec Z^{\,*}\wt E_0)}
 +\lra r^5\abs{\pa_t^l(\Pi\wt E_0)}
 \lesssim_l t^{-n-l-1}\la^2
 \int_{\R^3}\frac r{\lra r^5}\,dx
 \lesssim_l t^{-n-l-1}\la^2.
\end{equation}
We set
\begin{equation}\label{equ:second correction}
 \Psi^+=\wt\Psi+\mathcal A\lrs{\sum_\nu e^{i\nu t}S_\nu(\wt E_\nu)}.
\end{equation}
By the error estimate \eqref{equ:induction hypothesis,error terms},
we apply Lemma~\ref{lemma:correction at a fixed frequency}\textup{(ii)}
to $\wt E_\nu$ with $e=n+2$, $\ka=2$ for $\nu=0$ and $\ka=1$ for $\nu\ne0$.
Combining the increment estimates \eqref{equ:linear error,Hk}, the fixed-frequency estimates
\eqref{equ:pointwise estimates,Cnu}, \eqref{equ:energy bound,Cnu}
and the advanced energy estimate \eqref{equ:energy estimate,advanced solution}, we obtain
\begin{equation}\label{equ:increment bounds}
\begin{aligned}
 \lra r\abs{\pa_t^l(\Delta\Psi)_\nu}
 +t\abs{\pa_t^l\Delta(\Psi-H)_\nu}
 &\lesssim_l t^{-n-l}\la,\\
 \n{\pa_{t,x}\Delta(\Psi-\mathcal J)(t)}_2
 &\lesssim\lrs{\int_t^\wq s^{-2n}\la(s)^2\,ds}^{\frac12}
 \lesssim t^{\frac12-n}\la(t).
\end{aligned}
\end{equation}
By \eqref{equ:definition Psi E}, \eqref{equ:intermediate correction} and
\eqref{equ:second correction}, we have
\begin{align*}
 E^+&=\wt E-(\Box-V)\mathcal A\lrs{\sum_\nu e^{i\nu t}S_\nu(\wt E_\nu)}\\
 &\quad+(Q+\Psi^+)^5-(Q+\wt\Psi)^5-V(\Psi^+-\wt\Psi).
\end{align*}
Using the fixed-frequency pointwise estimate \eqref{equ:pointwise estimates,Cnu}, we have
\begin{equation*}
 \lra r\abs{\pa_t^l(\Psi^+-\wt\Psi)_\nu}
 \lesssim_l t^{-n-l-1}\la.
\end{equation*}
By the fixed-frequency correction estimate \eqref{equ:correction at frequency nu},
the projection estimate \eqref{equ:cancellation of the Jacobi components},
the product rule and the bounds \eqref{equ:bounds on the iterates}, \eqref{equ:increment bounds}, we arrive at
\begin{equation}\label{equ:expansion of the error,Phi+D}
 \lra r^4\left(\abs{\pa_t^l E_0^+}
 +\de(t)\max_\nu\abs{\pa_t^l E_\nu^+}\right)
 \lesssim_l t^{-n-l-1}\la^2.
\end{equation}

We set $T_*=T_0/4$. Starting at $T_*/2$ and applying the amplitude and increment estimates
\eqref{equ:amplitude increment estimates}, \eqref{equ:increment bounds}
and the error estimate \eqref{equ:expansion of the error,Phi+D} for $n=0,1$, we obtain,
after two corrections,
\begin{equation}\label{equ:two successive corrections}
\begin{gathered}
 \mu_j\in C^\wq([T_*,\wq))\qquad(0\leq j\leq J),\\
 \lra r^4\left(\abs{\pa_t^l E_0}
 +\de(t)\max_\nu\abs{\pa_t^l E_\nu}\right)
 \lesssim_l t^{-l-2}\la^2\qquad(t\geq2T_*).
\end{gathered}
\end{equation}
We choose a smooth cutoff $\eta$ with
$\mathbf1_{[2,\wq)}\leq\eta\leq\mathbf1_{(1,\wq)}$.
We set
\begin{equation*}
 \mathcal B_j(s)=
 \begin{cases}
 -\displaystyle\eta\lrs{\frac{s}{T_*}}\int_s^\wq e^{ik_j\tau}\mu_j(\tau)\,d\tau,&s>T_*,\\
 0,&s\leq T_*,
 \end{cases}
 \qquad(0\leq j\leq J).
\end{equation*}
By the amplitude estimates \eqref{equ:bounds on the iterates}
and integration by parts for $j\geq1$, we obtain
\begin{equation}\label{equ:free wave primitive}
\begin{gathered}
 \lrv{\int_s^\wq e^{ik_j\tau}\mu_j(\tau)\,d\tau}
 \lesssim\int_s^\wq\la(\tau)^2\,d\tau+\la(s)
 +\int_s^\wq\frac{\la(\tau)}{\tau}\,d\tau
 \lesssim\la(s),\\
 \abs{\mathcal B_j(s)}+\abs{\mathcal B_j'(s)}
 \lesssim\frac{\de(s)}s\quad(s>T_*),\qquad
 \mathcal B_j'(s)=e^{ik_js}\mu_j(s)\quad(s\geq2T_*).
\end{gathered}
\end{equation}
We define
\begin{equation}\label{equ:free incident wave,v}
 v(t,x)=\sum_{j=0}^J\operatorname{Re}\pa_t
 \int_{S^2}\mathcal B_j(t+x\cdot\om)\alpha_{k_j}(\om)\,d\om.
\end{equation}
By Plancherel's theorem in polar coordinates and the estimates \eqref{equ:free wave primitive}, we obtain
\begin{equation}\label{equ:free incident wave,energy}
\begin{gathered}
 \Box v=0,\qquad\vec v\in C(\R,\cH),\\
 \n{v(t)}_2+\n{\vec v(t)}_{\cH}
 \lesssim\sum_{j=0}^J\n{\mathcal B_j}_{H^1}
 \lesssim\frac{\de(T_*)}{\sqrt{T_*}}.
\end{gathered}
\end{equation}
Integrating by parts in the polar angle with axis $x/r$ in
\eqref{equ:free incident wave,v}, we obtain
\begin{equation}\label{equ:free incident wave,decay}
 \n{\lra r v(t)}_\wq\lesssim\sum_{j=0}^J\n{\mathcal B_j}_{W^{1,\wq}}\lesssim1.
\end{equation}
For $t\geq T_0=4T_*$, by the cutoff in \eqref{equ:definition Psi E} and
\eqref{equ:free wave primitive}, we have $\mathcal J=\chi(r/t)v$.
We set
\begin{equation}\label{equ:definition of approximate solution}
\begin{gathered}
 \Phi=Q+\Psi+\lrs{1-\chi\lrs{\frac rt}}v,\\
 \Box\Phi-\Phi^5=-E+(Q+\Psi)^5-\Phi^5.
\end{gathered}
\end{equation}
By the decay estimates \eqref{equ:decay estimates,Q},
the bounds on the iterates \eqref{equ:bounds on the iterates}
and the free wave estimate \eqref{equ:free incident wave,decay},
we have \eqref{equ:pointwise estimate,Phi}.
Using the error estimate \eqref{equ:two successive corrections} and
the free wave estimate \eqref{equ:free incident wave,energy}, we obtain
\begin{align*}
 t^4\n{\Box\Phi-\Phi^5}_2
 &\lesssim t^4\n{E}_2
 +t^4\n{\mathbf1_{\{4r>t\}}\lra r^{-4}v}_2\\
 &\lesssim\frac{t^2\la(t)^2}{\de(t)}+\n{v(t)}_2
 \lesssim\de(T_0).
\end{align*}
Finally, by the decay estimates \eqref{equ:decay estimates,Q},
the $L_s^1L_x^2$ bound in \eqref{equ:energy estimate,advanced solution}
and the energy increments in \eqref{equ:increment bounds}, we obtain
$\vec\Phi\in C_t\cH$ and
\begin{align*}
 \n{\vec\Phi(t)-\vec v(t)-(Q(t),0)}_{\cH}
 &\leq\n{Q_t(t)}_2+\n{\pa_{t,x}(\Psi-\mathcal J)(t)}_2\\
 &\lesssim\frac{\de(t)^2}{t}+\sqrt t\,\la(t)
 \lesssim\frac{\de(t)}{\sqrt t}.\qedhere
\end{align*}
\end{proof}

\subsection{Correction to an exact solution}\label{sec:Correction to an Exact Wave}
To complete the proof of Proposition~\ref{prop:construction of a solution oscillating along a stationary arc},
we construct a right inverse for the linearized operator and use it to
correct the approximate solution in Lemma~\ref{lemma:construction of an approximate solution}.

We define the real source space $\mathcal Y$ by
\begin{equation}\label{equ:source norm}
 \n{F}_{\mathcal Y}:=\sup_{t\geq T_0}
 t^4\n{F}_{L_s^1L_x^2([t,t+1])}.
\end{equation}

\begin{lemma}[Right inverse for the linearized operator]\label{lemma:approximate right inverse}
Let $\Phi$ be as in Lemma~\ref{lemma:construction of an approximate solution}.
For $0<\ep\ll1$ and $T_0\gg1$, there exists a linear operator $\mathcal K_\Phi$
such that, for every $F\in\mathcal Y$,
\begin{gather}
\begin{gathered}
 w=\mathcal K_\Phi F,\qquad
 \vec w\in C([T_0,\wq),\cH),\qquad (\Box-5\Phi^4)w=F,
\end{gathered}\label{equ:linearized equation,w}\\
 \sup_{t\geq T_0}t^2\lrs{
 \n{\vec w(t)}_{\cH}+\n{w}_{L_s^5L_x^{10}([t,t+1])}}
 \lesssim\n{F}_{\mathcal Y}.
 \label{equ:approximate right inverse}
\end{gather}
\end{lemma}

\begin{proof}
We first solve
\begin{equation*}
 f_{tt}+L(t)f=F,\qquad L(t)=-\Delta-V(a(t)),\qquad L_c=-\Delta-V(a_c).
\end{equation*}
By \cite[(3.19), (3.21)--(3.23) and Proposition~3.6]{DKMcompact},
there exist an $L^2$-orthonormal basis $\vec Y$ of the negative spectral subspace of $L_c$
and functions $\ell_j\in C_c^\wq(\R^3)$, $0\leq j\leq m$, such that
\begin{gather*}
 L_c\vec Y=-\vec Y\Ga^2,\qquad \Ga>0,\qquad
 (\ell z)_j=\int_{\R^3}\ell_jz,\\
 \ell\vec Y=0,\qquad \ell\vec Z(a_c)=I,\qquad
 \vec Y^{\,*}\vec Z(a_c)=0,
\end{gather*}
where $\Ga$ is a diagonal matrix. Applying the coercivity estimate in
\cite[Proposition~3.6]{DKMcompact} to $(I-\vec Y\vec Y^{\,*})z$,
we obtain for $\ell z=0$,
\begin{align*}
 \n{z}_{\dot H^1}^2
 &\lesssim\lra{L_cz,z}+2\abs{\Ga\vec Y^{\,*}z}^2\\
 &\leq\lra{L(t)z,z}+2\abs{\Ga\vec Y^{\,*}z}^2
 +C\ep\n{z}_{\dot H^1}^2.
\end{align*}
Since $\ell\vec Z(a_c)=I$, for small $\ep$, we have
\begin{equation}\label{equ:coercivity of the linearized operator}
\begin{gathered}
 \sup_{|a-a_c|\leq\ep}\n{(\ell\vec Z(a))^{-1}}<\wq,\\
 \n{z}_{\dot H^1}^2\lesssim\lra{L(t)z,z}+2\abs{\Ga\vec Y^{\,*}z}^2
 \qquad(\ell z=0).
\end{gathered}
\end{equation}

We set
\begin{equation}\label{equ:Jacobi decomposition in moving inverse}
\begin{gathered}
 b(t)=(\ell\vec Z(a(t)))^{-1}\ell f(t),\qquad z(t)=f(t)-\vec Z(a(t))b(t),\\
 g(t)=f_t(t)-\frac{d}{dt}\vec Z(a(t))b(t),\\
 h_\pm(t)=\vec Y^{\,*}g(t)\pm\Ga\vec Y^{\,*}z(t),\qquad
 E_L(t)=\n{g(t)}_2^2+\lra{L(t)z(t),z(t)}.
\end{gathered}
\end{equation}
By the coercivity estimate \eqref{equ:coercivity of the linearized operator}, we have
\begin{equation*}
 \n{(z,g)}_{\cH}^2\lesssim E_L+|h_+|^2+|h_-|^2.
\end{equation*}

By the parameter estimates \eqref{equ:decay estimates,Q} and the Jacobi asymptotics
\eqref{equ:Jacobi asymptotics}, we have
\begin{equation}\label{equ:time derivative estimates,Z,V}
\begin{gathered}
 \n{\pa_t^j\vec Z}_{L^2\cap\dot H^1}
 \lesssim\frac{\de^2}{t^j}\qquad(j=1,2),\qquad \n{V_t}_{\frac32}\lesssim\frac{\de^2}{t}.
\end{gathered}
\end{equation}
Differentiating the decomposition \eqref{equ:Jacobi decomposition in moving inverse}, we obtain
\begin{gather*}
 b'=(\ell\vec Z)^{-1}\ell g,\qquad z_t=g-\vec Zb',\qquad g_t=-L(t)z+F-\vec Z_{tt}b-\vec Z_tb'.
\end{gather*}
Since $L(t)\vec Z=0$, in the $\dot H^{-1},\dot H^1$ duality we have
\begin{equation*}
 \lra{L(t)z,z}=\lra{L(t)f,f},\qquad \lra{L(t)z,\vec Zb'}=\lra{L(t)\vec Zb',z}=0.
\end{equation*}
Using these identities, $L_c\vec Y=-\vec Y\Ga^2$ and an approximation argument, we derive
\begin{equation}\label{equ:energy and mode equations}
\begin{aligned}
 E_L'
 &=2\lra{g,F-\vec Z_{tt}b-\vec Z_tb'}-\int_{\R^3}V_tz^2\,dx,\\
 h_\pm'\mp\Ga h_\pm
 &=\vec Y^{\,*}\lrs{F-\vec Z_{tt}b-\vec Z_tb'+(L_c-L(t))z}\\
 &\quad\mp\Ga\vec Y^{\,*}\vec Zb'.
\end{aligned}
\end{equation}

For $T_0<T\leq\wq$, suppose that
\begin{equation}\label{equ:two-sided endpoint conditions}
\begin{gathered}
 h_-(T_0)=0,\qquad\lim_{t\uparrow T}(b,h_+,E_L)(t)=0,\\
 M_T=\sup_{T_0\leq t<T}t^3\n{(z(t),g(t))}_{\cH}<\wq.
\end{gathered}
\end{equation}
By \eqref{equ:coercivity of the linearized operator}--\eqref{equ:time derivative estimates,Z,V}
and $\lim_{s\uparrow T}b(s)=0$ in \eqref{equ:two-sided endpoint conditions}, we have
\begin{gather*}
 |b'(t)|\lesssim M_Tt^{-3},\qquad |b(t)|\leq\int_t^T|b'(s)|\,ds\lesssim M_Tt^{-2},\\
 \n{\vec Z_{tt}b+\vec Z_tb'}_2\lesssim\de(t)^2M_Tt^{-4}.
\end{gather*}

Using $\lim_{s\uparrow T}E_L(s)=0$ in \eqref{equ:two-sided endpoint conditions},
we integrate the energy identity \eqref{equ:energy and mode equations}
to obtain by H\"older's inequality, the time derivative estimates \eqref{equ:time derivative estimates,Z,V}
and the source norm \eqref{equ:source norm},
\begin{align*}
 |E_L(t)|
 &\lesssim M_T\int_t^T\lrs{\frac{\n{F(s)}_2}{s^3}
 +\frac{\de(T_0)^2M_T}{s^7}}ds\\
 &\lesssim\frac{M_T}{t^6}
 \lrs{\n{F}_{\mathcal Y}+\de(T_0)^2M_T}.
\end{align*}
Since $|a(t)-a_c|\leq\ep$ and $\vec Y^{\,*}\vec Z(a_c)=0$, we have
\begin{equation*}
 |\vec Y^{\,*}(L_c-L(t))z|\lesssim\ep\n{z}_{\dot H^1},
 \qquad |\vec Y^{\,*}\vec Z|\lesssim\ep.
\end{equation*}
Using $h_-(T_0)=0$ and $\lim_{s\uparrow T}h_+(s)=0$ in
\eqref{equ:two-sided endpoint conditions}, we integrate the equations for $h_+$ and $h_-$
in \eqref{equ:energy and mode equations} from $T$ and $T_0$, respectively,
and obtain by $\Ga>0$ and the source norm \eqref{equ:source norm},
\begin{align*}
 |h_\pm(t)|
 &\lesssim\int_{T_0}^T e^{-c|t-s|}\lrs{
 \n{F(s)}_2+\frac{(\ep+\de(T_0)^2)M_T}{s^3}}ds\\
 &\lesssim\frac{1}{t^3}\lrs{\n{F}_{\mathcal Y}
 +(\ep+\de(T_0)^2)M_T}.
\end{align*}
Combining the bounds for $E_L$ and $h_\pm$ with the coercivity estimate
\eqref{equ:coercivity of the linearized operator}, we get
\begin{align*}
 M_T^2
 &\lesssim M_T\n{F}_{\mathcal Y}+\n{F}_{\mathcal Y}^2
 +(\ep^2+\de(T_0)^2)M_T^2 \leq\frac12M_T^2+C\n{F}_{\mathcal Y}^2,
\end{align*}
where we chose $\ep$ small and $T_0$ large.
Combining $M_T\lesssim\n{F}_{\mathcal Y}$ with $|b(t)|\lesssim M_Tt^{-2}$, we arrive at
\begin{equation}\label{equ:two-sided energy estimate}
 \sup_{T_0\leq t<T}\lrs{
 t^3\n{(z(t),g(t))}_{\cH}+t^2|b(t)|}
 \lesssim\n{F}_{\mathcal Y}.
\end{equation}

For $T>T_0$ with $\log\log T\in\pi\mathbb Z$, we have $L(T)=L_c$ by
\eqref{equ:arc parameters}. We solve
\begin{equation*}
\begin{cases}
 \pa_t^2f_T+L(t)f_T=F,&t\in[T_0,T],\\
 (f_T,\pa_tf_T)(T)=(\vec Y\xi_T,-\vec Y\Ga\xi_T).
\end{cases}
\end{equation*}
For fixed $T$, we use the notation in \eqref{equ:Jacobi decomposition in moving inverse} for $f_T$.
By $\ell\vec Y=0$ and $L_c\vec Y=-\vec Y\Ga^2$, we have
\begin{equation*}
 (b,h_+,E_L)(T)=0.
\end{equation*}
Since $M_T<\wq$ for finite $T$, the conditions \eqref{equ:two-sided endpoint conditions}
hold whenever $h_-(T_0)=0$. Applying the uniform energy estimate
\eqref{equ:two-sided energy estimate} with $F=0$, we obtain
\begin{equation*}
 h_-(T_0)=0\quad\Longrightarrow\quad M_T=0\quad\Longrightarrow\quad\xi_T=0.
\end{equation*}
Thus, we may uniquely choose $\xi_T$ such that $h_-(T_0)=0$.

By the uniform estimate \eqref{equ:two-sided energy estimate}, we choose a sequence
$T_n\to\wq$ with $\log\log T_n\in\pi\mathbb Z$ such that
\begin{equation*}
 \vec f_{T_n}(T_0)\rightharpoonup\vec f(T_0)\quad\text{in }\cH.
\end{equation*}
We let $f$ solve $f_{tt}+L(t)f=F$ with the limiting data.
By the energy estimate for the linear wave equation and weak lower semicontinuity of the norm,
we pass to the limit in \eqref{equ:two-sided energy estimate} to obtain
\begin{gather*}
 \sup_{t\geq T_0}\lrs{t^3\n{(z(t),g(t))}_{\cH}+t^2|b(t)|}
 \lesssim\n{F}_{\mathcal Y},\\
 h_-(T_0)=0.
\end{gather*}

Applying \eqref{equ:two-sided energy estimate} with $T=\wq$ to the difference of two
such solutions, we conclude that the solution is unique and that $F\mapsto f$ is linear.
By the decomposition \eqref{equ:Jacobi decomposition in moving inverse},
the time derivative estimates \eqref{equ:time derivative estimates,Z,V}
and Sobolev's inequality, we obtain
\begin{equation}\label{equ:backward estimate,f}
\begin{gathered}
 (\Box-V)f=F,\qquad \vec f\in C([T_0,\wq),\cH),\\
\begin{aligned}
 \n{f(t)}_{\dot H^1}+\n{f(t)}_6+t\n{f_t(t)}_2
 &\lesssim t\n{(z(t),g(t))}_{\cH}+|b(t)| \lesssim t^{-2}\n{F}_{\mathcal Y}.
\end{aligned}
\end{gathered}
\end{equation}

We next correct the difference between $V$ and $5\Phi^4$.
By the definition \eqref{equ:incident wave expression},
the decay estimates \eqref{equ:decay estimates,Q}, \eqref{equ:spatial decay of incident waves}
and the pointwise estimates \eqref{equ:pointwise estimate,Phi}, we have
\begin{gather*}
 |H(\mu)|\lesssim\frac{\la}{\lra r},\\
 |Q^3\mu_j\psi_{k_j}|+t|\pa_t(Q^3\mu_j\psi_{k_j})|
 \lesssim\frac{\la}{\lra r^4}\qquad(1\leq j\leq J).
\end{gather*}
Using the pointwise estimates \eqref{equ:pointwise estimate,Phi}, we obtain
\begin{align*}
 |5\Phi^4-V-20Q^3H(\mu)|
 &\lesssim\frac{\la}{t\lra r^3}+\frac{\la^2}{\lra r^4} +\frac{\mathbf1_{\{4r>t\}}}{\lra r^4}.
\end{align*}
Using $\la=\frac{\de}{t}$, we derive
\begin{equation}\label{equ:oscillatory potential estimate}
 t^2\n{5\Phi^4-V-20Q^3H(\mu)}_3+t\n{5\Phi^4-V}_3
 \lesssim\de(t).
\end{equation}

By the estimate \eqref{equ:backward estimate,f} and H\"older's inequality, we obtain
\begin{align*}
 &\n{\lra{x}^2Q^3\mu_j\psi_{k_j}f}_2
 +t\n{\lra{x}^2\pa_t(Q^3\mu_j\psi_{k_j}f)}_2\\
 &\quad\lesssim\la\lrs{\n{f}_6+t\n{f_t}_2}
 \lesssim\frac{\de}{t^3}\n{F}_{\mathcal Y}.
\end{align*}
Applying Lemma~\ref{lemma:correction at a fixed frequency}\textup{(ii)}
with $\nu=k_j$, $n=0$, $e=3$ and $\ka=1$, we set
\begin{equation*}
 R=20\sum_{j=1}^J\operatorname{Re}
 \mathcal A\left(e^{ik_jt}S_{k_j}(Q^3\mu_j\psi_{k_j}f)\right).
\end{equation*}
By the fixed-frequency estimates \eqref{equ:pointwise estimates,Cnu}--\eqref{equ:energy bound,Cnu}, we have
\begin{equation}\label{equ:oscillatory correction R}
\begin{gathered}
 \vec R\in C([T_0,\wq),\cH),\\
\begin{aligned}
 &\n{R(t)}_6+\frac{1}{\sqrt t}\n{\pa_{t,x}R(t)}_2 +t\n{(\Box-V)R-20Q^3H(\mu)f}_2
 \lesssim\frac{\de}{t^3}\n{F}_{\mathcal Y}.
\end{aligned}
\end{gathered}
\end{equation}
We set
\begin{equation*}
 \wt{\mathcal K}_\Phi F=f+R.
\end{equation*}
By H\"older's inequality and the estimates \eqref{equ:backward estimate,f}--\eqref{equ:oscillatory correction R},
we obtain
\begin{align*}
 &\n{(\Box-5\Phi^4)\wt{\mathcal K}_\Phi F-F}_2\\
 &\quad\leq\n{(\Box-V)R-20Q^3H(\mu)f}_2\\
 &\qquad+\n{5\Phi^4-V-20Q^3H(\mu)}_3\n{f}_6 +\n{5\Phi^4-V}_3\n{R}_6\\
 &\quad\lesssim\frac{\de(t)}{t^4}\n{F}_{\mathcal Y}.
\end{align*}
By the source norm \eqref{equ:source norm},
\begin{equation*}
 \n{(\Box-5\Phi^4)\wt{\mathcal K}_\Phi F-F}_{\mathcal Y}
 \lesssim\de(T_0)\n{F}_{\mathcal Y}.
\end{equation*}
For large $T_0$, we obtain \eqref{equ:linearized equation,w} by a Neumann series with
\begin{equation*}
 \mathcal K_\Phi=\wt{\mathcal K}_\Phi
 \left[(\Box-5\Phi^4)\wt{\mathcal K}_\Phi\right]^{-1}.
\end{equation*}
By the estimates \eqref{equ:backward estimate,f} and \eqref{equ:oscillatory correction R}, we have
\begin{equation*}
 \n{\vec w(t)}_{\cH}\lesssim t^{-2}\n{F}_{\mathcal Y}.
\end{equation*}
Using the linearized equation \eqref{equ:linearized equation,w},
the pointwise bound \eqref{equ:pointwise estimate,Phi} and the Strichartz estimate
\cite[(2.10)]{CHS}, we obtain
\begin{align*}
 \n{w}_{L_s^5L_x^{10}([t,t+1])}
 &\lesssim\n{\vec w(t)}_{\cH}+\n{F}_{L_s^1L_x^2([t,t+1])} +\int_t^{t+1}\n{\Phi(s)}_{12}^4\n{w(s)}_6\,ds\\
 &\lesssim t^{-2}\n{F}_{\mathcal Y}.
\end{align*}
This proves \eqref{equ:approximate right inverse}.
\end{proof}

We now use Lemma~\ref{lemma:approximate right inverse}
to complete the proof of Proposition~\ref{prop:construction of a solution oscillating along a stationary arc}.

\begin{proof}[Proof of Proposition~\ref{prop:construction of a solution oscillating along a stationary arc}]
Setting $u=\Phi+\mathcal K_\Phi F$, we reduce the wave equation \eqref{equ:energy critical wave equation}
by the right inverse identity \eqref{equ:linearized equation,w} to
\begin{equation}\label{equ:fixed point equation,F}
 F=\mathcal N(F):=(\Phi+\mathcal K_\Phi F)^5-5\Phi^4\mathcal K_\Phi F-\Box\Phi.
\end{equation}
By H\"older's inequality, the pointwise bound \eqref{equ:pointwise estimate,Phi}
and the right inverse estimate \eqref{equ:approximate right inverse},
we obtain for $\n{F}_{\mathcal Y},\n{G}_{\mathcal Y}\leq1$,
\begin{align*}
 &t^4\n{\mathcal N(F)-\mathcal N(G)}_{L_s^1L_x^2([t,t+1])}\\
 &\quad\lesssim\sum_{j=2}^5t^{4-2j}
 (\n{F}_{\mathcal Y}+\n{G}_{\mathcal Y})^{j-1}\n{F-G}_{\mathcal Y}\\
 &\quad\lesssim(\n{F}_{\mathcal Y}+\n{G}_{\mathcal Y})\n{F-G}_{\mathcal Y}.
\end{align*}
By the residual estimate \eqref{equ:approximate solution,Phi}, we have
\begin{equation*}
 \n{\mathcal N(0)}_{\mathcal Y}=\n{\Phi^5-\Box\Phi}_{\mathcal Y}
 \lesssim\de(T_0).
\end{equation*}
For large $T_0$, we solve \eqref{equ:fixed point equation,F} by the contraction mapping theorem on the closed ball
\begin{equation*}
 \lr{F\in\mathcal Y:\n{F}_{\mathcal Y}\leq2\n{\mathcal N(0)}_{\mathcal Y}}.
\end{equation*}

Combining the approximate solution estimates \eqref{equ:approximate solution,Phi}
with the right inverse estimate \eqref{equ:approximate right inverse}, we obtain
\begin{equation}\label{equ:error estimate,u-Phi}
\begin{aligned}
 \n{\vec u(t)-\vec v(t)-(Q(t),0)}_{\cH}
 &\lesssim\frac{\de(t)}{\sqrt t}+\frac{\de(T_0)}{t^2}\\
 &\longrightarrow0\qquad(t\to\wq).
\end{aligned}
\end{equation}
By conservation of the free wave energy and the continuity of $a\mapsto Q(a)$
on $[a_c-\ep,a_c+\ep]$, we have
\begin{equation*}
 \sup_{t\geq T_0}\n{\vec u(t)}_{\cH}<\wq.
\end{equation*}
Restricting the arc to $[a_c-\ep,a_c+\ep]$ and translating $u,v$ by $T_0$,
we obtain \eqref{equ:oscillation along an arc of stationary solutions} with
\begin{gather*}
 a(t)=a_c+\ep\sin(\log\log(t+T_0)),\\
 t_n^\pm=\exp\lrs{\exp\lrs{2\pi n\pm\frac{\pi}{2}}}-T_0\longrightarrow\wq,\\
 a(t_n^\pm)=a_c\pm\ep=a_\pm.\qedhere
\end{gather*}
\end{proof}

\section{Further corollaries}\label{section:Further Corollaries}
In this section, we derive several further consequences of
Theorem~\ref{thm:soliton resolution along a prescribed sequence}
and the results in Section~\ref{section:Stationary Orbits and Their Spherical Geometry}.

\subsection{Wave dynamics}\label{sec:Wave Dynamics}
Let $u$ be a bounded forward-global solution with canonical free wave $v$ and let $(\be_{g},M_{g})_{g=1}^{d}$ be the pairs in Theorem~\ref{thm:soliton resolution along a prescribed sequence}.
By \eqref{equ:energy and momentum,decomposition}, we have
\begin{equation}\label{equ:energy momentum further corollaries}
 (E(u),P(u))=(E_{\mathrm{lin}}(v),P(v))+\sum_{g=1}^{d}\ga_{\be_{g}}M_{g}(1,\be_{g}).
\end{equation}
\begin{corollary}[Limits of the energy components]\label{cor:limits of the energy components}
We have
\begin{equation}\label{equ:limits of the energy components}
 \lim_{t\to\wq}
 \begin{pmatrix}
 \n{\nabla u(t)}_{2}^{2}\\
 \n{u_{t}(t)}_{2}^{2}\\
 \n{u(t)}_{6}^{6}
 \end{pmatrix}
 =E(u)\begin{pmatrix}1\\1\\0\end{pmatrix}
 +\lrs{\sum_{g=1}^{d}\frac{M_{g}}{\ga_{\be_{g}}}}
 \begin{pmatrix}2\\-1\\3\end{pmatrix}.
\end{equation}
In particular,
\begin{equation*}
 \lim_{t\to\wq}\lrs{\n{\nabla u(t)}_{2}^{2}-\n{u_{t}(t)}_{2}^{2}-\n{u(t)}_{6}^{6}}=0 .
\end{equation*}
\end{corollary}
\begin{proof}
By time reversal, unitarity and the weak convergence of the free wave in \eqref{equ:weak limit of a free wave}, we have
\begin{equation*}
\n{\nabla v(t)}_{2}^{2}-\n{v_{t}(t)}_{2}^{2}
=\lra{\vec{v}(2t),(v(0),-v_{t}(0))}_{\cH}\longrightarrow0 .
\end{equation*}
By conservation of the linear energy, we conclude that
\begin{equation*}
 \lim_{t\to\wq}\n{\nabla v(t)}_2^2
 =\lim_{t\to\wq}\n{v_t(t)}_2^2=E_{\mathrm{lin}}(v).
\end{equation*}
Along any sequence for which \eqref{equ:profile decomposition,masses} holds,
the mixed terms vanish by the parameter orthogonality
\eqref{equ:orthogonality of the parameters} and free wave decay \eqref{eq:free decay}.
Combining the traveling wave identities \eqref{equ:traveling wave,energy and momentum}
with the energy identity \eqref{equ:energy momentum further corollaries}, we obtain
\begin{equation*}
\begin{aligned}
 &\lim_{n\to\wq}\Big(\n{\nabla u(t_n)}_2^2,\n{u_t(t_n)}_2^2,\n{u(t_n)}_6^6\Big)\\
 &\quad=E_{\mathrm{lin}}(v)(1,1,0) +\sum_g M_g\lrs{\ga_{\be_g}+\frac{2}{\ga_{\be_g}},\ga_{\be_g}-\frac{1}{\ga_{\be_g}},\frac{3}{\ga_{\be_g}}}\\
 &\quad=E(u)(1,1,0)+\lrs{\sum_{g=1}^d\frac{M_g}{\ga_{\be_g}}}(2,-1,3).
\end{aligned}
\end{equation*}
By Theorem~\ref{thm:soliton resolution along a prescribed sequence}, every sequence $t_{n}\to\wq$ has such a subsequence, which proves \eqref{equ:limits of the energy components}.
\end{proof}

Next, we bound the total mass $\sum_{g=1}^{d}M_{g}$ in terms of $E(u)$ and $P(u)$
and hence derive a sufficient condition on the initial data
for fixed-profile soliton resolution.
\begin{corollary}[A criterion for fixed-profile soliton resolution]\label{cor:criterion in terms of energy and momentum}
We have
\begin{equation*}
 E(u)\geq\abs{P(u)},\qquad \sum_{g=1}^{d}M_{g}\leq\sqrt{E(u)^{2}-\abs{P(u)}^{2}}.
\end{equation*}
In particular, $u$ admits fixed-profile soliton resolution as in Conjecture~\ref{conj:fixed profile soliton resolution} whenever
\begin{equation*}
 E(u)^{2}-\abs{P(u)}^{2}<B_{0}^{2}.
\end{equation*}
\end{corollary}
\begin{proof}
Applying the triangle inequality in $\R^4$ to \eqref{equ:energy momentum further corollaries}, we get
\begin{align*}
 \sqrt{\abs{P(u)}^2+\lrs{\sum_g M_g}^2}
 &=\lrv{(P(v),0)+\sum_g M_g(\ga_{\be_g}\be_g,1)}\\
 &\leq\abs{P(v)}+\sum_g\ga_{\be_g}M_g \leq E_{\mathrm{lin}}(v)+\sum_g\ga_{\be_g}M_g=E(u).
\end{align*}
Thus,
\begin{align*}
 E(u)^2-\abs{P(u)}^2<B_0^2
 &\quad\Longrightarrow\quad\sum_g M_g<B<B_0
 \quad\Longrightarrow\quad u\in\Reach_B
\end{align*}
for some $B>0$. We conclude by Corollary~\ref{cor:threshold for fixed profile resolution}.
\end{proof}

In the radial case, the classification of stationary solutions
allows us to recover Conjecture~\ref{conj:fixed profile soliton resolution}
from the proof of Corollary~\ref{cor:equal mass soliton resolution},
without any restriction on the total mass.
This is precisely the part of \cite[Theorem~1]{DKMradial}.

\begin{proof}[Proof of the radial case of
Conjecture~\ref{conj:fixed profile soliton resolution}]
By uniqueness of the canonical free wave, $u-v$ is radial. Along any subsequence in
\eqref{equ:profile decomposition,masses}, we obtain by the parameter
orthogonality \eqref{equ:orthogonality of the parameters}
\begin{equation*}
 \sqrt{\la_{j,n}}\,(u-v)(t_n,a_{j,n}+\la_{j,n}\,\cdot)
 \rightharpoonup Q_j\circ S_{\be^j}\ne0\quad\text{in }\dot H^1.
\end{equation*}
By the radial Sobolev inequality, we have
\begin{equation*}
 \sqrt{\la_{j,n}}\,\abs{(u-v)(t_n,a_{j,n}+\la_{j,n}x)}
 \lesssim_u\lrv{x+\frac{a_{j,n}}{\la_{j,n}}}^{-\frac{1}{2}}.
\end{equation*}
Consequently, along any further subsequence,
\begin{align*}
 \frac{\abs{a_{j,n}}}{\la_{j,n}}\to\wq
 &\quad\Longrightarrow\quad
 \sqrt{\la_{j,n}}\,(u-v)(t_n,a_{j,n}+\la_{j,n}\,\cdot)\to0
 \quad\text{in }L^\wq_{\rm loc}
 \quad\Longrightarrow\quad Q_j=0,
\end{align*}
a contradiction. We pass to a subsequence and use the parameter limits
\eqref{equ:separation of parameters,intro} to get
\begin{equation*}
 \frac{a_{j,n}}{\la_{j,n}}\to b_j\in\R^3,\qquad
 \be^j=\lim_{n\to\wq}\frac{\la_{j,n}}{t_n}\frac{a_{j,n}}{\la_{j,n}}=0.
\end{equation*}
Thus,
\begin{equation*}
\begin{gathered}
 \la_{j,n}^{\frac{1}{2}}(u-v)(t_n,\la_{j,n}\cdot)
 \rightharpoonup Q_j(\cdot-b_j),\\
 Q_j(\cdot-b_j)\in\Sigma\cap\dot H^1_{\mathrm{rad}}
 =\lr{\pm\la^{-\frac{1}{2}}W\lrs{\frac{\cdot}{\la}}:\la>0}.
\end{gathered}
\end{equation*}
By the radial classification and the mass identity in
\eqref{equ:profile decomposition,masses}, we have
\begin{equation*}
 d\in\{0,1\},\qquad J\m(W)=\sum_{g=1}^{d}M_g.
\end{equation*}
As in the proof of Corollary~\ref{cor:equal mass soliton resolution}, we apply the
selection argument for \eqref{equ:equal mass selection} to the ordered scales
and signs to obtain
\begin{gather*}
 \vec u(t)-\vec v(t)=\sum_{j=1}^J\iota_j(t)\T_{\la_j(t),0,0}W+o_{\cH}(1),\\
 \iota(t)\in\{\pm1\}^J,\qquad
 \la_1(t)\ll\cdots\ll\la_J(t)\ll t\quad(J\geq1).
\end{gather*}
By the separation of the ordered scales and the weak convergence in
\eqref{equ:conformal orthogonality}, we have
\begin{equation*}
 \iota(s)\ne\iota(t)
 \quad\Longrightarrow\quad
 \n{(\vec u(s)-\vec v(s))-(\vec u(t)-\vec v(t))}_{\cH}\gtrsim_J 1,
 \qquad s,t\gg1.
\end{equation*}
By continuity of $\vec u-\vec v$, we conclude that $\iota$ is locally constant
on $[T,\wq)$ for $T$ sufficiently large.
Since this interval is connected, we have
\begin{equation*}
 \iota(t)=\iota(T),\qquad t\geq T. \qedhere
\end{equation*}
\end{proof}

We conclude this subsection with a rigidity result.
\begin{corollary}[Rigidity under recurrence]\label{cor:recurrence of the full phase}
Suppose that, for some $t_{0}\geq0$, there exist $t_{n}\to\wq$, $\la_{n}>0$ and $a_{n}\in\R^{3}$ such that
\begin{equation}\label{equ:recurrence up to scaling and translation}
 \begin{pmatrix}
 \la_{n}^{\frac{1}{2}}u(t_{n},a_{n}+\la_{n}\,\cdot)\\
 \la_{n}^{\frac{3}{2}}u_{t}(t_{n},a_{n}+\la_{n}\,\cdot)
 \end{pmatrix}
 \longrightarrow\vec{u}(t_{0})
 \quad\text{strongly in }\cH .
\end{equation}
Then
\begin{equation*}
 u\equiv0\qquad\text{or}\qquad u(t,x)=Q\bigl(S_{\be}(x-t\be)\bigr)
\end{equation*}
for some $Q\in\Sigma$ and $\abs{\be}<1$.
\end{corollary}
\begin{proof}
We may assume $\vec{u}(t_{0})\ne0$. Applying Theorem~\ref{thm:soliton resolution along a prescribed sequence} to the sequence in \eqref{equ:recurrence up to scaling and translation} and then Lemma~\ref{lemma:nonzero strong limit}, we obtain
\begin{equation*}
 v=0,\qquad J=1,\qquad \vec{u}(t_{0})=\T_{\la,a,\be}Q_{0},\qquad Q_{0}\in\Sigma .
\end{equation*}
By the formula for the traveling wave data \eqref{equ:traveling wave,initial data} and uniqueness for the Cauchy problem, the conclusion holds with
\begin{equation*}
 Q(y)=\la^{-\frac{1}{2}}Q_{0}\lrs{\frac{y-S_{\be}(a-t_{0}\be)}{\la}}\in\Sigma .\qedhere
\end{equation*}
\end{proof}

\subsection{Stationary conformal orbits}\label{sec:Stationary Conformal Orbits}
We next consider two consequences of the local constancy of the mass established in Lemma~\ref{lemma:local constancy of mass}\textup{(i)}.
\begin{corollary}[Local constancy of the intrinsic volume]\label{cor:local constancy of volume}
For every $0<B<\wq$ and $[X_{q}]\in\mathcal{X}_{B}$, there exists $\ep>0$ such that for all $[X_{r}]\in\mathcal{X}_{B}$,
\begin{equation*}
 d_{\mathrm{GH}}(X_{q},X_{r})<\ep
 \quad\Longrightarrow\quad
 \mathcal{H}^{3}(X_{r})=\mathcal{H}^{3}(X_{q})=3\m(q).
\end{equation*}
\end{corollary}
\begin{proof}
By the homeomorphism \eqref{equ:orbit metric homeomorphism} and the local constancy of the mass in
Lemma~\ref{lemma:local constancy of mass}\textup{(i)}, for some $\ep>0$, we have
\begin{equation*}
 d_{\mathrm{GH}}(X_q,X_r)<\ep\quad\Longrightarrow\quad\m(r)=\m(q).
\end{equation*}
The conclusion follows from the volume identity \eqref{equ:scalar curvature and volume,Xq}.
\end{proof}

To study compactness at a fixed mass, we put
\begin{equation*}
 \mathcal{S}_{\geq2}=\bigcup_{J\geq2}\lr{\sum_{j=1}^{J}\m(Q_j):Q_j\in\Sigma}.
\end{equation*}
For $\mathcal{I}\subset(0,\wq)$, we equip
\begin{equation*}
 \Mod(\mathcal{I})=\{[Q]:Q\in\Sigma,\ \m(Q)\in\mathcal{I}\},\qquad
 \Mod((0,B])=\Mod_{B},
\end{equation*}
with the strong $H^{1}(\Sthree)$ quotient topology on the spherical representatives.
\begin{corollary}[Compactness at nonresonant masses]\label{cor:compactness at nonresonant masses}
The set $\mathcal{S}_{\geq2}$ is countable and closed.
For every compact set $\mathcal{I}\subset(0,\wq)\setminus\mathcal{S}_{\geq2}$, we have
\begin{equation*}
 \Mod(\mathcal{I})\text{ is compact},\qquad \#(\m(\Sigma)\cap\mathcal{I})<\wq.
\end{equation*}
In particular, for every $c\in\m(\Sigma)\setminus\mathcal{S}_{\geq2}$, we have
\begin{equation*}
 \Mod(\{c\})\text{ is compact},\qquad \dist(c,\m(\Sigma)\setminus\{c\})>0.
\end{equation*}
Every connected component of $\Mod((0,\wq))$ meeting $\Mod(\{c\})$ is compact.
\end{corollary}
\begin{proof}
Countability follows from Lemma~\ref{lemma:local constancy of mass}\textup{(i)}.
To prove closedness, we take nonzero solutions $q_{i,n}$ of the Yamabe equation
\eqref{equ:Yamabe equation on the sphere} such that
\begin{equation*}
 k_n\m(W)\leq\sum_{i=1}^{k_n}\m(q_{i,n})\to b,\qquad k_n\geq2.
\end{equation*}
By the boundedness of the integer sequence $(k_n)$, we may assume $k_n=k$.
By the mass splitting \eqref{equ:Struwe decomposition,splitting of mass}, we pass to a common subsequence to get
\begin{gather*}
 b=\lim_{n\to\wq}\sum_{i=1}^k\m(q_{i,n})=\sum_{i=1}^k\sum_{j=1}^{J_i}\m(q_i^{(j)})\in\mathcal S_{\geq2},\qquad J_i\geq1.
\end{gather*}

Let $[q_n]\in\Mod(\mathcal I)$. By compactness of $\mathcal I$, we pass to a
subsequence along which $\m(q_n)$ converges in $\mathcal I$.
By the profile decomposition and mass splitting in
\eqref{equ:Struwe decomposition,splitting of mass}, we obtain along a further subsequence
\begin{gather*}
 q_n=\sum_{j=1}^J\rho(g_{j,n})q^{(j)}+o_{H^1}(1),\\
 \lim_{n\to\wq}\m(q_n)=\sum_{j=1}^J\m(q^{(j)})\in\mathcal I,\quad
 \mathcal I\cap\mathcal S_{\geq2}=\varnothing
 \quad\Longrightarrow\quad J=1.
\end{gather*}
Hence,
\begin{equation*}
 \rho(g_{1,n}^{-1})q_n\longrightarrow q^{(1)}\quad\text{in }H^1(\Sthree).
\end{equation*}
We conclude that $\Mod(\mathcal I)$ is compact. By Lemma~\ref{lemma:local constancy of mass}\textup{(i)},
its mass levels form a disjoint open cover, so
\begin{equation*}
 \#(\m(\Sigma)\cap\mathcal I)<\wq.
\end{equation*}

For $c\in\m(\Sigma)\setminus\mathcal{S}_{\geq2}$, we take $\mathcal{I}$ to be a small closed interval about $c$ disjoint from $\mathcal{S}_{\geq2}$.
Then $c$ is isolated in $\m(\Sigma)$ and $\Mod(\{c\})$ is compact.
By local constancy, each connected component meeting this level is a closed subset
of the compact space $\Mod(\{c\})$, and hence compact.
\end{proof}

\subsection{Optimality of Conjecture~\ref{conj:conformal soliton resolution}}\label{sec:optimality}
We prove the assertions in Remark~\ref{rem:optimality}.

\begin{proposition}\label{prop:stationary symmetry}
Let $T$ be a bounded real-linear operator on $\dot H^1(\R^3)$. Then
\begin{gather*}
 T\lrs{\la^{-\frac{1}{2}}W\lrs{\frac{\cdot-a}{\la}}}\in\Sigma\cup\{0\}\qquad(a\in\R^3,\ \la>0)\\[4pt]
 \Longleftrightarrow\quad T\in\{0\}\cup\{\pm\rho(g):g\in\G\}.
\end{gather*}
\end{proposition}
\begin{proof}
$\boldsymbol{\Longleftarrow}$. By conformal invariance \cite[Section~3.1.3]{DKMcompact}, we have
\begin{equation*}
 \rho(g)\Sigma=\Sigma=-\Sigma\qquad(g\in\G).
\end{equation*}

$\boldsymbol{\Longrightarrow}$. We transfer $T$ to $H^1(\Sthree)$ by the stereographic
correspondence \eqref{equ:stereographic covariance} with pole $(0,0,0,1)$. For
$z=(s,y)\in\R\times\R^4$, $s>\abs y$, we set
\begin{equation}\label{equ:stationary parameter family}
 q_z(\om)=\lrs{\frac{3}{4}}^{\frac{1}{4}} (s-y\cdot\om)^{-\frac{1}{2}},\qquad r_z=Tq_z.
\end{equation}
Completing the square in the ground state formula \eqref{equ:ground state mass bound}, we obtain
\begin{gather*}
 (s^2-\abs{y}^2)^{\frac{1}{4}} \Om^{\frac{1}{2}}q_z\circ\pi
 =\la^{-\frac{1}{2}} W\lrs{\frac{\cdot-a}{\la}},\\
 a=\frac{y'}{s-y_4},\qquad \la=\frac{\sqrt{s^2-\abs{y}^2}}{\sqrt{3}(s-y_4)},
\end{gather*}
where $y=(y',y_4)$. Thus, $(s^2-|y|^2)^{\frac{1}{4}}r_z$ solves the stationary equation
\eqref{equ:Yamabe equation on the sphere}. By the explicit formula \eqref{equ:stationary parameter family}
and the bounded linearity of $T$, we derive
\begin{equation}\label{equ:stationary parameter equations}
\begin{gathered}
 (\pa_s^2-\Delta_y)r_z=0,\qquad -\Delta_{\Sthree}r_z+\frac{3}{4}r_z=(s^2-\abs{y}^2)r_z^5,\\
 z\cdot\nabla_z r_z=-\frac{1}{2}r_z.
\end{gathered}
\end{equation}
For each multi-index $\al$, we obtain by \eqref{equ:stationary parameter family}
\begin{equation*}
 \left.\pa_y^\al q_{(1,y)}\right|_{y=0}=c_\al\om^\al,\qquad c_\al\ne0,
\end{equation*}
which, by a standard density argument, implies
\begin{equation}\label{equ:density of the stationary family}
 \overline{\operatorname{span} \{q_{(1,y)}:\abs{y}<\ep\}}^{\,H^1}=H^1(\Sthree)\qquad(0<\ep<1).
\end{equation}

By \eqref{equ:stationary parameter family}, the boundedness of $T$ and the stationary
regularity \eqref{equ:stationary regularity}, we have
\begin{equation}\label{equ:stationary parameter regularity}
 r_z\in C_z^\om H^1\cap C_z^0H^2.
\end{equation}
For $T\ne0$, by the ground state bound \eqref{equ:ground state mass bound}, the density
relation \eqref{equ:density of the stationary family} and the continuity in
\eqref{equ:stationary parameter regularity}, we have
\begin{equation*}
 r:=r_{(1,0)}\not\equiv0.
\end{equation*}
Using the regularity \eqref{equ:stationary parameter regularity}, the Sobolev embeddings
\begin{equation*}
 H^1\hookrightarrow L^6,\qquad H^2\hookrightarrow L^\wq,
\end{equation*}
and the product rule, we get
\begin{equation*}
 (s^2-\abs{y}^2)r_z^5\in C_z^3L^2\quad\Longrightarrow\quad r_z\in C_z^3H^2,
\end{equation*}
where the implication follows from elliptic regularity for the stationary equation in
\eqref{equ:stationary parameter equations}.
Applying $\pa_s^2-\Delta_y$ to the stationary equation in \eqref{equ:stationary parameter equations}, we derive
\begin{align*}
 0&=(\pa_s^2-\Delta_y)\big((s^2-\abs{y}^2)r_z^5\big)\\
 &=(s^2-\abs{y}^2)(\pa_s^2-\Delta_y)(r_z^5) +4z\cdot\nabla_z(r_z^5)+10r_z^5\\
 &=20(s^2-\abs{y}^2)r_z^3\left((\pa_s r_z)^2-\abs{\nabla_y r_z}^2\right),
\end{align*}
which shows that
\begin{equation}\label{equ:stationary null identity}
 (\pa_s r_z)^2=\abs{\nabla_y r_z}^2\qquad\text{on }\{r_z\ne0\}.
\end{equation}

By the homogeneity in \eqref{equ:stationary parameter equations},
\begin{equation*}
 \left.\pa_s r_z\right|_{z=(1,0)}=-\frac{1}{2}r.
\end{equation*}
Thus, we set
\begin{equation*}
 \vp=-\frac{\nabla_y r_z}{\pa_s r_z}\qquad\text{on }O,
\end{equation*}
where $O\Subset\{r\ne0\}$ is a nonempty ball and $z$ is sufficiently close to $(1,0)$. By the
parameter equations \eqref{equ:stationary parameter equations} and the identity
\eqref{equ:stationary null identity}, we have
\begin{equation}\label{equ:stationary direction equations}
 \abs{\vp}=1,\qquad z\cdot\nabla_z\vp=0,\qquad (\pa_s^2-\Delta_y) (\vp\pa_s r_z)=0.
\end{equation}
Taking the scalar product of the last equation in \eqref{equ:stationary direction equations}
with $\vp/\pa_s r_z$ and using \eqref{equ:stationary parameter equations} and
\eqref{equ:stationary direction equations}, we arrive at
\begin{align*}
 0&=\frac{\vp\cdot(\pa_s^2-\Delta_y)(\vp\pa_s r_z)}{\pa_s r_z} =\vp\cdot(\pa_s^2-\Delta_y)\vp\\
 &=\abs{\nabla_y\vp}^2-\abs{\pa_s\vp}^2 =\abs{\nabla_y\vp}^2-\frac{\abs{y\cdot\nabla_y\vp}^2}{s^2}\\
 &\geq\left(1-\frac{\abs{y}^2}{s^2}\right)\abs{\nabla_y\vp}^2,
\end{align*}
which, together with $s>\abs y$ and the homogeneity in
\eqref{equ:stationary direction equations}, implies $\nabla_z\vp=0$. By the homogeneity in
\eqref{equ:stationary parameter equations} and the definition of $\vp$,
\begin{equation*}
 \nabla_z r_z=-\frac{r_z(1,-\vp)}{2(s-y\cdot\vp)}
\quad\Longrightarrow\quad \nabla_z\lrs{(s-y\cdot\vp)^{\frac{1}{2}}r_z}=0.
\end{equation*}
Evaluating at $z=(1,0)$, we obtain
\begin{equation}\label{equ:stationary level set}
 r_z=\frac{r}{\sqrt{s-y\cdot\vp}},\qquad \vp=\frac{2}{r} \left.\nabla_y r_z\right|_{z=(1,0)}.
\end{equation}

Differentiating the stationary equation in \eqref{equ:stationary parameter equations} at
$z=(1,0)$, we obtain by elliptic regularity
\begin{equation*}
 \left.\pa_{y_i}r_z\right|_{z=(1,0)}
 \in\ker\left(-\Delta_{\Sthree} +\frac{3}{4}-5r^4\right) \subset C^\wq(\Sthree),
\end{equation*}
which, together with
\eqref{equ:stationary direction equations}--\eqref{equ:stationary level set}, implies
$\vp\in C^\wq(O,\Sthree)$. For $x\in O$ and $\xi\perp\vp(x)$, we substitute
\eqref{equ:stationary level set} with $z=(1,t\xi)$ into the stationary equation in
\eqref{equ:stationary parameter equations} and compare the coefficients of $t^2$ at $x$,
\begin{equation*}
 -r(x)^5\abs{\xi}^2
 =\frac{3}{8}\lrs{-\Delta_{\Sthree}+\frac{3}{4}}\big(r(\xi\cdot\vp)^2\big)(x)
 =-\frac{3}{4}r(x)\abs{(d\vp_x)^*\xi}^2,
\end{equation*}
where we used $\xi\cdot\vp(x)=0$. Thus, we have
\begin{equation}\label{equ:stationary conformal metric}
 \abs{(d\vp_x)^*\xi}^2=\frac{4}{3}r(x)^4\abs{\xi}^2
 \quad\Longrightarrow\quad \frac{3}{4}\vp^*g_0=r^4g_0.
\end{equation}

By Liouville's theorem, as in Section~\ref{sec:The Collapsed Nodal Metric}, we have $\vp=g|_O$
for some $g\in\G$. By \eqref{equ:stationary level set}--\eqref{equ:stationary conformal metric}
and the conformal action \eqref{equ:conformal action on the sphere}, we obtain,
for some $\ve=\pm1$,
\begin{equation}\label{equ:stationary action on a ball}
 r=\ve J_g^{\frac{1}{6}}q_{(1,0)},
 \qquad Tq_z=\ve J_g^{\frac{1}{6}}q_z\circ g=\ve\rho(g^{-1})q_z\qquad\text{on }O.
\end{equation}
By the analyticity of stationary solutions in
Section~\ref{sec:The Stationary Quotient and Analytic Arcs}, the identity
\eqref{equ:stationary action on a ball} for $Tq_z$ extends to $\Sthree$ for $z$ near $(1,0)$,
which, together with the density relation \eqref{equ:density of the stationary family}, implies
\begin{equation*}
 T=\ve\rho(g^{-1}). \qedhere
\end{equation*}
\end{proof}

We next apply Proposition~\ref{prop:stationary symmetry} to isometries of the stationary set.

\begin{corollary}\label{cor:stationary distance}
Let $\m(W)\leq B\leq\wq$. Suppose that
\begin{equation*}
 F:\{Q\in\Sigma:\m(Q)\leq B\} \longrightarrow\Sigma
\end{equation*}
preserves the $\dot H^1$-distance. Then there exist $g\in\G$ and $\ve=\pm1$ such that
\begin{equation*}
 F(Q)=\ve\rho(g)Q\qquad(Q\in\operatorname{dom}F).
\end{equation*}
\end{corollary}
\begin{proof}
Since $\operatorname{dom}F=-\operatorname{dom}F$ and $\operatorname{dom}F$ contains all
translates and dilates of $W$, the density relation
\eqref{equ:density of the stationary family} implies
\begin{equation*}
 \overline{\operatorname{span} \{Q-W:Q\in\operatorname{dom}F\}}^{\,\dot H^1}=\dot H^1(\R^3),
\end{equation*}
which, together with the polarization identity, implies that $F$ extends uniquely to an affine
isometric embedding
\begin{equation}\label{equ:affine stationary isometry}
 F(Q)=TQ+f,\qquad f=F(W)-TW,
\end{equation}
where $T$ is a linear isometry on $\dot H^1$.

For $P,Q\in\operatorname{dom}F$ with $P\ne\pm Q$, we use the stationary equation
\eqref{equ:stationary equation,Q} and expand the fifth powers by
\eqref{equ:affine stationary isometry} to derive
\begin{align*}
 0 &=-\Delta\sum_{\sigma=\pm1} \big(F(\sigma P)-F(\sigma Q)\big)\\
 &=\sum_{\sigma=\pm1} \big(F(\sigma P)^5-F(\sigma Q)^5\big)\\
 &=10f\,T(P-Q)\,T(P+Q)\big(2f^2+(TP)^2+(TQ)^2\big).
\end{align*}
By \eqref{equ:affine stationary isometry} and the analyticity of stationary solutions in
Section~\ref{sec:The Stationary Quotient and Analytic Arcs}, the functions
\begin{gather*}
 2f=F(P)+F(-P),\\
 2TP=F(P)-F(-P),\qquad 2TQ=F(Q)-F(-Q)
\end{gather*}
are real analytic. Since $T$ is an isometry and $P\ne\pm Q$, we have $T(P\pm Q)\not\equiv0$.
By analyticity, we conclude that $f=0$. The conclusion follows from Proposition~\ref{prop:stationary symmetry}.
\end{proof}

We now compare soliton resolution under the symmetry groups in Remark~\ref{rem:optimality}. Let
$H$ be as in Remark~\ref{rem:optimality}. By Corollary~\ref{cor:stationary distance},
\begin{equation*}
 H\subseteq\{\pm\rho(g):g\in\G\}.
\end{equation*}
We set
\begin{equation*}
 \mathcal R(H):=\left\{u\in\bigcup_{B>0}\Reach_B:
 \begin{gathered}
  \exists\,J\geq0,\ (Q_j,\be^j)_{j=1}^J,\\
  \forall\,t_n\to\wq,\quad\exists\,(\la_{j,n},a_{j,n},h_{j,n})_{j=1}^J,\\
  \displaystyle\vec u(t_n)-\vec v(t_n)
 =\sum_{j=1}^{J}\T_{\la_{j,n},a_{j,n},\be^j}(h_{j,n}Q_j)+o_{\cH}(1),\\
  h_{j,n}\in H\cap\{\pm\rho(k):k\in O(4)\}
 \end{gathered}
 \right\},
\end{equation*}
where $v$ is characterized by \eqref{equ:free radiation,exterior convergence}, the parameters
satisfy \eqref{equ:separation of parameters,intro}, and the profiles and velocities satisfy the
compatibility conditions in \eqref{equ:profile decomposition,masses}.

\begin{corollary}[Choice of profile classes]\label{cor:choice of profile classes}
Let $\G^+$ be the orientation-preserving conformal group.

\textup{(i)}\enspace We have
\begin{equation*}
 \mathcal R(H)\subseteq\mathcal R(\rho(\G)).
\end{equation*}

\textup{(ii)}\enspace For any solution $u_*$ constructed in \cite[Theorem~1.1]{CHS}
or \cite[Theorem~1.1]{CHStower}, the following are equivalent
\begin{align*}
 \textup{(a)}\quad& u_*\in\mathcal R(H),\\
 \textup{(b)}\quad& \rho(\G^+)\subseteq H,\\
 \textup{(c)}\quad& \mathcal R(H)=\mathcal R(\rho(\G)).
\end{align*}
\end{corollary}
\begin{proof}[Proof of \textup{(i)}]
For
\begin{equation*}
 L=\G\quad\text{or}\quad L=\Stab(\wq)=\{g\in\G:g(\wq)=\wq\},
\end{equation*}
we set $L^+=L\cap\G^+$ and prove
\begin{equation}\label{equ:resolution under the positive subgroup}
 \mathcal R(\{\pm\rho(g):g\in L\})=\mathcal R(\rho(L^+)).
\end{equation}

$\boldsymbol{\supseteq}$. This follows from
\begin{equation*}
 \rho(L^+)\subseteq\{\pm\rho(g):g\in L\}.
\end{equation*}

$\boldsymbol{\subseteq}$. Let
\begin{equation*}
 u\in\mathcal R(\{\pm\rho(g):g\in L\}).
\end{equation*}
By the compactness of $L\cap O(4)$ and the strong continuity of $\rho$, we obtain the localized
decomposition \eqref{equ:profile decomposition at a fixed velocity} along a subsequence of any
sequence $t_n\to\wq$, with
\begin{equation*}
 h_{j,n}\in L^+,\qquad P_j\in\{\pm\rho(k)Q_j:k\in L\cap O(4)\}.
\end{equation*}
Since $[L:L^+]=2$, the set
\begin{equation}\label{equ:finite candidate orbits}
 \bigcup_{j=1}^{J}\{\pm\rho(g)Q_j:g\in L\}
\end{equation}
consists of at most $4J$ distinct $L^+$-orbits, which are closed by the weak convergence in
\eqref{equ:conformal orthogonality} and hence pairwise separated in the $L^+$-quotient metric.

Replacing the isolation condition \eqref{equ:isolation of the conformal orbits} by the
separation of the $L^+$-orbits in \eqref{equ:finite candidate orbits}, we apply the matching
and continuity arguments in Section~\ref{section:Uniqueness of Conformal Orbits} and the
parameter reduction
\eqref{equ:conformal factorization}--\eqref{equ:distance to fixed conformal orbits} to obtain
\begin{equation*}
 u\in\mathcal R(\rho(L^+)).
\end{equation*}
Taking $L=\G$ in \eqref{equ:resolution under the positive subgroup}, we have
\begin{equation*}
 \mathcal R(H)\subseteq\mathcal R(\{\pm\rho(g):g\in\G\})
 =\mathcal R(\rho(\G^+))=\mathcal R(\rho(\G)).\qedhere
\end{equation*}
\end{proof}

\begin{proof}[Proof of \textup{(ii)}]
We take $L=\Stab(\wq)$ and first prove
\begin{equation}\label{equ:resolution of the oscillating examples}
 u_*\in\mathcal R(\rho(\G)) \setminus\mathcal R(\rho(L^+)).
\end{equation}
By \cite[(1.9)--(1.10)]{CHS} and
\cite[(1.4)--(1.6) and the proof of Proposition~2.2]{CHStower}, we have
\begin{equation}\label{equ:compact motion in a conformal orbit}
 \vec u_*(t)-\vec v(t)=(Q(t),0)+o_{\cH}(1),\qquad \{Q(t):t\gg1\}\Subset[Q].
\end{equation}
By the compactness in \eqref{equ:compact motion in a conformal orbit}, the argument for
\eqref{equ:single stationary limit} yields the exterior convergence \eqref{equ:free radiation,exterior convergence}.
Along a subsequence of any sequence $t_n\to\wq$, \eqref{equ:compact motion in a conformal orbit}
gives a decomposition satisfying \eqref{equ:profile decomposition,masses}--\eqref{equ:separation of parameters,intro} with
\begin{equation*}
 J=d=1,\qquad \be^1=\be_1=0,\qquad M_1=\m(Q).
\end{equation*}
Applying the parameter reduction \eqref{equ:conformal factorization}--\eqref{equ:distance to fixed conformal orbits}, we obtain
\begin{equation*}
 u_*\in\mathcal R(\rho(\G)).
\end{equation*}
By \cite[(1.10)]{CHS} and \cite[(1.6)]{CHStower}, there exist sequences
\begin{equation}\label{equ:distinct similarity limits}
 t_n^\pm\to\wq,\qquad Q(t_n^\pm)\to Q^\pm\quad\text{in }\dot H^1,\qquad Q^+\notin\rho(L^+)Q^-.
\end{equation}
By the compactness of $L^+\cap O(4)$, Lemma~\ref{lemma:nonzero strong limit} and the traveling
wave data \eqref{equ:traveling wave,initial data}, applied to the strong limits in
\eqref{equ:compact motion in a conformal orbit}--\eqref{equ:distinct similarity limits} as in
Section~\ref{sec:From Conformal Soliton Resolution to Isolation}, we have
\begin{align*}
 u_*\in\mathcal R(\rho(L^+)) &\quad\Longrightarrow\quad J=1,
 \quad\be^1\cdot\nabla Q^-=0\quad\Longrightarrow\quad \be^1=0\\
 &\quad\Longrightarrow\quad Q^\pm\in\rho(L^+)Q_1\quad\Longrightarrow\quad Q^+\in\rho(L^+)Q^-,
\end{align*}
where we used $0\ne Q^-\in L^6$ and the conformal factorization
\eqref{equ:conformal factorization}. This contradicts \eqref{equ:distinct similarity limits}
and proves \eqref{equ:resolution of the oscillating examples}.

\textbf{(b) $\boldsymbol{\Longrightarrow}$ (c).}\enspace By (i) and the resolution identity
\eqref{equ:resolution under the positive subgroup}, we have
\begin{equation*}
 \mathcal R(\rho(\G))=\mathcal R(\rho(\G^+))
\subseteq\mathcal R(H)\subseteq\mathcal R(\rho(\G)).
\end{equation*}

\textbf{(c) $\boldsymbol{\Longrightarrow}$ (a).}\enspace By
\eqref{equ:resolution of the oscillating examples},
\begin{equation*}
 u_*\in\mathcal R(\rho(\G))=\mathcal R(H).
\end{equation*}

\textbf{(a) $\boldsymbol{\Longrightarrow}$ (b).}\enspace By
\eqref{equ:resolution under the positive subgroup} and
\eqref{equ:resolution of the oscillating examples}, we have
\begin{equation*}
 H\not\subseteq\{\pm\rho(g):g\in L\}.
\end{equation*}
Thus, there exists $\ve\rho(g)\in H$ with $g(\wq)\ne\wq$. Composing $g$ on the left with a
translation, we may assume $g(\wq)=0$.

Since $(Kg)(\wq)=\wq$, we have $Kg\in L$. By the similarity decomposition,
\begin{equation*}
 \{(Kg)\tau_b(Kg)^{-1}:b\in\R^3\}=\{\tau_b:b\in\R^3\},
\end{equation*}
where
\begin{equation*}
 K(x)=\frac{x}{\abs{x}^2},\qquad \tau_b(x)=x+b.
\end{equation*}
Consequently,
\begin{equation}\label{equ:conjugated translations}
 \{\rho(K\tau_bK):b\in\R^3\}
 =\{\rho(g)\rho(\tau_b)\rho(g)^{-1}:b\in\R^3\}\subseteq H.
\end{equation}

For $\vec e,\vec f\in\mathbb S^2$, we have
\begin{equation*}
 R_{\vec e}K=\tau_{\vec e}(K\tau_{-\vec e}K)\tau_{\vec e},\qquad
 (R_{\vec e}K)(R_{\vec f}K)=R_{\vec e}R_{\vec f},
\end{equation*}
where $R_{\vec e}(x)=x-2(x\cdot\vec e)\vec e$. By \eqref{equ:conjugated translations},
\begin{equation*}
 \rho(R_{\vec e}K)\in H\qquad(\vec e\in\mathbb S^2),
 \qquad \rho(SO(3))=\{\rho(R_{\vec e}R_{\vec f}): \vec e,\vec f\in\mathbb S^2\}\subseteq H.
\end{equation*}
Together with translations and dilations, we obtain $\rho(L^+)\subseteq H$. For $h\in\G^+$ with
$h(\wq)\ne\wq$, we have
\begin{equation*}
 (R_{\vec e}K)\tau_{-h(\wq)}h\in L^+\quad\Longrightarrow\quad \rho(h)\in H.
\end{equation*}
Thus, $\rho(\G^+)\subseteq H$.
\end{proof}

\section*{AI disclosure}

In 2014, two of us (J.H. and X.C.) organized a seminar devoted to soliton
resolution, with the nonlinear Schr\"odinger equation as its initial focus.
Drawing on the literature discussed in \cite[Section~1.1]{CHS5}, we
subsequently noticed that radiation could move a sign-changing stationary
core through its conformal orbit and sustain recurrent changes of shape
modulo spatial similarities. After obtaining a corresponding construction
for the nonlinear Schr\"odinger equation, we turned to the nonlinear wave
equation, motivated by the expectation that radiation would have a weaker
influence on the core. This led to the papers \cite{CHS,CHS5,CHStower}.

The counterexamples in those papers suggested allowing each core to
evolve within a fixed conformal class. We then noticed a possible
connection between this dynamical formulation and the isolation of
stationary conformal orbits. In the present paper, we establish this
equivalence and characterize the same isolation property through the
intrinsic geometry of Yamabe metrics.

We formulated the main ideas of this paper. Although we noticed a
possible connection with the intrinsic geometry of Yamabe metrics,
developing this connection required methods outside our usual areas of
expertise. We therefore directed ChatGPT Astra~6.2 to develop
the geometric formulation and proof presented here. We also used ChatGPT
to assist with language editing and polishing.


\begin{thebibliography}{99}
\renewcommand{\baselinestretch}{1.00}\small
\rightskip=0pt plus 5em

\bibitem{Agmon}
S.~Agmon, \emph{Spectral properties of Schr\"odinger operators and scattering theory},
Ann. Scuola Norm. Sup. Pisa Cl. Sci. (4) \textbf{2}~(1975),~\href{https://www.numdam.org/item/ASNSP_1975_4_2_2_151_0/}{151--218}.

\bibitem{AH}
B.~Ammann and E.~Humbert, \emph{The second Yamabe invariant}, J. Funct. Anal. \textbf{235}~(2006),~\href{https://doi.org/10.1016/j.jfa.2005.11.006}{377--412}.

%\bibitem{Aryan}
%S.~Aryan, \emph{Continuous-in-time bubbling for the energy-critical heat flow}, \mbox{\href{https://arxiv.org/abs/2512.18840v3}{arXiv:2512.18840v3} (2026)}.

\bibitem{Aubin}
T.~Aubin, \emph{Probl\`emes isop\'erim\'etriques et espaces de Sobolev}, J. Differential Geom. \textbf{11}~(1976),~\href{https://doi.org/10.4310/jdg/1214433725}{573--598}.

%\bibitem{BG}
%H.~Bahouri and P.~G\'erard, \emph{High frequency approximation of solutions to critical nonlinear wave equations},
%Amer. J. Math. \textbf{121}~(1999),~\href{https://doi.org/10.1353/ajm.1999.0001}{131--175}.

\bibitem{BC}
A.~Bahri and S.~Chanillo, \emph{The difference of topology at infinity in changing-sign Yamabe problems on $\mathbb{S}^{3}$ (the case of two masses)},
Comm. Pure Appl. Math. \textbf{54}~(2001),~\href{https://doi.org/10.1002/1097-0312\%28200104\%2954\%3A4\%3C450\%3A\%3AAID-CPA2\%3E3.0.CO\%3B2-Y}{450--478}.

\bibitem{BM}
E.~Bierstone and P.~D.~Milman, \emph{Semianalytic and subanalytic sets}, Inst. Hautes \'Etudes Sci. Publ. Math. \textbf{67}~(1988),~\href{https://doi.org/10.1007/BF02699126}{5--42}.

\bibitem{BK}
H.~Br\'ezis and T.~Kato, \emph{Remarks on the Schr\"odinger operator with singular complex potentials},
J. Math. Pures Appl. (9) \textbf{58}~(1979),~\href{https://sites.math.rutgers.edu/~brezis/PUBlications/070journal.pdf}{137--151}.

\bibitem{BrezisLieb}
H.~Br\'ezis and E.~Lieb, \emph{A relation between pointwise convergence of functions and convergence of functionals},
Proc. Amer. Math. Soc. \textbf{88}~(1983),~\href{https://doi.org/10.1090/S0002-9939-1983-0699419-3}{486--490}.

\bibitem{BBI}
D.~Burago, Yu.~Burago, and S.~Ivanov, \emph{\href{https://doi.org/10.1090/gsm/033}{A Course in Metric Geometry}},
Graduate Studies in Mathematics, vol.~33, American Mathematical Society, Providence, RI, 2001.

\bibitem{CGS}
L.~A.~Caffarelli, B.~Gidas, and J.~Spruck, \emph{Asymptotic symmetry and local behavior of semilinear elliptic equations with critical Sobolev growth},
Comm. Pure Appl. Math. \textbf{42}~(1989),~\href{https://doi.org/10.1002/cpa.3160420304}{271--297}.

\bibitem{CT}
J.~Campos and M.~Tarallo, \emph{Large minimal period orbits of periodic autonomous systems},
Nonlinearity \textbf{17}~(2004),~\href{https://doi.org/10.1088/0951-7715/17/1/020}{357--370}.

%\bibitem{CCR}
%A.~Carlotto, O.~Chodosh, and Y.~A.~Rubinstein, \emph{Slowly converging Yamabe flows}, Geom. Topol. \textbf{19}~(2015),~\href{https://doi.org/10.2140/gt.2015.19.1523}{1523--1568}.

\bibitem{CHStower}
X.~Chen, J.~Holmer, and S.~Shen, \emph{Conformal oscillation, a global Kelvin tower, and concentric Type~II blow-up for the three-dimensional quintic wave equation},
\mbox{\href{https://arxiv.org/abs/2611.41699v1}{arXiv:2611.41699v1} (2026)}.

\bibitem{CHS}
X.~Chen, J.~Holmer, and S.~Shen, \emph{A counterexample to fixed-profile soliton resolution for the three-dimensional quintic wave equation},
\mbox{\href{https://arxiv.org/abs/2611.17291v2}{arXiv:2611.17291v2} (2026)}.

\bibitem{CHS5}
X.~Chen, J.~Holmer, and S.~Shen, \emph{Radiation and persistent shape dynamics for the five-dimensional energy-critical nonlinear wave equation},
\mbox{\href{https://arxiv.org/abs/2611.17243v2}{arXiv:2611.17243v2} (2026)}.

%\bibitem{Ciobotaru}
%C.~Ciobotaru, \emph{A unified proof of the Howe--Moore property}, J. Lie Theory \textbf{25}~(2015),~\href{https://doi.org/10.5802/jolt.828}{65--89}.

\bibitem{CP}
M.~Clapp and A.~Pistoia, \emph{Symmetries, Hopf fibrations and supercritical elliptic problems},
in \emph{Mathematical Congress of the Americas} (J.~A.~de la Pe\~na, J.~A.~L\'opez-Mimbela, M.~Nakamura, and J.~Petean, eds.), Contemp. Math., vol.~656, American Mathematical Society, Providence, RI, 2016, pp.~\href{https://doi.org/10.1090/conm/656/13100}{1--12}.

\bibitem{CPW}
M.~Clapp, A.~Pistoia, and T.~Weth, \emph{An upper bound for the least energy of a nodal solution to the Yamabe equation on the sphere},
Minimax Theory Appl. \textbf{7}~(2022),~\href{https://www.heldermann.de/MTA/MTA07/MTA072/mta07008.htm}{173--184}.

\bibitem{CDKM}
C.~Collot, T.~Duyckaerts, C.~E.~Kenig, and F.~Merle, \emph{Non-radial soliton resolution for the energy critical wave equation for initial data with compact support},
Discrete Contin. Dyn. Syst. \textbf{56}~(2026),~\href{https://doi.org/10.3934/dcds.2026115}{501--556}.

%\bibitem{CoteLaurent}
%R.~C\^ote and C.~Laurent, \emph{Concentration close to the cone for linear waves}, Rev. Mat. Iberoam. \textbf{40}~(2024),~\href{https://doi.org/10.4171/RMI/1399}{201--250}.

\bibitem{DMPPi}
M.~del Pino, M.~Musso, F.~Pacard, and A.~Pistoia, \emph{Large energy entire solutions for the Yamabe equation},
J. Differential Equations \textbf{251}~(2011),~\href{https://doi.org/10.1016/j.jde.2011.03.008}{2568--2597}.

\bibitem{Ding}
W.~Y.~Ding, \emph{On a conformally invariant elliptic equation on $\mathbb{R}^{n}$}, Comm. Math. Phys. \textbf{107}~(1986),~\href{https://doi.org/10.1007/BF01209398}{331--335}.

\bibitem{DJKM}
T.~Duyckaerts, H.~Jia, C.~E.~Kenig, and F.~Merle, \emph{Soliton resolution along a sequence of times for the focusing energy critical wave equation},
Geom. Funct. Anal. \textbf{27}~(2017),~\href{https://doi.org/10.1007/s00039-017-0418-7}{798--862}.

%\bibitem{DKMannuli}
%T.~Duyckaerts, C.~E.~Kenig, and F.~Merle, \emph{Universality of blow-up profile for small radial type II blow-up solutions of the energy-critical wave equation},
%J. Eur. Math. Soc. \textbf{13}~(2011),~\href{https://doi.org/10.4171/JEMS/261}{533--599}.

\bibitem{DKMuniversality}
T.~Duyckaerts, C.~E.~Kenig, and F.~Merle, \emph{Universality of the blow-up profile for small type II blow-up solutions of the energy-critical wave equation: the nonradial case},
J. Eur. Math. Soc. \textbf{14}~(2012),~\href{https://doi.org/10.4171/JEMS/336}{1389--1454}.

\bibitem{DKMradial}
T.~Duyckaerts, C.~E.~Kenig, and F.~Merle, \emph{Classification of radial solutions of the focusing, energy-critical wave equation},
Camb. J. Math. \textbf{1}~(2013),~\href{https://doi.org/10.4310/CJM.2013.v1.n1.a3}{75--144}.

\bibitem{DKMprofiles}
T.~Duyckaerts, C.~E.~Kenig, and F.~Merle, \emph{Profiles for bounded solutions of dispersive equations, with applications to energy-critical wave and Schr\"odinger equations},
Commun. Pure Appl. Anal. \textbf{14}~(2015),~\href{https://doi.org/10.3934/cpaa.2015.14.1275}{1275--1326}.

\bibitem{DKM}
T.~Duyckaerts, C.~E.~Kenig, and F.~Merle, \emph{Concentration-compactness and universal profiles for the non-radial energy critical wave equation},
Nonlinear Anal. \textbf{138}~(2016),~\href{https://doi.org/10.1016/j.na.2015.12.027}{44--82}.

\bibitem{DKMglobal}
T.~Duyckaerts, C.~E.~Kenig, and F.~Merle, \emph{Global existence for solutions of the focusing wave equation with the compactness property},
Ann. Inst. H. Poincar\'e C Anal. Non Lin\'eaire \textbf{33}~(2016),~\href{https://doi.org/10.1016/j.anihpc.2015.08.002}{1675--1690}.

\bibitem{DKMcompact}
T.~Duyckaerts, C.~E.~Kenig, and F.~Merle, \emph{Solutions of the focusing nonradial critical wave equation with the compactness property},
Ann. Sc. Norm. Super. Pisa Cl. Sci. (5) \textbf{15}~(2016),~\href{https://doi.org/10.2422/2036-2145.201402_001}{731--808}.

\bibitem{DKMscattering}
T.~Duyckaerts, C.~E.~Kenig, and F.~Merle, \emph{Scattering profile for global solutions of the energy-critical wave equation},
J. Eur. Math. Soc. \textbf{21}~(2019),~\href{https://doi.org/10.4171/JEMS/882}{2117--2162}.

%\bibitem{DKMexterior}
%T.~Duyckaerts, C.~E.~Kenig, and F.~Merle, \emph{Exterior energy bounds for the critical wave equation close to the ground state},
%Comm. Math. Phys. \textbf{379}~(2020),~\href{https://doi.org/10.1007/s00220-020-03757-6}{1113--1175}.

%\bibitem{DKMActa}
%T.~Duyckaerts, C.~E.~Kenig, and F.~Merle, \emph{Soliton resolution for the radial critical wave equation in all odd space dimensions},
%Acta Math. \textbf{230}~(2023),~\href{https://doi.org/10.4310/ACTA.2023.v230.n1.a1}{1--92}.

\bibitem{EM}
M.~Engelstein and D.~Mendelson, \emph{Non-uniqueness of bubbling for wave maps}, Ars Inven. Anal. (2022),~\href{https://doi.org/10.15781/kz11-np83}{Paper No.~5}.

%\bibitem{FM}
%P.~M.~N.~Feehan and M.~Maridakis, \emph{\L{}ojasiewicz--Simon gradient inequalities for analytic and Morse--Bott functions on Banach spaces},
%J. Reine Angew. Math. \textbf{765}~(2020),~\href{https://doi.org/10.1515/crelle-2019-0029}{35--67}.

\bibitem{FPP}
J.~C.~Fern\'andez, O.~Palmas, and J.~Petean, \emph{Supercritical elliptic problems on the round sphere and nodal solutions to the Yamabe problem in projective spaces},
Discrete Contin. Dyn. Syst. \textbf{40}~(2020),~\href{https://doi.org/10.3934/dcds.2020123}{2495--2514}.

\bibitem{FP}
J.~C.~Fern\'andez and J.~Petean, \emph{Low energy nodal solutions to the Yamabe equation},
J. Differential Equations \textbf{268}~(2020),~\href{https://doi.org/10.1016/j.jde.2019.11.043}{6576--6597}.

%\bibitem{Friedlander73}
%F.~G.~Friedlander, \emph{An inverse problem for radiation fields}, Proc. London Math. Soc. (3) \textbf{27}~(1973),~\href{https://doi.org/10.1112/plms/s3-27.3.551}{551--576}.

%\bibitem{Friedlander80}
%F.~G.~Friedlander, \emph{Radiation fields and hyperbolic scattering theory},
%Math. Proc. Cambridge Philos. Soc. \textbf{88}~(1980),~\href{https://doi.org/10.1017/S0305004100057819}{483--515}.

\bibitem{FN}
S.~Fu\v{c}\'{\i}k and J.~Ne\v{c}as, \emph{Spectral theory of nonlinear operators},
in \emph{Proceedings of Equadiff~III} (Brno, 1972), M.~R\'ab and J.~Vosmansk\'y (eds.),
Univ. J.~E.~Purkyn\v{e}, Brno, 1973, pp.~\href{https://dml.cz/handle/10338.dmlcz/700074}{163--174}.

\bibitem{Gerard}
P.~G\'erard, \emph{Description du d\'efaut de compacit\'e de l'injection de Sobolev},
ESAIM Control Optim. Calc. Var. \textbf{3}~(1998),~\href{https://doi.org/10.1051/cocv:1998107}{213--233}.

\bibitem{Grillakis}
M.~G.~Grillakis, \emph{Regularity and asymptotic behavior of the wave equation with a critical nonlinearity},
Ann. of Math. (2) \textbf{132}~(1990),~\href{https://doi.org/10.2307/1971427}{485--509}.

%\bibitem{Grinis}
%R.~Grinis, \emph{Quantization of time-like energy for wave maps into spheres}, Comm. Math. Phys. \textbf{352}~(2017),~\href{https://doi.org/10.1007/s00220-016-2766-9}{641--702}.

%\bibitem{HM}
%R.~E.~Howe and C.~C.~Moore, \emph{Asymptotic properties of unitary representations}, J. Funct. Anal. \textbf{32}~(1979),~\href{https://doi.org/10.1016/0022-1236(79)90078-8}{72--96}.

\bibitem{IM}
T.~Iwaniec and G.~Martin, \emph{\href{https://doi.org/10.1093/oso/9780198509295.001.0001}{Geometric Function Theory and Non-linear Analysis}},
Oxford Mathematical Monographs, Oxford University Press, Oxford, 2001.

%\bibitem{JL}
%J.~Jendrej and A.~Lawrie, \emph{Soliton resolution for the energy-critical nonlinear wave equation in the radial case},
%Ann. PDE \textbf{9}~(2023),~\href{https://doi.org/10.1007/s40818-023-00159-4}{Paper No.~18}.

\bibitem{JLS}
J.~Jendrej, A.~Lawrie, and W.~Schlag, \emph{Continuous in time bubble decomposition for the harmonic map heat flow},
Forum Math. Pi \textbf{13}~(2025),~\href{https://doi.org/10.1017/fmp.2024.15}{e4, 1--37}.

\bibitem{JK}
A.~Jensen and T.~Kato, \emph{Spectral properties of Schr\"odinger operators and time-decay of the wave functions},
Duke Math. J. \textbf{46}~(1979),~\href{https://doi.org/10.1215/S0012-7094-79-04631-3}{583--611}.

%\bibitem{Jia}
%H.~Jia, \emph{Soliton resolution along a sequence of times with dispersive error for type II singular solutions to focusing energy critical wave equation},
%\mbox{\href{https://arxiv.org/abs/1510.00075v2}{arXiv:1510.00075v2} (2016)}.

\bibitem{Kadar}
I.~Kadar, \emph{Construction of multi-soliton solutions for the energy critical wave equation in dimension 3},
\mbox{\href{https://arxiv.org/abs/2409.05267v1}{arXiv:2409.05267v1} (2024)}.

\bibitem{KenigMerle}
C.~E.~Kenig and F.~Merle, \emph{Global well-posedness, scattering and blow-up for the energy-critical focusing non-linear wave equation},
Acta Math. \textbf{201}~(2008),~\href{https://doi.org/10.1007/s11511-008-0031-6}{147--212}.

\bibitem{LP}
J.~M.~Lee and T.~H.~Parker, \emph{The Yamabe problem}, Bull. Amer. Math. Soc. (N.S.) \textbf{17}~(1987),~\href{https://doi.org/10.1090/S0273-0979-1987-15514-5}{37--91}.

%\bibitem{LiShenWangWei}
%L.~Li, R.~Shen, C.~Wang, and L.~Wei, \emph{Asymptotic behaviour of non-radiative solution to the wave equations},
%J. Differential Equations \textbf{441}~(2025),~\href{https://doi.org/10.1016/j.jde.2025.113547}{Paper No.~113547}.

%\bibitem{LiShenWei}
%L.~Li, R.~Shen, and L.~Wei, \emph{Explicit formula of radiation fields of free waves with applications on channel of energy},
%Anal. PDE \textbf{17}~(2024),~\href{https://doi.org/10.2140/apde.2024.17.723}{723--748}.

\bibitem{Morrey}
C.~B.~Morrey, Jr., \emph{On the analyticity of the solutions of analytic non-linear elliptic systems of partial differential equations. Part I. Analyticity in the interior},
Amer. J. Math. \textbf{80}~(1958),~\href{https://doi.org/10.2307/2372830}{198--218}.

\bibitem{MW}
M.~Musso and J.~Wei, \emph{Nondegeneracy of nodal solutions to the critical Yamabe problem},
Comm. Math. Phys. \textbf{340}~(2015),~\href{https://doi.org/10.1007/s00220-015-2462-1}{1049--1107}.

\bibitem{MS}
S.~B.~Myers and N.~E.~Steenrod, \emph{The group of isometries of a Riemannian manifold}, Ann. of Math. (2) \textbf{40}~(1939),~\href{https://doi.org/10.2307/1968928}{400--416}.

\bibitem{NP}
S.~L.~N.~Neves and A.~Pistoia, \emph{Nondegeneracy of low-energy nodal solutions to the Yamabe equation}, \mbox{\href{https://arxiv.org/abs/2610.40960v2}{arXiv:2610.40960v2} (2026)}.

\bibitem{PS}
I.~Patyi and S.~B.~Simon, \emph{On real analytic Banach manifolds},
J. Lond. Math. Soc. (2) \textbf{80}~(2009),~\href{https://doi.org/10.1112/jlms/jdp031}{375--387}.

\bibitem{Pillai}
M.~Pillai, \emph{Global, non-scattering solutions to the quintic, focusing semilinear wave equation on $\mathbb{R}^{1+3}$},
\mbox{\href{https://arxiv.org/abs/2108.12024v1}{arXiv:2108.12024v1} (2021)}.

\bibitem{Premoselli}
B.~Premoselli, \emph{A priori estimates for finite-energy sign-changing blowing-up solutions of critical elliptic equations},
Int. Math. Res. Not. IMRN (2024),~no.~6,~\href{https://doi.org/10.1093/imrn/rnad237}{5212--5273}.

\bibitem{Rosen}
G.~Rosen, \emph{Minimum value for $c$ in the Sobolev inequality $\n{\phi^{3}}\leq c\n{\nabla\phi}^{3}$},
SIAM J. Appl. Math. \textbf{21}~(1971),~\href{https://doi.org/10.1137/0121004}{30--32}.

\bibitem{ShatahStruwe}
J.~Shatah and M.~Struwe, \emph{Regularity results for nonlinear wave equations},
Ann. of Math. (2) \textbf{138}~(1993),~\href{https://doi.org/10.2307/2946554}{503--518}.

\bibitem{ShenMultibubble}
R.~Shen, \emph{Nonexistence of multi-bubble radial solutions to the 3D energy critical wave equation}, \mbox{\href{https://arxiv.org/abs/2603.21602v1}{arXiv:2603.21602v1} (2026)}.

%\bibitem{Simon}
%L.~Simon, \emph{Asymptotics for a class of non-linear evolution equations, with applications to geometric problems},
%Ann. of Math. (2) \textbf{118}~(1983),~\href{https://doi.org/10.2307/2006981}{525--571}.

\bibitem{Struwe}
M.~Struwe, \emph{A global compactness result for elliptic boundary value problems involving limiting nonlinearities},
Math. Z. \textbf{187}~(1984),~\href{https://doi.org/10.1007/BF01174186}{511--517}.

\bibitem{StruweWave}
M.~Struwe, \emph{Globally regular solutions to the $u^{5}$ Klein-Gordon equation},
Ann. Scuola Norm. Sup. Pisa Cl. Sci. (4) \textbf{15}~(1988),~\href{https://www.numdam.org/item/ASNSP_1988_4_15_3_495_0/}{495--513}.

\bibitem{Talenti}
G.~Talenti, \emph{Best constant in Sobolev inequality}, Ann. Mat. Pura Appl. (4) \textbf{110}~(1976),~\href{https://doi.org/10.1007/BF02418013}{353--372}.

\bibitem{Topping}
P.~Topping, \emph{Winding behaviour of finite-time singularities of the harmonic map heat flow},
Math. Z. \textbf{247}~(2004),~\href{https://doi.org/10.1007/s00209-003-0582-3}{279--302}.

\bibitem{Weth}
T.~Weth, \emph{Energy bounds for entire nodal solutions of autonomous superlinear equations},
Calc. Var. Partial Differential Equations \textbf{27}~(2006),~\href{https://doi.org/10.1007/s00526-006-0015-3}{421--437}.

\bibitem{GT}
D.~Gilbarg and N.~S.~Trudinger, \emph{\href{https://doi.org/10.1007/978-3-642-61798-0}{Elliptic Partial Differential Equations of Second Order}},
2nd ed., Classics in Mathematics, Springer-Verlag, Berlin, 2001.

\end{thebibliography}
\end{document}